%% file: thesis.tex
\input{Preamble/preamble}

\begin{document}

\input{FrontMatter/frontmatter}
  \input{MainMatter/mainmatter}

\input{BackMatter/backmatter}
\end{document}

%% file: Preamble/preamble.tex
\documentclass[oneside,language=en]{jkuthesis}
\input{Preamble/definitions}

\input{Preamble/fonts}

\input{Preamble/packages}

\input{Preamble/commands}

\input{Preamble/glossaries}

\DeclareFieldFormat[article,inproceedings,incollection,inbook]{titlecase}{\ifcurrentfield{title}{\MakeSentenceCase*{#1}}{#1}}
\hypersetup{
  pdftitle={Structural Properties and Control of Flat Systems: Quasi-Static Feedback Linearization and Triangular Forms},
  pdfauthor={Georg Hartl}
}

%% file: Preamble/definitions.tex
\thesisset{
  frontcoverlanguage=en,
  sworndeclarationlanguage=en,
  title={ Structural Properties and Control of Flat Systems: Quasi-Static Feedback Linearization and Triangular Forms},
  author={Dipl.-Ing.\\ \mbox{Georg Hartl}},
  authorsex=m, %
  institute={\mbox{Institute of} \mbox{Control Systems}
  },
  thesistype=diss,
  degree=drtechn,
  study={Technische Wissenschaften},
  supervisor={\mbox{Univ.-Prof.} \mbox{Dipl.-Ing. Dr.techn.} \mbox{Markus Sch{\"o}berl}},
  supervisorsex=m, %
  secondexaminer={\mbox{Assoz. Univ.-Prof.} \mbox{Dipl.-Ing. Dr.techn.} \mbox{Hubert Gattringer}}, %
  secondexaminersex=m, %
  assistance=false,
  assistant={Assistant Name},
  city={Linz},
  day={DD},
  month={September},
  year={2026}
}

\aboutauthor{\emph{\Author} lorem ipsum dolor sit amet, consectetuer adipiscing elit. Ut purus elit, vestibulum ut, placerat ac, adipiscing vitae, felis. Curabitur dictum gravida mauris. Nam arcu libero, nonummy eget, consectetuer id, vulputate a, magna.}

\aboutthesis{\lipsum[1]}

%% file: Preamble/fonts.tex
\def\mainfontname{TeX Gyre Pagella}
\def\mathfontname{TeX Gyre Pagella Math}
\def\sansfontname{Source Sans Pro}
\def\monofontname{Source Code Pro}

\def\mainnormalname{Regular}
\def\sansnormalname{Regular}
\def\mononormalname{Regular}

\def\mainboldname{Bold}
\def\sansboldname{Semibold}
\def\monoboldname{Bold}

\def\mainitalicname{Italic}
\def\sansitalicname{Italic}

\def\mainbolditalicname{Bold Italic}
\def\sansbolditalicname{Semibold Italic}

\ifLuaTeX
  \newfontfamily\rmfamilyliningnumbers[
    Ligatures={TeX,Common},
    Numbers=Lining,
    BoldFont=\mainfontname{} \mainboldname{},
    ItalicFont=\mainfontname{} \mainitalicname{},
    BoldItalicFont=\mainfontname{} \mainbolditalicname{},
    SlantedFont=\mainfontname{} \mainnormalname{},
    BoldSlantedFont=\mainfontname{} \mainboldname{},
    SmallCapsFeatures={FakeSlant=0},
    SlantedFeatures={FakeSlant=0.2},
    BoldSlantedFeatures={FakeSlant=0.2}
    ]{\mainfontname{} \mainnormalname{}}
  
  \ifx\rmfamilyliningnumbers\undefined\else
  \fi
\fi

%% file: Preamble/packages.tex
\usepackage{enumitem}
\usepackage{moreenum}
\usepackage{amsmath}
\usepackage{amssymb}
\usepackage{mathtools}
\usepackage{xspace}
\usepackage{arydshln}
\usepackage{indentfirst}
\usepackage{cleveref}
\usepackage{tikz-cd}
\usepackage{aliascnt}
\usetikzlibrary{calc,tikzmark}
\definecolor{zone}{gray}{0.8}

\makeatletter
\@ifundefined{ie}{\typeout{>>> ie is NOT defined}}{\typeout{>>> ie IS defined: \meaning\ie}}
\@ifundefined{eg}{\typeout{>>> eg is NOT defined}}{\typeout{>>> eg IS defined: \meaning\eg}}
\makeatother

%% file: Preamble/commands.tex
\DeclareMathOperator*{\spn}{span}    %
\newcommand{\Spn}[1]{\spn\left\{#1\right\}}        %
\newcommand{\spnb}[1]{\spn\bigl\{#1\bigr\}}
\newcommand{\spnB}[1]{\spn\Bigl\{#1\Bigr\}}
\DeclareMathOperator*{\rk}{rank}    
\newcommand{\Rk}[1]{\rk\left(#1\right)}       
\newcommand{\Rkb}[1]{\rk\bigl(#1\bigr)}

\newcommand{\Dim}[1]{\dim\left(#1\right)}
\newcommand{\cauchy}{\mathcal{C}}
\newcommand{\Cauchy}[1]{\mathcal{C}\bigl(#1\bigr)}
\DeclareMathOperator{\D}{d}
\DeclareMathOperator{\Lie}{L}
\DeclareMathOperator{\ad}{ad}
\newcommand{\Ad}[3]{\ad^{#1}_{#2} #3}
\newcommand{\Mod}{\operatorname{~mod~}}
\newcommand{\pad}[1]{\partial_{#1}}
 
\newcommand{\crk}[1]{\underset{#1}{\subset}}
\DeclareMathOperator{\image}{im}

\newcommand{\dif}{\mathop{}\!\mathrm{d}}
\newcommand{\ddif}{d_{\mathrm{diff}}}
\newcommand{\ddiff}[1]{d_{\mathrm{diff}}(#1)}
\newcommand{\dmax}{d_{\mathrm{max}}}
\newcommand{\dmin}{d_{\mathrm{min}}}
\newcommand{\drp}{d_{rp}}

\newcommand{\crkone}{\underset{1}{\subset}}
\newcommand{\crktwo}{\underset{2}{\subset}}
\newcommand{\crksub}[1]{\underset{#1}{\subset}}
\newcommand{\idxsum}[1]{\vert #1 \vert}
\newcommand{\rotsubset}{\mathrel{\rotatebox[origin=c]{90}{$\underset{1}{\subset}$}}}

\newcommand{\M}{\mathcal{M}}
\newcommand{\X}{\mathcal{X}}
\newcommand{\T}{\mathcal{T}}
\newcommand{\U}{\mathcal{U}}
\newcommand{\Y}{\mathcal{Y}}
\newcommand{\W}{\mathcal{W}}
\newcommand{\V}{\mathcal{V}}
\newcommand{\R}{\mathbb{R}}
\newcommand{\N}{\mathcal{N}}
\newcommand{\On}{\mathcal{O}}
\newcommand{\Ts}{\T^\ast}

\newcommand{\XUlu}{\mathcal{X}\times\U_{[0,l_u]}}

\newcommand{\TX}{\T(\X)}
\newcommand{\TsX}{\Ts(\X)}
\newcommand{\TpX}{\T_p(\X)}
\newcommand{\TspX}{\Ts_p(\X)}
\newcommand{\TXU}{\T(\X\times\U)}

\newcommand{\Dd}{\mathcal{D}}
\newcommand{\Ed}{\mathcal{E}}
\newcommand{\Fd}{\mathcal{F}}
\newcommand{\Ld}{\mathcal{L}}
\newcommand{\Pc}[1]{\mathcal{P}_{#1}}
\newcommand{\Qc}[1]{\mathcal{Q}_{#1}}

\newcommand{\zdot}{\dot{z}}
\newcommand{\xidot}{\dot{\xi}}
\newcommand{\chidot}{\dot{\chi}}
\newcommand{\zetadot}{\dot{\zeta}}

\newcommand{\inv}{\includegraphics[width=.8em]{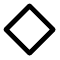}}
\newcommand{\notinv}{\includegraphics[width=.8em]{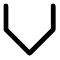}}
\newcommand{\myleftbrace}[1]{\left\{ \vphantom{\rule{0pt}{#1}} \right.}

\renewcommand{\ie}{i.\,e.,\@\xspace}
\renewcommand{\eg}{e.\,g.,\@\xspace}

\newcommand{\eqdashrule}{\noalign{\vskip4pt\hbox to \linewidth{\leaders\hbox{- }\hfill}\vskip4pt}}

\numberwithin{DefThmLemCorRem}{chapter}

\newaliascnt{definition}{DefThmLemCorRem}
\newtheorem{definition}[definition]{Definition}
\aliascntresetthe{definition}

\newaliascnt{theorem}{DefThmLemCorRem}
\newtheorem{theorem}[theorem]{Theorem}
\aliascntresetthe{theorem}

\newaliascnt{corollary}{DefThmLemCorRem}
\newtheorem{corollary}[corollary]{Corollary}
\aliascntresetthe{corollary}

\newaliascnt{proposition}{DefThmLemCorRem}
\newtheorem{proposition}[proposition]{Proposition}
\aliascntresetthe{proposition}

\newaliascnt{lemma}{DefThmLemCorRem}
\newtheorem{lemma}[lemma]{Lemma}
\aliascntresetthe{lemma}

\newaliascnt{remark}{DefThmLemCorRem}
\newtheorem{remark}[remark]{Remark}
\aliascntresetthe{remark}

\newaliascnt{exmpl}{DefThmLemCorRem}
\newtheorem{exmpl}[exmpl]{Example}
\aliascntresetthe{exmpl}

\newaliascnt{algorithm}{DefThmLemCorRem}
\newtheorem{algorithm}[algorithm]{Algorithm}
\aliascntresetthe{algorithm}

\newaliascnt{property}{DefThmLemCorRem}

\aliascntresetthe{property}

\crefname{definition}{definition}{definitions}
\Crefname{definition}{Definition}{Definitions}
\crefname{theorem}{theorem}{theorems}
\Crefname{theorem}{Theorem}{Theorems}
\crefname{corollary}{corollary}{corollaries}
\Crefname{corollary}{Corollary}{Corollaries}
\crefname{proposition}{proposition}{propositions}
\Crefname{proposition}{Proposition}{Propositions}
\crefname{lemma}{lemma}{lemmas}
\Crefname{lemma}{Lemma}{Lemmas}
\crefname{remark}{remark}{remarks}
\Crefname{remark}{Remark}{Remarks}
\crefname{exmpl}{example}{examples}
\Crefname{exmpl}{Example}{Examples}
\crefname{algorithm}{algorithm}{algorithms}
\Crefname{algorithm}{Algorithm}{Algorithms}
\crefname{property}{property}{properties}
\Crefname{property}{Property}{Properties}

%% file: Preamble/glossaries.tex
\newglossaryentry{api}{
  name={API},
  description={An Application Programming Interface (API) is a particular set
of rules and specifications that a software program can follow to access and
make use of the services and resources provided by another particular software
program that implements that API}}

\newglossaryentry{eg}{name={e.g.},
  description={for example (Latin \emph{exempli gratia})},
  type=abbrev}
\newglossaryentry{ie}{name={i.e.},
  description={that is (Latin \emph{id est})},
  type=abbrev}

\newacronym{lvm}{LVM}{Logical Volume Manager}
\newacronym{lsi}{LSI}{Least Squares Identification}

\newglossaryentry{pi}{name={$\pi$},
  description={Mathematical constant, the ratio of a circle's circumference to its diameter, approximately equal to 3.14159},
  type=symb}
\newglossaryentry{e}{name={$e$},
  description={Euler's number, a mathematical constant, approximately equal to 2.71828},
  type=symb}

%% file: FrontMatter/frontmatter.tex
\frontcover
\frontmatter

\input{FrontMatter/abstract}

\input{FrontMatter/to}
\input{FrontMatter/acknowledgement}
\cleardoublepage
\tableofcontents*

%% file: FrontMatter/abstract.tex
\chapterabstract
\thispagestyle{empty}
\newcommand{\red}[1]{\textcolor{red}{#1}}

The introduction of the system property \emph{differential flatness}, which allows for modifying a nonlinear system via endogenous dynamic feedback so that it possesses the input--output behavior of decoupled integrator chains, \ie the exact linearization of a nonlinear system, together with
its application to control can be considered a milestone of nonlinear control
theory.
Differential flatness allows for systematic solutions to, \eg trajectory
planning and stable tracking.
Flatness-based tracking control design is a two-step procedure, in which
the nonlinear system is first exactly linearized.
Subsequently, a tracking controller can be designed using linear methods.
Exploiting flatness relies on a \emph{flat output} of the system, \ie on a set
of functions that may depend on the state, the inputs, and finitely many of its
time derivatives and that conversely allows for expressing the state and input variables in terms of this flat output and its time derivatives.

The research addressed in this thesis is twofold.
First, we address the exact linearization via quasi-static state
feedback, and the corresponding tracking control design, for a class of
flat mechanical systems in both classical and generalized state-space
representation.
The control laws under consideration feed back only measurable state variables
and preserve the state dimension, thereby achieving a minimal order of
the tracking-error dynamics.
By means of the structural properties of the considered system class, we
show that stable tracking of rest-to-rest transitions is only possible for
certain lengths of the integrator chains, and we present a systematic
procedure for trajectory tracking control design.

While flatness-based tracking control design can only be applied once a flat
output is known, the computation of a flat output is in general
nontrivial, as no generally applicable necessary and sufficient
conditions exist to verify flatness of multi-input systems.
The second aspect of flatness examined in this thesis therefore concerns
structural properties of flat systems that contribute both to deriving
procedures for computing or verifying flat output candidates and to
establishing verifiable sufficient conditions for flatness using \emph{flat
	triangular forms}, \ie system representations in which a flat output is
given by the top state variables.
Based on an existing flat triangular form for control-affine two-input
systems that has a very general structure, we develop an algorithm that
identifies candidates for flat-output components.
Moving on to three-input systems, we establish structural properties of the
time derivatives of a flat output that depends solely on the state and the
input.
Based on this derivative structure, we provide a detailed characterization of
when such three-input systems can be rendered exactly linearizable via static
feedback after a minimal number of prolongations of suitably chosen
	inputs following a static input transformation, and we introduce a general
flat triangular form for three-input systems together with a geometric
characterization in terms of a given $x$-flat output that depends solely on the state.
Finally, considering control-affine systems with at least three inputs,
we present a structurally flat triangular form that is obtained by
	combining linear subsystems with a so-called \emph{multi-chained form}.
For two specific instances of this triangular form, we present necessary and
sufficient conditions that determine whether a control-affine system can
be transformed into these normal forms via static state and input
transformations. If this test succeeds, one finds a flat output without having
to explicitly transform the system into the triangular form.

\chapterkurzfassung
\thispagestyle{empty}

Die Einführung \emph{differentieller Flachheit} als Systemeigenschaft, die es
erlaubt, das Eingangs-Ausgangs-Verhalten eines nichtlinearen
Systems durch eine endogene dynamische Rückführung so zu verändern, dass es
sich wie entkoppelte Integratorketten verhält, kann als ein Meilenstein der
nichtlinearen Regelungstheorie betrachtet werden.
Basierend auf differentieller Flachheit können im Allgemeinen
nichttriviale Aufgaben wie Trajektorienplanung oder Trajektorienfolgeregelung
systematisch gelöst werden.
Dabei erfolgt der Entwurf flachheitsbasierter Folgeregelungen im
Wesentlichen in zwei Schritten.
Zuerst wird das System mithilfe einer endogenen dynamischen Rückführung
exakt linearisiert.
Anschließend wird für das linearisierte System mit linearen Methoden ein
Folgeregler entworfen.
Um Flachheit für regelungstechnische Aufgaben zu nutzen, benötigt man einen
\emph{flachen Ausgang}, d.\,h. einen Satz von
Funktionen, die vom Zustand, dem Eingang sowie endlich vielen
Zeitableitungen des Eingangs abhängen können und die umgekehrt eine
Parametrierung des Zustands und des Eingangs anhand dieser Funktionen und
deren Zeitableitungen erlauben.

Diese Arbeit behandelt im Wesentlichen zwei Themengebiete.
Zuerst widmen wir uns der exakten Linearisierung mittels quasistatischer
Zustandsrückführung für eine Klasse mechanischer Systeme sowohl in
klassischer als auch in verallgemeinerter Zustandsraumdarstellung.
Die daraus resultierenden Folgeregelungen verwenden nur messbare
Zustandsgrößen als rückgeführte Signale.
Außerdem entspricht die Ordnung des geschlossenen Kreises der des
ursprünglichen Systems, womit eine in Summe minimale Ordnung der
Folgefehlerdynamik erreicht werden kann.
Des Weiteren nutzen wir die Eigenschaften der betrachteten
Systemklasse, um zu zeigen, dass eine stabile Folgeregelung für
	Übergänge zwischen Ruhelagen nur für bestimmte Längen der
	Integratorketten realisierbar ist, und wir präsentieren eine
systematische Methode zum Entwurf dieser
	Trajektorienfolgeregelungen.

Der Entwurf flachheitsbasierter Folgeregelungen ist nur dann möglich, wenn
ein flacher Ausgang bekannt ist.
Die Berechnung flacher Ausgänge ist im Allgemeinen jedoch eine sehr
schwierige Aufgabe, da es keinen allgemein gültigen Test gibt, um
nichtlineare Systeme mit mehreren Eingängen auf Flachheit zu prüfen.
Die zweite Fragestellung, der wir uns im Rahmen dieser Arbeit widmen,
beschäftigt sich somit mit strukturellen Eigenschaften flacher Systeme,
die einerseits dazu beitragen, Algorithmen zur Berechnung und
Verifikation von Kandidaten flacher Ausgänge zu entwerfen, und
andererseits dazu, rechentechnisch handhabbare hinreichende Bedingungen
für Flachheit zu formulieren.
Für Letzteres haben sich strukturell \emph{flache Dreiecksformen}~-- also Normalformen, die einen flachen Ausgang in
Form ihrer obersten Zustandsvariablen besitzen~-- als praktikabel erwiesen.
Basierend auf einer bereits bekannten, sehr allgemein gehaltenen
strukturell flachen Dreiecksform für eingangsaffine Systeme mit zwei
Eingängen entwerfen wir einen Algorithmus, der dazu dient,
Kandidaten flacher Ausgänge zu identifizieren.
Für Systeme mit drei Eingängen und einem flachen Ausgang, der nur vom
Zustand und von den Eingangsgrößen abhängt, formulieren wir
strukturelle Eigenschaften der Zeitableitungen dieses flachen Ausgangs.
Darauf aufbauend beschreiben wir für einen gegebenen flachen Ausgang, wann
diese Systeme nach einer minimalen Anzahl an Prolongationen geeignet
gewählter, statisch transformierter Eingänge durch eine statische Rückführung
exakt linearisierbar sind.
Zusätzlich stellen wir eine möglichst allgemeine strukturell flache
Dreiecksform für eingangsaffine Systeme mit drei Eingängen vor und
beschreiben diese geometrisch vollständig anhand eines gegebenen,
	ausschließlich vom Zustand abhängenden flachen Ausgangs.
Schließlich präsentieren wir für eingangsaffine Systeme mit mindestens
	drei Eingängen eine strukturell flache Dreiecksform, die auf einer
	sogenannten \emph{Multi-Chained-Form} basiert.
Für zwei Vertreter dieser Dreiecksform formulieren wir überprüfbare
notwendige und hinreichende Bedingungen, um zu testen, ob ein
eingangsaffines System mittels einer regulären Zustands- und einer
	statischen Eingangstransformation in eine dieser Dreiecksformen transformiert
werden kann.
Dabei liefert ein positiver Test eine Vorschrift, um einen
flachen Ausgang zu berechnen, ohne das System explizit in die
	jeweilige Dreiecksform transformieren zu müssen.

%% file: FrontMatter/to.tex
\chapter*{}
\thispagestyle{empty}
\vspace*{\fill}
\begin{center}
	\Large\textit{To Anamaria}
\end{center}
\vspace*{\fill}

%% file: FrontMatter/acknowledgement.tex
\chapteracknowledgement
\thispagestyle{empty}

While pursuing my undergraduate studies at the Johannes Kepler University Linz, it would never have occurred to me that I would one day conduct research in the field of applied mathematics for dynamical systems theory, let alone write a doctoral thesis on it.
However, attending the graduate courses on the control of nonlinear systems using geometric methods sparked my curiosity for this field.
These courses were taught by Markus Schöberl, who eventually became my supervisor and who initiated and led the FWF project P36473, which financially supported the creation of this work.
His talent for explaining, for making hard topics accessible, and his focus on core ideas not only shaped my trajectory towards conducting research in the incredibly broad and exciting field of the control of nonlinear dynamical systems, but also proved invaluable throughout this research, whenever new ideas were needed or old ones led nowhere, for which I am deeply thankful.
Second, I am very grateful to Conrad Gstöttner and Bernd Kolar.
Their comprehensive insights and extraordinary abilities in the geometric analysis of flat systems were undoubtedly indispensable.
I am especially thankful for Conrad's ideas, the fruitful discussions, and his comprehensive preliminary works, which at times made it hard to find anything new, but which, on the other hand, laid in large part the foundation for the outcome of this work.
Of course, thanks also go to my colleagues Johannes, Kevin, Lukas, Mathias, Moritz, Raphael, and Simon from the Institute of Control Systems for their contributions to daily life at the institute, fruitful lunch discussions, and more or less fruitful investment tips.
Finally, I want to thank my wife, Anamaria, for her unconditional support that kept me sane and motivated, especially when long hours and even longer equations tried to achieve the opposite.
Without her, I would not even have started this journey.

%% file: MainMatter/mainmatter.tex
\mainmatter

\chapter{Introduction}\label{ch:introduction}
\input{MainMatter/01_introduction/00_introduction.tex}

\chapter{Mathematical Foundations}\label{ch:foundations}
\input{MainMatter/02_foundations/00_foundations_intro.tex}
\input{MainMatter/02_foundations/01_foundations_manifolds.tex}
\input{MainMatter/02_foundations/02_foundations_tangentBundle.tex}
\input{MainMatter/02_foundations/03_foundations_cotangentBundle.tex}
\input{MainMatter/02_foundations/04_foundations_LieDerivative.tex}
\input{MainMatter/02_foundations/05_foundations_distributions.tex}
\input{MainMatter/02_foundations/07_foundations_Frobenius.tex}
\input{MainMatter/02_foundations/08_foundations_controlSystems.tex}
\chapter{Differential Flatness}\label{ch:flatness}
\input{MainMatter/03_flatness/00_flatness_intro.tex}
\input{MainMatter/03_flatness/01_flatness_history.tex}
\input{MainMatter/03_flatness/02_flatness_stateInputManifold.tex} 		%
\input{MainMatter/03_flatness/03_flatness_definition.tex} 		%

\chapter{Exact Linearization and Trajectory Tracking}\label{ch:exactLin}
\input{MainMatter/04_exactLinearization/00_exactLinearization_intro.tex}
\input{MainMatter/04_exactLinearization/01_exactLinearization_statesInputs.tex}

\input{MainMatter/04_exactLinearization/02_exactLinearization_feedbackClasses.tex}

\input{MainMatter/04_exactLinearization/03_exactLinearization_staticFeedback.tex}
\input{MainMatter/04_exactLinearization/04_exactLinearization_dynamicFeedback.tex}
\input{MainMatter/04_exactLinearization/05_exactLinearization_quasistaticFeedbackBrunovsky.tex}
\input{MainMatter/04_exactLinearization/06_exactLinearization_quasistaticFeedbackClassic.tex}
\input{MainMatter/04_exactLinearization/07_exactLinearization_endogenousFeedbackGeneralized.tex}

\chapter{Exact Linearization of Lagrangian Control Systems}\label{ch:Lagrangian}
\input{MainMatter/05_Lagrangian/00_Lagrangian_intro.tex}
\input{MainMatter/05_Lagrangian/01_Lagrangian_LagrangianControlSystems.tex}
\input{MainMatter/05_Lagrangian/02_Lagrangian_exactLinearization_clcs.tex}
\input{MainMatter/05_Lagrangian/03_Lagrangian_exactLinearization_glcs.tex}

\input{MainMatter/05_Lagrangian/04_Lagrangian_FBC_gantry_crane.tex}
\input{MainMatter/05_Lagrangian/05_Lagrangian_conclusion.tex}

\chapter{Linearization via Prolongation}\label{ch:prolong}
\input{MainMatter/06_prolongations/00_prolongations_intro.tex}
\input{MainMatter/06_prolongations/01_prolongations_knownResults.tex}

\input{MainMatter/06_prolongations/02_prolongations_mainResults.tex}
\input{MainMatter/06_prolongations/03_prolongations_examples.tex}
\input{MainMatter/06_prolongations/04_prolongations_conclusion.tex}

\chapter{On Triangular Forms for Control-Affine Two-Input Systems}\label{ch:2GTF}
\input{MainMatter/07_2GTF/00_2GTF_intro.tex}
\input{MainMatter/07_2GTF/01_2GTF_knownResults.tex}
\input{MainMatter/07_2GTF/02_2GTF_mainResults.tex}
\input{MainMatter/07_2GTF/03_2GTF_examples.tex}
\input{MainMatter/07_2GTF/04_2GTF_proofs.tex}
\input{MainMatter/07_2GTF/05_2GTF_conclusion.tex}
\chapter{On Triangular Forms for Control-Affine Three-Input Systems}\label{ch:3GTF}
\input{MainMatter/08_3GTF/00_3GTF_intro.tex}
\input{MainMatter/08_3GTF/01_3GTF_preliminaries.tex}
\input{MainMatter/08_3GTF/02_3GTF_mainResults.tex}

\input{MainMatter/08_3GTF/03_3GTF_examples.tex}
\input{MainMatter/08_3GTF/04_3GTF_proofs.tex}
\input{MainMatter/08_3GTF/05_3GTF_conclusion.tex}

\chapter{A Flat Triangular Structure Based on a Multi-Chained Form}\label{ch:MCTF}
\input{MainMatter/09_multiChained/00_multiChained_intro.tex}
\input{MainMatter/09_multiChained/01_multiChained_knownResults.tex}

\input{MainMatter/09_multiChained/02_multiChained_mainResults.tex}
\input{MainMatter/09_multiChained/03_multiChained_examples.tex}
\input{MainMatter/09_multiChained/04_multiChained_proofs.tex}
\input{MainMatter/09_multiChained/05_multiChained_conclusion.tex}

%% file: MainMatter/01_introduction/00_introduction.tex
Engineering practice is fundamentally concerned with designing applications that achieve high performance under resource and stability constraints.
Fulfilling these demands requires a detailed understanding of the underlying physical processes. 
For systems that evolve continuously in time, dynamical models based on differential equations are arguably the most widely used framework.
Dynamical systems described by linear first-order ordinary differential equations of the form\vspace{-0.5ex}
\begin{align}\label{eq:intro:lin_sys}
	\begin{aligned}
		\dot{x}&=Ax + Bu\, ,
	\end{aligned}\vspace{-0.5ex}
\end{align}
with the state $x \in \mathbb{R}^n$, the input $u \in \mathbb{R}^m$, and constant matrices $A\in\mathbb{R}^{n\times n}$ and $B\in\mathbb{R}^{n\times m}$, \ie linear time-invariant systems, have been extensively studied in the second half of the 20th century.
Their study was directly linked to the growing interest in control engineering as a discipline that examines how to choose the freely assignable variable $u$ (the control input) using, \eg state feedback,  such that the system \eqref{eq:intro:lin_sys} exhibits a certain desired behavior.
The systematic treatment of systems in \emph{state-space representation} \eqref{eq:intro:lin_sys} in the 1960s by, \eg Kalman \parencite*{Kalman:GeneralTheoryControl:1960, Kalman:MathematicalDescriptionLinear:1963}, led to a variety of powerful methods for the solution of feedforward and feedback design problems universally applicable to linear time-invariant systems.

Even though linear state-space models work surprisingly well for a wide range of engineering tasks, their dynamics are not rich enough to capture the behavior of technological problems generally encountered in areas like robotics, aerospace or autonomous driving.
To describe the dynamics of a significantly extended spectrum of practical applications, we consider ordinary differential equations of the form\vspace{-0.5ex}
\begin{align}\label{eq:intro:nonlin_sys}
	\begin{aligned}
		\dot{x}&=f(x,u)\, ,
	\end{aligned}\vspace{-0.5ex}
\end{align}
where the right-hand side is represented by smooth functions $f$ of the state $x \in \mathcal{X}$ and the input $u \in \mathcal{U}$ evolving on $n$- and $m$-dimensional manifolds $\mathcal{X}$ and $\mathcal{U}$. 
In general, the dot-operator denotes differentiation with respect to an independent variable. For physical systems, this variable is time, conventionally denoted by $t$.
In contrast to the linear case, the situation regarding feedforward and feedback design for the unrestricted class of systems \eqref{eq:intro:nonlin_sys} is considerably more involved, since smoothness of $f$ alone imposes too little structure to permit systematic design procedures that apply in full generality. 
Given structural properties of specific subclasses of \eqref{eq:intro:nonlin_sys}, a particularly appealing strategy is to restrict to systems that can be rendered equivalent to a linear system by state and feedback transformations, thereby making the methods developed for~\eqref{eq:intro:lin_sys} available again.

In this thesis, we study nonlinear systems of the form~\eqref{eq:intro:nonlin_sys} that exhibit the structural property of \emph{differential flatness}, which we will from now on simply refer to as \emph{flatness}. 
The notion of flatness was introduced in the 1990s by Fliess, Lévine, Martin and Rouchon \parencite*{FliessLevineMartinRouchon:OnFlatSystems:NOLCOS:1992-2, FliessLevineMartinRouchon:SurLesSystemesPlats:1992, FliessLevineMartinRouchon:FlatnessDefect:IJC:1995}, and has since become a central concept of nonlinear control theory.
Loosely speaking, a control system of the form~\eqref{eq:intro:nonlin_sys} is flat if there exists an $m$-tuple of differentially independent functions of the form 
\begin{equation}\label{eq:intro:flat_output}
	y = \varphi(x, u, \dot u, \ldots, u^{(\nu)} )\, ,
\end{equation}
where $u^{(\nu)}$ represents the $\nu$-th time derivative of $u$, such that the state $x$ and the input $u$ can be expressed in terms of the functions~\eqref{eq:intro:flat_output} and finitely many of their time derivatives via the map
\begin{subequations}\label{eq:intro:flat_param}
	\begin{align}
		&\begin{aligned}\label{eq:intro:flat_param_x}
			x=F_x(y,\dot{y},\ldots,y^{(r-1)})\, ,
		\end{aligned}\\
		&\begin{aligned}\label{eq:intro:flat_param_u}
			u=F_u(y,\dot{y},\ldots,y^{(r)})\,.
		\end{aligned}
	\end{align}
\end{subequations}
We call the $m$-tuple of functions~\eqref{eq:intro:flat_output} a \emph{flat output} of the given system and the associated map~\eqref{eq:intro:flat_param} a \emph{flat parameterization}.
The flatness property establishes a one-to-one correspondence between the solutions $(x(t),u(t))$ of a flat system~\eqref{eq:intro:nonlin_sys} and the sufficiently often differentiable trajectories $y(t)$ of a flat output, since every solution determines a unique trajectory $y(t)$, and, conversely, every such $y(t)$ yields a solution $(x(t),u(t))$ by substitution into the flat parameterization~\eqref{eq:intro:flat_param}.
As all system trajectories are parameterized by the flat output and its time derivatives, the evolution of every state and control variable is obtained without integration.
A similar notion, of underdetermined differential equations whose solutions can be expressed without integration, was already studied by \textcite{Hilbert:DGn:1912} and \textcite{Cartan:1914}.

The correspondence between the solutions of a flat system and the trajectories of a flat output gives rise to constructive procedures that significantly simplify trajectory planning and feedback controller design, both tasks that are nontrivial for general nonlinear systems.
Since its introduction, flatness-based methods have been applied successfully across many fields of engineering, including mechanical systems such as cranes, robotic manipulators, ground vehicles, and aerial vehicles \parencite[see, \eg][]{FliessLevineMartinRouchon:FlatnessDefect:IJC:1995, Martin:AircraftControl:1996, Mellinger:MinimumSnapQuadrotor:2011,  Tang:FlatnessMobileRobot:2011}, 
electrical systems such as DC, synchronous, and induction motors and DC-DC converters \parencite[see, \eg][]{Low:LinPMSM:1995, Martin:InductionMotors:1996, Sira-Ramirez:FlatnessDCDC:1996}, and process systems such as chemical reactors \parencite[see, \eg][]{Rothfuss:FlatnessChemicalReactor:1996}.
A comprehensive list of mechanical systems that are flat is provided by \textcite{Murray:CatalogFlatMechSys:1995} and \textcite{Martin:FlatSystemsEquivalenceFeedback:2001}, while \textcite{SoheilHamedani:FlatnessPowerSystemsReview:2016} published a catalog of different classes of flat electrical power systems.
Moreover, the flatness-based approach has also been extended to the class of infinite-dimensional systems, such as nonlinear systems with delays and systems with distributed parameters modeled by boundary-controlled partial differential equations \parencite[see, \eg][]{Mounier:FlatnessNonlinearDelay:1998, Laroche:MotionPlanningHeat:2000, Meurer:TrackingControlBoundary:2009}.

In flatness-based tracking control design, one typically applies an endogenous feedback law---in simple terms, a feedback law involving only system variables, \ie states, inputs, and time derivatives of inputs---that \emph{exactly linearizes} the system, such that the closed-loop input--output dynamics is given by $m$ integrator chains
\begin{equation}\label{eq:intro:exact_lin}
	y_j^{(l_j)} = w_j, \quad j=1,\ldots,m\, ,
\end{equation}
with respective lengths $l_j$, between a new input $w$ and the flat output $y$.
Thus, once a linearizing feedback for a given flat system has been found, designing a controller that stably tracks trajectories of a flat output $y(t)$ reduces to applying linear control methods to the exactly linearized system~\eqref{eq:intro:exact_lin}.
For a system with a given flat output, flatness-based trajectory tracking control design can therefore be summarized as a two-step procedure. 
First, exactly linearize the system via a suitable endogenous feedback such that the feedback modified system behaves like $m$ decoupled integrator chains~\eqref{eq:intro:exact_lin}.
Second, design a trajectory tracking controller based on the linear input--output behavior~\eqref{eq:intro:exact_lin}.

The construction of a linearizing feedback law is itself an active research problem, with several distinct approaches that differ in their advantages and limitations.
\textcite{FliessLevineMartinRouchon:LieBacklundEquivalence:TAC:1999} have shown that the exact linearization of flat systems is systematically achievable by applying endogenous dynamic feedback of the form
\begin{equation*}\label{eq:intro:fb_dynamic}
	\begin{aligned}
		\dot z & = f_z(x,z,w), \\
		u & = \Phi_u(x,z,w).
	\end{aligned}
\end{equation*} 
However, this approach has the disadvantage of increasing the order of the closed-loop system dynamics, consequently resulting in an increased order of the tracking error dynamics. 
As an alternative, \textcite{DelaleauRudolph:ControlQuasiStaticGen:IJC:1998} demonstrated that every flat system is linearizable by a quasi-static feedback law 
\begin{equation}\label{eq:intro:fb_brunovsky}
	u=\Phi_u(\Tilde{x}_B, w, \dot w, \ldots, w^{(\beta)})
\end{equation}
of a so-called \emph{generalized Brunovský state} $\Tilde{x}_B$ that consists of suitably chosen consecutive time derivatives of the flat output $y$ meeting $\Dim{\Tilde{x}_B}=\Dim{x}$.\footnote{The notions \emph{classical} and \emph{generalized} are used to distinguish between a so-called generalized state-space representation $\dot{\tilde{x}} = f(\tilde{x}, u, \dot u, \ldots, u^{(\gamma)})$ with the generalized state $\tilde x$, where the right-hand side explicitly depends on time derivatives of the input $u$, and a classical state-space representation~\eqref{eq:intro:nonlin_sys} with classical state $x$.}
Consequently, applying such a feedback law preserves the order of the closed-loop system dynamics. 
However, $\Tilde{x}_B$ consists of time derivatives of the flat output and is typically not among the measured system variables.
More importantly, even when $\Tilde{x}_B$ is available, the new input $w$ introduced by~\eqref{eq:intro:fb_brunovsky} cannot always be assigned independently of the classical state $x$, in which case no tracking control law based on~\eqref{eq:intro:fb_brunovsky} achieves asymptotic tracking of the flat output.
Hence, the exact linearization of nonlinear control systems by a quasi-static feedback law 
\begin{equation}\label{eq:intro:fb_classical}
	u=\Phi_u(x,w, \dot w, \ldots,  w^{(\beta)})
\end{equation}
of the \emph{classical state} $x$ is of significant interest. For systems in classical state-space representation~\eqref{eq:intro:nonlin_sys} with a flat output of the form $ y = \varphi(x, u) $, known as $(x, u)$-flat systems, \textcite{Delaleau:FiltrationsFeedbackSynthesis-I:1998} showed in a differential-algebraic setting that a linearizing feedback law of the form \eqref{eq:intro:fb_classical} is guaranteed to exist. 
In a differential-geometric framework, \textcite{Gstottner:TrackingControl:SIGMA:2024} derived similar results and presented an algorithm that determines the lengths of the integrator chains~\eqref{eq:intro:exact_lin} and the associated linearizing quasi-static feedback~\eqref{eq:intro:fb_classical}.

Given their various practical applications, flatness-based trajectory tracking of mechanical systems described by the Lagrangian formalism is particularly relevant.
The first major topic of this thesis is the exact linearization and tracking control design of minimally underactuated configuration flat Lagrangian systems, \ie a class of mechanical systems with $p$ degrees of freedom, $p-1$ inputs, and a flat output depending only on configuration variables \parencite[see, \eg][]{Rathinam:MinimallyUnderactuatedLagrangian:SIAM:1998}.
The contributions are as follows:

\begin{itemize}
	\item \textbf{Exact linearization of classical Lagrangian control systems.} We study the exact linearization of configuration flat Lagrangian control systems with $p$ degrees of freedom and $p-1$ inputs by quasi-static feedback of classical states. 
	First, we present a detailed analysis of the structure of the parameterization of the system variables by the flat output. 
	Based on that, we systematically construct a linearizing quasi-static feedback law of the classical state such that the closed-loop system behaves like decoupled integrator chains. 
	Our approach shows that the construction of a generalized Brunovský state can be completely circumvented. 
	Furthermore, we present a method for determining the lengths of the integrator chains achieved by quasi-static feedback laws that allow for rest-to-rest transitions \parencite[see][]{Hartl:ExactLinearizationClassical:LHMNC:2024}.
	\item \textbf{Exact linearization of generalized Lagrangian control systems.} We examine the exact linearization of configuration flat Lagrangian control systems in generalized state-space representation with $p$ degrees of freedom and $p-1$ control inputs by quasi-static feedback of the generalized state. 
	We formally introduce generalized Lagrangian control systems, which are obtained when configuration variables are considered as inputs instead of forces.
	For this system class, we present all possible lengths of integrator chains that can be achieved via an exact linearization by quasi-static feedback of the generalized state while enabling rest-to-rest transitions.
	We show that such feedback laws can be systematically derived without using generalized Brunovský states \parencite[see][]{Hartl:ExactLinearizationGeneralized:MTNS:2024, Hartl:ExakteLinearisierung:AT:2025}. 
	\item \textbf{Tracking control design for classical and generalized Lagrangian control systems.} We systematically design tracking control laws for classical and generalized Lagrangian control systems based on the exactly linearized systems.
	We compare both approaches via simulation of the two-dimensional gantry crane.
\end{itemize}

Once a flat output~\eqref{eq:intro:flat_output} and its corresponding flat parameterization~\eqref{eq:intro:flat_param} have been found, flatness-based control design can be conducted systematically.
Computing a flat output thus appears to be not only the decisive step in exploiting flatness, but also the most difficult one, as for general nonlinear multi-input systems, neither easily verifiable necessary and sufficient conditions for flatness nor computationally tractable methods for constructing flat outputs are known.
The literature contains many results establishing flatness for particular systems, but comparatively few that characterize flatness for entire classes.
For the system classes where a test is available, that test is typically constructive, since it does not merely verify flatness but simultaneously yields a solvable system of linear partial differential equations associated to a flat output.
While solving such a system of partial differential equations is not entirely trivial, it is not regarded as the principal difficulty in this thesis.
Well-known classes of flat systems, for which a comprehensive solution is provided by \textcite{Jakubczyk:Linearization:1980, Hunt:LinEquTimeVarying:1981}, are \emph{static feedback linearizable} (SFL\footnote{We use \emph{SFL} as an abbreviation for \emph{static feedback linearization} and, by extension, for the associated notion of \emph{static feedback linearizability}.}) systems, \ie systems that can be exactly linearized by a static state feedback 
\begin{equation*}
	u=\Phi_u(x,w)\, .
\end{equation*}
Further system classes that admit verifiable tests for flatness include driftless two-input systems, as well as two-input and multi-input systems that become static feedback linearizable after a two-fold and a one-fold prolongation of a suitably chosen control, respectively \parencite[see, \eg][]{Martin:DriftlessSystems:1994, Nicolau:FlatnessMultiInputDiffOne:SIAM:2017, Gstottner:NecSuffCondDiffTwo:IJC:2023}.
An effective alternative to deriving necessary and sufficient conditions for flatness of specific system classes is the characterization of structurally flat triangular forms, in which the flat output typically appears among the top variables \parencite[see, \eg][]{Martin:DriftlessSystems:1994, Bououden:TriangularZeroFlat:2011, Li:CharacterizationECF:2013, Li:MultiChainedWithDrift:2016, Gstottner:TFBasedOnECF:IJC:2022}.
For various flat triangular forms, complete characterizations are available that involve only differentiation and algebraic operations, thereby providing sufficient conditions for flatness together with tractable procedures for computing flat outputs.
The second part of this thesis is therefore devoted to such structurally flat triangular forms and provides the following contributions:

\begin{itemize}
	\item \textbf{Structural results on linearization via prolongations.} We derive sufficient conditions under which flat multi-input systems become SFL via a minimal number of prolongations. For $(x,u)$-flat three-input systems, we describe the structure of the time derivatives of the flat-output components under suitable input transformations and we characterize SFL via a minimal number of prolongations in terms of the relative degrees, the highest derivative orders occurring in the flat parameterization and the minimal dynamic extension that renders the system SFL \parencite[see][]{Hartl:Prolongations:CDC:2026}.
	\item \textbf{Structural results on triangular forms for control-affine two-input systems.} We examine a broadly applicable triangular normal form for $x$-flat control-affine systems with two inputs. First, we show that this triangular form encompasses a wide range of established normal forms. Next, we prove that any $(x,u)$-flat two-input system can be transformed into this triangular structure after a finite number of prolongations of each input. Finally, we introduce a refined algorithm for identifying candidates for $x$-flat outputs. Through illustrative examples, we demonstrate the usefulness of our results. In particular, we show that the refined algorithm exceeds the capabilities of existing methods for computing flat outputs based on triangular forms \parencite[see][]{Hartl:AlgoGTF2:ICSTCC:2025}.
	\item \textbf{A general structurally flat triangular form for three-input systems.} We introduce the general structurally flat triangular form for $x$-flat control-affine three-input systems and present necessary and sufficient conditions for a system with a given $x$-flat output to be static feedback equivalent (SFE) to this form. We prove that every $(x,u)$-flat three-input system that is SFL via a minimal number of prolongations can be transformed into the general triangular form after a finite number of input prolongations \parencite[see][]{Hartl:ThreeInputGTF:CDC:2026}.
	\item \textbf{A flat triangular structure based on a multi-chained form.} We introduce a structurally flat triangular form for control-affine systems with at least three inputs that is based on a multi-chained form. For two specific instances of this structure, we provide complete geometric characterizations, \ie necessary and sufficient conditions under which a control-affine system is static feedback equivalent to the respective triangular form. These characterizations yield sufficient conditions for differential flatness and, in turn, constructive procedures for computing flat outputs \parencite[see][]{Hartl:MultiChained:ECC:2026}.
\end{itemize}
\newpage
The present work is structured as follows.
Chapter~\ref{ch:foundations} covers the mathematical foundations.
Chapter~\ref{ch:flatness} introduces flatness within the differential-geometric framework used throughout the thesis.
Chapter~\ref{ch:exactLin} recasts the concepts of exact linearization via endogenous feedback and flatness-based trajectory tracking control design in the differential-geometric framework of this work.
Chapter~\ref{ch:Lagrangian} shows how a linearizing quasi-static feedback can be systematically designed for minimally underactuated Lagrangian control systems in classical and generalized state-space representation. 
Furthermore, it is demonstrated how to design a trajectory tracking controller based on these results.
\Cref{ch:prolong} studies when flat multi-input systems become SFL via a minimal number of prolongations, and presents detailed results for three-input systems.
\Cref{ch:2GTF} provides structural results on a general triangular form for control-affine two-input systems and derives a refined algorithm for computing candidates for $x$-flat outputs.
\Cref{ch:3GTF} presents a general triangular form for three-input systems, while \Cref{ch:MCTF} introduces a structurally flat triangular form based on a multi-chained form.
All chapters are accompanied by illustrating examples and concluding remarks.

%% file: MainMatter/02_foundations/00_foundations_intro.tex
The development of differential geometry and the study of dynamical systems are closely linked and have continually influenced each other.
One of the reasons is that the solution of a dynamical system generally evolves on a manifold, \ie a space that locally looks like an open subset of the Euclidean space.
How the system trajectories change over time is then described by vectors tangent to the manifold under consideration, collected into vector fields. By means of differential geometry, dynamical systems, and thus control systems, can be treated as geometric objects in a coordinate-free manner. 
This coordinate-invariant description further allows system properties to be characterized in a way that can be tested independently of the choice of coordinates. 
There exist numerous books studying differential geometry itself, or treating dynamical systems within a differential-geometric framework. 
This chapter presents only the basic concepts of differential geometry used throughout this work. 
For readers without a background in geometry the presentation of these concepts may be too brief. 
We refer, for instance, to \textcite{Boothby:DifferentiableManifolds:1975,Abraham:TensorAnalysis:1988,Spivak:DiffGeoIntro:1999,Lee:SmoothManifolds:2012} for a comprehensive introduction to this admittedly very broad subject.
Additionally, \textcite{ Nijmeijer:NonlinearSystems:1990, Isidori:NonlinearSystems:1995, Sastry:NonlinearSystems:1999} provide detailed introductions to geometric methods in the area of control theory. 

%% file: MainMatter/02_foundations/01_foundations_manifolds.tex
\section{Smooth Manifolds, Maps, Fibered Manifolds and Fiber Bundles}\label{sec:foundations:manifolds}

\begin{figure}
	\centering
	\includegraphics[width=1.0\textwidth]{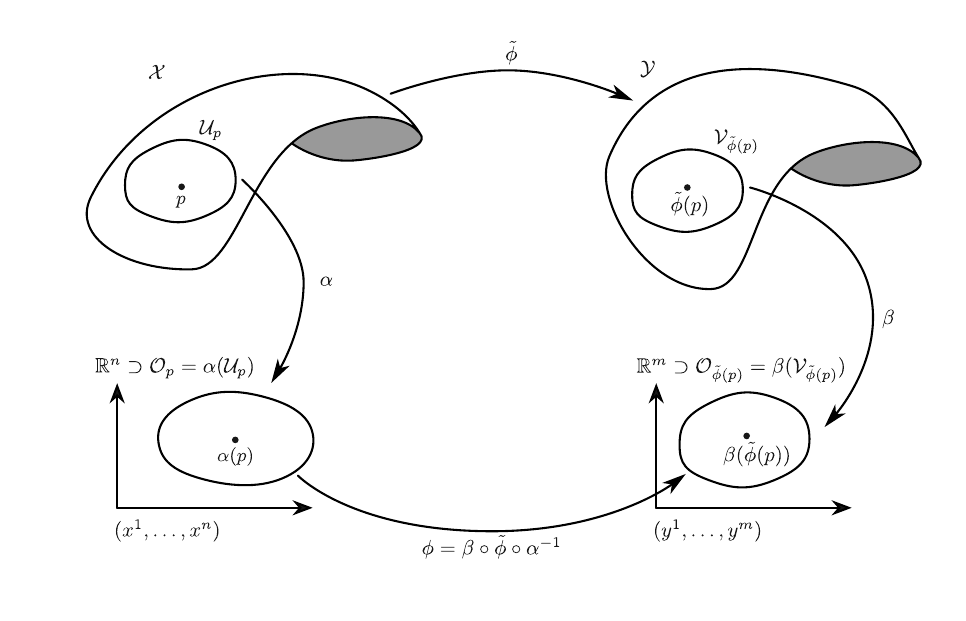}
	\caption{Maps between smooth manifolds.}
	\label{fig:prelim:manifold_map}
\end{figure}

Throughout this thesis, we adopt the Einstein summation convention and omit the index range whenever it is clear from context.
Further, we use the symbols $\subset$ and $\supset$ in the inclusive sense, allowing equality.
Let $\X$ be an $n$-dimensional smooth manifold.
As shown on the left-hand side of Figure~\ref{fig:prelim:manifold_map}, a \emph{coordinate chart} on $\X$ is a pair $(\U_p, \alpha)$ where $\U_p$ is an open neighborhood of $p \in \X$ and $\alpha: \U_p \rightarrow \On_p$ is a homeomorphism from $\U_p$ to an open subset $\On_p = \alpha(\U_p) \subset \mathbb{R}^n$.
The map $\alpha$ is called a \emph{coordinate map}, and the coordinate functions $(x^1,\ldots,x^n)$ defined by $\alpha: \U_p \rightarrow \On_p,\, p \mapsto (x^1(p), \ldots, x^n(p))$ are called \emph{local coordinates} on $\U_p$.

\textbf{Maps.}~Let $C^\infty(\X)$ denote the set of smooth functions $f: \X \rightarrow \mathbb{R}$.
Given a second manifold $\Y$ with $\dim(\Y) = m$, a smooth map $\tilde\phi: \X \rightarrow \Y$ generalizes the notion of a smooth function.
Figure~\ref{fig:prelim:manifold_map} illustrates two charts $(\U_p, \alpha)$ and $(\V_{\tilde\phi(p)}, \beta)$ with local coordinates $(x^1,\ldots,x^n)$ and $(y^1,\ldots,y^m)$.
Provided $\tilde\phi(\U_p) \subset \V_{\tilde\phi(p)}$, the composite map
\vspace{-0.5ex}
\begin{equation}
	\label{eq:foundations:coordinatemap}
	\phi = \beta \circ \tilde\phi \circ \alpha^{-1}: \On_p \rightarrow \On_{\tilde\phi(p)}
\end{equation}
\vspace{-0.5ex}
is well defined and called a \emph{coordinate representation} of $\tilde\phi$.
In local coordinates, \eqref{eq:foundations:coordinatemap} is given by $y=\phi(x)$ with the components $y^j = \phi^j(x)$, $j = 1,\ldots,m$.
Since we work throughout in local coordinates, these coordinate representations are our primary objects.
We introduce the underlying intrinsic map $\tilde\phi$ for completeness but do not rely on it in what follows.
Accordingly, we speak of a manifold $\X$ with local coordinates $(x^1,\ldots,x^n)$ rather than of the open subset $\On_p \subset \mathbb{R}^n$ determined by a coordinate chart $(\U_p, \alpha)$, and we directly work with the coordinate representation $\phi$. 
By slight abuse of notation, we usually write $\phi: \mathbb{R}^n \rightarrow \mathbb{R}^m$, or $\phi: \X \rightarrow \Y$ when we want to keep the underlying manifolds in view.

\textbf{Rank, diffeomorphisms, and submersions.}~The $m \times n$ Jacobian of an $m$-tuple of functions $\phi = (\phi^1,\ldots,\phi^m)$ is denoted by $\pad{x}\phi$.
The \emph{rank} of a smooth map $\phi: \X \rightarrow \Y$ at a point $p$ is the rank of its Jacobian $\pad{x}\phi$ at $p$.
The map $\phi$ has \emph{constant rank} if this rank is the same at every point $p \in \X$.
Unless specified otherwise, we restrict attention to subsets of $\X$ on which all maps have constant rank and all regularity conditions are satisfied.
For $\dim(\X) = \dim(\Y) = n$, a smooth map $\phi: \R^n \rightarrow \R^n, \, (x^1,\ldots,x^n) \mapsto (\phi^1(x),\ldots,\phi^n(x))$ is a local \emph{diffeomorphism} if it has a smooth inverse on a neighborhood of $p$.
By the inverse function theorem, this holds if and only if its Jacobian has full rank, \ie $\rk(\pad{x}\phi) = n$.
For $\dim(\X) > \dim(\Y)$, the map $\phi: \R^n \rightarrow \R^m, \, (x^1,\ldots,x^n) \mapsto (\phi^1(x),\ldots,\phi^m(x))$ is a \emph{submersion} if its Jacobian has full rank, \ie $\rk(\pad{x}\phi) = m$.
Constant-rank maps admit a normal form in adapted local coordinates by the \emph{constant-rank theorem} \parencite[see, \eg][]{Lee:SmoothManifolds:2012}.
For a map of constant rank $k$, there exist adapted local coordinates around $p$ and $\phi(p)$ in which $\phi: (x^1,\ldots,x^n) \mapsto (x^1,\ldots,x^k,0,\ldots,0)$, with $m-k$ trailing zeros.
In particular, a submersion corresponds to $k = m$, for there always exist local coordinates such that $\phi: (x^1,\ldots,x^n) \mapsto (x^1,\ldots,x^m)$.
Its $m$ component functions can then be completed by $n-m$ further functions $\phi^{m+1}(x),\ldots,\phi^n(x)$ to a local diffeomorphism $\phi = (\phi^1(x),\ldots,\phi^n(x))$.

\textbf{Fibered manifolds and fiber bundles.}~Let $\Ed$ and $\mathcal{B}$ be two manifolds, where $\dim(\Ed)=n$, $\dim(\mathcal{B})=m$, and $n>m$, together with a  surjective submersion $\pi:\Ed \rightarrow \mathcal{B}$. The associated triple $(\Ed, \pi, \mathcal{B})$ is then called a \emph{fibered manifold}, and $\Ed$, $\mathcal{B}$, and $\pi$ are referred to as the total space, the base space and the projection, respectively.
The \emph{fiber} of a point $p \in \mathcal{B}$ is given by the $(n-m)$-dimensional submanifold $\Ed_p=\pi^{-1}(p) \subset \Ed$.
Since $\pi$ is a submersion, around each point of $\Ed$ there exist coordinates that are \emph{adapted} to the fibered manifold in the sense that $(x^1, \ldots, x^m)$ are local coordinates for the base space $\mathcal{B}$ and $(x^1, \ldots, x^m,u^1, \ldots, u^{n-m})$ represent local coordinates for the total space $\Ed$. In these \emph{adapted coordinates}, the projection $\pi$ reads $\pi(x,u)=x$, so the base coordinates $x$ stay constant along each fiber.

A fibered manifold $(\Ed, \pi, \mathcal{B})$ is a \emph{fiber bundle} if it is locally trivial, \ie there exist a manifold $\mathcal{F}$ (the \emph{typical fiber}) and a diffeomorphism $\psi_p:\pi^{-1}(\mathcal{V}_p)\rightarrow \mathcal{V}_p \times \mathcal{F}$ defined on an open neighborhood $\mathcal{V}_p \subset \mathcal{B}$ around a point $p \in \mathcal{B}$ such that $\mathrm{pr}_1\circ\psi_p=\pi$.
Local triviality means that the bundle $(\mathcal{E}, \pi, \mathcal{B})$ is, over a neighborhood $\mathcal{V}_p$ of each point, indistinguishable from the trivial bundle $(\mathcal{V}_p \times \mathcal{F}, \mathrm{pr}_1, \mathcal{V}_p)$, and all fibers are diffeomorphic to the typical fiber $\mathcal{F}$, as the following diagram shows:
\begin{equation*}
	\begin{tikzcd}[column sep=large, row sep=large]
		\pi^{-1}(\mathcal{V}_p) \arrow[rr, "\psi_p", ""'] \arrow[dr, "\pi"'] & & \mathcal{V}_p \times \mathcal{F} \arrow[dl, "\mathrm{pr}_1"] \\
		& \mathcal{V}_p &
	\end{tikzcd}
\end{equation*}
The diffeomorphism $\psi_p$ is called the \emph{local trivialization} over $\mathcal{V}_p$.
If $\Ed=\mathcal{B}\times \mathcal{F}$ with $\pi=\mathrm{pr}_1$ holds globally, the fiber bundle is called \emph{trivial}. 
The Möbius strip is an example of a fiber bundle that is non-trivial.

The notion of a \emph{section} transfers the idea of the \emph{graph of a function} $f:\mathbb{R}\rightarrow\mathbb{R}^n$ to a fibered manifold $(\mathcal{E},\pi,\mathcal{B})$.
A section is a smooth map $\sigma:\mathcal{B}\rightarrow\mathcal{E}$ that is a right inverse of the projection, \ie $\pi\circ\sigma=\mathrm{id}_\mathcal{B}$, assigning to each base point $p\in\mathcal{B}$ an element $\sigma(p)\in \Ed$ of the fiber above it.
The condition $\pi(\sigma(p))=p$ simply requires $\sigma(p)$ to lie in the fiber over $p$.
This generalizes the idea of a graph of a function, as the total space $\mathcal{E}$ need not be a Cartesian product, and identifies the base $\mathcal{B}$ with the image $\sigma(\mathcal{B})\subset\mathcal{E}$ as an embedded submanifold.
We denote the set of all smooth sections of $(\mathcal{E},\pi,\mathcal{B})$ by $\Gamma(\mathcal{E})$.

A \emph{vector bundle} is a fiber bundle whose typical fiber $\mathcal{F}$ is a vector space and whose trivializations restrict to a linear isomorphism on each fiber.
That is, on the overlap $\mathcal{V}_{\alpha} \cap \mathcal{V}_{\beta}$ of two trivializations $\psi_\alpha,\psi_\beta$ the transition map takes the form
\begin{equation*}\label{eq:prelim:vb_transition}
	(\psi_\alpha\circ\psi_\beta^{-1})(x,v)=(x,\,A(x)v),
\end{equation*}
where $A(x)$ is a linear invertible map. Hence, the fibers transform linearly and possess a well-defined vector-space structure.
The canonical example of a vector bundle is the \emph{tangent bundle} $(T(\X),\tau_\X,\X)$, whose fiber over $p\in\X$ is the tangent space $\T_p\X$ introduced in the following section.

%% file: MainMatter/02_foundations/02_foundations_tangentBundle.tex
\section{Tangent Bundle and Vector Fields}\label{sec:foundations:tangentBundle}
\textbf{Tangent bundle.}~At each point $p\in\X$ the tangent space $\TpX$ is the $n$-dimensional vector space of tangent vectors at $p$. 
With respect to the local coordinates $(x^1,\ldots,x^n)$, a basis for $\TpX$ is given by the coordinate basis vectors $\{\partial_{x^1},\ldots,\partial_{x^n}\}$.
Collecting the tangent spaces over all points of $\X$ yields the total space
\begin{align*}\label{eq:prelim:tangent_bundle}
		\TX=\bigcup_{p\in\X}\TpX\,,
\end{align*}
which is a $2n$-dimensional manifold with induced coordinates $(x^i,\dot{x}^i)$, where the $\dot{x}^i$ refer to the basis $\{\partial_{x^i}\}$. 
With the natural projection $\tau_\X:\TX\rightarrow\X$ assigning each tangent vector its base point, we further define the vector bundle $(\TX, \tau_\X, \X)$, also known as the \textit{tangent bundle}.

\textbf{Vector fields.}~A vector field is a smooth section $v:\X\rightarrow\TX$ of the tangent bundle, \ie a smooth assignment of a tangent vector $v(p)\in\TpX$ to every point $p\in\X$. 
The set of all vector fields is denoted by $\Gamma(\TX)$. In local coordinates, a vector field $v$ reads
\begin{align*}
	\begin{aligned}
		v&=v^i(x)\partial_{x^i}\,,
	\end{aligned}
\end{align*}
with the smooth functions $v^i(x)$ as its components. 
Under a change of coordinates $\hat{x}=\Phi_{\hat x}(x)$ with inverse $x=\Phi_{x}(\hat{x})$, the components transform as
\begin{equation}\label{eq:prelim:vectorTransformation}
		\hat{v}^i(\hat{x})=(\partial_{x^k}\Phi^i_{\hat x}(x)v^k(x))\circ\Phi_{x}(\hat{x}).
\end{equation}
Hence, the vector field $v$ in new coordinates is of the form $v=\hat{v}^i(\hat{x})\partial_{\hat{x}^i}$.
Given a function $\alpha(x): \X \rightarrow \mathbb{R}$, it follows that $\alpha(x)v(x)$ is also a vector field. 
Hence, the set of all vector fields $\Gamma(\TX)$ forms a \emph{module} over the ring of smooth functions $C^\infty(\X)$.

\textbf{Straightening vector fields.}~Every vector field $v\in\Gamma(\TX)$ generates, at least locally, a flow $\phi_\tau:\X\rightarrow\X$, given by the general solution $x(\tau)=\phi_\tau(x(0))$ of the autonomous system
\begin{align*}
	\begin{aligned}
		\dot{x}^i(\tau)&=v^i(x(\tau))\,,&i&=1,\ldots,n,
	\end{aligned}
\end{align*}
where the dot denotes differentiation with respect to the curve parameter $\tau$. 
Around any point at which $v$ does not vanish, the flow can be used to straighten the vector field.
The local change of coordinates
\begin{align}\label{eq:prelim:flowbox}
	\begin{aligned}
		x&=\phi_{\hat{x}^1}\circ\psi(\hat{x}^2,\ldots,\hat{x}^n),
	\end{aligned}
\end{align}
with $\psi$ being any smooth map rendering \eqref{eq:prelim:flowbox} invertible, then yields the coordinate vector field $v=\partial_{\hat{x}^1}$. 
This is the content of the so-called \textit{flow-box theorem}.

%% file: MainMatter/02_foundations/03_foundations_cotangentBundle.tex
\newpage
\section{Cotangent Bundle and Covector Fields}\label{sec:foundations:cotangentBundle}
\textbf{Cotangent bundle.}~Dual to the tangent space, the cotangent space $\TspX$ at a point $p\in\X$ is the $n$-dimensional vector space of linear functionals, also called covectors or one-forms. 
In local coordinates, the cotangent space at a point $p$ is spanned by the holonomic basis $\{\dif x^1,\ldots,\dif x^n\}$, dual to $\{\partial_{x^i}\}$ in the sense that $\dif x^i(\partial_{x^j})=\delta^i_j$, with $\delta^i_j$ representing the Kronecker delta.
The union of $\TspX$ over all points on $\X$,
\begin{align*}
	\begin{aligned}
		\TsX&=\bigcup_{p\in\X}\TspX,
	\end{aligned}
\end{align*}
with induced coordinates $(x^i,\dot{x}_i)$ referring to the basis $\{\dif x^i\}$, is the total space of the so-called \textit{cotangent bundle} $(\TsX, \tau^\ast_\X, \X)$, with $\tau^\ast_\X$ denoting the natural projection $\tau^\ast_\X:\TsX\rightarrow\X$.

\textbf{Covector fields.}~A covector field, or differential one-form, is a smooth section $\omega:\X\rightarrow\TsX$ of the cotangent bundle, taking the form
\begin{align*}
	\begin{aligned}
		\omega&=\omega_i(x) \dif x^i
	\end{aligned}
\end{align*}
in local coordinates. 
The set of all covector fields is denoted by $\Gamma(\TsX)$. 
Under the change of coordinates $\hat{x}=\Phi_{\hat x}(x)$, with its inverse $x = \Phi_{x}(\hat x)$, the components transform as
\begin{align*}
	\begin{aligned}
		\hat{\omega}_i(\hat{x})&=(\omega_k(x)\circ\Phi_{x}(\hat{x}))\,\partial_{\hat{x}^i}\Phi^k_{x}(\hat{x}),
	\end{aligned}
\end{align*}
\ie oppositely to the components of a vector field \eqref{eq:prelim:vectorTransformation}. 
After such a coordinate transformation, $\omega$ is given by $\omega=\hat{\omega}_i(\hat{x})\dif\hat{x}^i$. 

The interior product is denoted by $\rfloor$ and maps a vector field and a covector field to a function on $\X$ via the relation $v \rfloor \omega = v^i \omega_i$.

\begin{remark}
	It is convenient to think of a vector field as a column-vector
	\begin{equation*}
		v(x) = 
		\begin{bmatrix}
			v^1(x) \\ v^2(x) \\ \vdots \\ v^n(x)
		\end{bmatrix} .
	\end{equation*}
	Similarly, we may think of a covector field $\omega$ as a row-vector
	\begin{equation*}
		\omega(x) = 
		\begin{bmatrix}
			\omega_1(x) & \omega_2(x) & \cdots & \omega_n(x)
		\end{bmatrix} .
	\end{equation*}
	Then, the interior product of $v$ and $\omega$ is simply the matrix product $\omega v = \omega_i v^i$.
\end{remark}

A distinguished covector field is the differential $\dif h$ of a function $h\in C^\infty(\X)$. 
In local coordinates, the differential $\dif h$ is given by $\dif h=\partial_{x^i}h\,\dif x^i$. 
We call a differential one-form $\omega$ exact if there exists a function $h\in C^\infty(\X)$ such that $\omega=\dif h$.

\textbf{Tensors.}~A tensor of type $(r,s)$ assigns each point $p \in \X$ a multi-linear map 
\begin{equation*}\label{eq:foundations:multi-linear_map}
	M_p: \underbrace{\TspX \times \cdots \times \TspX}_{\text{times }r} \times \underbrace{\TpX \times \cdots \times \TpX}_{\text{times }s} \rightarrow \mathbb{R} 
\end{equation*}
that takes $r$ covectors and $s$ vectors as inputs. 
A tensor field is the union of all maps $M_p$ over $\X$. 
In local coordinates, a tensor field of type $(r,s)$ takes the form
\begin{equation*}\label{eq:foundations:tensor_field}
	M = M^{j_1 \ldots j_r}_{i_1 \ldots i_s}(x) \dif x^{i_1} \otimes \cdots \otimes \dif x^{i_s} \otimes \partial_{x^{j_1}} \otimes \cdots \otimes \partial_{x^{j_r}} .
\end{equation*}
Hence, vector fields and covector fields are $(1,0)$ and $(0,1)$ tensors, respectively.

\section{Functional Dependence and Independence}
Following \textcite{Olver:LieGroupsDEn:1993}, we first introduce the notion of \emph{functional dependence} and \emph{independence}, and then state the associated criterion via differentials that is used throughout this thesis.

\begin{definition}\label{def:prelim:functional_dependence}
	Let $h^1,\ldots,h^k\in C^\infty(\X)$ be a set of smooth functions on $\X$. The functions $h^1,\ldots,h^k$ are called \emph{functionally dependent} if for each $p\in\X$ there exist a neighborhood $\mathcal{V}$ of $p$ with local coordinates $(x^1,\ldots,x^n)$, an open neighborhood $\mathcal{W}\subset\mathbb{R}^k$ of $h(p)$, and a smooth real-valued function $\psi(y^1,\ldots,y^k):\mathcal{W} \rightarrow \mathbb{R}$, not identically zero on any open subset of $\mathcal{W}$, such that
	\begin{equation*}
		\psi(h^1(x),\ldots,h^k(x))=0
	\end{equation*}
	for all $x\in\mathcal{V}$. Conversely, $h^1,\ldots,h^k$ are called \emph{functionally independent} if they are not functionally dependent on any open subset $\mathcal{V}\subset\X$.
\end{definition}

The following theorem provides conditions for functional dependence that can be verified by linear-algebraic means.

\begin{theorem}\label{thm:prelim:differentials_and_jacobian}
	Consider an $n$-dimensional manifold $\X$ and a $k$-tuple of smooth functions \mbox{$h=(h^1,\ldots,h^k):\X\rightarrow\mathbb{R}^k$}.
	On an open subset $\mathcal{V}\subset\X$ with local coordinates $(x^1,\ldots,x^n)$, the functions $h^1,\ldots,h^k$ are functionally dependent if and only if the differentials $\dif h^1,\ldots,\dif h^k$ are linearly dependent.
	Conversely, $h^1,\ldots,h^k$ are functionally independent on $\mathcal{V}$ if and only if the differentials $\dif h^1,\ldots,\dif h^k$ are linearly independent on $\mathcal{V}$.
\end{theorem}

\begin{proof}
	Let $p\in\X$ and let $\mathcal{V}$ be an open neighborhood of $p$ with local coordinates $(x^1,\ldots,x^n)$. 
	Further, let $\mathcal{W} \subset \mathbb{R}^k$ be an open neighborhood of $h(p)$.
	We prove the equivalence of the two statements (i) $h^1,\ldots,h^k$ are functionally dependent on $\mathcal{V}$, (ii) the differentials $\dif h^1,\ldots,\dif h^k$ are linearly dependent on $\mathcal{V}$.
	
	\smallskip\noindent(i)$\Rightarrow$(ii). 
	Assume (i) and that there exists a smooth function $\psi:\mathcal{W}\rightarrow\mathbb{R}$, not identically zero on any open subset of $\mathcal{W}$, such that $\psi(h(x))=0$ on $\mathcal{V}$. 
	The differential of $\psi(h(x))$ then satisfies the relation
	\begin{equation}
		\label{eq:prelim:differentials_and_jacobian_prf1}
		(\partial_{y^j}\psi)(\pad{x^i}h^j(x))\dif x^i = (\partial_{y^j}\psi) \dif h^j(x) = 0, \quad i = 1,\ldots, n, \quad j = 1,\ldots,k.
	\end{equation}
	Suppose, for contradiction, that $\dif h^1,\ldots,\dif h^k$ were linearly independent on $\mathcal{V}$. 
	Then $h$ would be a submersion on $\mathcal{V}$, and the image $h(\mathcal{V})$ would contain an open subset $\mathcal{U}\subset\mathcal{W}$. 
	Linear independence of the differentials applied to~\eqref{eq:prelim:differentials_and_jacobian_prf1} would force all coefficients $(\partial_{y^j}\psi)(h(x))$ to vanish on $\mathcal{V}$, so that $\partial_y\psi=0$ on $\mathcal{U}$. Together with $\psi(h(x))=0$ this would yield $\psi\equiv 0$ on $\mathcal{U}$, contradicting the assumption that $\psi$ is not identically zero on any open subset of $\mathcal{W}$.
	Hence, the differentials $\dif h^i$ are linearly dependent on $\mathcal{V}$.
	
	\smallskip\noindent(ii)$\Rightarrow$(i).
	Under the assumption (ii), and given the fact that the coefficients of the differentials $\dif h^1, \ldots, \dif h^k$ are the rows of the associated Jacobian $\partial_xh$, it follows that $\rk(\partial_xh)<k$ on $\mathcal{V}$, and by the regularity convention this rank is constant, say $\rk(\partial_xh)=r<k$.
	By the constant-rank theorem, see, \eg \parencite{Lee:SmoothManifolds:2012}, there exist local coordinates around $p$ and coordinates $(y^1,\ldots,y^k)$ on a neighborhood $\mathcal{W}$ of $h(p)$ in which $h: (x^1,\ldots,x^n)\mapsto(x^1,\ldots,x^r,0,\ldots,0)\,$.
	Choosing $\psi(y^1,\ldots,y^k)=y^k$ in these coordinates gives a smooth function on $\mathcal{W}$, not identically zero on any open subset of $\mathcal{W}$, with $\psi(h(x))=0$ near $p$, establishing functional dependence.
	
	Since the rank of $\partial_xh$ is constant on $\mathcal{V}$, the differentials are either linearly dependent or linearly independent throughout $\mathcal{V}$. The corresponding statement for functional independence is therefore the negation of (i) and (ii).
\end{proof}

In the case $k=n$, functional independence of $h^1,\ldots,h^n$ around $p\in\X$ makes the map $h: x\mapsto(h^1(x),\ldots,h^n(x))$ a local diffeomorphism by the inverse function theorem.
Hence, $h^i$ serve as local coordinates around $p$. 
If $k<n$ and the functions $h^1,\ldots,h^k$ are functionally independent, then $h$ is a \emph{submersion} on $\mathcal{V}$, and $h$ can be completed by $n-k$ further functions to a full local coordinate system \parencite[see, \eg][]{Lee:SmoothManifolds:2012}.

\begin{corollary}\label{cor:prelim:functional_dependence}
	Consider the smooth functions $g, h^1, \ldots, h^k \in C^\infty(\mathcal{V})$ defined on an open subset $\mathcal{V}\subset\X$, and let $h^1,\ldots,h^k$ be functionally independent on $\mathcal{V}$.
	Then, around each $p\in\mathcal{V}$, there exists a smooth function $\psi$ defined on a neighborhood of $h(p)$ in $\mathbb{R}^k$ such that $g=\psi(h^1,\ldots,h^k)$ if and only if $\dif g \in \spnb{\!\dif h^1, \ldots, \dif h^k}$.
	In this case $\psi$ is unique.
\end{corollary}

%% file: MainMatter/02_foundations/04_foundations_LieDerivative.tex
\section{Lie Derivative and Lie Bracket}\label{sec:foundations:LieDerivative}
The \textit{Lie derivative} measures the change of a geometric object along the flow of a vector field. 
For a function $h\in C^\infty(\X)$ and a vector field $v\in\Gamma(\TX)$ the Lie derivative of $h$ along $v$ is denoted by $\Lie_vh$, is again a smooth function on $\X$, and is given in coordinates by $\Lie_vh=v^i\partial_{x^i}h$. 
Iterated Lie derivatives are written $\Lie_v^kh=\Lie_v(\Lie_v^{k-1}h)$ for $k\geq 1$, with $\Lie_v^0h=h$. 

\textbf{Lie bracket.}~Given two vector fields $v,w \in\Gamma(\TX)$, the \textit{Lie bracket} $[v,w] \in\Gamma(\TX)$ is again a vector field.
It is defined through its action on functions $h\in C^\infty(\X)$ as the commutator of the Lie derivatives along $v$ and $w$, \ie
\begin{equation*}
	\Lie_{[v,w]}h=\Lie_v\Lie_wh-\Lie_w\Lie_vh,
\end{equation*}
and its local coordinate expression is given by
\begin{equation*}
	[v,w]=(v^j\partial_{x^j}w^i-w^j\partial_{x^j}v^i)\partial_{x^i}.
\end{equation*}
It can be shown that the Lie derivative of a vector field $w$ along a vector field $v$, defined via the flow of $v$, coincides with the Lie bracket, that is $\Lie_v w = [v,w]$.
The bracket defines an $\mathbb{R}$-bilinear, antisymmetric map \mbox{$[\cdot,\cdot]:\Gamma(\TX)\times\Gamma(\TX)\rightarrow\Gamma(\TX)$} that satisfies the Jacobi identity
\begin{equation*}
	[u,[v,w]]+[w,[u,v]]+[v,[w,u]]=0
\end{equation*}
for all $u,v,w\in\Gamma(\TX)$.
Equipped with this bracket, $\Gamma(\TX)$ is a \textit{Lie algebra} over $\mathbb{R}$.

The properties of the mathematical structure that is built by equipping $\Gamma(\TX)$ with the Lie bracket $[\cdot, \cdot]$ form the basis of various differential geometric approaches to analyze flat systems.
This thesis is no exception, as the properties of families of vector fields exploited for flatness analysis in later chapters are basically statements about how these vector fields behave under the Lie bracket.
While the bracket is $\mathbb{R}$-bilinear, it is not bilinear over $C^\infty(\X)$. 
Instead, for $\lambda,\mu\in C^\infty(\X)$, it follows that
\begin{equation}
	\label{eq:foundations:Leibniz}
	[\lambda v,\mu w] =\lambda\mu[v,w]+(\Lie_v\mu)\,\lambda w-(\Lie_w\lambda)\,\mu v\,.
\end{equation}
For repeated Lie brackets with a fixed vector field we use the notation
\begin{align*}
	\begin{aligned}
		\Ad{k}{v}{w}&=[v,\Ad{k-1}{v}{w}]\,,&k&\geq 1\,,&&\text{with}&\Ad{0}{v}{w}&=w\,.
	\end{aligned}
\end{align*}

%% file: MainMatter/02_foundations/05_foundations_distributions.tex
\section{Distributions and Codistributions }\label{sec:foundations:dist_codist}

\textbf{Distributions.}~In the literature on geometric control, see, \eg the work of \textcite{Bullo:GeometricControlMechanical:2005} or \textcite{Sastry:NonlinearSystems:1999}, a distribution $\Dd$ is commonly defined as a map that assigns to each point $p\in\X$ a subspace $\Dd(p)\subset\TpX$. 
The dimension of the subspace $\Dd(p)$ indicates the rank of the corresponding distribution $\Dd$ at $p$ and depends in general on the considered point $p \in \X$. 
If the rank is locally constant around $p$, then $p$ is a regular point of the distribution, and if every point of a distribution is regular, the distribution itself is called regular.
The definition of a distribution according to, \eg \textcite{Lee:SmoothManifolds:2012}, however, is the following: \textit{A distribution on $\X$ of rank $d$ is a rank-$d$ subbundle of $\TX$.}
Consequently, a distribution according to \textcite{Lee:SmoothManifolds:2012} corresponds to a regular distribution as introduced, \eg by \textcite{Bullo:GeometricControlMechanical:2005} or \textcite{Sastry:NonlinearSystems:1999}.
A (regular) rank-$d$ distribution $\Dd$ on $\X$ is then defined via the union
\begin{equation*}
	\Dd = \bigcup_{p\in\X} \Dd(p),
\end{equation*}
with $\Dd(p)$ denoting a $d$-dimensional linear subspace $\Dd(p) \subset \T_p(\X)$ for each $p \in \X$.
For smooth distributions $\Dd$, there exist for each point $p \in \X$ a neighborhood $\mathcal{V}$ with smooth vector fields $v_1, \ldots, v_d$ on $\mathcal{V}$ such that the corresponding tangent vectors $v_1(q),\ldots,v_d(q)$ form a basis of $\Dd(q)$ at every $q\in\V$.
In that case, we write
\begin{equation*}\label{eq:prelim:generated_distribution}
	\Dd = \spn\{ v_1, \ldots, v_d \},
\end{equation*}
\ie $\Dd$ is (locally) spanned by its (local) generators $v_1, \ldots, v_d$ over $C^\infty(\X)$. 

Throughout this thesis, we restrict ourselves to regular smooth distributions, \ie to smooth distributions in the sense of~\textcite{Lee:SmoothManifolds:2012}.
A vector field $v \in \Gamma(\T(\X))$ is said to \emph{belong} to a distribution $\Dd$,
written $v \in \Dd$, if $v(p) \in \Dd(p)$ holds for every $p \in \X$.
Since the vector fields belonging to $\Dd$ form a module over $C^\infty(\X)$, every
$v \in \Dd$ with $\Dd = \spn\{v_1, \ldots, v_d\}$ is of the form
\begin{equation*}
	v(x) = \alpha^1(x)v_1(x) + \ldots + \alpha^d(x)v_d(x).
\end{equation*}
Hence, $v \in \Dd$ implies that $v$ can be expressed via a linear combination of the vector fields $v_1, \ldots, v_d$ over $C^\infty(\X)$. 
We say that two vector fields $v$ and $w$ are \textit{collinear modulo a distribution} $\Dd$, denoted by $v = w \mod \Dd$, if there exist functions $\alpha,\beta \in C^\infty(\X)$, not both identically zero, such that $\alpha v + \beta w \in \Dd$.
Let $\Dd_1$ and $\Dd_2$ be two smooth distributions on $\X$. Their pointwise sum and intersection, defined fibrewise by
\begin{equation*}
	\begin{aligned}
		\begin{aligned}
			(\Dd_1+\Dd_2)(p) &= \{v_1 + v_2 \mid v_1 \in \Dd_1(p),\, v_2 \in \Dd_2(p)\},\\
			(\Dd_1\cap\Dd_2)(p) &= \{v \mid v \in \Dd_1(p) \text{ and } v \in \Dd_2(p)\},
		\end{aligned}
	\end{aligned}
\end{equation*}
for every $p \in \X$, are again distributions on $\X$.
While the smoothness of the distribution $\Dd_1+\Dd_2$ follows from the smoothness of $\Dd_1$ and $\Dd_2$, the distribution $\Dd_1 \cap \Dd_2$ is smooth in a neighborhood around a point $p \in \X$ if $p$ is a regular point for the distributions $\Dd_1, \Dd_2$ and $\Dd_1 \cap \Dd_2$. 

Let us consider a vector field $v \in \Gamma(\T(\X))$ and two distributions
\begin{equation*}
	\Dd_1 = \spn \{v_{1,1}, \ldots, v_{1,k} \}, \quad \text{ and } \quad \Dd_2 = \spn \{v_{2,1}, \ldots, v_{2,l} \}.
\end{equation*}
Then, $[\Dd_1, \Dd_2]$ is the distribution generated by all possible brackets $[v_{1,i}, v_{2,j}]$ with $1\leq i \leq k$ and $1 \leq j \leq l$, that is
\begin{equation*}
	[\Dd_1, \Dd_2] = \spn \{ [v_{1,1},v_{2,1}], \ldots, [v_{1,1},v_{2,l}], \ldots, [v_{1,k},v_{2,1}], \ldots, [v_{1,k},v_{2,l}] \}.
\end{equation*}
Similarly, $[v, \Dd_1]$ denotes the distribution 
\begin{equation*}
	[v, \Dd_1] = \spn \{ [v,v_{1,1}], \ldots, [v,v_{1,k}] \},
\end{equation*}
spanned by all possible vector fields $[v, v_{1,i}]$, $1\leq i \leq k$.

One should bear in mind that differential geometry is fundamentally built to study geometric objects independently of how they are presented, be it by coordinates or by a choice of generators. 
While the sums $\Dd_1 + [v,\Dd_1]$ and $\Dd_1 + \Dd_2 + [\Dd_1, \Dd_2]$ are well-defined as distributions, the spans of the brackets $[v, \Dd_1]$ or $[\Dd_1, \Dd_2]$ depend on the choice of generators for $\Dd_1$ and $\Dd_2$, and are therefore not intrinsic to $\Dd_1$ and $\Dd_2$.
The following example illustrates this point. 
\begin{example}
	Consider a 3-dimensional manifold $\X$ with the vector field $v=\pad{x^3}$ and a rank-2 distribution $\Dd_1 = \spn \{ v_{1,1}, v_{1,2} \} = \spn \{ \pad{x^1}, \pad{x^2} \}$. 
	Clearly, a different choice of generators \mbox{$\hat \Dd_1 = \spn \{ \hat v_{1,1}, \hat v_{1,2} \} = \spn \{ \pad{x^1}, \pad{x^2} + x^3\pad{x^1}\}$} spans the same distribution. 
	However, the brackets \mbox{$[v, \Dd_1]$} vanish while \mbox{$[v, \hat \Dd_1] = \spn\{ \pad{x^1} \}$} is nonzero, whereas \mbox{$\Dd_1 + [v, \Dd_1] = \hat \Dd_1 + [v, \hat \Dd_1]$}.
\end{example}
\noindent The notation $\Dd_1\crk{k}\Dd_2$ indicates that $\Dd_1$ is contained in $\Dd_2$ and that the rank difference, \ie the \emph{corank}, between these two distributions is given by $\rk(\Dd_2) - \rk(\Dd_1) = k$. A distribution is \textit{involutive} if $[\Dd, \Dd] \subset \Dd$, \ie if the Lie bracket of any two vector fields in $\Dd$ lies again in $\Dd$.
\begin{lemma}\label{lem:prelim:involutive_intersection}
	The intersection of two involutive distributions $\Dd_1$ and $\Dd_2$ is again involutive.
\end{lemma}
\begin{proof}
	Let $\Dd_1$ and $\Dd_2$ be two involutive distributions. 
	Any two vector fields $v,w \in \Dd_1 \cap \Dd_2$ satisfy $[v,w] \in \Dd_1$ and $[v,w] \in \Dd_2$, and thus $[v,w] \in \Dd_1 \cap \Dd_2$.
\end{proof}
\noindent For any distribution $\Dd$, there exists a uniquely determined smallest involutive distribution containing~$\Dd$ that is called its \textit{involutive closure} $\overline{\Dd}$. 
By Lemma~\ref{lem:prelim:involutive_intersection}, $\overline{\Dd}$ can equivalently be characterized as the intersection of all involutive distributions that include $\Dd$ \parencite[see, \eg][]{Sastry:NonlinearSystems:1999}.
A more detailed discussion of involutive closures can be found, \eg in \textcite{Bullo:GeometricControlMechanical:2005}.
Towards the computation of $\overline{\Dd}$, we introduce the derived flag of a distribution as the sequence of distributions $\Dd^{(0)} \subset \Dd^{(1)} \subset \cdots $ defined recursively via
\begin{equation}\label{eq:prelim:derived}
	\Dd^{(k+1)} = \Dd^{(k)}+[\Dd^{(k)}, \Dd^{(k)}], \quad \Dd^{(0)} = \Dd, \quad k\geq 0 .
\end{equation}

Contrary to the involutive closure $\overline{\Dd}$ containing elements of the flags~\eqref{eq:prelim:derived} as non-involutive subdistributions, one could search for certain involutive subdistributions of $\Dd$.
One such specific involutive subdistribution of $\Dd$ is its so-called \emph{Cauchy characteristic distribution}
\begin{align*}
	\begin{aligned}
		\Cauchy{\Dd}&=\{\,v\in\Dd\mid[v,\Dd]\subset\Dd\,\},
	\end{aligned}
\end{align*}
which collects the directions of $\Dd$ whose Lie bracket with every vector field of $\Dd$ remains in $\Dd$.
Clearly, an involutive distribution $\Dd$ also represents its Cauchy characteristics.
However, the involutivity of $\Cauchy{\Dd}$ with $\Dd$ being non-involutive can be easily shown using the Jacobi identity. Let $u \in \Dd$ and $v,w \in \Cauchy{\Dd}$ be three vector fields. By means of $[v,u] \in \Dd$, $[w,u]\in \Dd$ and via the Jacobi identity
\begin{equation*}
	[u,\underbrace{[v,w]}_{\in \Dd}] 
	+ \underbrace{[w,[u,v]]}_{\in \Dd} 
	+ \underbrace{[v,[w,u]]}_{\in \Dd} = 0
\end{equation*}
it follows that $[u,[v,w]] \in \Dd$. 
This directly implies involutivity of $\Cauchy{\Dd}$, as for any two vector fields $v,w\in\Cauchy{\Dd}$ their Lie bracket meets $[v,w]\in\Cauchy{\Dd}$.

\textbf{Codistributions.}~The dual object to a distribution is a \textit{codistribution}.
A codistribution $\Pc{}$ assigns to each point $p\in\X$ a subspace $\Pc{}(p)\subset \TspX$ of the cotangent space. The rank of $\Pc{}$ at some point $p$ is the dimension of the assigned subspace. 
As for distributions, we restrict ourselves throughout to regular smooth codistributions, \ie those of locally constant rank. 
Let $\Pc{}$ be a rank-$d$ codistribution. 
Then $\Pc{}$ is given by
\begin{equation*}
	\Pc{} = \spn\{\omega^1,\ldots,\omega^d\},
\end{equation*}
locally spanned over $C^\infty(\X)$ by one-forms $\omega^1,\ldots,\omega^d$.
Codistributions arise naturally as spans of differentials $\dif h^1,\ldots,\dif h^d$ of smooth functions $h^1,\ldots,h^d$.
As for distributions, the pointwise sum $\Pc1+\Pc2$ and intersection $\Pc1\cap\Pc2$, defined fibrewise by
\begin{align*}
	(\Pc1+\Pc2)(p) &= \{\omega^1+\omega^2 \mid \omega^1\in\Pc1(p),\,\omega^2\in\Pc2(p)\},\\
	(\Pc1\cap\Pc2)(p) &= \{\omega \mid \omega\in\Pc1(p)\text{ and }\omega\in\Pc2(p)\},
\end{align*}
are again codistributions. 

\textbf{Annihilator.}~Distributions and codistributions are linked by the annihilation relation. 
The \textit{annihilator} of a distribution $\Dd$ is the codistribution
\begin{equation*}
	\Dd^\perp = \{\,\omega\in\TsX \mid v \rfloor \omega = 0 \ \text{for all } v\in\Dd\,\},
\end{equation*}
and, conversely, the annihilator of a codistribution $\Pc{}$ is the distribution 
\begin{equation*}
	\Pc{}^\perp = \{\,v\in\TX \mid v \rfloor \omega = 0 \text{ for all } \omega\in\Pc{}\,\}.
\end{equation*} 
Here, on an $n$-dimensional manifold, the ranks of a (co)distribution and its annihilator are complementary in the sense that
\begin{equation*}
	\rk(\Dd) + \rk(\Dd^\perp) = \rk(\Pc{}) + \rk(\Pc{}^\perp) = n.
\end{equation*}
The annihilator thus defines an inclusion-reversing bijection between distributions and codistributions whose inverse is again the annihilator, \ie $(\Dd^\perp)^\perp = \Dd$ and $(\Pc{}^\perp)^\perp = \Pc{}$. 
In particular,
\begin{equation*}
	\Dd_1 \subset \Dd_2 \quad\Longleftrightarrow\quad \Dd_2^\perp \subset \Dd_1^\perp,
\end{equation*}
so that $\Dd_1 \crk{k} \Dd_2$ holds if and only if $\Dd_2^\perp \crk{k} \Dd_1^\perp$, and sums and intersections are exchanged, \ie
\begin{equation*}
	(\Dd_1 + \Dd_2)^\perp = \Dd_1^\perp \cap \Dd_2^\perp, \quad \text{and} \quad
	(\Dd_1 \cap \Dd_2)^\perp = \Dd_1^\perp + \Dd_2^\perp,
\end{equation*}
with the analogous identities holding for codistributions.

%% file: MainMatter/02_foundations/07_foundations_Frobenius.tex
\section{The Frobenius Theorem}
\label{sec:foundations:Frobenius}

Given a distribution $\Dd$, it is natural to ask whether there exist submanifolds whose tangent spaces coincide with $\Dd$ at every point.
In simple words, a \emph{submanifold} $\mathcal{S}$ of $\X$ is a subset $\mathcal{S} \subset \X$ that behaves like a manifold.
The Frobenius theorem answers this question of \emph{integrability}.
Consider a rank-$d$ distribution $\Dd$ on $\X$, with $\dim(\X) = n$.
A $d$-dimensional submanifold $\mathcal{N} \subset \X$ is called an \emph{integral manifold} of $\Dd$ if $\T_p(\mathcal{N}) = \Dd(p)$ for every $p \in \mathcal{N}$.
The distribution $\Dd$ is said to be \emph{integrable} if every point of $\X$ is contained in an integral manifold of $\Dd$.
Having introduced integrability via integral manifolds, we establish its locally equivalent characterization in terms of the annihilator $\Dd^\perp$.
Locally, an integral manifold $\mathcal{N} \subset \X$ can be described via the equations
\begin{equation*}
	h^1 = c^1,\ldots,h^{n-d} = c^{n-d},
\end{equation*}
where $h^1,\ldots,h^{n-d} \in C^\infty(\X)$ are functionally independent functions and $c^1,\ldots,c^{n-d} \in \mathbb{R}$ are constants.
Since a vector field $v \in \Gamma(\TX)$ is tangent to $\mathcal{N}$ precisely when $v \rfloor \dif h^i = 0$ for all $1 \leq i \leq n-d$, the annihilator of $\Dd$ is given by
\begin{equation}\label{eq:prelim:annihilator-exact}
	\Dd^\perp = \spn\{ \dif h^1,\ldots,\dif h^{n-d} \},
\end{equation}
\ie $\Dd$ is integrable if and only if, locally around each point, its annihilator is spanned by exact one-forms.
The forward direction is shown above.
Conversely, if $\Dd^\perp = \spn\{\dif h^1,\ldots,\dif h^{n-d}\}$ locally with functionally independent $h^i$, then the common level sets $h^1 = c^1,\ldots,h^{n-d} = c^{n-d}$ are $d$-dimensional submanifolds whose tangent spaces are annihilated by all $\dif h^i$.
Hence these submanifolds are integral manifolds of $\Dd$.

The Frobenius theorem provides necessary and sufficient conditions for the integrability of a distribution.
While several versions appear in the literature, we state its local formulation in terms of distributions and vector fields.
\begin{theorem}\label{thm:prelim:Frobenius}
	A distribution $\Dd$ on $\X$ is integrable if and only if it is involutive.
\end{theorem}
The implication from~\eqref{eq:prelim:annihilator-exact} to involutivity is immediate.
Let $v_j, v_k \in \Dd$ and $\dif h^i \in \Dd^\perp$.
Since $v_j, v_k \in \Dd$, we have $\Lie_{v_j} h^i = v_j \rfloor \dif h^i = 0$ and $\Lie_{v_k} h^i = v_k \rfloor \dif h^i = 0$.
Consequently,
\begin{equation*}
	\Lie_{[v_j, v_k]} h^i
	= \Lie_{v_j}\Lie_{v_k}h^i - \Lie_{v_k}\Lie_{v_j}h^i = 0,
\end{equation*}
which implies $[v_j, v_k] \in \Dd$ for all $v_j, v_k \in \Dd$.
The converse, \ie that involutivity of $\Dd$ guarantees the existence of a basis of $\Dd^\perp$ consisting of exact one-forms, and hence of associated integral manifolds, is the substantive part of the theorem.
For a detailed proof of Theorem~\ref{thm:prelim:Frobenius} we refer, \eg to the textbooks of \textcite{Sastry:NonlinearSystems:1999} or \textcite{Lee:SmoothManifolds:2012}.

By Theorem~\ref{thm:prelim:Frobenius}, one can simultaneously straighten out the vector fields that span an involutive distribution $\Dd = \spn\{v_1,\ldots,v_d\}$. 
Since such an involutive distribution admits, locally around each point, functionally independent functions $h^1,\ldots,h^{n-d}$ whose differentials satisfy~\eqref{eq:prelim:annihilator-exact}, these functions are the $n-d$ independent solutions of the system of partial differential equations of Frobenius type
\begin{equation*}
		v_1 \rfloor \dif h = v^i_1 \, \pad{x^i} h = 0, \quad \ldots,  \quad
		v_d \rfloor \dif h = v^i_d \, \pad{x^i} h = 0.
\end{equation*}
Completing the solutions $h^1,\ldots,h^{n-d}$ by functions $\psi^1,\ldots,\psi^d$ such that
\begin{equation*}\label{eq:prelim:straightening_D}
	z^1 = \psi^1(x),\ \ldots,\ z^d = \psi^d(x),\quad
	z^{d+1} = h^1(x),\ \ldots,\ z^n = h^{n-d}(x)
\end{equation*}
represents a local diffeomorphism on $\X$, the distribution $\Dd$ is \emph{straightened}.
Since $\dif z^{d+i} = \dif h^i$ for all $1 \leq i \leq n-d$, the distribution and its annihilator are locally given by
\begin{equation*}
	\Dd = \spn\{\partial_{z^1},\ldots,\partial_{z^d}\}, \quad \text{and} \quad \Dd^\perp = \spn\{\dif z^{d+1},\ldots,\dif z^n\}.
\end{equation*}
In these coordinates, the level sets $z^{d+1} = c^{d+1},\ldots,z^n = c^n$ with constants $c^{d+1},\ldots,c^n \in \mathbb{R}$ are the integral manifolds of $\Dd$.

%% file: MainMatter/02_foundations/08_foundations_controlSystems.tex
\section{Control Systems in a Differential-Geometric Framework}
\label{sec:foundations:controlSystems}

This section discusses the representation of nonlinear control systems as differential-geometric objects given by vector fields on suitable manifolds.
Since geometric objects are invariant under coordinate transformations, an elegant approach is to find suitable coordinates revealing useful system inherent properties.
Establishing geometric properties that describe such structural characteristics enables, \eg the development of coordinate-invariant tests to verify whether a system possesses such structures that are only revealed in certain coordinates.
The goal of this section is to establish the differential geometric framework control systems are embedded in for developing such geometric characterizations. 

\subsection{Static Feedback Equivalence}
\label{sec:foundations:controlSystems:SFE}
We consider control systems of the form
\begin{equation}\label{eq:prelim:nonlin_control_sys}
	\dot x = f(x,u),
\end{equation}
with the state $x$ evolving on an $n$-dimensional manifold $\X$, the control input $u$ taking values on an $m$-dimensional manifold $\U$, and smooth functions $f^i(x,u):\X\times \U \rightarrow \mathbb{R}$, $i=1,\ldots,n$.
We refer to the Cartesian product $\X \times \U$ as the \emph{state-input manifold}.
Since we consider only neighborhoods of regular points, we identify the manifolds $\X$ and $\U$ with open subsets of $\mathbb{R}^n$ and $\mathbb{R}^m$.
The state-input manifold $\X \times \U$ is the total space of the trivial bundle $(\X \times \U, \pi_{\X \times \U}, \X)$ with typical fiber $\U$ and projection $\pi_{\X \times \U}:\X \times \U \rightarrow \X$.
Invertible state and static input transformations of the form
\begin{equation}\label{eq:prelim:SFT}
	\tag{SFT}
	\begin{alignedat}{2}
		\hat x & = \Phi_{\hat x}(x),    & \hspace{2em} x & = \Phi_{x}(\hat x), \\
		\hat u & = \Phi_{\hat u}(x,u),  & \hspace{2em} u & = \Phi_{u}(\hat x, \hat u),
	\end{alignedat}
\end{equation}
where the second column denotes the inverse transformation, preserve the structure of the fiber bundle $(\X \times \U, \pi_{\X \times \U}, \X)$.
We refer to the transformation law given above as a static feedback transformation~\eqref{eq:prelim:SFT}.
Under a change of coordinates of the form~\eqref{eq:prelim:SFT}, we obtain the representation
\begin{equation}\label{eq:prelim:trf_nonlin_control_sys}
	\dot{\hat x}^i = \left( f^k(x,u)\pad{ x^k }\Phi^i_{\hat x}(x) \right) \circ \left( \Phi_x(\hat x), \Phi_u(\hat x, \hat u) \right) = \hat f^i(\hat x, \hat u), \quad i=1,\ldots,n,
\end{equation}
of a given control system~\eqref{eq:prelim:nonlin_control_sys}. 
In this sense, we introduce the notion of \emph{static feedback equivalence} (SFE) as follows.

\begin{definition}
	A nonlinear control system of the form~\eqref{eq:prelim:nonlin_control_sys} is said to be static feedback equivalent to another control system $\dot {\hat x} = \hat f(\hat x, \hat u)$, if there exists a coordinate transformation of the form~\eqref{eq:prelim:SFT} such that the system dynamics satisfy~\eqref{eq:prelim:trf_nonlin_control_sys}.
\end{definition}

\subsection{Identifying Control Systems with Vector Fields}
\label{sec:foundations:controlSystems:VectorFields}
Naively, one would identify a control system of the form~\eqref{eq:prelim:nonlin_control_sys} with the vector field
\begin{equation}\label{eq:prelim:vec_field_nonlinSys}
	f_{(x,u)} = f^i(x,u)\pad{x^i}
\end{equation}
on $\X \times \U$.
Since~\eqref{eq:prelim:trf_nonlin_control_sys} is a representation of~\eqref{eq:prelim:nonlin_control_sys} in different coordinates, the same identification applied in the coordinates $(\hat x, \hat u)$ yields the vector field
\begin{equation}\label{eq:prelim:trf_vec_field_nonlinSys}
	\hat f_{(\hat x,\hat u)} = \hat f^i(\hat x, \hat u)\pad{\hat x^i}
\end{equation}
on $\X \times \U$ with $\hat f^i(\hat x, \hat u) = \bigl( f^k(x,u)\pad{ x^k }\Phi^i_{\hat x}(x) \bigr) \circ \left( \Phi_x(\hat x), \Phi_u(\hat x, \hat u) \right)$, which should then represent the same control system.
However, this identification is not consistent under static feedback transformations, as the following consideration shows.
A general vector field $v \in \Gamma(\TXU)$ reads in adapted coordinates
\begin{equation*}
	v = \dot x^i\pad{x^i} + \dot u^j \pad{u^j}.
\end{equation*}
For $v$ to represent the control system~\eqref{eq:prelim:nonlin_control_sys}, its $\pad{x}$-components must coincide with the right-hand side of~\eqref{eq:prelim:nonlin_control_sys}, \ie $\dot x^i = f^i(x,u)$.
The components $\dot u^j$ remain unrestricted, since the evolution of the control input is not subject to any differential equation.
The vector field~\eqref{eq:prelim:vec_field_nonlinSys} corresponds to the particular choice $\dot u^j = 0$.
This choice, however, is not preserved under static feedback transformations.
In the coordinates $(\hat x, \hat u)$ introduced by~\eqref{eq:prelim:SFT}, the vector field~\eqref{eq:prelim:vec_field_nonlinSys} reads
\begin{equation}
	\label{eq:foundations:f_transformed}
	f_{(\hat x, \hat u)} = \dot {\hat x}^i\pad{\hat x^i} + \dot {\hat u}^j \pad{\hat u^j}
\end{equation}
with components
\begin{equation*}
	\begin{aligned}
		\dot{\hat x}^i & = \left( f^k(x,u)\pad{ x^k }\Phi^i_{\hat x}(x) \right) \circ \left( \Phi_x(\hat x), \Phi_u(\hat x, \hat u) \right), \\
		\dot{\hat u}^j & = \left( f^k(x,u)\pad{ x^k }\Phi^j_{\hat u}(x,u) \right) \circ \left( \Phi_x(\hat x), \Phi_u(\hat x, \hat u) \right).
	\end{aligned}
\end{equation*}
While the components $\dot{\hat x}^i$ coincide with the transformed system representation~\eqref{eq:prelim:trf_nonlin_control_sys}, the components $\dot{\hat u}^j$ are in general nonzero.
Comparing~\eqref{eq:foundations:f_transformed} with~\eqref{eq:prelim:trf_vec_field_nonlinSys} therefore yields $f_{(\hat x, \hat u)} = \hat f_{(\hat x,\hat u)} + \dot{\hat u}^j\pad{\hat u^j}$.
Hence, the identification produces different vector fields in different adapted coordinates.
In adapted coordinates $(\hat x,\hat u)$, the vector fields $f_{(\hat x,\hat u)}$ and $\hat f_{(\hat x,\hat u)}$ differ by components in $\pad{\hat u}$-direction only.
Such vertical components carry no information about the system, since the evolution of the control input remains unrestricted in any adapted coordinates.
Consequently, any two vector fields on $\X \times \U$ representing the control system~\eqref{eq:prelim:nonlin_control_sys} differ only by vertical components, \ie components tangent to the fibers of $(\X \times \U, \pi_{\X \times \U}, \X)$.
A control system~\eqref{eq:prelim:nonlin_control_sys} therefore admits a representation independent of the choice of adapted coordinates by the equivalence class
\begin{equation*}\label{eq:prelim:vec_field_equ_class}
	f \Mod \Spn{\pad{u}} \, ,
\end{equation*}
that is, by the vector field~\eqref{eq:prelim:vec_field_nonlinSys} on $\X\times\U$ determined only up to its $\pad{u}$-components.\footnote{An alternative is to define the system dynamics as a section of the \emph{pullback bundle} $\pi_{\X\times\U}^*(\T(\X))$, see, \eg \textcite{Schoberl:GeometricStructuralProperties:Habil:2014} or \textcite{Schlacher:GeometrischeDarstellungNichtlinearer:AT:2014}.}
After applying a coordinate transformation of the form~\eqref{eq:prelim:SFT}, the associated system dynamics~\eqref{eq:prelim:trf_nonlin_control_sys} are given by the coefficients of the $\pad{\hat x}$-components, see~\eqref{eq:foundations:f_transformed}, while the $\pad{\hat u}$-components are of no further interest.

We call an object constructed from the vector field $f=f^i(x,u)\pad{x^i}$ \emph{feedback invariant} if it does not change when $f=f^i(x,u)\pad{x^i}$ is replaced by  $f=f^i(x,u)\pad{x^i} + \dot u^j(x,u)\pad{u^j}$, with arbitrary coefficients $\dot u^j$.
Such objects are invariant under static feedback transformations~\eqref{eq:prelim:SFT} and are therefore assigned to a control system~\eqref{eq:prelim:nonlin_control_sys} independently of the choice of adapted coordinates.
For example, the distribution $\Spn{\pad{u}, [\pad{u}, f]}$ is feedback invariant, since the vertical components are already contained in $\Spn{\pad{u}}$, whereas $\Spn{[\pad{u},f]}$ is not.
Likewise, $\Lie_f h$ of a function $h(x)$ is feedback invariant, while $\Lie_f h$ for $h(x,u)$ is not.

\subsection{Control-Affine Systems}
\label{sec:foundations:controlSystems:ControlAffine}
An important subclass of~\eqref{eq:prelim:nonlin_control_sys} is given by \emph{control-affine systems}, which are of the form
\begin{equation}\label{eq:prelim:control_affine}
	\dot x = f(x) + g_1(x)u^1 + \cdots + g_m(x)u^m.
\end{equation}
The invertible state and input transformations that preserve this control-affine structure are of the form
\begin{equation}\label{eq:prelim:AFT}
	\tag{AFT}
	\begin{alignedat}{2}
		\hat x   & = \Phi_{\hat x}(x),
		& \hspace{2em}
		x   & = \Phi_{x}(\hat x), \\
		\hat u^j & = \alpha^j_{\hat u}(x) + \beta^j_{\hat u,k}(x)u^k,
		& \hspace{2em}
		u^j & = \left( (\hat u^k - \alpha^k_{\hat u}(x))\beta^j_{u,k}(x) \right)\circ\Phi_x(\hat x),
	\end{alignedat}
\end{equation}
$j=1,\ldots,m$, where the second column denotes the inverse transformation.
Here $\beta^j_{\hat u,k}$ and $\beta^j_{u,k}$ are the components of an invertible $m\times m$ matrix $\beta(x)$ and its inverse.

After the state transformation $\hat x = \Phi_{\hat x}(x)$, the representation~\eqref{eq:prelim:control_affine} reads
\begin{equation}\label{eq:prelim:control_affine_ST}
	\dot{\hat x}^i = \hat f^i_u(\hat x) + \hat g^i_{u,1}(\hat x)u^1 + \cdots + \hat g^i_{u,m}(\hat x)u^m,
	\quad i=1,\ldots,n,
\end{equation}
with
\begin{equation}\label{eq:prelim:control_affine_ST_components}
	\begin{aligned}
		\hat f^i_u(\hat x)     & = \left( f^k(x)\pad{x^k}\Phi^i_{\hat x}(x) \right)\circ\Phi_x(\hat x), \\
		\hat g^i_{u,j}(\hat x) & = \left( g^k_j(x)\pad{x^k}\Phi^i_{\hat x}(x) \right)\circ\Phi_x(\hat x).
	\end{aligned}
\end{equation}
Applying in addition the static input transformation, \ie substituting 
\mbox{$u^j = \left( (\hat u^k - \alpha^k_{\hat u}(x))\beta^j_{u,k}(x) \right)\circ\Phi_x(\hat x)$}, $j=1,\ldots,m$, 
the system takes the form
\begin{equation}\label{eq:prelim:control_affine_AFT}
	\dot{\hat x}^i = \hat f^i(\hat x) + \hat g^i_{1}(\hat x)\hat u^1 + \cdots + \hat g^i_{m}(\hat x)\hat u^m, \quad i=1,\ldots,n,
\end{equation}
with
\begin{equation*}
	\begin{aligned}
		\hat f^i(\hat x)     & = \left( \left( f^k(x) - g^k_j(x)\alpha^l_{\hat u}(x)\beta^j_{u,l}(x) \right)\pad{x^k}\Phi^i_{\hat x}(x) \right)\circ\Phi_x(\hat x), \\
		\hat g^i_{l}(\hat x) & = \left( g^k_j(x)\beta^j_{u,l}(x)\pad{x^k}\Phi^i_{\hat x}(x) \right)\circ\Phi_x(\hat x),
	\end{aligned}
\end{equation*}
$l=1,\ldots,m$.
Collecting terms, these coefficients can be written as
\begin{equation}\label{eq:prelim:control_affine_lin_comb}
	\begin{aligned}
		\hat f^i(\hat x)     & = \hat f^i_u(\hat x) - \hat g^i_{u,j}(\hat x)\,\gamma^j_\alpha(\hat x), \\
		\hat g^i_{l}(\hat x) & = \hat g^i_{u,j}(\hat x)\,\gamma^j_{\beta,l}(\hat x),
	\end{aligned}
\end{equation}
with the abbreviations
\begin{equation*}\label{eq:prelim:control_affine_gamma}
	\gamma^j_\alpha(\hat x) = \left( \beta^j_{u,l}(x)\alpha^l_{\hat u}(x) \right)\circ\Phi_x(\hat x), \qquad
	\gamma^j_{\beta,l}(\hat x) = \beta^j_{u,l}(x)\circ\Phi_x(\hat x).
\end{equation*}
As $\beta(x)$ is invertible, the matrix $\big[ \gamma^j_{\beta,l}(\hat x) \big]$ is also invertible.

As in the general nonlinear case, we ask which geometric objects can be assigned to a control-affine system~\eqref{eq:prelim:control_affine} in a feedback invariant manner, \ie objects left unchanged by transformations of the form~\eqref{eq:prelim:AFT}.
Let us first verify whether the $n$-tuples of functions $f(x),g_1(x),\ldots,g_m(x)$ representing a control-affine system of the form~\eqref{eq:prelim:control_affine} can be meaningfully identified with the vector fields
\begin{equation}\label{eq:prelim:control_affine_vec_fields}
	f = f^i(x)\pad{x^i}, \quad g_1 = g^i_1(x)\pad{x^i}, \quad \ldots, \quad g_m = g^i_m(x)\pad{x^i}
\end{equation}
on the state manifold $\X$, where we denote $f$ as the drift and $g_1, \ldots, g_m$ as the input vector fields.
Under a change of state coordinates of the form $\hat x = \Phi_{\hat x}(x)$, the components of the vector fields~\eqref{eq:prelim:control_affine_vec_fields} transform according to~\eqref{eq:prelim:vectorTransformation}.
A comparison with \eqref{eq:prelim:control_affine_ST_components} clearly shows that the vector fields~\eqref{eq:prelim:control_affine_vec_fields} represent the drift and the corresponding input vector fields independently of the choice of state coordinates.

Let $\hat f_u = \hat f^i_u(\hat x)\pad{\hat x^i}$ and $\hat g_{u,j} = \hat g^i_{u,j}(\hat x)\pad{\hat x^i}$ denote the drift and the input vector fields of~\eqref{eq:prelim:control_affine_ST}, that means of~\eqref{eq:prelim:control_affine} expressed in the coordinates $\hat x$.
Further, let $\hat f = \hat f^i(\hat x)\pad{\hat x^i}$ and $\hat g_{j} = \hat g^i_{j}(\hat x)\pad{\hat x^i}$ denote the drift and the input vector fields of~\eqref{eq:prelim:control_affine_AFT}, that means of~\eqref{eq:prelim:control_affine} under the affine feedback transformation~\eqref{eq:prelim:AFT}.
By~\eqref{eq:prelim:control_affine_lin_comb}, the input vector fields of the feedback transformed system satisfy $\hat g_{l} = \hat g_{u,j}\,\gamma^j_{\beta,l}$, $l=1,\ldots,m$. 
Since $\big[ \gamma^j_{\beta,l} \big]$ is invertible they span the same distribution as the input vector fields of the state transformed system~\eqref{eq:prelim:control_affine_ST} and thus as the input vector fields of the original control system~\eqref{eq:prelim:control_affine}, that means
\begin{equation*}
	\spn\{\hat g_{1},\ldots,\hat g_{m}\} = \spn\{g_{1},\ldots, g_{m}\}.
\end{equation*}
Hence, we introduce the \emph{input distribution} $\Dd = \spn\{g_1,\ldots,g_m\}$ as a geometric object that can be identified with a control-affine system~\eqref{eq:prelim:control_affine} in a feedback-invariant manner.
While the drift transforms as a well-defined vector field under regular state transformations, it is not preserved by the affine feedback transformation~\eqref{eq:prelim:AFT}, since~\eqref{eq:prelim:control_affine_lin_comb} establishes that the drift vector field associated to the feedback transformed system is related to~\eqref{eq:prelim:control_affine_ST} via
\begin{equation*}
	\hat f = \hat f_u - \gamma^j_\alpha\,\hat g_{u,j} = \hat f_u \mod \Dd .
\end{equation*}
The drift is therefore determined only up to elements of $\Dd$, and the sole drift vector field is not feedback invariant.
Consequently, a geometric object is feedback invariant in the control-affine sense if it does not change when the drift $f$ is replaced by $f + \lambda^j g_j$ with arbitrary smooth functions $\lambda^j(x)$, and the input vector fields $g_j$ are replaced by independent linear combinations thereof.
These considerations can be summarized in the following lemma.
\begin{lemma}\label{lem:foundations:feedback_invariant_distributions}
	Let $\Ed$ be a feedback invariant distribution that is assigned to a control-affine system~\eqref{eq:prelim:control_affine}.
	Then the following statements hold:
	\begin{enumerate}[label=\roman*)]
		\item The distribution $\Ed+[\Ed,\Ed]$ is feedback invariant.
		\item If $\Ed$ is involutive and contains the input distribution $\Dd = \spn\{g_1,\ldots,g_m\}$, then the distribution $\Ed+[f,\Ed]$ is feedback invariant.
	\end{enumerate}
\end{lemma}

\begin{proof}
	Statement i) is an immediate consequence of the fact that $\Ed+[\Ed,\Ed]$ is determined by $\Ed$ alone.
	It therefore does not depend on the choice of the drift and of the input vector fields.
	
	To prove statement ii), let $\hat f = f - \gamma^j_\alpha g_j$ denote the drift of the feedback transformed system~\eqref{eq:prelim:control_affine_lin_comb}, and consider a vector field $v\in\Ed$.
	The corresponding Lie bracket is given by
	\begin{equation*}
		[\hat f,v] = [f,v] - \gamma^j_\alpha[g_j,v] + (\Lie_v\gamma^j_\alpha)\,g_j\,.
	\end{equation*}
	By assumption we have $g_j\in\Dd\subset\Ed$. 
	Consequently the third term is contained in $\Ed$.
	The involutivity of $\Ed$ further implies $[g_j,v]\in[\Ed,\Ed]\subset\Ed$, and thus that the second term is contained in $\Ed$ as well.
	Hence, we obtain $[\hat f,v]\in[f,v]+\Ed$ and therefore $\Ed+[\hat f,\Ed]=\Ed+[f,\Ed]$.
\end{proof}

\subsection{Static Feedback Equivalence to Control-Affine Systems}
\label{sec:foundations:controlSystems:SFEtoCAS}
Given an arbitrary control system of the form~\eqref{eq:prelim:nonlin_control_sys} whose inputs $u$ generally enter the right-hand side in a nonlinear way, \textcite{Schlacher:JetSpaceApproach:MICNON:2015} \parencite[see also][Lemma 2.2]{Gstottner:PhDThesis:2023} demonstrated how to determine geometrically whether it is possible to render such a system into a control-affine representation~\eqref{eq:prelim:control_affine} by solely applying a static feedback transformation of the form $\hat u = \Phi_{\hat u}(x,u)$.
We associate with~\eqref{eq:prelim:nonlin_control_sys} the vector field $f = f^i(x,u)\pad{x^i}$ on $\X\times\U$ and the distributions
\begin{equation}\label{eq:prelim:D0_D1}
	\Dd_0 = \Spn{\pad{u}}, \quad \text{and} \quad \Dd_1 = \Dd_0 + [f,\Dd_0].
\end{equation}
Since $\Dd_0$ is involutive and $f$ is determined only up to elements of $\Dd_0$, both distributions are feedback invariant, so the following criterion may be evaluated in any adapted coordinates.

\begin{lemma}\label{lem:foundations:control_affine}
	Consider a general nonlinear system of the form~\eqref{eq:prelim:nonlin_control_sys} with $\rk(\pad{u}f)=m$ and let $\Dd_0$ and $\Dd_1$ be defined by~\eqref{eq:prelim:D0_D1}.
	The system admits a control-affine representation, \ie there exists an invertible static input transformation $\hat u = \Phi_{\hat u}(x,u)$ rendering the system into the form~\eqref{eq:prelim:control_affine}, if and only if
	\begin{equation*}
		\Dd_0 \subset \Cauchy{\Dd_1}.
	\end{equation*}
\end{lemma}

\begin{proof}
	\emph{Necessity.} Assume the system is already in the control-affine form~\eqref{eq:prelim:control_affine}, so that $f = (f^i(x)+g^i_j(x)u^j)\pad{x^i}$.
	Then $[\pad{u^j},f]=g_j$ and therefore $\Dd_1 = \Spn{\pad{u},g_1,\ldots,g_m}$.
	Since the input vector fields $g_j$ depend on $x$ only, we have $[\pad{u^j},g_k]=0$ and $[\pad{u^j},\pad{u^k}]=0$, hence $\Dd_0\subset\Cauchy{\Dd_1}$.
	
	\emph{Sufficiency.} Let $\Dd_0\subset\Cauchy{\Dd_1}$.
	Because of $\rk(\pad{u}f)=m$, there exists a possible renumbering of the state variables resulting in the invertible input transformation
	\begin{equation*}
		\hat u^j = f^j(x,u), \quad j=1,\ldots,m.
	\end{equation*}
	In the new coordinates, the system takes the form
	\begin{equation}\label{eq:prelim:control_affine_normal_form}
		\begin{aligned}
			\dot x^j & = \hat u^j, & \quad & j=1,\ldots,m, \\
			\dot x^i & = \hat f^i(x,\hat u), & \quad & i=m+1,\ldots,n.
		\end{aligned}
	\end{equation}
	Evaluating $\Dd_1$ in these coordinates yields $\Dd_1 = \Spn{\pad{\hat u^1},\ldots,\pad{\hat u^m},v_1,\ldots,v_m}$ with
	\begin{equation*}
		v_j = \pad{x^j} + (\pad{\hat u^j}\hat f^i)\pad{x^i}, \quad j = 1,\ldots,m, \quad i=m+1,\ldots,n.
	\end{equation*}
	By assumption $\pad{\hat u^j}\in\Cauchy{\Dd_1}$, so that
	$[\pad{\hat u^j},v_k] = (\pad{\hat u^j}\pad{\hat u^k}\hat f^i)\pad{x^i} \in \Dd_1$ for all $j,k=1,\ldots,m$.
	Clearly, $[\pad{\hat u^j},v_k]$ has no components in the directions $\pad{\hat u}$ and $\pad{x^1},\ldots,\pad{x^m}$.
	Given that any vector field $w \in \Dd_1$ that has no components in the directions $\pad{x^1},\ldots,\pad{x^m}$ satisfies $w \in \Spn{\pad{\hat u}}$, it follows that $[\pad{\hat u^j},v_k]\in \Dd_1$ implies $[\pad{\hat u^j},v_k]=0$.
	Consequently $\pad{\hat u^j}\pad{\hat u^k}\hat f^i=0$ for all $j,k=1,\ldots,m$ and $i=m+1,\ldots,n$, which shows that the functions $\hat f^i$ are affine in $\hat u$.
	Therefore~\eqref{eq:prelim:control_affine_normal_form} is in control-affine form.
\end{proof}

\begin{exmpl}\label{ex:foundations:control_affine}
	Consider the non-affine systems
	\begin{equation*}
		\begin{aligned}
			\dot x^1 & = e^{u^1},   &  \qquad  \dot x^1 & = u^1, \\
			\dot x^2 & = u^2,       &  \qquad  \dot x^2 & = u^2, \\
			\dot x^3 & = x^2e^{u^1}, & \qquad  \dot x^3 & = u^1u^2,
		\end{aligned}
	\end{equation*}
	with three states and two inputs.
	For the left-hand side system, we obtain
	\begin{equation*}
		\Dd_1 = \Spn{\pad{u^1},\pad{u^2},\pad{x^1}+x^2\pad{x^3},\pad{x^2}},
	\end{equation*}
	where $\Dd_0\subset\Cauchy{\Dd_1}$ is clearly met.
	Indeed, the input transformation $\hat u^1 = e^{u^1}$, $\hat u^2 = u^2$ yields the control-affine representation $\dot x^1 = \hat u^1$, $\dot x^2 = \hat u^2$, $\dot x^3 = x^2\hat u^1$.
	
	For the right system, we obtain $[\pad{u^1},f]=\pad{x^1}+u^2\pad{x^3}$ and $[\pad{u^2},f]=\pad{x^2}+u^1\pad{x^3}$, hence
	\begin{equation*}
		\Dd_1 = \Spn{\pad{u^1},\pad{u^2},\pad{x^1}+u^2\pad{x^3},\pad{x^2}+u^1\pad{x^3}}.
	\end{equation*}
	Here $[\pad{u^1},\pad{x^2}+u^1\pad{x^3}]=\pad{x^3}\notin\Dd_1$, and thus $\Dd_0\not\subset\Cauchy{\Dd_1}$.
	Accordingly, there exists no static input transformation that renders this system control-affine.
\end{exmpl}

\newpage
To conclude the control-affine case, we show that this setting is less restrictive than it first appears.
Prolonging every input once, \ie appending the equations $\dot u^j = v^j$ and regarding $(x,u)$ as the new state with $v$ as the new input, turns an arbitrary system $\dot x = f(x,u)$ into the control-affine system 
\begin{equation*}
	\begin{aligned}
		\dot x & = f(x,u), \\
		\dot u & = v
	\end{aligned}
\end{equation*}
evolving on $\X\times\U$.
Its drift vector field is $f = f^i(x,u)\pad{x^i}$, its input vector fields are the coordinate vector fields $\pad{u^j}$, and its input distribution is $\Spn{\pad{u}}$.
Many results stated for control-affine systems therefore carry over to the general case by passing to this prolongation \parencite{Gstottner:PhDThesis:2023, Nijmeijer:NonlinearSystems:1990}.

%% file: MainMatter/03_flatness/00_flatness_intro.tex
Nearly all systems treated in this work are either of the form
\begin{equation}\label{eq:flatness:fxu}
	\dot x = f(x,u)
\end{equation}
with $n$ states $x$ and $m$ inputs $u$, or special cases of it.\footnote{Chapter~\ref{ch:Lagrangian} represents an exception, since it treats also systems in generalized state-space representation that are introduced in Section~\ref{sec:exactLinearization:statesInputs}.}
This chapter gives a differential-geometric introduction to flatness analysis for the general case~\eqref{eq:flatness:fxu}.
After some historical remarks in Section~\ref{sec:flatness:history}, we present a geometric framework in Section~\ref{sec:flatness:ext_mf} that is used to rigorously define flatness in Section~\ref{sec:flatness:defn}.

%% file: MainMatter/03_flatness/01_flatness_history.tex
\section{Historical Remarks}\label{sec:flatness:history}

The foundation for flatness was laid as early as the 18th century, when \textcite{Monge:Integration:1784} studied the question of parameterizing the solutions of an underdetermined system of ordinary differential equations without integration.\footnote{Here the system of ordinary differential equations arises as the characteristic (Monge) equation of an associated first-order partial differential equation.}
Monge solved this problem only for the simplest case, and his method was extended throughout the 19th century.
\textcite{Hilbert:DGn:1912} reframed the question more generally and introduced the notions of an integral-free resolution (\emph{integrallose Auflösung}) of a single higher-order ordinary differential equation in two functions of one variable and of an invertible integral-free transformation (\emph{umkehrbar integrallose Transformation}) between two such equations.
The latter defines a notion of equivalence, and Hilbert further proved that not every differential equation is solvable without integrals.

The French geometer \textcite{Cartan:1914} took up the problem Hilbert had posed and solved it for systems whose general solution depends on a single arbitrary function of one argument.
He recast Hilbert's equivalence through the notion of \emph{prolongation}, where a system is first extended by adjoining derivatives of its variables, so that two systems are \emph{absolutely equivalent} when suitable prolongations of them agree up to a change of variables.
The solutions of two absolutely equivalent systems stand in one-to-one correspondence.
Cartan then characterized the systems admitting an integral-free resolution by the vanishing of an integer invariant, the \emph{class} of the system, read off from the successive derived systems of an associated Pfaffian system.
For arbitrarily underdetermined systems of differential equations, this class of problems became known as the \emph{Monge problem} \parencite{Zervos:MongeProblem:1932}.
For the relation of the Monge problem to control systems, we refer to \textcite{Avanessoff:MongeParameterization:2007}.

Several decades later, the control-theory community took up equivalence problems of this kind.
In the 1980s, the theory of equivalence of nonlinear control systems to linear ones via static state feedback was developed in the framework of differential geometry, including a complete characterization of static feedback linearizability in the multi-input case \parencite[see, \eg][]{Jakubczyk:Linearization:1980, Nijmeijer:NonlinearSystems:1990, Isidori:NonlinearSystems:1995}.
Dual conditions in terms of exterior differential systems were derived, \eg by \textcite{GardnerShadwick:AlgoExactLin:1992}.
Generalizing the static feedback linearizability problem, \textcite{Isidori:SuffCondFullLin:1986} were among the first to study whether a system is linearizable via dynamic feedback.
For single-input systems, \textcite{Charlet:DynamicLinearization:1989} demonstrated that static and dynamic feedback linearizability coincide.
In the 1990s, Fliess, L{\'e}vine, Martin, and Rouchon introduced the concept of \emph{differential flatness}, which captures exactly the systems that are linearizable via endogenous dynamic feedback \parencite{FliessLevineMartinRouchon:SurLesSystemesPlats:1992, FliessLevineMartinRouchon:FlatnessDefect:IJC:1995, FliessLevineMartinRouchon:LieBacklundEquivalence:TAC:1999}.
With the notion of flatness, the ideas of the early 1900s resurfaced.

Indeed, a control system of the form~\eqref{eq:flatness:fxu} is an underdetermined system of $n$ ordinary differential equations in $n+m$ unknown functions.
Since the trajectories $t \mapsto (x(t), u(t))$ of a flat control system~\eqref{eq:flatness:fxu} can be parameterized, freely and without integration, by $m$ arbitrary functions $y(t)$ and finitely many of their derivatives, the property of flatness is a generalization of Cartan's \emph{class zero} to control systems with multiple inputs.\footnote{%
	Cartan treated systems whose general solution depends on one arbitrary function of one argument, which corresponds to the single-input case.
	He noted that the passage to two arbitrary functions raises considerable difficulties \parencite[16]{Cartan:1914}, and the multi-input flatness problem can be interpreted as a control-theoretic version of that harder question.}
The correspondence was made explicit by \textcite{vanNieuwstadt:FlatnessAndEquivalence:1998}, who identified flatness with absolute equivalence to a trivial system, and by \textcite{FliessLevineMartinRouchon:LieBacklundEquivalence:TAC:1999}, who phrased absolute equivalence through Lie--Bäcklund transformations on infinite-dimensional manifolds that carry coordinates for the state, the input, and all of its time derivatives.
The arbitrary function of Cartan's classical theory becomes the flat output, and the integral-free expressions for the remaining unknowns become the flat parameterization.
This thesis adopts the differential-geometric point of view in a framework based on finite-dimensional manifolds rather than the infinite-dimensional setting of~\textcite{FliessLevineMartinRouchon:LieBacklundEquivalence:TAC:1999}.

%% file: MainMatter/03_flatness/02_flatness_stateInputManifold.tex
\section{Index Notation}
\label{sec:flatness:indexNotation}

Throughout this work, time derivatives of arbitrary order play a crucial role.
To enhance readability, we use subscripts in squared brackets to denote the order of time derivatives.
This notation is applied to time derivatives of functions and to coordinates on manifolds with derivative coordinates.

\textbf{Derivatives of functions.}~We write $h_{[\alpha]}$ for the $\alpha$th time derivative of a smooth function $h$, with the convention $h_{[0]}=h$.
For a vector-valued function $h=(h^1,\ldots,h^m)$, the notation carries over component-wise, \ie $h_{[\alpha]}=(h^1_{[\alpha]},\ldots,h^m_{[\alpha]})$.
Further, we write $h^j_{[a^j,b^j]}=(h^j_{[a^j]},\ldots,h^j_{[b^j]})$ to collect all derivatives of the orders $a^j\geq 0$ to $b^j \geq 0$, where $h^j_{[a^j,b^j]}$ is empty whenever $a^j > b^j$. 

\textbf{Derivative coordinates.}~Using the same index notation for derivatives, we also work on manifolds whose coordinates are the successive time derivatives of a set of variables.
Consider, for example, the manifold $\Y_{[0,\alpha]}$ with local coordinates $(y^1,\ldots,y^m,\ldots,y^1_{[\alpha]},\ldots,y^m_{[\alpha]})$, where the subscript $[\alpha]$ again marks the $\alpha$th time derivative.
We refer to such kind of coordinates as \emph{derivative coordinates}.
Along every trajectory $t\mapsto y(t)$, the derivative coordinate $y^j_{[\alpha]}$ takes the value of the $\alpha$th time derivative of $y^j$.

\textbf{Multi-indices.}~Multi-indices, denoted by capital Latin letters, keep expressions that contain derivatives of several orders compact.
For a multi-index $A=(a^1,\ldots,a^m)$ and a second multi-index $B=(b^1,\ldots,b^m)$, we set
\begin{align*}
	h_{[A]}&=(h^1_{[a^1]},\ldots,h^m_{[a^m]})\,,&h_{[0,A]}&=(h^1_{[0,a^1]},\ldots,h^m_{[0,a^m]})\,,&h_{[A,B]}&=(h^1_{[a^1,b^1]},\ldots,h^m_{[a^m,b^m]})\,.
\end{align*}
We write $A\leq B$ if $a^j\leq b^j$ holds for $j=1,\ldots,m$.
Sums and differences of multi-indices are formed entry by entry, and for an integer $\alpha$ we define $A\pm \alpha=(a^1\pm \alpha,\ldots,a^m\pm \alpha)$.
Negative entries may arise in this way and are covered by the convention on empty blocks above.
We also write $\idxsum{A}=\sum_{j=1}^{m}a^j$.
Multi-indices appear with the Lie derivative as well, so that for a vector field $f$ we have $\Lie_f^Ah=(\Lie_f^{a^1}h^1,\ldots,\Lie_f^{a^m}h^m)$.

\textbf{Block decomposition.}~When $h$ is split into blocks, the leading subscript names the block while a further square-bracketed subscript indicates the order of differentiation.
For instance,
\begin{align*}
	h_{[\alpha]}&=(\underbrace{h^1_{[\alpha]},\ldots,h^{m_1}_{[\alpha]}}_{h_{1,{[\alpha]}}},\underbrace{h^{m_1+1}_{[\alpha]},\ldots,h^m_{[\alpha]}}_{h_{2,{[\alpha]}}})
\end{align*}
and $h_{1,[A_1]}=(h^1_{1,[a_1^1]},\ldots,h^{m_1}_{1,[a_1^{m_1}]})$ for a multi-index $A_1=(a_1^1,\ldots,a_1^{m_1})$.

\begin{exmpl}
	Take the tuple $h=(h^1,h^2)$, the integer $\alpha=2$ and the multi-indices $A=(1,3)$ and $B=(2,3)$.
	These yield $h_{[\alpha]}=(h^1_{[2]},h^2_{[2]})$, $h_{[A]}=(h^1_{[1]},h^2_{[3]})$, $h_{[0,A]}=(h^1,h^1_{[1]},h^2,h^2_{[1]},h^2_{[2]},h^2_{[3]})$ and $h_{[A,B]}=(h^1_{[1]},h^1_{[2]},h^2_{[3]})$, together with $h_{[A+\alpha]}=(h^1_{[3]},h^2_{[5]})$ and $h_{[0,A-\alpha]}=(h^2,h^2_{[1]})$.
	In the last expression the first block is empty, since $A-\alpha=(-1,1)$.
\end{exmpl}

\section{The Extended State-Input Manifold}\label{sec:flatness:ext_mf}
A thorough differential-geometric definition of flatness requires a framework that allows to compute higher order time derivatives of a function $\varphi^j(x,u_{[0,\nu]})$ along trajectories of~\eqref{eq:flatness:fxu}.
Therefore, we introduce a finite-dimensional differential geometric framework like, \eg in the work of \textcite{Kolar:PropertiesFlatSystems:NOLCOS:2016}, \textcite{Kolar:PhDThesis:2017}, and \textcite{Gstottner:PhDThesis:2023}.
Let $\X\times\mathcal{U}_{[0,l_u]}$ be the extended state-input manifold with local coordinates $(x,u_{[0,l_u]})$.
These coordinates collect the state $x$ together with the input $u$ and its time derivatives up to some finite order $l_u$, written compactly as $u_{[0,l_u]}=(u,u_{[1]},\ldots,u_{[l_u]})$.
For a given control system~\eqref{eq:flatness:fxu}, we define the vector field
\begin{equation}\label{eq:flatness:extended_vector_field}
	f_u=f^i(x,u)\partial_{x^i}+\sum_{\alpha=0}^{l_u-1}u^j_{[\alpha+1]}\partial_{u^j_{[\alpha]}}\,.
\end{equation}
The vector field~\eqref{eq:flatness:extended_vector_field} on $\X\times\mathcal{U}_{[0,l_u]}$ represents an extension of the vector field $f^i(x,u)\pad{x^i}$
by carrying the input derivatives as further coordinates evolving according to $\dot{u}_{[\alpha]}=u_{[\alpha+1]}$.
A smooth function on $\XUlu$ is called a \emph{system variable}. 
The time derivative of a function $h(x,u_{[0,l_u-1]})$ along trajectories $(x(t),u(t))$ of~\eqref{eq:flatness:fxu} can be determined via the Lie derivative along $f_u$, \ie $h_{[1]} = \Lie_{f_u}h$.
Throughout, we assume that $l_u$ is chosen large enough such that the time derivative of every relevant function on $\X\times\mathcal{U}_{[0,l_u]}$ is given by the Lie derivative along~\eqref{eq:flatness:extended_vector_field}.\footnote{%
	This assumption is what renders the framework insensitive to input transformations.
	The derivatives of a transformed input $\hat u=\Phi_u(x,u)$ are given by
	$\hat u_{[\alpha]}=\Lie^{\alpha}_{f_u}\Phi_u=\Phi_{u,[\alpha]}(x,u_{[0,\alpha]}),\, \alpha=0,\ldots,l_u\,$.
	Since the Jacobian of $(x,u_{[0,l_u]})\mapsto(x,\hat u_{[0,l_u]})$ is block triangular with the regular blocks $\pad{u^j}\Phi^i_u$ on its diagonal, this yields a coordinate transformation on $\X\times\mathcal{U}_{[0,l_u]}$.
	In the new coordinates the vector field~\eqref{eq:flatness:extended_vector_field} reads
	\begin{equation*}
		f_u=\underbrace{\hat f^i(x,\hat u)\pad{x^i}+\sum_{\alpha=0}^{l_u-1}\hat u^j_{[\alpha+1]}\pad{\hat u^j_{[\alpha]}}}_{\hat f_u}+\ldots\pad{\hat u^j_{[l_u]}}\,,
	\end{equation*}
	with $\hat f=f\circ\Phi_u^{-1}(x,\hat u)$.
	The components in the $\pad{\hat u^j_{[l_u]}}$-directions are in general non-zero. %
	However, they can be ignored as long as $l_u$ is chosen large enough, so that after applying an input transformation we can work with $\hat f_u$ alone, which is of the same structure as $f_u$ in the original coordinates.
	An additional state transformation $\hat x=\Phi_x(x)$ affects only the $\pad{x^i}$-components and results in $\hat f^i(\hat x,\hat u)=\bigl(f^l(x,u)\pad{x^l}\Phi^i_x(x)\bigr)\circ\Phi^{-1}(\hat x,\hat u)$.%
}

%% file: MainMatter/03_flatness/03_flatness_definition.tex
\section{The Definition of Differential Flatness}\label{sec:flatness:defn}

For a control system of the form~\eqref{eq:flatness:fxu} whose trajectories evolve on $\X \times \U_{[0,l_u]}$ and with which we identify the extended vector field~\eqref{eq:flatness:extended_vector_field} we define flatness as follows.

\begin{definition}\label{def:flatness}
	A control system of the form~\eqref{eq:flatness:fxu} is flat if there exist $m$ smooth functions of the form
	\begin{equation}\label{eq:flatness:defn_flat_output}
		y^j = \varphi^j(x,u_{[0,\nu]}), \quad j=1,\ldots,m,
	\end{equation}
	defined on $\X \times \U_{[0,l_u]}$ such that the state $x$ and the input $u$ can be locally expressed in terms of~$\varphi$ and finitely many of its time derivatives via the identity
	\begin{subequations}\label{eq:flatness:defn_flat_para}
		\begin{align}
			x^i & = F^i_x( \varphi, \Lie_{f_u} \varphi, \ldots, \Lie^{R-1}_{f_u}\varphi ), & 
			\hspace{-3em} i & = 1,\ldots, n, \label{eq:flatness:defn_flat_para_x} \\
			u^j & = F^j_u( \varphi, \Lie_{f_u} \varphi, \ldots, \Lie^{R}_{f_u}\varphi ), & 
			\hspace{-3em} j & = 1,\ldots, m, \label{eq:flatness:defn_flat_para_u} 
		\end{align}
	\end{subequations}
	with smooth functions $F_x^i$, $F_u^j$ and some multi-index $R=(r^1,\ldots,r^m)$ collecting the highest time derivative orders occurring in the right-hand side of~\eqref{eq:flatness:defn_flat_para}. 
	We call the $m$-tuple~\eqref{eq:flatness:defn_flat_output} a flat output of the system~\eqref{eq:flatness:fxu} and refer to~\eqref{eq:flatness:defn_flat_para} as the corresponding flat parameterization.
\end{definition}

Working only in neighborhoods of regular points, Definition~\ref{def:flatness} can also be cast in two equivalent forms.
Firstly, exterior differentiation of the flat parameterization~\eqref{eq:flatness:defn_flat_para} gives the inclusions
\begin{subequations}\label{eq:flatness:span_inclusions}
	\begin{align}
		\spn\{\dif x\} &\subset \spn\{ \dif \varphi_{[0,R-1]} \}, \\
		\spn\{\dif u\} &\subset \spn\{ \dif \varphi_{[0,R]} \}.
	\end{align}
\end{subequations}
Using \Cref{cor:prelim:functional_dependence}, one can show that a system~\eqref{eq:flatness:fxu} with~\eqref{eq:flatness:defn_flat_output} is flat if and only if~\eqref{eq:flatness:span_inclusions} holds.
A detailed proof is provided in \textcite[][Chapter 4]{Kolar:PhDThesis:2017}.

\begin{figure}[htbp!]
	\centering
	\includegraphics[width=1.0\textwidth]{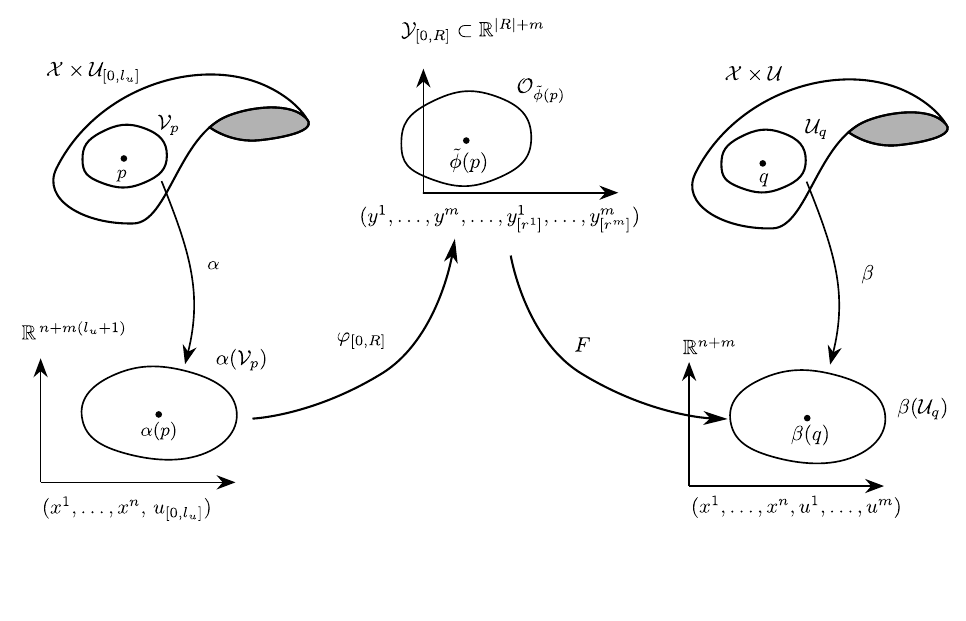}
	\caption{The flat output and the flat parameterization as maps.}
	\label{fig:flatness:maps}
\end{figure}

Secondly, the parameterization~\eqref{eq:flatness:defn_flat_para} can be read at the level of maps, see Figure~\ref{fig:flatness:maps}.
Collecting the flat output and its time derivatives defines the map
\begin{equation*}\label{eq:flatness:Phi}
	\varphi_{[0,R]} : \X \times \U_{[0, l_u]} \rightarrow \Y_{[0,R]}
\end{equation*}
onto the manifold $\Y_{[0,R]}$ with local coordinates $(y^1,\ldots,y^m,\ldots,y^1_{[r^1]},\ldots,y^m_{[r^m]})$, which we also call the \emph{extended flat-output manifold}.
The system is then flat if and only if there exists a smooth map $F: \Y_{[0,R]} \rightarrow \X \times \U$ with $(x,u) = F \circ \varphi_{[0,R]}$.
Written out, the flat parameterization $F$ takes the form
\begin{subequations}\label{eq:flatness:param_map}
	\begin{align}
		x^i & = F^i_x( y_{[0, R-1]} ), & \hspace{-5em} i & = 1,\ldots, n, \label{eq:flatness:param_map_x} \\
		u^j & = F^j_u( y_{[0, R]} ),   & \hspace{-5em} j & = 1,\ldots, m, \label{eq:flatness:param_map_u}
	\end{align}
\end{subequations}
and is necessarily a submersion.

We conclude with two further implications of flatness.
For every order $\beta$ the differentials $\dif\varphi, \dif\Lie_{f_u}\varphi, \ldots, \dif\Lie_{f_u}^\beta\varphi$ of the flat output and its successive time derivatives are linearly independent.\footnote{Strictly speaking, $\Lie_{f_u}^\beta\varphi$ is a function on $\XUlu$ only for orders $\beta$ that are bounded in terms of $l_u$. Since $l_u$ can always be chosen sufficiently large, we omit such upper bounds whenever a derivative order is arbitrary.}
Consequently, no nontrivial autonomous differential equation $\chi(y_{[0,\beta]}) = 0$ constrains the time evolution of the flat output, which is why the components of $\varphi$ are also called \emph{differentially independent} functions.
In turn, this independence singles out a unique minimal multi-index $R = (r^1, \ldots, r^m)$, whose entry $r^j$ is the highest order to which the component $y^j$ must be differentiated in order to recover $x$ and $u$ via~\eqref{eq:flatness:defn_flat_para}.
Corollary~\ref{cor:prelim:functional_dependence} finally shows that the accompanying maps $F_x$ and $F_u$ in~\eqref{eq:flatness:defn_flat_para} are unique as well.
Throughout, $R$ denotes this minimal multi-index.

Figure~\ref{fig:flatness:maps} gives an illustration of the flatness definition in terms of maps between manifolds as well as an intuitive interpretation for the notion of \emph{flatness}.
Given that there exists no differential equation $\chi(y_{[0,\beta]}) = 0$ constraining the time evolution of a flat output~\eqref{eq:flatness:defn_flat_output}, introducing these derivatives as coordinates of the extended flat-output manifold $\Y_{[0,R]}$ implies that this manifold is an open subset of $\R^{\idxsum{R}+m}$.
As an open subset of a Euclidean space, $\Y_{[0,R]}$ is not curved, and in this geometric sense the system is \emph{flat}.
The flat output and each of its time derivatives can be assigned freely and independently, so prescribing a trajectory in $\Y_{[0,R]}$ amounts to choosing the values of $y$ and its derivatives, with the corresponding state and input then following from the flat parameterization.
Time derivatives of functions $h(y_{[0,R-1]})$ along trajectories $y_{[0,R]}(t)$ can then be determined via the Lie derivative along the vector field
\begin{equation}\label{eq:flatness:fy}
	f_y = \sum^{r^j-1}_{\alpha=0}y^j_{[\alpha+1]}\pad{y^j_{[\alpha]}}.
\end{equation}

Following \textcite{Nicolau:FlatnessMultiInputDiffOne:SIAM:2017} or \textcite{Gstottner:TrackingControl:SIGMA:2024}, we name a flat output by the variables on which it depends.
A flat output depending at most on the $\nu$-th time derivatives of the inputs is called an $(x,u_{[0,\nu]})$-flat output, and a system possessing such a flat output an $(x,u_{[0,\nu]})$-flat system.
Flat outputs of the form $\varphi(x)$ and $\varphi(x,u)$, called $x$-flat and $(x,u)$-flat outputs, respectively, represent the best studied instances.
We do not require an $(x,u_{[0,\nu]})$-flat output to depend on $u_{[\nu]}$ explicitly.
Every $x$-flat output is therefore also an $(x,u)$-flat output, and an $(x,u)$-flat output may in fact be an $x$-flat output.
An $(x,u)$-flat output that depends explicitly on $u$ is of course never an $x$-flat output.

\begin{remark}
	We use multi-indices and scalar indices for derivative orders according to the following convention.
	A multi-index $A = (a^1, \ldots, a^m)$ is used whenever the derivative orders of the individual components of a tuple must be distinguished.
	For instance, in the flat parameterization~\eqref{eq:flatness:defn_flat_para}, the entry $r^j$ of the minimal multi-index $R$ is the highest derivative order of the component $y^j$ occurring in the parameterization of the system inputs.
	A scalar index, typically a small letter, is used whenever only the existence of a common finite bound matters.
	For instance, in the flat output~\eqref{eq:flatness:defn_flat_output}, we write $\varphi(x, u, \ldots, u_{[\nu]})$ with an integer $\nu$, since the derivative order of each individual input component in each component of $\varphi$ is of no relevance for our studies.
	The same convention underlies the manifold $\X \times \U_{[0,l_u]}$, where we introduce local derivative coordinates of all input components up to a common order $l_u$.
\end{remark}

%% file: MainMatter/04_exactLinearization/00_exactLinearization_intro.tex
This chapter lays the foundation for our first major research question, namely the systematic construction of quasi-static linearizing feedback laws for mechanical systems.
Every flat system is equivalent to a linear controllable system by an \emph{endogenous dynamic feedback}, as established by \textcite{FliessLevineMartinRouchon:FlatnessDefect:IJC:1995} \parencite[see also][]{Martin:EndogenousFeedbacks:1994, FliessLevineMartinRouchon:LieBacklundEquivalence:TAC:1999}.
We refer to this equivalence as \emph{exact linearization} by endogenous dynamic feedback.
A direct consequence, and one of the main reasons for the significance of flatness in control engineering, is that trajectory tracking for flat systems can be addressed systematically by linear methods.
Flatness-based trajectory tracking is a powerful control method that ensures that the flat output $y$ follows a reference trajectory $y^{\mathrm{d}}(t)$ in a stable manner, \ie the tracking error $e=y-y^{\mathrm{d}}$ possesses an asymptotically stable dynamics.
The design of a flatness-based tracking controller is a two-step procedure.
In the first step, the flat system is exactly linearized by a suitable feedback such that the input--output behavior of the feedback-modified system is given by $m$ decoupled integrator chains.
In the second step, a tracking control law is designed based on the exactly linearized system.

In this section, we recast the concepts of endogenous feedback, originally introduced in differential-algebraic and infinite-dimensional geometric settings, in the finite-dimensional differential-geometric framework of this work.
We begin by briefly discussing the notions of inputs and states and their role in endogenous feedback.
We recall the special case of exact linearization by static feedback, followed by exact linearization via endogenous dynamic feedback, via quasi-static feedback of generalized Brunovsk{\'y} states and via quasi-static feedback of the classical state.
The sections covering exact linearization via the named feedback classes are accompanied by design procedures for flatness-based trajectory tracking controllers.

%% file: MainMatter/04_exactLinearization/01_exactLinearization_statesInputs.tex
\section{States and Inputs}
\label{sec:exactLinearization:statesInputs}

In this chapter, we consider system representations and feedback classes that may involve time derivatives of input variables.
This section formally introduces such \emph{generalized state-space representations}, and then recalls the notions of states and inputs. 
Subsequently, we extend the definition of flatness to systems in generalized state-space representations.

\begin{definition}
	A control system with $m$ inputs $u$ and $n$ states $\tilde{x}$ in generalized state-space representation is of the form
	\begin{equation}\label{eq:flatness:gen_state_space}
		\dot{\Tilde{x}} = \Tilde{f}(\Tilde{x}, u_{[0,\gamma_u]}),
	\end{equation}
	where the right-hand side explicitly depends on time derivatives of the input $u$ up to some finite order $\gamma_u \geq 1$.
	The tuple of state variables $\Tilde{x}$ is called the \emph{generalized state} of~\eqref{eq:flatness:gen_state_space}.
\end{definition}
\begin{remark}
	When we want to distinguish between the state-space representations~\eqref{eq:flatness:fxu} and~\eqref{eq:flatness:gen_state_space}, we refer to the former as classical state-space representation.
	Furthermore, emphasizing the role of the state associated with~\eqref{eq:flatness:fxu}, we refer to $x$ as the classical state.
	If no generalized state or state-space representation is of interest, we omit \emph{classical} and just speak of the state $x$.
\end{remark}

\textbf{States and inputs.}~Exact linearization is achieved by introducing new input variables $w$ via an \emph{endogenous feedback} such that the closed-loop system behaves like decoupled integrator chains between $w$ and the flat output $y$.
Whether given variables $w$ qualify as new inputs for flatness based trajectory tracking control is thus a recurring question in \Cref{ch:exactLin,ch:Lagrangian}.
Therefore, we begin by briefly recalling the notions of states and inputs, restricting ourselves to the essentials. 
For a comprehensive study and a more general approach, we refer to \textcite{Rudolph:FlatnessBook:2021}.

The point of departure is a system in classical~\eqref{eq:flatness:fxu} or generalized state-space representation~\eqref{eq:flatness:gen_state_space}, where $\tilde{x} = x$ in the classical case.
The system trajectories evolve on the manifold $\tilde{\X}\times \U_{[0,l_u]}$ with local coordinates $(\tilde{x}, u_{[0,l_u]})$.
Hence, the differentials $\dif \tilde{x}, \dif u_{[0,\beta]}$ are linearly independent for every $\beta \geq 0$.
Furthermore, every system variable is by definition a function on $\tilde{\X}\times \U_{[0,l_u]}$, \ie a function of $\tilde{x}$, $u$, and finitely many time derivatives of $u$.
We regard $u$ and $\tilde{x}$ as the reference pair of an input and an associated state.
A recurring question is which other tuples of system variables also qualify as an input and an associated state.
The following definition characterizes such pairs.

\begin{definition}\label{def:exactLin:state_input}
	Consider a system in classical~\eqref{eq:flatness:fxu} or generalized state-space representation~\eqref{eq:flatness:gen_state_space}.
	Let $w$ and $\bar{x}$ be an $m$-tuple and an $\bar n$-tuple, $\bar n \geq 0$, of system variables, respectively.
	We call $w$ an input of~\eqref{eq:flatness:fxu} or~\eqref{eq:flatness:gen_state_space} and $\bar{x}$ a state with respect to the input $w$ if
	\begin{enumerate}[label=\roman*)]
		\item the differentials $\dif \bar{x}, \dif w_{[0,\beta]}$ are linearly independent for every order $\beta \geq 0$, and
		\item every system variable is a function of $\bar{x}$ and finitely many time derivatives of $w$.
	\end{enumerate}
\end{definition}
\begin{remark}
	\Cref{def:exactLin:state_input} allows states $\bar{x}$ with $\bar n < n$ or even $\bar n = 0$. 
	However, these cases are of no interest for trajectory tracking control laws realized via the original control inputs $u$, as comprehensively discussed in \Cref{sec:exactLinearization:quasistaticFeedbackBrunovsky,sec:exactLinearization:quasistaticFeedbackClassic}.
\end{remark}

The two conditions of \Cref{def:exactLin:state_input} admit the following interpretation:\vspace{-0.5ex}
\begin{enumerate}[label=\roman*)]
	\item The input variables $w^1,\ldots,w^m$ are the $m$ free variables of the system, \ie variables whose trajectories $t \mapsto w(t)$ can be assigned freely, and there exists no functional relation of the form $\psi(\bar x, w_{[0,\beta]})=0$, with arbitrary differentiation order $\beta$, that holds identically along system solutions.\vspace{-0.5ex}
	\item For a given input $w$, the state variables $\bar x$ comprise those variables needed to completely describe the system behavior, \ie the trajectories of all system variables are determined by the input trajectory $w(t)$ together with an initial value $\bar x(0)$.\vspace{-0.5ex}
\end{enumerate}

\textbf{Flatness for systems in generalized state-space representation.}~Analogous to classical systems, system trajectories of~\eqref{eq:flatness:gen_state_space} evolve on a manifold $\tilde{\X}\times \U_{[0,l_u]}$ with local coordinates $(\tilde{x}, u_{[0,l_u]})$ and the time derivative of a function $h(\tilde{x},u_{[0,l_u-1]})$ is given by the Lie derivative along the vector field
\begin{equation*}\label{eq:flatness:generalized_extended_vector_field}
	\tilde{f}_u=\Tilde{f}^i(\Tilde{x}, u_{[0,\gamma_u]})\partial_{\tilde{x}^i}+\sum_{\alpha=0}^{l_u-1}u^j_{[\alpha+1]}\partial_{u^j_{[\alpha]}}.
\end{equation*}
The definition of flatness remains valid for systems in generalized state-space representation, with the exception that the flat parameterizations of the states and inputs are in general not defined via the same multi-index $R$. 
\begin{definition}\label{def:flatness_generalized}
	A control system of the form~\eqref{eq:flatness:gen_state_space} is flat if there exist $m$ smooth functions of the form $y^j = \varphi^j(\tilde{x},u_{[0,\nu]})$, $j=1,\ldots,m$, defined on $\tilde{\X} \times \U_{[0,l_u]}$ such that the state $\tilde{x}$ and the input $u$ can be locally expressed in terms of~$\varphi$ and finitely many of its time derivatives via the identity
	\begin{subequations}\label{eq:flatness:defn_flat_para_generalized}
		\begin{align}
			\tilde{x}^i & = F^i_{\tilde{x}}( \varphi, \Lie_{\tilde{f}_u} \varphi, \ldots, \Lie^{\tilde{R}-1}_{\tilde{f}_u}\varphi ), & 
			\hspace{-3em} i & = 1,\ldots, n, \label{eq:flatness:defn_flat_para_x_generalized} \\
			u^j & = F^j_u( \varphi, \Lie_{\tilde{f}_u} \varphi, \ldots, \Lie^{\tilde{S}}_{\tilde{f}_u}\varphi ), & 
			\hspace{-3em} j & = 1,\ldots, m, \label{eq:flatness:defn_flat_para_u_generalized} 
		\end{align}
	\end{subequations}
	with smooth functions $F_{\tilde{x}}^i$, $F_u^j$ and multi-indices $\tilde{R}=(\tilde{r}^1,\ldots,\tilde{r}^m)$ and $\tilde{S}=(\tilde{s}^1,\ldots,\tilde{s}^m)$ collecting the highest time derivative orders occurring in the right-hand side of~\eqref{eq:flatness:defn_flat_para_x_generalized} and~\eqref{eq:flatness:defn_flat_para_u_generalized}, respectively.
\end{definition}

\begin{remark}
	To distinguish the multi-indices $\tilde{R}$ and $\tilde{S}$ from the classical case, we mark them with the tilde symbol.
\end{remark}

%% file: MainMatter/04_exactLinearization/02_exactLinearization_feedbackClasses.tex
\section{Feedback Classes}
\label{sec:exactLinearization:feedbackClasses}

The idea behind endogenous feedback is essentially to modify the input--output behavior of a system without adding information beyond what is already contained in the initial state and the input trajectory. 
In the following, we provide definitions for endogenous feedback classes that are in particular relevant for exact linearization of flat control systems of the form~\eqref{eq:flatness:fxu} as an intermediate step towards trajectory tracking control.\footnote{ The feedback classes presented in this section are defined analogously for generalized control systems. However, to enhance readability we do not explicitly restate these definitions in this section. }

\begin{definition}\label{eq:flatness:endogenous_feedback}
	Consider a system of the form~\eqref{eq:flatness:fxu} and a dynamic feedback of the form
	\begin{equation}\label{eq:flatness:dynamic_feedback}
		\begin{aligned}
			\dot z &= f_{z}(x, z, w_{[0,\gamma_w]}), \\
			u      &= \Phi_u(x, z, w_{[0,\gamma_w]}),
		\end{aligned}
	\end{equation}
	with a controller state $z = (z^1, \ldots, z^{n_z})$ and some finite integer $\gamma_w \geq 0$, introducing new input variables $w = (w^1, \ldots, w^m)$.
	The feedback~\eqref{eq:flatness:dynamic_feedback} is \emph{endogenous} if its state $z$ and the new input $w$ can be expressed, along closed-loop trajectories, through the state $x$ and finitely many time derivatives of the input $u$, that is
	\begin{subequations}\label{eq:flatness:endogenous_cond}
		\begin{align}
			z &= \Phi_z(x, u_{[0,\gamma_u]}), \label{eq:flatness:endogenous_cond_z}\\
			w &= \Phi_w(x, u_{[0,\gamma_u]}), \label{eq:flatness:endogenous_cond_w}
		\end{align}
	\end{subequations}
	with smooth functions $\Phi_z$, $\Phi_w$ and some finite integer $\gamma_u \geq 0$. 
\end{definition} 

\begin{remark}
	A special case of the endogenous feedback~\eqref{eq:flatness:dynamic_feedback} is the classical endogenous dynamic feedback
	\begin{equation*}\label{eq:flatness:classical_dynamic_feedback}
		\begin{aligned}
			\dot z &= f_{z}(x, z, w), \\
			u      &= \Phi_u(x, z, w)
		\end{aligned}
	\end{equation*}
	that introduces no time derivatives of the new input $w$.
\end{remark}

Applying~\eqref{eq:flatness:dynamic_feedback} to~\eqref{eq:flatness:fxu} yields the closed-loop system
\begin{equation}\label{eq:flatness:closed_loop}
	\begin{aligned}
		\dot x &= f\big(x, \Phi_u(x, z, w_{[0,\gamma_w]})\big), \\
		\dot z &= f_z(x, z, w_{[0,\gamma_w]}),
	\end{aligned}
\end{equation}
with the extended state $(x, z)$.
For $\gamma_w \geq 1$, the closed-loop system~\eqref{eq:flatness:closed_loop} is in generalized state-space representation.
The system trajectories then evolve on an extended state-input manifold $\X \times \mathcal{Z} \times \mathcal{W}_{[0,l_w]}$ with local coordinates $(x,z,w_{[0,l_w]})$ and a sufficiently large integer $l_w$.

\begin{remark}
	The simplest endogenous dynamic feedback is the prolongation
	\begin{equation*}
		\begin{aligned}
			\dot x & = f(x,u), \\
			\dot u & = w,
		\end{aligned}
	\end{equation*}
	which adjoins~\eqref{eq:flatness:fxu} by a dynamic feedback~\eqref{eq:flatness:dynamic_feedback} of the form
	\begin{equation*}
		\hspace{-2.5em}
		\begin{aligned}
			\dot z & = w,\\
			u & = z.
		\end{aligned}
	\end{equation*}
\end{remark}

In contrast to an endogenous dynamic feedback, a \emph{quasi-static feedback} introduces no controller dynamics, \ie $n_z=0$, so that the closed-loop system is of the same order $n$ as the original system~\eqref{eq:flatness:fxu}.

\begin{definition}\label{def:flatness:quasi-static_fb}
	Consider a control system~\eqref{eq:flatness:fxu} with state $x$ and input $u$.
	An endogenous feedback of the form
	\begin{equation}\label{eq:flatness:endogenous_fb}
		u = \Phi_u(x,w_{[0,\gamma_w]})
	\end{equation}
	introducing the new input variables $w=(w^1,\ldots,w^m)$ is a so-called \emph{quasi-static feedback} of the (classical) state $x$.
\end{definition}

\noindent The closed-loop system associated to the quasi-static feedback~\eqref{eq:flatness:endogenous_fb} is then in generalized state-space representation
\begin{equation}
	\dot x = f\bigl(x,\Phi_u(x,w_{[0,\gamma_w]})\bigr).
\end{equation}
A direct consequence of the endogeneity in Definition~\ref{def:flatness:quasi-static_fb} is that the time derivatives of the original input $u$ and the new input $w$ satisfy, for any $k\geq0$, the relations
\begin{equation*}\label{eq:flatness:quasi-static_relation}
	\begin{alignedat}{2}
		u & = \Phi_u(x,w_{[0,\gamma_w]}), & \hspace{3em} w & = \Phi_w(x,u_{[0,\gamma_u]}), \\
		u_{[1]} & = \Phi_{u,[1]}(x,w_{[0,\gamma_w+1]}), & \hspace{3em} w_{[1]} & = \Phi_{w,[1]}(x,u_{[0,\gamma_u+1]}), \\
		& \hspace{0.5em} \vdots & & \hspace{0.5em} \vdots \\
		u_{[k]} & = \Phi_{u,[k]}(x,w_{[0,\gamma_w+k]}), & \hspace{3em} w_{[k]} & = \Phi_{w,[k]}(x,u_{[0,\gamma_u+k]}). \\
	\end{alignedat}
\end{equation*}
The terminology \emph{quasi-static} highlights the fact that the trajectory of either input can be computed from the state $x$ and the trajectory of the other input by differentiation alone, \ie without integration.
If a feedback introduces neither a controller dynamics nor time derivatives of a newly chosen input $w$, \ie $\gamma_w = 0$, we speak of the well-known \emph{static feedback} that is of the form $u=\Phi_u(x,w)$.

The variables $z$ and $w$ introduced by the feedback are functions of the state $x$, the input $u$ and finitely many time derivatives of $u$, and conversely, $u$ is a function of $x$, $z$ and finitely many time derivatives of $w$.
The behavior of both the closed-loop system and of the original system is completely described by an initial state $x(0)$ and the input trajectory $u(t)$, and the flatness property can neither be lost nor gained via endogenous feedback.\footnote{In contrast, exogenous feedback may render a flat system~\eqref{eq:flatness:fxu} non-flat, since it introduces variables that are not expressible through $x$, $u$ and finitely many time derivatives of $u$ \parencite[see, \eg Remark 4.1]{Rudolph:FlatnessBook:2021}.}
In particular, time derivatives of arbitrary order $A=(a^1,\ldots,a^m)$ of a flat output~\eqref{eq:flatness:defn_flat_output} are of the form $\varphi_{[A]}(x, u_{[0,\nu+a]})$, with $a = \max(a^1,\ldots,a^m)$, and thus satisfy the endogeneity condition~\eqref{eq:flatness:endogenous_cond_w}.
In the remainder of this chapter, we discuss how the derivative orders $A$ can be chosen such that the new input
\begin{equation*}\label{eq:flatness:endogenous_w_choice}
	w = \varphi_{[A]}(x, u_{[0,\nu+a]})
\end{equation*}
with $a=\max(a^1,\ldots,a^m)$, can be introduced by static, endogenous dynamic, or quasi-static feedback. 
The resulting closed-loop system then exhibits a linear input--output behavior of the form
\begin{equation*}
	y^j_{[a^j]} = w^j, \quad j=1,\ldots,m,
\end{equation*}
between the new input $w$ and the flat output $y$.

%% file: MainMatter/04_exactLinearization/03_exactLinearization_staticFeedback.tex
\section{Exact Linearization via Static Feedback}
\label{sec:exactLinearization:staticFeedback}

The simplest flat systems are those where the flat parameterization~\eqref{eq:flatness:param_map} represents a diffeomorphism, \ie where $\idxsum{R} = n$, also known as \emph{input--state linearizable} or \emph{static feedback linearizable} systems.
We refer to flat outputs where the associated flat parameterization is a diffeomorphism as \emph{linearizing outputs}.
For linearizing outputs, the inclusion of~\eqref{eq:flatness:span_inclusions} becomes the equality
\begin{subequations}
	\begin{align}
		\spn \{ \dif x \} & = \spn\{\dif \varphi_{[0,R-1]}\}, \label{eq:flatness:EL_static_dx} \\
		\spn \{ \dif x, \dif u \} & = \spn\{\dif \varphi_{[0,R]}\} \label{eq:flatness:EL_static_du}.
	\end{align}
\end{subequations}
The relation \eqref{eq:flatness:EL_static_dx} implies that the corresponding flat output $\varphi$ and its time derivatives up to the orders $R-1$ can only depend on the state $x$, while \eqref{eq:flatness:EL_static_du} implies that $\rk ( \pad{u}\varphi_{[R]} ) = m$.
Hence, we can introduce a state diffeomorphism and an invertible static input transformation~\eqref{eq:prelim:SFT} of the form
\begin{subequations}\label{eq:flatness:EL_static_closed_loop_SFT}
	\begin{align*}
		\bigl( \hat x^1_j, \ldots, \hat x^{r^j}_j \bigr) & = \bigl(\varphi^j(x), \ldots, \varphi^j_{[r^j-1]}(x)\bigr) = \varphi^j_{[0,r^j-1]}(x), \\
		w^j & = \varphi^j_{[r^j]}(x,u), \hspace{4.5em} j= 1,\ldots,m.
	\end{align*}
\end{subequations}
In these coordinates, the closed-loop system takes the form
\begin{subequations}\label{eq:flatness:EL_static_closed_loop}
	\begin{align}
		\dot{\hat{x}}^i_j \hspace{0.3em}&= \hat{x}^{i+1}_j, & 
		\hspace{-6em} i & = 1,\ldots, r^j-1,  \\
		\dot{\hat{x}}^{r^j}_j & = w^j, & 
		\hspace{-6em} j & = 1,\ldots, m,
	\end{align}
\end{subequations}
behaving like $m$ decoupled integrator chains 
\begin{equation*}
	y^j_{[r^j]} = w^j, \quad j=1,\ldots,m,
\end{equation*}
between the new input $w$ and the linearizing output $y=(\hat x^1_1, \ldots, \hat x^1_m)$.
Choosing the time derivatives $\varphi^j_{[r^j]}$ of the flat-output components as new input variables $w^j$ thus yields a linear input--output behavior of the closed-loop system.
The closed-loop system~\eqref{eq:flatness:EL_static_closed_loop} is then said to be in \emph{Brunovsk{\'y} normal form}.
For control systems that have been exactly linearized via static state feedback, the summed length $\idxsum{R} = r^1 + \cdots +r^m = n$ of the integrator chains is exactly the dimension of the state manifold $\X$.

Stable tracking of a sufficiently often differentiable reference trajectory $y^{\mathrm{d}}(t)$ can be achieved via a state control law of the form
\begin{equation*}\label{eq:flatness:tracking_control_w_static}
	w^j = y^{j,\mathrm{d}}_{[r^j]} - \sum_{\beta=0}^{r^j-1}\alpha^{j,\beta}_{}\left( \varphi^j_{[\beta]}(x) - y^{j,\mathrm{d}}_{[\beta]} \right), \quad j = 1,\ldots, m.
\end{equation*}
With the tracking error $e^j = y^j-y^{j,\mathrm{d}}$, the linear tracking error dynamics read
\begin{equation*}
	e^j_{[r^j]} + \sum_{\beta=0}^{r^j-1}\alpha^{j,\beta}_{}e^j_{[\beta]} = 0, \quad j=1,\ldots,m,
\end{equation*}
and can be rendered asymptotically stable by suitably choosing the coefficients $\alpha^{j,\beta} \in \mathbb{R}$.

%% file: MainMatter/04_exactLinearization/04_exactLinearization_dynamicFeedback.tex
\section{Exact Linearization via Endogenous Dynamic Feedback}
\label{sec:exactLinearization:dynamicFeedback}

The concept of endogenous dynamic feedback allows for an equivalence relation for differentially flat systems.
A control system~\eqref{eq:flatness:fxu} is flat if and only if it can be rendered static feedback linearizable via endogenous dynamic feedback~\eqref{eq:flatness:dynamic_feedback}, as explicitly stated by \textcite{FliessLevineMartinRouchon:FlatnessDefect:IJC:1995} and \textcite[Corollary 9]{FliessLevineMartinRouchon:LieBacklundEquivalence:TAC:1999}. 
This means that every flat system can be rendered static feedback linearizable via dynamic extensions. 
Consider a control system~\eqref{eq:flatness:fxu} with a given flat output~\eqref{eq:flatness:defn_flat_output}.
The flat parameterization $F_x: \R^{\idxsum{R}} \rightarrow \R^{n}$ of the state $x$ is a submersion, and can thus  be extended to a diffeomorphism \mbox{$F_{x,z} = (F_x, F_z): \mathbb{R}^{\idxsum{R}} \to \mathbb{R}^{\idxsum{R}}$} by  adjoining $\idxsum{R} - n$ functions \mbox{$z = F_z(y_{[0,R-1]})$}.
Introducing the new input $w = y_{[R]}$ then yields the diffeomorphism 
\begin{equation*}
	\Psi: \R^{\idxsum{R}+m} \rightarrow \R^{\idxsum{R}+m}: \quad y_{[0,R]} \mapsto \bigl(F_x(y_{[0,R-1]}), F_z(y_{[0,R-1]}), y_{[R]}\bigr)
\end{equation*}
with local codomain coordinates $(x,z,w)$.
Since the first-order time derivatives of the variables $z$ take the form $\dot z=\Lie_{f_y}(F_z(y_{[0,R-1]})) = F_{z,[1]}(y_{[0,R]})$, we obtain the dynamic extension
\begin{equation}\label{eq:flatness:endogenous_dynamic_feedback}
	\begin{aligned}
		\dot{z} & = F_{z,[1]} \circ \Psi^{-1}(x,z,w), \\
		u & = F_u \circ \Psi^{-1}(x,z,w),
	\end{aligned}
\end{equation}
that results in a linear input--output behavior $y_{[R]} = w$ of the closed-loop system
\begin{equation}
	\label{eq:el:endogenous_dynamic_feedback_closed_loop}
	\begin{aligned}
		\dot{x} & = f\bigl(x, F_u \circ \Psi^{-1}(x,z,w)\bigr), \\
		\dot{z} & = F_{z,[1]} \circ \Psi^{-1}(x,z,w).
	\end{aligned}
\end{equation}

While the linear behavior of the closed-loop system is not directly visible in the state-space representation~\eqref{eq:el:endogenous_dynamic_feedback_closed_loop}, it emerges after applying a state transformation of the form
\begin{equation}
	\begin{aligned}
		\bigl( \tilde x^1_j, \ldots, \tilde x^{r^j}_j \bigr) & = \varphi^j_{[0,r^j-1]}(x,z), \quad j = 1,\ldots,m,
	\end{aligned}
\end{equation}
which is static for the dynamically extended closed-loop system~\eqref{eq:el:endogenous_dynamic_feedback_closed_loop}, and where we employed the inverse of the diffeomorphism $F_{x,z}$, \ie $y_{[0,R-1]} \circ F_{x,z}^{-1}(x,z) = \varphi_{[0,R-1]}(x,z)$.
The closed-loop system then takes the form
\begin{subequations}
	\begin{align*}
		\dot{\tilde{x}}^i_j \hspace{0.3em}&= \tilde{x}^{i+1}_j, & 
		\hspace{-6em} i & = 1,\ldots, r^j-1,  \\
		\dot{\tilde{x}}^{r^j}_j & = w^j, & 
		\hspace{-6em} j & = 1,\ldots, m. 
	\end{align*}
\end{subequations}
Following, \eg \textcite{Gstottner:NecSuffCondDiffTwo:IJC:2023}, the quantity
\begin{equation*}
	d_{\mathrm{diff}}(\varphi) = \idxsum{R} - n = \Dim{z}    
\end{equation*}
is called the \emph{differential difference} of $\varphi$.
Accordingly, the  differential difference is the minimal dimension of a dynamic extension~\eqref{eq:flatness:endogenous_dynamic_feedback} that renders a flat system static feedback linearizable with its given flat output $\varphi$ as a linearizing output.
The differential difference of a system, denoted by $\ddif$, is the smallest differential difference among all possible flat outputs.

\subsection{Tracking Control Based on Endogenous Dynamic Feedback}

Once a control system~\eqref{eq:flatness:fxu} with a given flat output~\eqref{eq:flatness:defn_flat_output} has been exactly linearized via endogenous dynamic feedback, a trajectory tracking controller can be designed systematically using linear methods.
Such a controller ensures that the flat output $y$ stably tracks a sufficiently smooth reference trajectory $y^{\mathrm{d}}(t)$.
Choosing the linear feedback
\begin{equation}\label{eq:flatness:tracking_control_w_dynamic_feedback}
	w^j = y^{j,\mathrm{d}}_{[r^j]} - \sum_{\beta=0}^{r^j-1}\alpha^{j,\beta}_{}\left( y^j_{[\beta]} - y^{j,\mathrm{d}}_{[\beta]} \right), \quad j = 1,\ldots, m,
\end{equation}
yields the linear tracking error dynamics
\begin{equation*}
	e^j_{[r^j]} + \sum_{\beta=0}^{r^j-1}\alpha^{j,\beta}_{}e^j_{[\beta]} = 0, \quad j=1,\ldots,m,
\end{equation*}
with the tracking error $e^j = y^j-y^{j,\mathrm{d}}$.
The roots of the characteristic polynomials associated to each tracking error $e^j$ can be modified by the coefficients $\alpha^{j,\beta} \in \mathbb{R}$.

When the flat output $y$ and its time derivatives $y_{[1,R]}$ are available as feedback signals, the tracking control law~\eqref{eq:flatness:tracking_control_w_dynamic_feedback} can be implemented directly.
But also in the more realistic case, where the state $x$ can be measured or estimated, \textcite{FliessLevineMartinRouchon:LieBacklundEquivalence:TAC:1999} show that it is possible to systematically design a tracking controller for the flat output based on the feedback~\eqref{eq:flatness:endogenous_dynamic_feedback}.
Since $(F_x, F_z)$ is a diffeomorphism, the time derivatives $y_{[0,R-1]}$ appearing in~\eqref{eq:flatness:tracking_control_w_dynamic_feedback} can be expressed in terms of the coordinates $(x,z)$.
Substituting the resulting feedback into~\eqref{eq:flatness:endogenous_dynamic_feedback} yields the dynamic tracking control law
\begin{equation*}
	\begin{aligned}
		\dot z & = \Lambda_z(x,z,y^{\mathrm{d}}_{[0,R]}), \\
		u & = \Lambda_u(x,z,y^{\mathrm{d}}_{[0,R]}).
	\end{aligned}
\end{equation*}
As a result, tracking control design based on the endogenous dynamic feedback~\eqref{eq:flatness:endogenous_dynamic_feedback} yields a linear tracking error behavior, where the individual error dynamics have the orders $r^1,\ldots,r^m$.
Their sum $\idxsum{R} = n + \ddiff{\varphi}$ is the dimension of the closed loop formed by the system and the dynamic extension.

%% file: MainMatter/04_exactLinearization/05_exactLinearization_quasistaticFeedbackBrunovsky.tex
\section{Exact Linearization via Quasi-Static Feedback of a Generalized Brunovsk{\'y} State}
\label{sec:exactLinearization:quasistaticFeedbackBrunovsky}

The previous section has shown that every flat system~\eqref{eq:flatness:fxu} can be exactly linearized by an endogenous dynamic feedback of the form~\eqref{eq:flatness:endogenous_dynamic_feedback}.
The concept of quasi-static feedback of generalized states, originally introduced by \textcite{DelaleauFliess:StructureDecouplingFiltration:1992}, provides an alternative approach to the exact linearization of flat systems.
Using a differential-algebraic setting, \textcite{Rudolph:QuasiStatic:1995} and \textcite{DelaleauRudolph:QuasiStaticGen:ECC:1995} demonstrated that a system is flat \emph{if and only if} it can be exactly linearized by a quasi-static feedback of a so-called \emph{generalized Brunovsk{\'y} state}.

A generalized state $\Tilde{x}$ of~\eqref{eq:flatness:fxu} can be introduced via a so-called \emph{generalized state transformation}.

\begin{definition}\label{def:flatness:gen_state_trf}
	Consider a system of the form~\eqref{eq:flatness:fxu} with the classical state $x$ and the input $u$.
	A generalized state $\tilde{x}$ of the given system satisfies a relation of the form
	\begin{equation}\label{eq:flatness:generalized_state_transformation}
		\Tilde{x}^i = \Phi^i_{\Tilde{x}}(x, u_{[0, \alpha-1]}), \quad i = 1, \ldots, n,
	\end{equation}
	that is invertible with respect to $x$ and may explicitly depend on the input $u$ and its time derivatives.
	We call~\eqref{eq:flatness:generalized_state_transformation} a generalized state transformation with its inverse taking the form
	\begin{equation*}
		x^i = \Phi^i_{x}(\Tilde{x}, u_{[0, \alpha-1]}), \quad i = 1, \ldots, n.
	\end{equation*}
\end{definition}

Equivalently, \Cref{def:flatness:gen_state_trf} establishes that a generalized state $\tilde{x}$ of~\eqref{eq:flatness:fxu} remains a state with respect to the original input $u$, see \Cref{def:exactLin:state_input}.
In other words, a generalized state transformation changes nothing about the fact that $u(t)$ can be assigned freely, \ie independently of the state $\tilde{x}$.

The concepts of generalized states and quasi-static feedback are useful for the exact linearization of flat systems.
In a differential-algebraic setting, \textcite{Rudolph:QuasiStatic:1995} demonstrated that every flat system~\eqref{eq:flatness:fxu} with a given flat output~\eqref{eq:flatness:defn_flat_output} admits a multi-index $A=(a^1,\ldots,a^m)$ with $\idxsum{A}=n$, such that the time derivatives $\varphi_{[0,A-1]}(x, u_{[0,\nu + a - 1]})$ of the flat output up to the orders $A-1$, with $a=\max(a^1,\ldots,a^m)$, are functionally independent of the input $u$ and its time derivatives.\footnote{To be precise, \textcite{Rudolph:QuasiStatic:1995} showed that such a multi-index $A$ exists for flat systems in generalized state-space representation~\eqref{eq:flatness:gen_state_space}, which includes the classical case. }
Similar results have been proved by~\textcite[Appendix~A.2]{Kolar:PhDThesis:2017} in the same differential-geometric framework we adopt in this work.
Via \Cref{cor:prelim:functional_dependence}, it follows directly that the differentials
\begin{equation*}
	\dif \varphi_{[0,A-1]}, \dif u, \dif u_{[1]}, \ldots, \dif u_{[\beta]}
\end{equation*}
are linearly independent up to any derivative order $\beta\geq 0$.
Consequently, every flat system admits a generalized state transformation of the form
\begin{equation}\label{eq:flatness:xB}
	\Tilde{x}_B = \varphi_{[0,A-1]}(x, u_{[0,\nu+a-1]}),
\end{equation}
with a multi-index $A=(a^1,\ldots,a^m)$, $\idxsum{A}=n$.
More precisely, we write the relation~\eqref{eq:flatness:xB} as
\begin{equation*}\label{eq:flatness:xB_explicitly}
	(\Tilde{x}^1_{j}, \ldots, \Tilde{x}^{a^j}_{j}) = (\varphi^j(x, u_{[0,\nu]}), \ldots, \varphi^j_{[a^j-1]}(x, u_{[0,\nu+a^j-1]})), \quad j=1,\ldots,m.
\end{equation*}
For the components of $\Tilde{x}_B$ we omit the subscript $B$ and write $\Tilde{x}^i_j$, where the lower index numbers the chain and the upper index the position within it.
The generalized state $\Tilde{x}_B$ defined by~\eqref{eq:flatness:xB} consists of consecutive chains of time derivatives of the flat output components, and is called a \emph{generalized Brunovsk{\'y} state}.
The resulting generalized state-space system then takes the form
\begin{equation}\label{eq:flatness:f_xBu}
	\dot{\Tilde{x}}_B = \Tilde{f}(\Tilde{x}_B, u_{[0,\nu + a]}).
\end{equation}
The local inverse of~\eqref{eq:flatness:xB} with respect to $x$ takes the form
\begin{equation}\label{eq:flatness:xB_inverse}
	x = \Phi_{x}(\Tilde{x}_B, u_{[0,a+\nu-1]}),
\end{equation}
and its existence is guaranteed by construction.
The vector field
\begin{equation}\label{eq:flatness:tilde_fu}
	\tilde{f}_u = \Tilde{f}^{i_1}_1(\Tilde{x}_B, u_{[0,\nu + a]})\pad{\Tilde{x}^{i_1}_1} + \cdots + \Tilde{f}^{i_m}_m(\Tilde{x}_B, u_{[0,\nu + a]})\pad{\Tilde{x}^{i_m}_m} + \sum_{\beta=0}^{l_u-1}u^j_{[\beta+1]}\pad{u^j_{[\beta]}},
\end{equation}
with $i_j=1,\ldots,a^j$ and $j=1,\ldots,m$, is used to compute time derivatives of functions on $\tilde{\X} \times \U_{[0,l_u]}$ in local coordinates $(\Tilde{x}_B, u_{[0,l_u]})$ along system trajectories.

In the following, we show that the control system~\eqref{eq:flatness:f_xBu} in generalized state-space representation can be exactly linearized by a \emph{quasi-static feedback of the generalized Brunovsk{\'y} state} $\Tilde{x}_B$, where the new input is given by suitable time derivatives of the flat output.
Let us first introduce the relation
\begin{equation}\label{eq:flatness:quasi-static_w_xB}
	w = \varphi_{[A]}(\Phi_{x}(\Tilde{x}_B, u_{[0,\nu+a-1]}), u_{[0,\nu+a]}) \eqqcolon \Phi_{w}(\Tilde{x}_B, u_{[0,\nu+a]})
\end{equation}
between an $m$-tuple of system variables $w$ and the flat-output derivatives $\varphi_{[A]}$.
Then the variables $w$ and $u$ satisfy, for any $k \geq 0$, the quasi-static relations
\begin{equation}\label{eq:flatness:relations_w_u}
	\begin{alignedat}{2}
		u & = \Phi_{u}(\Tilde{x}_B, w_{[0,R-A]}), & \hspace{3em} w & = \Phi_{w}(\Tilde{x}_B, u_{[0,\nu+a]}), \\
		u_{[1]} & = \Phi_{u, [1]}(\Tilde{x}_B, w_{[0,R-A+1]}), & \hspace{3em} w_{[1]} & = \Phi_{w, [1]}(\Tilde{x}_B, u_{[0,\nu+a+1]}), \\
		& \hspace{0.5em} \vdots & &  \hspace{0.5em} \vdots \\
		u_{[k]} & = \Phi_{u, [k]}(\Tilde{x}_B, w_{[0,R-A+k]}), & \hspace{3em} w_{[k]} & = \Phi_{w, [k]}(\Tilde{x}_B, u_{[0,\nu+a+k]}).
	\end{alignedat}
\end{equation}
The left-hand side column of~\eqref{eq:flatness:relations_w_u} is computed via the derivatives of the flat parameterization of the input $F_u(y_{[0,R]})$, $F_{u,[1]}(y_{[0,R+1]})$, \ldots, $F_{u,[k]}(y_{[0,R+k]})$, which can simply be computed via repeated Lie derivatives along the vector field $f_y$ of the form~\eqref{eq:flatness:fy}, and subsequent substitution of $y_{[0,A-1]} = \Tilde{x}_B$ and $y_{[A,R+k]} = w_{[0,R-A+k]}$.
The right-hand side column is obtained via repeated Lie derivatives along the vector field $\Tilde{f}_u$ of the form~\eqref{eq:flatness:tilde_fu}.
Given that the differentials $\dif \Tilde{x}_B, \dif \varphi_{[A]}, \dif \varphi_{[A+1]}, \ldots, \dif \varphi_{[A+\beta]}$ are linearly independent by construction, together with the relations~\eqref{eq:flatness:xB_inverse} and~\eqref{eq:flatness:relations_w_u}, it follows that the choice~\eqref{eq:flatness:quasi-static_w_xB} is a new input for the given control system in generalized state-space representation~\eqref{eq:flatness:f_xBu} according to \Cref{def:exactLin:state_input}.
Equivalently, choosing~\eqref{eq:flatness:quasi-static_w_xB} as new input variables ensures that the trajectory $w(t)$ can be assigned freely without being restricted by $\Tilde{x}_B$.
The feedback that introduces the new input variables~\eqref{eq:flatness:quasi-static_w_xB} follows explicitly from the flat parameterization~\eqref{eq:flatness:param_map_u} of the original input $u$.
Substituting $y^j_{[0,a^j-1]} = (\tilde{x}^{1}_{j}, \ldots, \tilde{x}^{a^j}_{j})$ and $y^j_{[a^j, r^j]} = w^j_{[0,r^j-a^j]}$ for all $1 \leq j \leq m$ into $F_u(y_{[0,R]})$ thus yields the quasi-static feedback\footnote{Recall that any range $y_{[a^j,b^j]}$ with $a^j>b^j$ is empty. Therefore, the feedback~\eqref{eq:flatness:quasi-static_u_xB} does not necessarily depend on all state variables contained in $\tilde{x}_B$.}
\begin{equation}\label{eq:flatness:quasi-static_u_xB}
	u = F_u(\Tilde{x}_B, w_{[0,R-A]}) \eqqcolon \Phi_u(\Tilde{x}_B, w_{[0,R-A]}),
\end{equation}
of the generalized Brunovsk{\'y} state $\tilde{x}_B$.

The closed-loop state-space representation follows directly from the structure of the generalized Brunovsk{\'y} state, which consists of consecutive time derivatives of the flat output. In the coordinates $(\Tilde{x}_B, w_{[0,l_w]})$, the closed-loop system
\begin{equation*}
	\dot{\Tilde{x}}_B = \Tilde{f}(\Tilde{x}_B, \Phi_{u,[0,\nu + a]}(\tilde{x}_B,w_{[0,R-A+\nu+a]}))
\end{equation*}
thus takes the form of $m$ decoupled integrator chains
\begin{equation}\label{eq:flatness:xB_closed_loop}
	\begin{alignedat}{3}
		\dot{\tilde{x}}^1_{1} & = \tilde{x}^{2}_{1}, & & \hspace{2em} \cdots \hspace{2em} & \dot{\tilde{x}}^1_{m} & = \tilde{x}^{2}_{m}, \\
		\dot{\tilde{x}}^2_{1} & = \tilde{x}^{3}_{1}, & & \hspace{2em} \cdots \hspace{2em} & \dot{\tilde{x}}^2_{m} & = \tilde{x}^{3}_{m}, \\[-0.5em]
		& \hspace{0.5em} \vdots & & & & \hspace{0.5em} \vdots \\[-0.5em]
		\dot{\tilde{x}}^{a^1}_1 & = w^1, & & \hspace{2em} \cdots \hspace{2em} & \dot{\tilde{x}}^{a^m}_m & = w^m,
	\end{alignedat}
\end{equation}
with the input--output behavior
\begin{equation}\label{eq:flatness:xB_io}
	y^j_{[a^j]} = w^j, \quad j = 1, \ldots, m,
\end{equation}
between the flat output $y=(\tilde{x}^1_{1},\ldots,\tilde{x}^1_m)$ and the new input $w$.
The chain lengths sum to the dimension of the classical state, \ie $\idxsum{A} = n$.

In summary, we have obtained the linear input--output behavior~\eqref{eq:flatness:xB_io} in two steps, transforming the system~\eqref{eq:flatness:fxu} into~\eqref{eq:flatness:xB_closed_loop}.
The generalized state transformation~\eqref{eq:flatness:xB} replaces the classical representation~\eqref{eq:flatness:fxu} with the generalized state-space representation~\eqref{eq:flatness:f_xBu}, in which the generalized Brunovsk{\'y} state $\Tilde{x}_B$ is a state with respect to the original input $u$.
The quasi-static feedback~\eqref{eq:flatness:quasi-static_u_xB} of the generalized Brunovsk\'y state $\Tilde{x}_B$ then introduces the new input $w$ for~\eqref{eq:flatness:f_xBu}.
However, as the following example illustrates, introducing a new input $w$ via a quasi-static feedback of a generalized Brunovsk{\'y} state does not imply that the classical state $x$ is also a state with respect to $w$.
\begin{exmpl}\label{exa:flatness:brunovsky_1}
	Consider the system
	\begin{equation}\label{eq:flatness:exa_system_1}
		\dot{x}^1 = x^3 + u^1, \qquad \dot{x}^2 = x^3, \qquad \dot{x}^3 = u^2
	\end{equation}
	with the flat output $y = \varphi(x) = (x^1, x^2)$, taken from \textcite[Appendix~A.2]{Kolar:PhDThesis:2017}.
	The flat parameterization reads
	\begin{equation*}
		x^1 = y^1, \qquad x^2 = y^2, \qquad x^3 = y^2_{[1]}, \qquad u^1 = y^1_{[1]} - y^2_{[1]}, \qquad u^2 = y^2_{[2]},
	\end{equation*}
	with the minimal multi-index $R = (1,2)$.
	The choice $A = (2,1)$ yields the generalized Brunovsk{\'y} state
	\begin{equation*}
		\Tilde{x}_B = \varphi_{[0,A-1]} = (x^1, x^3 + u^1, x^2)
	\end{equation*}
	with $a^1 = 2 > r^1 = 1$, and the new input $w = \varphi_{[A]} = (y^1_{[2]}, y^2_{[1]}) = \Phi_w(\Tilde{x}_B, u_{[0,1]})$ with $w^1 = u^2 + u^1_{[1]}$ and $w^2 = \Tilde{x}^2_1 - u^1$.
	Substituting $y_{[0,A-1]} = \Tilde{x}_B$ and $y_{[A,R]} = w_{[0,R-A]}$ into the flat parameterization of the input yields the quasi-static feedback law
	\begin{equation*}
		u^1 = \Tilde{x}^2_1 - w^2, \qquad u^2 = w^2_{[1]},
	\end{equation*}
	in which the component $w^1$ does not occur, since the range $w^1_{[0,r^1-a^1]} = w^1_{[0,-1]}$ is empty.
	It occurs from the order $k = a^1 - r^1 = 1$ on, as the prolonged relations
	\begin{equation*}
		u^1_{[1]} = w^1 - w^2_{[1]}, \qquad u^2_{[1]} = w^2_{[2]}
	\end{equation*}
	show.
	Observe furthermore that the classical state $x$ is not a state with respect to the new input $w$, since $w^2 = x^3$ renders the differentials $\dif x, \dif w$ linearly dependent.
\end{exmpl}

\begin{remark}
	Note that a valid Brunovsk{\'y} state is also given by $\tilde x_B = (\varphi^1, \varphi^2, \varphi^2_{[1]})$ with $A = (1,2)$ coinciding with $R$.
	Introducing the new input $w=\varphi_{[A]}$ then preserves $x$ as a state with respect to $w$.
	The disadvantageous choice $A = (2,1)$, however, has demonstrative character and shall illustrate that applying such a generalized state transformation and subsequently introducing $w=\varphi_{[A]}$ as new input does not ensure that $x$ is also a state with respect to $w$.
\end{remark}

\subsection{Trajectory Tracking Based on Quasi-Static Feedback of a Generalized Brunovsk{\'y} State}
\label{sec:flatness:trajectory_tracking_control_Brunovsky}

In the preceding section we have shown that a flat control system~\eqref{eq:flatness:fxu} admits a generalized Brunovsk{\'y} state $\Tilde{x}_B = \varphi_{[0,A-1]}(x, u_{[0,\nu+a-1]})$ with a multi-index $A = (a^1,\ldots,a^m)$, $\idxsum{A} = n$, and that the associated generalized state-space representation~\eqref{eq:flatness:f_xBu} is exactly linearized by the quasi-static feedback
\begin{equation}\label{eq:flatness:tracking_control_Brunovsky_feedback_u}
	u = \Phi_u(\Tilde{x}_B, w_{[0,R-A]})
\end{equation}
of the generalized Brunovsk{\'y} state.
The resulting integrator chains $y_{[A]}=w$ serve as the basis for the design of a trajectory tracking control for the flat output.
For the implementation of the resulting control law, we assume in the following that $\Tilde{x}_B$ is available from measurements.
For a sufficiently smooth reference trajectory $y^{\mathrm{d}}(t)$, the control law
\begin{equation}\label{eq:flatness:tracking_control_Brunovsky_feedback_w}
	w^j = y^{j,\mathrm{d}}_{[a^j]} - \sum_{\beta=0}^{a^j-1}\alpha^{j,\beta}\big( y^j_{[\beta]} - y^{j,\mathrm{d}}_{[\beta]} \big), \quad j = 1,\ldots,m,
\end{equation}
yields the linear tracking error dynamics $e^j_{[a^j]} + \sum_{\beta=0}^{a^j-1}\alpha^{j,\beta} e^j_{[\beta]} = 0$, $j = 1,\ldots,m$, with the tracking errors $e^j = y^j - y^{j,\mathrm{d}}$.
Choosing the coefficients $\alpha^{j,\beta}$ such that the characteristic polynomials of the tracking error dynamics are Hurwitz renders the tracking errors asymptotically stable.
The linearizing feedback~\eqref{eq:flatness:tracking_control_Brunovsky_feedback_u}, however, requires time derivatives of the new input up to the orders $R-A$.
Following~\textcite{DelaleauRudolph:ControlQuasiStaticGen:IJC:1998, Rudolph:FlatnessBook:2021}, we compute the time derivatives
\begin{equation}\label{eq:flatness:tracking_control_Brunovsky_feedback_wk}
	w^j_{[k]} = y^{j,\mathrm{d}}_{[a^j+k]} - \sum_{\beta=0}^{a^j-1}\alpha^{j,\beta}\big( y^j_{[\beta+k]} - y^{j,\mathrm{d}}_{[\beta+k]} \big), \quad k = 1,\ldots,r^j-a^j,
\end{equation}
of~\eqref{eq:flatness:tracking_control_Brunovsky_feedback_w} by repeated differentiation along the reference trajectory.
Substituting $y^j_{[l]} = \Tilde{x}^{l+1}_j$ for $0 \leq l \leq a^j-1$ and $y^j_{[l]} = w^j_{[l-a^j]}$ for $a^j \leq l \leq r^j-1$ into~\eqref{eq:flatness:tracking_control_Brunovsky_feedback_w} and~\eqref{eq:flatness:tracking_control_Brunovsky_feedback_wk} accordingly yields the system of linear equations
\begin{equation}\label{eq:flatness:tracking_control_Brunovsky_triangular}
	\begin{aligned}
		w^j & = y^{j,\mathrm{d}}_{[a^j]} - \sum_{\beta=0}^{a^j-1}\alpha^{j,\beta}\big( \Tilde{x}^{\beta+1}_j - y^{j,\mathrm{d}}_{[\beta]} \big), \\
		w^j_{[1]} & = y^{j,\mathrm{d}}_{[a^j+1]} - \alpha^{j,a^j-1}\big( w^j - y^{j,\mathrm{d}}_{[a^j]} \big) - \sum_{\beta=0}^{a^j-2}\alpha^{j,\beta}\big( \Tilde{x}^{\beta+2}_j - y^{j,\mathrm{d}}_{[\beta+1]} \big), \\
		w^j_{[2]} & = y^{j,\mathrm{d}}_{[a^j+2]} - \sum_{\beta=a^j-2}^{a^j-1}\alpha^{j,\beta}\big( w^j_{[\beta+2-a^j]} - y^{j,\mathrm{d}}_{[\beta+2]} \big) - \sum_{\beta=0}^{a^j-3}\alpha^{j,\beta}\big( \Tilde{x}^{\beta+3}_j - y^{j,\mathrm{d}}_{[\beta+2]} \big), \\
		& \hspace{0.5em}\vdots \\
		w^j_{[r^j-a^j]} & = y^{j,\mathrm{d}}_{[r^j]} - \hspace{-1em} \sum_{\beta=\max(2a^j-r^j,\,0)}^{a^j-1} \hspace{-1em} \alpha^{j,\beta}\big( w^j_{[\beta+r^j-2a^j]} - y^{j,\mathrm{d}}_{[\beta+r^j-a^j]} \big) - \hspace{-0.5em} \sum_{\beta=0}^{2a^j-r^j-1} \hspace{-0.5em} \alpha^{j,\beta}\big( \Tilde{x}^{\beta+r^j-a^j+1}_j - y^{j,\mathrm{d}}_{[\beta+r^j-a^j]} \big),
	\end{aligned}
\end{equation}
for each $j = 1,\ldots,m$.\footnote{Note that the Einstein summation rule does not apply for the terms $\alpha^{j,\beta} \tilde{x}^{\beta+k}_j$. The lower index $j$ of the state variable $\tilde{x}^{\beta+k}_j$ indicates the variable's association with the $j$th integrator chain.}
The right-hand side of the equation for each $w^j_{[k]}$ involves the components of $\Tilde{x}_B$, the reference trajectory, and the time derivatives $w^j_{[0]}, \ldots, w^j_{[k-1]}$ only.
The system~\eqref{eq:flatness:tracking_control_Brunovsky_triangular} is therefore triangular and can be solved from top to bottom for the unknowns $w_{[0,R-A]}$ as functions of $\Tilde{x}_B$ and $y^{\mathrm{d}}_{[0,R]}$.
Substituting the solution into~\eqref{eq:flatness:tracking_control_Brunovsky_feedback_u} finally yields a tracking control law of the form
\begin{equation}\label{eq:flatness:tracking_control_Brunovsky_law}
	u = \Lambda_u(\Tilde{x}_B, y^{\mathrm{d}}_{[0,R]}).
\end{equation}
Compared to the tracking control law based on the endogenous dynamic feedback~\eqref{eq:flatness:endogenous_dynamic_feedback}, the control law~\eqref{eq:flatness:tracking_control_Brunovsky_law} involves no controller dynamics.
The orders of the tracking error dynamics are given by $a^1, \ldots, a^m$, and their sum $\idxsum{A}=n$ coincides with the order $n$ of the given system.

The construction of the tracking control law~\eqref{eq:flatness:tracking_control_Brunovsky_law} for the system~\eqref{eq:flatness:f_xBu} ensures stable tracking of the flat output $y=(\tilde{x}^1_1,\ldots,\tilde{x}^1_m)$.
In practice, however, any control law for a system $\dot x = f(x,u)$ has to be realized through the actuators, which enter the dynamics via the inputs $u$.
In the following example we therefore demonstrate that the tracking control law~\eqref{eq:flatness:tracking_control_Brunovsky_law} is not necessarily useful when applied to the associated system in classical state-space representation.

\begin{exmpl}\label{exa:flatness:tracking_A21}
	We continue \Cref{exa:flatness:brunovsky_1}.
	We examine the design of a tracking controller for the classical system~\eqref{eq:flatness:exa_system_1} according to the procedure given above, based on the quasi-static feedback
	\begin{equation}\label{eq:flatness:example_A21_u}
		u=(\tilde{x}^2_1-w^2, w^2_{[1]})
	\end{equation}
	of the generalized Brunovsk{\'y} state $\tilde{x}_B=(x^1,x^3+u^1,x^2)$ with the multi-index $A=(2,1)$.\footnote{Please note that the choice $A=(1,2)$ in contrast clearly results in a suitable tracking control law.}
	As already observed in~\Cref{exa:flatness:brunovsky_1}, the component $w^1$ is absent in the feedback~\eqref{eq:flatness:example_A21_u} and occurs only in the prolonged relation $u^1_{[1]} = w^1 - w^2_{[1]}$.
	This implies that tracking of the flat output component $y^1$ based on the feedback~\eqref{eq:flatness:example_A21_u} can only be achieved at the cost of an additional controller state.
	
	At first, tracking the second flat-output component seems achievable.
	The relation $w^2 = x^3$, however, shows that $w^2$ is a function of the classical state alone.
	Given any initial condition $x^3(0)$, assigning an arbitrary input trajectory $w^2(t)$ would force an instantaneous change of $x^3$, which is not realizable via the input $u$, since it acts on the time derivative $\dot{x}$ only.
	In the following, we demonstrate that stable tracking of the component $y^2=x^2$ is not possible via a tracking control law~\eqref{eq:flatness:tracking_control_Brunovsky_law} based on~\eqref{eq:flatness:example_A21_u}.
	A chain of length $a^2 = 1$ suggests the control law
	\begin{equation*}\label{eq:ex:w2_control}
		\begin{aligned}
			w^2 & = y^{2,\mathrm{d}}_{[1]} - \alpha^{2,0}(y^2 - y^{2,\mathrm{d}}), \\
			w^2_{[1]} & = y^{2,\mathrm{d}}_{[2]} - \alpha^{2,0}(y^2_{[1]} - y^{2,\mathrm{d}}_{[1]}),
		\end{aligned}
	\end{equation*}
	where the first-order time derivative $w^2_{[1]}$ is required by the feedback~\eqref{eq:flatness:example_A21_u}.
	Replacing $y^2_{[1]}$ by $w^2$, as if the control law were realized as in the closed loop $\dot{\tilde{x}}^1_1=\tilde{x}^2_1$, $\dot{\tilde{x}}^2_1=w^1$, $\dot{\tilde{x}}^1_2 = w^2$, yields
	\begin{equation}\label{eq:ex:u2_substituted}
		w^2_{[1]} = y^{2,\mathrm{d}}_{[2]} - \alpha^{2,0}\,(w^2 - y^{2,\mathrm{d}}_{[1]}),
	\end{equation}
	whereas inserting the (measurable) value $y^2_{[1]} = x^3$ yields
	\begin{equation}\label{eq:ex:u2_actual}
		w^2_{[1]} = y^{2,\mathrm{d}}_{[2]} - \alpha^{2,0}\,(x^3 - y^{2,\mathrm{d}}_{[1]}).
	\end{equation}
	With the tracking error $e^2=x^2-y^{2,\mathrm{d}}$ and its time derivatives $e^2_{[1]} = x^3 - y^{2,\mathrm{d}}_{[1]}$ and $e^2_{[2]} = u^2 - y^{2,\mathrm{d}}_{[2]}$, the resulting error dynamics for the closed-loop system are given by
	\begin{equation*}\label{eq:ex:error_dynamics}
		e^2_{[2]} - (\alpha^{2,0})^2 e^2 = 0
		\qquad\text{and}\qquad
		e^2_{[2]} + \alpha^{2,0} e^2_{[1]} = 0,
	\end{equation*}
	with the roots $\pm \alpha^{2,0}$ and $\{0, -\alpha^{2,0}\}$ for the control laws~\eqref{eq:ex:u2_substituted} and~\eqref{eq:ex:u2_actual}, respectively.
	Consequently, neither error dynamics can be rendered asymptotically stable.
\end{exmpl}

\Cref{exa:flatness:tracking_A21} illustrates that a tracking control law based on exact linearization via quasi-static feedback of a generalized Brunovsk{\'y} state does not guarantee stable tracking when applied to the original system.
The following subsection therefore relates the quasi-static feedback of a generalized Brunovsk{\'y} state to a quasi-static feedback of the classical state.

\subsection{Replacing a Generalized Brunovsk{\'y} State with the Classical State}

Evaluating the feedback~\eqref{eq:flatness:quasi-static_u_xB} requires the values of the generalized Brunovsk{\'y} state $\Tilde{x}_B$, which are typically not among the measured system variables.
In the idealized scenario in which the full classical state $x$ is measured, a possible way to obtain $\Tilde{x}_B$ for a flat output of the form $\varphi(x)$ is robust numerical differentiation of the measured signal $\varphi(x(t))$.
Apart from the difficulties of numerical differentiation, the availability of $\Tilde{x}_B$ does not guarantee that the design procedure of \Cref{sec:flatness:trajectory_tracking_control_Brunovsky} yields a control law that achieves asymptotic tracking for classical control systems~\eqref{eq:flatness:fxu}, as discussed in \Cref{exa:flatness:tracking_A21}.
We therefore ask whether the generalized Brunovsk{\'y} state in the feedback~\eqref{eq:flatness:quasi-static_u_xB} can be replaced entirely by the classical state $x$.

Following \textcite[Remark 3.7]{Gstottner:PhDThesis:2023}, a reasonable approach to eliminate $\Tilde{x}_B$ from~\eqref{eq:flatness:quasi-static_u_xB} in favor of the classical state $x$ and time derivatives of $w$ is to substitute~\eqref{eq:flatness:xB} into the left-hand side column of~\eqref{eq:flatness:relations_w_u}, which results in the system of equations
\begin{equation}\label{eq:flatness:implicit_equ_sys_u}
	\begin{alignedat}{1}
		u & = \Phi_{u}(\varphi_{[0,A-1]}(x, u_{[0,\nu+a-1]}), w_{[0,R-A]}), \\
		u_{[1]} & = \Phi_{u, [1]}(\varphi_{[0,A-1]}(x, u_{[0,\nu+a-1]}), w_{[0,R-A+1]}), \\
		&  \hspace{0.5em} \vdots \\
		u_{[\nu+a-1]} & = \Phi_{u, [\nu+a-1]}(\varphi_{[0,A-1]}(x, u_{[0,\nu+a-1]}), w_{[0,R-A+(\nu+a-1)]}),
	\end{alignedat}
\end{equation}
implicit in the unknowns $u, u_{[1]}, \ldots, u_{[\nu+a-1]}$.
To replace $\tilde{x}_B$ with the classical state $x$ in the feedback~\eqref{eq:flatness:quasi-static_u_xB}, it remains to solve~\eqref{eq:flatness:implicit_equ_sys_u} for $u_{[0,\nu+a-1]}$.
By means of the system of equations given above, the following proposition establishes a relation between quasi-static feedback of a generalized Brunovsk{\'y} state and of the classical state.

\begin{proposition}\label{prop:flatness:quasi_static_classical}
	Consider a control system of the form~\eqref{eq:flatness:fxu} with the state $x$, the input $u$, and a flat output~\eqref{eq:flatness:defn_flat_output}.
	Let $A=(a^1,\ldots,a^m)$ be a multi-index such that~\eqref{eq:flatness:xB} is a generalized Brunovsk{\'y} state of the given system, and let the quasi-static feedback~\eqref{eq:flatness:quasi-static_u_xB} introduce the new input variables~\eqref{eq:flatness:quasi-static_w_xB}.
	Then the following two statements are equivalent.
	\begin{enumerate}[label=\roman*)]
		\item \label{item:flatness:quasi_static_classical_1}The associated system of equations~\eqref{eq:flatness:implicit_equ_sys_u} can be solved for the unknowns $u, u_{[1]}, \ldots, u_{[\nu+a-1]}$ as functions of $x$ and finitely many time derivatives of $w$.
		\item \label{item:flatness:quasi_static_classical_2}The differentials
		\begin{equation}\label{eq:flatness:dx_dvarphiA}
			\dif x, \dif \varphi_{[A,R-1]}
		\end{equation}
		are linearly independent.
	\end{enumerate}
\end{proposition}

\begin{proof}
	We work in the local coordinates $(\Tilde{x}_B, w_{[0,l_w]})$.
	Substituting $y_{[0,A-1]} = \Tilde{x}_B$ and $y_{[A,R-1]} = w_{[0,R-A-1]}$ into the flat parameterization $F_x$ of the state yields
	\begin{equation}\label{eq:flatness:proof_x_of_xB_w}
		x = F_x(\Tilde{x}_B, w_{[0,R-A-1]}).
	\end{equation}
	Since $\idxsum{A} = n$, the Jacobian $\pad{\Tilde{x}_B}F_x$ is a square matrix of dimension $n$.
	
	\smallskip\noindent\emph{Preliminary step.}~We show that statement~\ref{item:flatness:quasi_static_classical_2} is equivalent to the rank condition
	\begin{equation}\label{eq:flatness:proof_rank_condition}
		\rk\big(\pad{\Tilde{x}_B}F_x\big) = n.
	\end{equation}
	In the coordinates $(\tilde{x}_B, w_{[0,l_w]})$, the differentials~\eqref{eq:flatness:dx_dvarphiA} take the form
	\begin{equation}\label{eq:flatness:dx_dw_dw1}
		\dif F_x^1(\Tilde{x}_B, w_{[0,R-A-1]}), \ldots, F_x^n(\Tilde{x}_B, w_{[0,R-A-1]}), \dif w^1_{[0,r^1-a^1-1]}, \ldots, \dif w^m_{[0,r^m-a^m-1]},
	\end{equation}
	with
	\begin{equation}\label{eq:flatness:Fxi}
		\dif F_x^i(\Tilde{x}_B, w_{[0,R-A-1]}) = \pad{\tilde{x}^k_j}F_x^i \dif \tilde{x}^k_j + \pad{w^j}F_x^i \dif w^j + \cdots + \pad{w^j_{[r^j-a^j-1]}}F_x^i \dif w^j_{[r^j-a^j-1]},
	\end{equation}
	for $1 \leq i \leq n$ and $k=1,\ldots,a^j$, $j=1,\ldots,m$.
	Consequently, the terms of~\eqref{eq:flatness:Fxi} containing $\dif w^j_{[0,r^j-a^j-1]}$ can be eliminated via suitable linear combinations.
	Given that the coefficients $\pad{\tilde{x}^k_j}F_x^i$ are exactly the entries of the Jacobian $\pad{\tilde{x}_B}F_x$, the differentials~\eqref{eq:flatness:dx_dw_dw1} are linearly independent if and only if~\eqref{eq:flatness:proof_rank_condition} holds.
	
	\smallskip\noindent\emph{\ref{item:flatness:quasi_static_classical_2}$\Rightarrow$\ref{item:flatness:quasi_static_classical_1}}~By the preliminary step, the square matrix $\pad{\Tilde{x}_B}F_x$ is regular.
	The implicit function theorem thus allows us to solve~\eqref{eq:flatness:proof_x_of_xB_w} locally for the generalized Brunovsk{\'y} state, which yields
	\begin{equation}\label{eq:flatness:proof_xB_of_x_w}
		\Tilde{x}_B = \Phi_{\Tilde{x}_B}(x, w_{[0,R-A-1]}).
	\end{equation}
	Substituting~\eqref{eq:flatness:proof_xB_of_x_w} into the left-hand side column of~\eqref{eq:flatness:relations_w_u} gives
	\begin{equation*}\label{eq:flatness:proof_u_of_x_w}
		u_{[k]} = \Phi_{u, [k]}\big(\Phi_{\Tilde{x}_B}(x, w_{[0,R-A-1]}), w_{[0,R-A+k]}\big), \quad k = 0, \ldots, \nu+a-1,
	\end{equation*}
	representing a solution of~\eqref{eq:flatness:implicit_equ_sys_u}.
	
	\smallskip\noindent\emph{\ref{item:flatness:quasi_static_classical_1}$\Rightarrow$\ref{item:flatness:quasi_static_classical_2}}~Assume that there exists a solution of~\eqref{eq:flatness:implicit_equ_sys_u} taking the form
	\begin{equation}\label{eq:flatness:proof_solution}
		u_{[k]} = \hat{\Phi}_{u,[k]}(x, w_{[0,\gamma_w]}), \quad k = 0, \ldots, \nu+a-1,
	\end{equation}
	with a finite order $\gamma_w$, $\gamma_w \geq R-A+(\nu+a-1)$.
	Substituting~\eqref{eq:flatness:proof_solution} into~\eqref{eq:flatness:xB} results in the relation
	\begin{equation}\label{eq:flatness:proof_Psi}
		\Tilde{x}_B = \varphi_{[0,A-1]}\big(x, \hat{\Phi}_{u,[0,\nu+a-1]}(x, w_{[0,\gamma_w]})\big) \eqqcolon \Psi(x, w_{[0,\gamma_w]}).
	\end{equation}
	Substituting~\eqref{eq:flatness:proof_x_of_xB_w} into~\eqref{eq:flatness:proof_Psi} yields the identity
	\begin{equation}\label{eq:flatness:proof_identity}
		\Tilde{x}_B = \Psi\big(F_x(\Tilde{x}_B, w_{[0,R-A-1]}), w_{[0,\gamma_w]}\big)
	\end{equation}
	in the coordinates $(\Tilde{x}_B, w_{[0,l_w]})$.
	Taking the exterior derivative of~\eqref{eq:flatness:proof_identity} yields
	\begin{equation*}
		\spnb{\dif \tilde{x}_B} \subset \spnb{\dif F_x(\Tilde{x}_B, w_{[0,R-A-1]}), \dif w_{[0,\gamma_w]} } .
	\end{equation*}
	By means of the relation~\eqref{eq:flatness:Fxi}, analogous arguments as in the preliminary step show that~\eqref{eq:flatness:proof_identity} directly implies~\eqref{eq:flatness:proof_rank_condition}.
\end{proof}

A possible interpretation of \Cref{prop:flatness:quasi_static_classical} is that one can replace the generalized Brunovsk{\'y} state $\tilde{x}_B$ in~\eqref{eq:flatness:quasi-static_u_xB} with the classical state $x$ if and only if $x$ is also a state with respect to the new input $w$, \ie a trajectory for the new input $w(t)$ is not restricted by the classical state $x$ in any form.
This observation follows from the following consideration.
Given $\spn\{ \dif x \} \subset \spn\{ \dif \varphi_{[0,R-1]} \}$ and the linear independence of $\dif \varphi, \dif \varphi_{[1]}, \ldots, \dif \varphi_{[\beta]}$ up to arbitrary order $\beta$, linear independence of~\eqref{eq:flatness:dx_dvarphiA} implies linear independence of the differentials $\dif x, \dif \varphi_{[A]}, \dif \varphi_{[A+1]}, \ldots, \dif \varphi_{[A+\beta]}$ for any $\beta \geq 0$.
Equivalently, according to item~\ref{item:flatness:quasi_static_classical_1} of \Cref{prop:flatness:quasi_static_classical}, with $w=\varphi_{[A]}$ the input $u$ and finitely many of its time derivatives can be expressed as functions of $x$, $w$ and finitely many time derivatives of $w$.
Hence, both conditions of \Cref{def:exactLin:state_input} are satisfied, \ie $x$ is a state with respect to $w$.
\Cref{prop:flatness:quasi_static_classical} immediately implies the following necessary condition on $A$ for $x$ being a state with respect to the new input $w$ that has been introduced via a quasi-static feedback of $\tilde{x}_B$.

\begin{corollary}
	Consider the assumptions of \Cref{prop:flatness:quasi_static_classical}.
	If the classical state $x$ is a state with respect to the new input $w$, then $A \leq R$.
\end{corollary}
\begin{remark}\label{rem:flatness:R_A}
	We are not aware of a result guaranteeing that every flat system admits a Brunovsk\'y state with a multi-index $A \leq R$.
\end{remark}

\begin{remark}
	Replacing the generalized Brunovsk{\'y} state $\tilde{x}_B$ in the system of equations~\eqref{eq:flatness:tracking_control_Brunovsky_triangular} destroys in general the triangular structure that has been exploited for expressing $w_{[0,R-A]}$ as functions of $\tilde{x}_B$ and the derivatives $y^{\mathrm{d}}_{[0,R]}$ of the reference trajectory.
\end{remark}

The following example shows a system where the classical state $x$ is not a state with respect to the new input $w$ introduced via a quasi-static feedback of a generalized Brunovsk{\'y} state.

\begin{exmpl}\label{exa:flatness:brunovsky_2}
	Consider again the system~\eqref{eq:flatness:exa_system_1} with the flat output $y=(x^1,x^2)$ and the choice $A=(2,1)$, which yields the generalized Brunovsk{\'y} state $\Tilde{x}_B=(x^1,x^3+u^1,x^2)$.
	Computing the time derivatives of the input parameterization
	\begin{equation*}
		u=(y^1_{[1]} - y^2_{[1]}, y^2_{[2]}), \quad u_{[1]} = (y^1_{[2]} - y^2_{[2]}, y^2_{[3]}), \quad \ldots
	\end{equation*}
	and subsequently substituting $\Tilde{x}_B=(x^1,x^3+u^1,x^2)=(y^1,y^1_{[1]}, y^2)$ as well as $w=(y^1_{[2]},y^2_{[1]})$ and its higher time derivatives yields the system of equations
	\begin{equation*}
		u=(x^3+u^1 -w^2, w^2_{[1]}), \quad u_{[1]} = (w^1-w^2_{[1]}, w^2_{[2]}), \quad  \ldots
	\end{equation*}
	which clearly cannot be solved for $u^1$.
\end{exmpl}

To conclude, this subsection raises the question whether the exact linearization of a flat system of the form $\dot x = f(x,u)$ can also be achieved directly by a quasi-static feedback of the classical state $x$ and whether a corresponding trajectory tracking control law of the desired form
\begin{equation*}
	u = \Lambda_u(x,y^{\mathrm{d}}_{[0,R]})
\end{equation*}
exists.
We address this question in the following section.

%% file: MainMatter/04_exactLinearization/06_exactLinearization_quasistaticFeedbackClassic.tex
\section{Exact Linearization via Quasi-Static Feedback of the Classical State}
\label{sec:exactLinearization:quasistaticFeedbackClassic}

Whatever integrator chains are prescribed for the exact linearization of a control system~\eqref{eq:flatness:fxu} with a flat output~\eqref{eq:flatness:defn_flat_output}, the control law is realized through the actuators of the given system~\eqref{eq:flatness:fxu}, which act on the time derivative $\dot{x}$ only.
The results presented in~\textcite{Gstottner:TrackingControl:SIGMA:2024} take the original actuation into account and require from the beginning that the classical state $x$ be a state with respect to the new input $w$.
First, \textcite{Gstottner:TrackingControl:SIGMA:2024} present conditions that guarantee that certain time derivatives of pairwise distinct components of a flat output~\eqref{eq:flatness:defn_flat_output} can be introduced as new inputs for a system~\eqref{eq:flatness:fxu} via endogenous feedback. 
The following theorem restates the conditions presented by \textcite[Theorem 3.1]{Gstottner:TrackingControl:SIGMA:2024} as necessary and sufficient in the notion of this work.

\begin{theorem}\label{thm:el:end_fb_of_x}
	Consider a control system~\eqref{eq:flatness:fxu} with a given flat output~\eqref{eq:flatness:defn_flat_output} and the associated multi-index $R$.
	Assume that the multi-index $A=(a^1,\ldots,a^m)$ satisfies $A\leq R$ and let $a=\max(A)$.
	Then the following statements are equivalent:
	\begin{enumerate}[label=\roman*)]
		\item \label{item:el:end_fb_of_x_1} The differentials
		\begin{equation}\label{eq:el:independence_condition}
			\dif x, \dif \varphi_{[A,R-1]}
		\end{equation}
		are linearly independent.
		\item \label{item:el:end_fb_of_x_2} The $m$-tuple $w = \varphi_{[A]}(x,u_{[0,\nu+a]})$ of derivatives of the flat output can be introduced as a new input by an endogenous feedback of the form
		\begin{equation}\label{eq:el:endogenous_classical_fb}
			\begin{aligned}
				\dot z &= f_{z}(x, z, w_{[0,\gamma_w]}), \\
				u      &= \Phi_u(x, z, w_{[0,\gamma_w]}),
			\end{aligned}
		\end{equation}
		with a controller state $z$ of dimension $n_z$ and some finite integer $\gamma_w \geq 0$.
		The controller state then has the dimension $n_z = \idxsum{A} - n$, and for $\idxsum{A} = n$ it is empty, so that~\eqref{eq:el:endogenous_classical_fb} is a quasi-static feedback of the classical state $x$.
	\end{enumerate}
\end{theorem}
\begin{proof}
	The first part of the proof has already been carried out in \textcite{Gstottner:TrackingControl:SIGMA:2024}. The second part of the proof uses the notion of states, inputs and endogenous feedback introduced in \Cref{sec:exactLinearization:statesInputs} and \ref{sec:exactLinearization:feedbackClasses}.
	
	\emph{$\ref{item:el:end_fb_of_x_1}\Rightarrow \ref{item:el:end_fb_of_x_2}$}.~For the proof, we refer to~\textcite[Theorem 3.1]{Gstottner:TrackingControl:SIGMA:2024}.
	
	\emph{$\ref{item:el:end_fb_of_x_2}\Rightarrow \ref{item:el:end_fb_of_x_1}$}.~Applying a feedback~\eqref{eq:el:endogenous_classical_fb} to the given control system yields the closed-loop system
	\begin{equation*}
		\begin{aligned}
			\dot x &= f\big(x, \Phi_u(x, z, w_{[0,\gamma_w]})\big), \\
			\dot z &= f_z(x, z, w_{[0,\gamma_w]}),
		\end{aligned}
	\end{equation*}
	in which $w$ is by assumption an input with the associated state $(x,z)$, according to the notion introduced in \Cref{sec:exactLinearization:statesInputs}.
	Hence, no relation of the form $\psi(x, z, w_{[0,\beta]}) = 0$ holds for any order $\beta$, and the differentials $\dif x, \dif z, \dif w_{[0,\beta]}$ are linearly independent.
	Omitting $\dif z$ leaves the differentials $\dif x, \dif w_{[0,\beta]}$ linearly independent.
	By substituting $w_{[\beta]} = \varphi_{[A+\beta]}$ for any $\beta \geq 0$ and expressing these differentials in the coordinates $(x,u_{[0,l_u]})$, it follows that $\dif x, \dif \varphi_{[A,A+\beta]}$ are linearly independent, implying that~\eqref{eq:el:independence_condition} are linearly independent as well.
\end{proof}

The linear independence of the differentials~\eqref{eq:el:independence_condition} ensures that there exists no functional relation of the form $\psi(x,\varphi_{[A]},\ldots,\varphi_{[A+\beta]})=0$, with any arbitrary large integer $\beta \geq 0$.
This implies that trajectories of the derivatives $\varphi_{[A]}$ are not constrained by $x$ in any form, \ie trajectories for the new input $w(t)$ can be assigned independently of the current state of the system.
Put differently, modifying a control system~\eqref{eq:flatness:fxu} by a feedback according to \Cref{thm:el:end_fb_of_x} preserves $x$ as a state with respect to the new input $w$.

After~\eqref{eq:el:endogenous_classical_fb} has been applied, the exactly linearized system exhibits the input--output behavior of $m$ decoupled integrator chains of the form $y_{[A]}=w$.
A tracking controller based on these integrator chains yields tracking error dynamics of individual orders $a^1,\ldots,a^m$.
The design of a flatness-based tracking controller therefore aims to choose the orders $A=(a^1,\ldots,a^m)$ as low as possible.
The independence of the differentials~\eqref{eq:el:independence_condition} can only hold for multi-indices with $\idxsum{A} \geq n$.
The lowest achievable orders are thus characterized by $\idxsum{A}=n$, in which case the linearizing feedback is quasi-static.
While the question whether every flat system~\eqref{eq:flatness:fxu} can be exactly linearized by a quasi-static feedback of the classical state is still open, the existence of such a linearizing feedback for every $(x,u)$-flat system can be deduced from the results of \textcite{Delaleau:FiltrationsFeedbackSynthesis-I:1998, Delaleau:FiltrationsFeedbackSynthesis-II:1998} formulated in differential-algebraic terms.
Within the same finite-dimensional differential-geometric framework used in this work, \textcite{Gstottner:TrackingControl:SIGMA:2024} show that every $(x,u)$-flat system is exactly linearizable by a quasi-static feedback of $x$.
Further, \textcite{Gstottner:TrackingControl:SIGMA:2024} also provide an algorithm based on successive coordinate transformations which yields the orders $A=(a^1,\ldots,a^m)$ of the integrator chains and the associated linearizing feedback.
The following theorem summarizes the main results of \textcite[Section~3.1]{Gstottner:TrackingControl:SIGMA:2024}.
\begin{theorem}\label{thm:el:xu_flat_qs_fb}
	Consider a control system~\eqref{eq:flatness:fxu} with a given $(x,u)$-flat output $y=\varphi(x,u)$.
	Then the components of $\varphi$ and the associated multi-index $R$ can always be arranged into $s \leq m$ blocks
	\begin{equation*}\label{eq:el:blocks}
		\varphi = (\varphi_1,\ldots,\varphi_s), \quad
		\varphi_i = (\varphi^1_i,\ldots,\varphi^{m_i}_i), \quad
		R = (R_1,\ldots,R_s), \quad
		m_1 + \ldots + m_s = m,
	\end{equation*}
	where $R_i$ collects those components of $R$ that belong to the block $\varphi_i$, such that for a multi-index $A = (A_1,\ldots,A_s)$ with blocks $A_i = (a^1_i,\ldots,a^{m_i}_i)$ meeting $\idxsum{A} = n$ and $A \leq R$,
	\begin{enumerate}[label=\roman*)]
		\item the differentials~\eqref{eq:el:independence_condition} are linearly independent,
		\item the new input variables $w = \varphi_{[A]}(x,u_{[0,\max(A)]})$ can be introduced via a quasi-static feedback
		\begin{equation}\label{eq:el:qs_fb_of_x}
			u = \Phi_u(x, w_{[0,R-A]})
		\end{equation}
		of the classical state $x$, and
		\item the flat output and its derivatives up to the orders $A$ take the form
		\begin{equation}\label{eq:el:triangular_structure}
			\begin{aligned}
				y_{1,[0,A_1-1]} &= \hat{\varphi}_{1,[0,A_1-1]}(x), \\
				y_{1,[A_1]}     &= w_1, \\
				y_{2,[0,A_2-1]} &= \hat{\varphi}_{2,[0,A_2-1]}(x, w_{1,[0,R_1-A_1-1]}), \\
				y_{2,[A_2]}     &= w_2, \\
				&\ \, \vdots \\
				y_{s,[0,A_s-1]} &= \hat{\varphi}_{s,[0,A_s-1]}(x, w_{1,[0,R_1-A_1-1]}, \ldots, w_{s-1,[0,R_{s-1}-A_{s-1}-1]}), \\
				y_{s,[A_s]}     &= w_s.
			\end{aligned}
		\end{equation}
	\end{enumerate}
\end{theorem}

\noindent Consequently, every $(x,u)$-flat system~\eqref{eq:flatness:fxu} can be exactly linearized with respect to every $(x,u)$-flat output by a quasi-static feedback~\eqref{eq:el:qs_fb_of_x} of the classical state $x$.

\begin{remark}
	That no derivatives of $w$ beyond the orders $R-A-1$ occur in~\eqref{eq:el:triangular_structure} follows from the flat parameterization $x=F_x(y_{[0,R-1]})$ of the state.
	Substituting $y_{[A,R-1]}$ with $w_{[0,R-A-1]}$ in $F_x$ yields the relation $x=F_x(y_{[0,A-1]}, w_{[0,R-A-1]})$.
	Because of $\idxsum{A}=n$, the Jacobian matrix $\pad{y_{[0,A-1]}}{F_x}$ is square.
	By reasoning analogous to the preliminary step of the proof of \Cref{prop:flatness:quasi_static_classical}, the linear independence of the differentials~\eqref{eq:el:independence_condition} implies that this Jacobian matrix is regular.
	The implicit function theorem hence guarantees the existence of a unique local solution
	\begin{equation}\label{eq:el:solution_yAm1}
		y_{[0,A-1]} = \hat \varphi_{[0,A-1]}(x, w_{[0,R-A-1]}),
	\end{equation}
	which shows that the functions $ \hat \varphi_{[0,A-1]}$ in~\eqref{eq:el:triangular_structure} depend on $x$ and $w_{[0,R-A-1]}$ only.
	Substituting~\eqref{eq:el:solution_yAm1} and $y_{[A,R]}=w_{[0,R-A]}$ into the flat parameterization $F_u$ of the input yields the linearizing quasi-static feedback of the classical state
	\begin{equation*}
		u = F_u \circ( \hat \varphi_{[0,A-1]}(x, w_{[0,R-A-1]}), w_{[0,R-A]}) \eqqcolon \Phi_u(x,w_{[0,R-A]}).
	\end{equation*}
\end{remark}

\textcite{Gstottner:TrackingControl:SIGMA:2024} present an algorithm that successively replaces the coordinates $(u,u_{[1]},\ldots)$ on $\X \times \U_{[0,l_u]}$ by $(w,w_{[1]},\ldots)$.
As a result, one obtains the multi-index $A=(A_1,\ldots,A_s)$ of~\Cref{thm:el:xu_flat_qs_fb} and the associated linearizing feedback~\eqref{eq:el:qs_fb_of_x} resulting in the linear input--output behavior
\begin{equation}\label{eq:el:int_chains_qu_st_classic}
	y^{j_i}_{i,[a^{j_i}_i]} = w^{j_i}_i, \qquad i=1,\ldots,s, \quad j_i=1,\ldots,m_i,
\end{equation}
between the flat output $y$ and the new input $w$.
Every $(x,u)$-flat system~\eqref{eq:flatness:fxu} admits such a multi-index $A$ and is therefore exactly linearizable via a feedback of the form~\eqref{eq:el:qs_fb_of_x}.
The coordinates constructed by the algorithm are of interest beyond the derivation of the feedback law~\eqref{eq:el:qs_fb_of_x}.
The derivatives $y_{i,[0,A_i-1]}$ of the $i$th block in~\eqref{eq:el:triangular_structure} depend on the classical state $x$ and on the preceding blocks $w_1,\ldots,w_{i-1}$ only.
This triangular structure is not merely a theoretical result of the algorithmic procedure.
As the following subsection demonstrates, the triangular dependence~\eqref{eq:el:triangular_structure} ensures the design of a trajectory tracking controller based on the quasi-static feedback of the classical state for $(x,u)$-flat control systems of the form~\eqref{eq:flatness:fxu}.

\subsection{Trajectory Tracking Based on Quasi-Static Feedback of the Classical State}
\label{sec:exactLinearization:quasistaticFeedbackClassic_tt}
Based on the integrator chains~\eqref{eq:el:int_chains_qu_st_classic}, the control law
\begin{equation}\label{eq:el:tracking_law}
	w^{j_i}_i = y^{j_i,\mathrm{d}}_{i,[a^{j_i}_i]} - \sum_{\beta=0}^{a^{j_i}_i-1} \alpha^{j_i,\beta}_i \big( y^{j_i}_{i,[\beta]} - y^{j_i,\mathrm{d}}_{i,[\beta]} \big),
	\qquad i=1,\ldots,s, \quad j_i=1,\ldots,m_i,
\end{equation}
yields the decoupled linear tracking error dynamics $	e^{j_i}_{i,[a^{j_i}_i]} + \sum_{\beta=0}^{a^{j_i}_i-1} \alpha^{j_i,\beta}_i e^{j_i}_{i,[\beta]} = 0$ for the tracking errors $e^{j_i}_i = y^{j_i}_i - y^{j_i,\mathrm{d}}_i$.
The roots of the associated characteristic polynomials can be placed by choosing the coefficients $\alpha^{j_i,\beta}_i \in \mathbb{R}$.
The total order $\idxsum{A}$ of the error dynamics equals the order $n$ of the original system~\eqref{eq:flatness:fxu}.

Under the assumption that only the state $x$ is available as feedback signal for the control system~\eqref{eq:flatness:fxu}, practical implementation of the control law~\eqref{eq:el:tracking_law} requires expressing the derivatives $w_{[0,R-A]}$ in terms of the classical state $x$ and derivatives $y^{\mathrm{d}}_{[0,R]}$ of the reference trajectory.
To this end, we compute the time derivatives
\begin{equation}\label{eq:el:tracking_law_derivatives}
	w^{j_i}_{i,[k]} = y^{j_i,\mathrm{d}}_{i,[a^{j_i}_i+k]} - \sum_{\beta=0}^{a^{j_i}_i-1} \alpha^{j_i,\beta}_i \big( y^{j_i}_{i,[\beta+k]} - y^{j_i,\mathrm{d}}_{i,[\beta+k]} \big), \quad k = 1,\ldots, r^{j_i}_{ i } - a^{j_i}_{ i },
\end{equation}
of~\eqref{eq:el:tracking_law} for each $1 \leq i \leq s$ and $1 \leq j_i \leq m_i$.
Replacing $y_{[0,A-1]}$ according to~\eqref{eq:el:solution_yAm1} and the remaining derivatives $y_{[A,R-1]}$ by $w_{[0,R-A-1]}$ in~\eqref{eq:el:tracking_law} and~\eqref{eq:el:tracking_law_derivatives} results in the system of equations
\begin{equation}\label{eq:el:tracking_law_derivatives_equation_system}
	\begin{aligned}
		w^{j_i}_i & = y^{j_i,\mathrm{d}}_{i,[a^{j_i}_i]} - 
		\sum_{\beta=0}^{a^{j_i}_i-1} \alpha^{j_i,\beta}_i \big( \hat{\varphi}^{j_i}_{i,[\beta]}(x, w_{1,[0,R_1-A_1-1]}, \ldots, w_{i-1,[0,R_{i-1}-A_{i-1}-1]}) - y^{j_{i},\mathrm{d}}_{i,[\beta]} \big), \\
		w^{j_i}_{i,[1]} & = y^{j_i,\mathrm{d}}_{i,[a^{j_i}_i+1]} - 
		\alpha^{j_i,a^{j_i}_i-1}_i \big( w^{j_i}_i - y^{j_i,\mathrm{d}}_{i,[a^{j_i}_{ i }]} \big) \\ 
		& \hspace{4.9em} - \hspace{0.4em}
		\sum_{\beta=0}^{a^{j_i}_i-2} \alpha^{j_i,\beta}_i \big( \hat{\varphi}^{j_i}_{i,[\beta+1]}(x, \ldots, w_{i-1,[0,R_{i-1}-A_{i-1}-1]}) - y^{j_i,\mathrm{d}}_{i,[\beta+1]} \big), \\
		& \hspace{0.5em} \vdots \\
		w^{j_i}_{i,[r^{j_i}_{ i } - a^{j_i}_{ i }]} & = y^{j_i,\mathrm{d}}_{i,[r^{j_i}_{ i }]} - \hspace{-1em}
		\sum_{\beta=\max(2a^{j_i}_i-r^{j_i}_i, 0)}^{a^{j_i}_i-1} \hspace{-1em} \alpha^{j_i,\beta}_i \big( w^{j_i}_{i,[ \beta + r^{j_i}_{ i } - 2a^{j_i}_{ i } ]} - y^{j_i,\mathrm{d}}_{i,[ \beta + r^{j_i}_{ i } - a^{j_i}_{ i }]} \big) \\
		& \hspace{3.9em} - \hspace{0.4em}
		\sum_{\beta=0}^{2a^{j_i}_i-r^{j_i}_i-1} \hspace{0.4em} \alpha^{j_i,\beta}_i \big( \hat{\varphi}^{j_i}_{i,[\beta+r^{j_i}_{ i } - a^{j_i}_{ i }]}(x, \ldots, w_{i-1,[0,R_{i-1}-A_{i-1}-1]}) - y^{j_i,\mathrm{d}}_{i,[\beta+r^{j_i}_{ i } - a^{j_i}_{ i }]} \big), 
	\end{aligned}
\end{equation}
$i = 1, \ldots, s$, $j_i = 1, \ldots, m_i$.
The triangular structure~\eqref{eq:el:triangular_structure} carries over to the system of equations~\eqref{eq:el:tracking_law_derivatives_equation_system} that can therefore be solved from top to bottom for the derivatives
\begin{equation}\label{eq:el:w_solution}
	w_{[0,R-A]} = \Lambda_{w,[0,R-A]}(x, y^{\mathrm{d}}_{[0,R]}) .
\end{equation}
Substituting~\eqref{eq:el:w_solution} into the linearizing feedback~\eqref{eq:el:qs_fb_of_x} finally yields a tracking control law of the form
\begin{equation*}\label{eq:el:tracking_control_law}
	u =  \Lambda_u(x, y^{\mathrm{d}}_{[0,R]}),
\end{equation*}
which requires the classical state $x$ and the reference trajectory only.

%% file: MainMatter/04_exactLinearization/07_exactLinearization_endogenousFeedbackGeneralized.tex
\section{Exact Linearization via Endogenous Feedback of the Generalized State}
\label{sec:exactLinearization:endogenousFeedbackGeneralized}

In this section, we consider a system in generalized state-space representation~\eqref{eq:flatness:gen_state_space}.
We assume that the system possesses a flat output of the form $y = \varphi(\tilde{x},u_{[0,\nu]})$.
According to Definition~\ref{def:flatness_generalized}, the flat parameterization then reads
\begin{equation}\label{eq:el:flat_para_generalized}
	\begin{aligned}
		\tilde{x} & = F_{\tilde{x}}(\varphi_{[0,\tilde{R}-1]}), \\
		u & = F_u(\varphi_{[0,\tilde{S}]}),
	\end{aligned}
\end{equation}
with the multi-indices $\tilde{R}$ and $\tilde{S}$.
For the following, we consider a control system that takes the form~\eqref{eq:flatness:gen_state_space} directly, rather than arising from a classical state-space representation to which a generalized state transformation has been applied.
We admit only state transformations of the form $\hat{\tilde{x}} = \Phi_{\hat{\tilde{x}}}(\tilde{x})$, \ie involving $\tilde{x}$ alone, and no transformations that involve inputs and their time derivatives.
If $\tilde{x}$ is available from measurements, it is of interest to construct a linearizing feedback that requires no signal other than $\tilde{x}$, and, based on it, a tracking controller whose error dynamics is of minimal order.
As in the classical case, easily verifiable conditions ensure that certain time derivatives of the flat output can be introduced as new inputs for the system~\eqref{eq:flatness:gen_state_space} via endogenous feedback.
\begin{theorem}\label{thm:el:end_fb_of_generalized_x}
	Consider a control system~\eqref{eq:flatness:gen_state_space} with a given flat output $y = \varphi(\tilde{x},u_{[0,\nu]})$ and the corresponding multi-index $\tilde{R}$.
	Assume that the multi-index $\tilde{A}=(\tilde{a}^1,\ldots,\tilde{a}^m)$ satisfies $\tilde{A}\leq \tilde{R}$ and let $\tilde{a}=\max(\tilde{A})$.
	The following statements are equivalent:
	\begin{enumerate}[label=\roman*)]
		\item \label{item:el:end_fb_of_generalized_x_1} The differentials
		\begin{equation}\label{eq:el:independence_condition_generalized}
			\dif \tilde{x}, \dif \varphi_{[\tilde{A},\tilde{R}-1]}
		\end{equation}
		are linearly independent. 
		\item \label{item:el:end_fb_of_generalized_x_2} The $m$-tuple $w = \varphi_{[\tilde{A}]}(\tilde{x},u_{[0,\nu+\tilde{a}]})$ of derivatives of the flat output can be introduced as a new input by an endogenous feedback of the form
		\begin{equation}\label{eq:el:endogenous_generalized_fb}
			\begin{aligned}
				\dot z & = f_{z}(\tilde{x}, z, w_{[0,\gamma_w]}), \\
				u_{[0,\gamma_u]} & = \Phi_{u,[0,\gamma_u]}(\tilde{x}, z, w_{[0,\gamma_w]}),
			\end{aligned}
		\end{equation}
		with a controller state $z$ and some finite integer $\gamma_w \geq 0$.
		The controller state then has the dimension $n_z = \idxsum{\tilde{A}} - n$, and for $\idxsum{\tilde{A}} = n$ it is empty, so that~\eqref{eq:el:endogenous_generalized_fb} is a quasi-static feedback of the generalized state $\tilde{x}$.
	\end{enumerate}
\end{theorem}

\begin{proof}
	The proof of the direction $\ref{item:el:end_fb_of_generalized_x_1} \Rightarrow \ref{item:el:end_fb_of_generalized_x_2}$ is constructive and proceeds in two steps.
	In the first step, we show that the flat output and its time derivatives up to any required order can be expressed in terms of newly introduced coordinates $\tilde{x}$, $z$, and finitely many time derivatives of $w$.
	In the second step, we construct the endogenous feedback~\eqref{eq:el:endogenous_generalized_fb} from the flat parameterization.
	
	\noindent \textit{Step 1: Construction of the coordinates $\tilde{x}$, $z$, and $w_{[0,\gamma_w]}$.}
	Expressed in the coordinates $y_{[0,\tilde{R}-1]}$, the parameterization~\eqref{eq:el:flat_para_generalized} gives $\tilde{x}=F_{\tilde{x}}(y_{[0,\tilde{R}-1]})$.
	The assumed linear independence of the differentials~\eqref{eq:el:independence_condition_generalized} implies that the map
	\begin{equation*}\label{eq:el:proof_gen_submersion}
		\mathbb{R}^{\idxsum{\tilde{R}}} \to \mathbb{R}^{\,n+\idxsum{\tilde{R}}-\idxsum{\tilde{A}}}, \qquad
		y_{[0,\tilde{R}-1]} \mapsto \big( F_{\tilde{x}}(y_{[0,\tilde{R}-1]}),\; y_{[\tilde{A},\tilde{R}-1]} \big)
	\end{equation*}
	is a submersion, where the domain and codomain differ in dimension by $\idxsum{\tilde{A}}-n$.
	Consequently, there exist $\idxsum{\tilde{A}}-n$ functions $z^l=F^l_z(y_{[0,\tilde{R}-1]})$, $l=1,\ldots,\idxsum{\tilde{A}}-n$, such that the map
	\begin{equation}\label{eq:el:proof_gen_diffeo}
		\mathbb{R}^{\idxsum{\tilde{R}}} \to \mathbb{R}^{\idxsum{\tilde{R}}}, \qquad
		y_{[0,\tilde{R}-1]} \mapsto \big( F_{\tilde{x}}(y_{[0,\tilde{R}-1]}),\; F_z(y_{[0,\tilde{R}-1]}),\; y_{[\tilde{A},\tilde{R}-1]} \big),
	\end{equation}
	with the codomain coordinates $(\tilde{x},z,w_{[0,\tilde{R}-\tilde{A}-1]})$, is a local diffeomorphism.
	
	\noindent As in the classical case, flatness implies $\spn\{\dif \tilde{x}\} \subset \spn\big\{ \dif \varphi_{[0,\tilde{R}-1]} \big\}$, and the differentials $\dif \varphi_{[0,\beta]}$ are linearly independent up to any order $\beta$.
	Together with the linear independence of~\eqref{eq:el:independence_condition_generalized}, it follows that the differentials $\dif \tilde{x}, \dif \varphi_{[\tilde{A},\tilde{A}+\beta]}$ are linearly independent for any $\beta \geq 0$.
	We now fix an integer $\gamma \geq 1$ large enough that $\tilde{R}+(\gamma-1) \geq \tilde{S}+\gamma_u$ holds, and adjoin the $\gamma m$ derivatives $y_{[\tilde{R},\tilde{R}+(\gamma-1)]}$ to the domain and the $\gamma m$ derivatives $w_{[\tilde{R}-\tilde{A},(\tilde{R}-\tilde{A})+(\gamma-1)]}$ to the codomain of~\eqref{eq:el:proof_gen_diffeo}, which results in the map
	\begin{equation}\label{eq:el:proof_gen_diffeo_gamma}
		\Psi: \mathbb{R}^{\idxsum{\tilde{R}}+\gamma m} \to \mathbb{R}^{\idxsum{\tilde{R}}+\gamma m}, \qquad
		y_{[0,\tilde{R}+(\gamma-1)]} \mapsto \big( F_{\tilde{x}}(y_{[0,\tilde{R}-1]}),\; F_z(y_{[0,\tilde{R}-1]}),\; y_{[\tilde{A},\tilde{R}+(\gamma-1)]} \big),
	\end{equation}
	with the codomain coordinates $(\tilde{x},z,w_{[0,(\tilde{R}-\tilde{A})+(\gamma-1)]})$.
	Given the linear independence of the differentials $\dif \tilde{x}, \dif \varphi_{[\tilde{A},\tilde{A}+\beta]}$ for any $\beta \geq 0$ and the fact that the adjoined derivative coordinates enter neither $F_{\tilde{x}}$ nor $F_z$, the map~\eqref{eq:el:proof_gen_diffeo_gamma} is a local diffeomorphism as well.
	
	\noindent \textit{Step 2: Construction of the endogenous feedback.}
	Let us first consider the controller dynamics.
	Using the flat coordinates $y_{[0,\tilde{R}-1]}$ and the relation $z=F_z(y_{[0,\tilde{R}-1]})$, the first-order time derivative of $z$ takes the form $\dot{z}=\Lie_{f_y}F_z=F_{z,[1]}(y_{[0,\tilde{R}]})$.
	Composing with the inverse of~\eqref{eq:el:proof_gen_diffeo_gamma} then yields the relation
	\begin{equation}\label{eq:el:proof_gen_zdot}
		\dot{z} = F_{z,[1]} \circ \Psi^{-1} \eqqcolon f_z(\tilde{x},z,w_{[0,\gamma_w]}),
	\end{equation}
	with some integer $0 \leq \gamma_w \leq \max( (\tilde{R}-\tilde{A})+(\gamma-1) )$ as upper bound for the highest occurring time derivatives.
	Analogously, we express the input $u$ and its time derivatives in terms of $\tilde{x}$, $z$, and time derivatives of $w$.
	Repeated differentiation of the parameterization~\eqref{eq:el:flat_para_generalized} of $u$ along~\eqref{eq:flatness:fy} gives $u_{[k]}=F_{u,[k]}(y_{[0,\tilde{S}+k]})$ for any $k \geq 0$.
	Since $\gamma$ has been chosen such that $\tilde{R}+(\gamma-1) \geq \tilde{S}+\gamma_u$ holds, composing with the inverse of~\eqref{eq:el:proof_gen_diffeo_gamma} yields
	\begin{equation}\label{eq:el:proof_gen_u}
		u_{[k]} = F_{u,[k]} \circ \Psi^{-1} \eqqcolon \Phi_{u,[k]}(\tilde{x},z,w_{[0,\gamma_w]}), \qquad k=0,\ldots,\gamma_u.
	\end{equation}
	In contrast to the classical case, the right-hand side of~\eqref{eq:flatness:gen_state_space} depends on the input derivatives $u_{[0,\gamma_u]}$, and thus all relations~\eqref{eq:el:proof_gen_u} are required.
	Substituting~\eqref{eq:el:proof_gen_u} into~\eqref{eq:flatness:gen_state_space} and adjoining the controller dynamics~\eqref{eq:el:proof_gen_zdot} results in
	\begin{equation}\label{eq:el:proof_gen_closed_loop}
		\begin{aligned}
			\dot{\tilde{x}} & = \tilde{f}\big(\tilde{x},\Phi_{u,[0,\gamma_u]}(\tilde{x},z,w_{[0,\gamma_w]})\big), \\ 
			\dot{z} & = f_z(\tilde{x},z,w_{[0,\gamma_w]}).
		\end{aligned}
	\end{equation}
	It remains to show that $w$ is indeed an input of~\eqref{eq:el:proof_gen_closed_loop} and that the constructed feedback is endogenous.
	Since~\eqref{eq:el:proof_gen_diffeo_gamma} is a local diffeomorphism for any $\gamma \geq 1$, the differentials $\dif \tilde{x}, \dif z, \dif w_{[0,\beta]}$ are linearly independent up to any order of differentiation $\beta$, and every function on $\tilde{\X}\times\U_{[0,l_u]}$ can be also expressed in terms of $(\tilde{x}, z)$ and finitely many time derivatives of $w$.
	Hence, both conditions of \Cref{def:exactLin:state_input} are satisfied, and thus $w$ is an input of~\eqref{eq:el:proof_gen_closed_loop}.
	In other words, no relation restricts the trajectory $w(t)$ through the extended state, and $(\tilde{x},z)$ is a state with respect to $w$.
	Endogeneity follows from $z=F_z(\varphi_{[0,\tilde{R}-1]})$ and $w=\varphi_{[\tilde{A}]}$, both of which are functions of $\tilde{x}$ and finitely many time derivatives of $u$.
	For $\idxsum{\tilde{A}}=n$, no functions $F_z$ are adjoined in~\eqref{eq:el:proof_gen_diffeo}, the controller state is empty, and the feedback reduces to the quasi-static feedback $u=\Phi_u(\tilde{x},w_{[0,\gamma_w]})$
	of the generalized state.
	Then the closed-loop system~\eqref{eq:el:proof_gen_closed_loop} with the extended state $(\tilde{x},z)$ exhibits the linear input--output behavior $y_{[\tilde{A}]}=w$.
	
	To prove the direction $\ref{item:el:end_fb_of_generalized_x_2} \Rightarrow \ref{item:el:end_fb_of_generalized_x_1}$, we proceed analogous to the proof of \Cref{thm:el:end_fb_of_x}. Applying a feedback~\eqref{eq:el:endogenous_generalized_fb} to the given control system yields the closed-loop system~\eqref{eq:el:proof_gen_closed_loop} in which $w$ is by assumption an input with the associated state $(\tilde{x},z)$, according to the notion introduced in Section~\ref{sec:exactLinearization:statesInputs}.
	Hence, no relation of the form $\psi(\tilde{x}, z, w_{[0,\beta]}) = 0$ holds for any order $\beta$, and the differentials $\dif \tilde{x}, \dif z, \dif w_{[0,\beta]}$ are linearly independent.
	Omitting $\dif z$ leaves the differentials $\dif \tilde{x}, \dif w_{[0,\beta]}$ linearly independent.
	By substituting $w_{[\beta]} = \varphi_{[\tilde{A}+\beta]}$ for any $\beta \geq 0$ and expressing these differentials in the coordinates $(\tilde{x},u_{[0,l_u]})$, we obtain that $\dif \tilde{x}, \dif \varphi_{[\tilde{A},\tilde{A}+\beta]}$ are linearly independent for any $\beta \geq 0$, implying that~\eqref{eq:el:independence_condition_generalized} are linearly independent as well.
\end{proof}

Once a system~\eqref{eq:flatness:gen_state_space} has been exactly linearized via an endogenous feedback~\eqref{eq:el:endogenous_generalized_fb}, the resulting integrator chains $y_{[\tilde{A}]}=w$ suggest a trajectory tracking control design analogous to the preceding sections.
The corresponding control law and its time derivatives up to the order $\gamma_w$ involve derivatives of the flat output $y$ that can be expressed as  functions of $\tilde{x}$, $z$, and finitely many time derivatives of $w$ via the inverse of~\eqref{eq:el:proof_gen_diffeo_gamma}.
The resulting system of equations is therefore implicit in the unknowns given by $w$ and its time derivatives and its solvability is not guaranteed by the conditions given in Theorem~\ref{thm:el:end_fb_of_generalized_x}.
In \Cref{sec:flatness:trajectory_tracking_control_Brunovsky}, the chain structure of the generalized Brunovsk{\'y} state renders the corresponding system~\eqref{eq:flatness:tracking_control_Brunovsky_triangular} triangular.
For $(x,u)$-flat systems, the triangular dependence~\eqref{eq:el:triangular_structure} constructed by the algorithm of~\textcite{Gstottner:TrackingControl:SIGMA:2024} serves the same purpose.
Results characterizing systems of the form~\eqref{eq:flatness:gen_state_space} that admit a tracking control law requiring the generalized state $\tilde{x}$ and the reference trajectory only are still missing.
An algorithmic construction of a suitable multi-index $\tilde{A}$ together with the associated triangular structure, analogous to \Cref{thm:el:xu_flat_qs_fb}, remains an open problem.

%% file: MainMatter/05_Lagrangian/00_Lagrangian_intro.tex
Among the many known flat systems, mechanical systems are of special interest due to their practical relevance, and the analysis of flatness for mechanical systems has become an extensively researched area (see, e.g., \textcite{Murray:CatalogFlatMechSys:1995, Rathinam:MinimallyUnderactuatedLagrangian:SIAM:1998, SatoIwai:ConfigFlatnessUnderactuatedLagrangian:2012,Knoll:ConfigurationFlatnessLinear:2014, Nicolau:MechanicalFlatness:EJC:2026}). 
In this chapter, we restrict ourselves to holonomic mechanical systems described by the Lagrangian formalism with a Lagrangian of the form kinetic minus potential energy, where no dissipative forces are considered.
Following \textcite{Rathinam:MinimallyUnderactuatedLagrangian:SIAM:1998}, we refer to this class as \emph{Lagrangian control systems} (LCS). 
Lagrangian control systems with $p$ degrees of freedom and $p$ control inputs, \ie fully actuated systems, are known to always be flat, see, e.g., \textcite{Murray:CatalogFlatMechSys:1995}. 
The next more complicated case is that of \emph{minimally underactuated configuration-flat} LCS, which possess $p-1$ control inputs and a flat output depending only on configuration variables.
\textcite{Rathinam:MinimallyUnderactuatedLagrangian:SIAM:1998} have established necessary and sufficient conditions for configuration-flatness of minimally underactuated LCS.
While Lagrangian control systems in classical state-space representation are predominantly considered in the literature and in practice, LCS in generalized state-space representation not only allow simplified physical modeling but also enable the design of more robust control laws, see, e.g., \textcite{Fliess:SimplifiedApproachCrane:CDC:1991}. 
When mechanical systems are considered and positions or angles are introduced as control inputs instead of forces and torques, as in \textcite{Fliess:SimplifiedApproachCrane:CDC:1991, Rudolph:ExamplesRemarksOnQuasiStaticFeedback:AUT:1998}, one typically obtains system equations involving time derivatives of these new inputs.
The associated generalized state comprises those positions, \ie configuration variables, and velocities that have not been introduced as input variables of the generalized system.

We present the results of \textcite{Hartl:ExactLinearizationClassical:LHMNC:2024} for the classical case and \textcite{Hartl:ExactLinearizationGeneralized:MTNS:2024} for the generalized case \parencite[see also][]{Hartl:ExakteLinearisierung:AT:2025}:
\begin{enumerate}[label = \Roman*)]
	\item We provide a systematic construction of the exact linearization of minimally underactuated configuration-flat Lagrangian systems in both classical and generalized state-space representation by quasi-static feedback of the respective state. 
	By means of the Jacobian matrix of the flat parameterization of the classical or generalized state, we show how suitable time derivatives of the flat output can be systematically chosen as new inputs such that the feedback modified system behaves like decoupled integrator chains.
	\item We further determine all possible integrator-chain lengths achievable by a quasi-static feedback of the classical or generalized state for which the resulting feedback law exhibits no singularities at equilibrium points. 
	Thereby, trajectory tracking control design for rest-to-rest transitions can be successfully achieved.
\end{enumerate}

Throughout this chapter, we refer to feedback laws that are free of singularities in a neighborhood of an equilibrium as \emph{regular} feedback laws. 
The presented approach uses neither successive coordinate transformations nor Brunovský states.

This chapter is organized as follows. 
\Cref{sec:lag:lcs} introduces the class of minimally underactuated configuration-flat LCS in classical and generalized state-space representation.
By means of the established system properties, \Cref{sec:lag:el_tt_clcs} demonstrates systematical exact linearization and trajectory tracking control design of minimally underactuated configuration-flat LCS in classical state-space representation based on quasi-static feedback of the classical state.
Similarly, \Cref{sec:lag:el_tt_glcs} shows how to exactly linearize minimally underactuated configuration-flat LCS in generalized state-space representation via quasi-static feedback of the generalized state.
Furthermore, trajectory tracking control design based on a quasi-static feedback of the generalized state is discussed.
Both sections focus on the design of trajectory tracking controllers that enable rest-to-rest transitions and are accompanied by a practical example, the two-dimensional gantry crane.
Tracking controllers for the gantry crane in classical and generalized state-space representation are designed and compared via simulation in \Cref{sec:lag:el_tt_crane}.
Finally, concluding remarks are given in \Cref{sec:lag:conclusion}.

%% file: MainMatter/05_Lagrangian/01_Lagrangian_LagrangianControlSystems.tex
\section{Lagrangian Control Systems (LCS)}
\label{sec:lag:lcs}

This section introduces the class of LCS considered throughout this chapter, both in classical and in generalized state-space representation.
For configuration-flat LCS, we examine the structure of the corresponding flat parameterization. 
The results are illustrated by a practical example, the two-dimensional gantry crane, that will accompany this chapter as a running example.

\subsection{LCS in Classical State-Space Representation (cLCS)}
\label{sec:lag:lcs:clcs}
We consider mechanical systems whose dynamics are described by the Lagrange formalism with a Lagrangian of the form kinetic minus potential energy that is defined in terms of Riemannian geometry.
For the geometric description of Lagrangian control systems, we therefore present the basic concept of Riemannian manifolds first.
\begin{definition}\label{def:lag:riemannian}
	Consider a $p$-dimensional manifold $\mathcal{Q}$ with local coordinates $(q^1, \ldots, q^p)$.
	A \emph{metric tensor} on $\mathcal{Q}$ is a tensor field of type $(0,2)$ that assigns to every point $q \in \mathcal{Q}$ a symmetric and positive definite bilinear map
	\begin{equation*}\label{eq:lag:metric_tensor}
		g_q \colon \T_q(\mathcal{Q}) \times \T_q(\mathcal{Q}) \to \mathbb{R}
	\end{equation*}
	and takes the form $g = g_{kl}(q) \dif q^k \otimes \dif q^l$ in local coordinates.
	Symmetry implies $g_{kl} = g_{lk}$, whereas positive definiteness means $g_q(v,v) > 0$ for every non-vanishing $v \in \T_q(\mathcal{Q})$.
	A manifold $\mathcal{Q}$ equipped with a metric tensor $g$ is called a \emph{Riemannian manifold}.
\end{definition}
\noindent In terms of local coordinates, positive definiteness states that the matrix $[g_{kl}(q)]$ is regular at every point of $\mathcal{Q}$, and we denote the components of its inverse by $g^{kl}$, so that $g^{ik} g_{kl} = \delta^i_l$.

\textbf{Lagrange formalism.}~Using Lagrangian mechanics, we proceed by formally introducing the subclass of mechanical systems that \textcite{Rathinam:MinimallyUnderactuatedLagrangian:SIAM:1998} have characterized with respect to configuration-flatness and that we consider throughout this chapter.
For a mechanical system with $p$ degrees of freedom, the $p$-dimensional Riemannian manifold $\mathcal{Q}$ denotes the system's \emph{configuration space} with local coordinates $(q^1, \ldots, q^p)$.
For the total space $\T(\mathcal{Q})$, we use the local coordinates $(q^1, \ldots, q^p, \dot{q}^1, \ldots, \dot{q}^p)$.
We call $(q^1, \ldots, q^p)$ the \emph{configuration variables} and $(\dot{q}^1, \ldots, \dot{q}^p)$ the corresponding \emph{generalized velocities}.
With a potential energy function $V \colon \mathcal{Q} \to \mathbb{R}$, the Lagrangian $L \colon \T(\mathcal{Q}) \to \mathbb{R}$ is taken to be of the form kinetic minus potential energy,
\begin{equation}\label{eq:lag:lagrangian}
	L(q, \dot{q}) = \frac{1}{2} g_{kl}(q) \dot{q}^k \dot{q}^l - V(q),
\end{equation}
with the kinetic energy being determined via the Riemannian metric $g$ \parencite[see, \eg][]{Rathinam:MinimallyUnderactuatedLagrangian:SIAM:1998, Bullo:GeometricControlMechanical:2005}.

\noindent For control problems, mechanical systems of interest are actuated, \ie external forces can be applied to the system through control inputs.
In particular, we consider systems in which the control inputs $u = (u^1, \ldots, u^m)$ enter the equations of motion through coefficient functions $F_{jl}(q)$, $j = 1, \ldots, m,\;$ $l = 1, \ldots, p$, which depend on the configuration variables only.
The implicit equations of motion are then given by the Euler--Lagrange equations
\begin{equation}\label{eq:lag:eom}
	\frac{\dif}{\dif t} \left( \frac{\partial L(q,\dot{q})}{\partial \dot{q}^l} \right) - \frac{\partial L(q,\dot{q})}{\partial q^l} = F_{jl}(q) u^j,
	\qquad l = 1, \ldots, p.
\end{equation}
\noindent Geometrically, forces are covectors on $\mathcal{Q}$, since they pair with velocities to yield instantaneous power.
The control forces of~\eqref{eq:lag:eom} accordingly determine a codistribution	\mbox{$\Fd = \Spn{F_1, \ldots, F_m} \subset \T^*(\mathcal{Q})$} of rank $m$, with $F_j = F_{jl}(q)\, \dif q^l$.
The corresponding annihilator $\Fd^\perp = \Spn{\xi_1, \ldots, \xi_{p-m}}$ consists of the vector fields $\xi_k = \xi^{l}_k(q)\, \partial_{q^l}$ satisfying $\xi_k \rfloor F_j = \xi^{l}_k F_{jl} = 0$.
Contracting~\eqref{eq:lag:eom} with $\Fd^\perp$ eliminates the control inputs and yields the $p - m$ ordinary differential equations
\begin{equation}\label{eq:lag:annihilated_eom}
	\xi^{l}_k\left( \frac{\dif}{\dif t} \left( \frac{\partial L(q,\dot{q})}{\partial \dot{q}^l} \right) - \frac{\partial L(q,\dot{q})}{\partial q^l} \right) = 0, \qquad k = 1,\ldots, p-m,
\end{equation} 
satisfied by every feasible trajectory.

\begin{remark}
	These equations form the basis of the flatness-characterization established by \textcite{Rathinam:MinimallyUnderactuatedLagrangian:SIAM:1998}.
	In principle, the analysis of \textcite{Rathinam:MinimallyUnderactuatedLagrangian:SIAM:1998} also allows dissipative forces of the form $r^j(q,\dot{q})\,F_j$. 
	Given that such forces are annihilated by $\Fd^\perp$, they do not influence the flatness analysis based on the ordinary differential equations~\eqref{eq:lag:annihilated_eom}.
	Additionally, such terms can be compensated by the invertible static feedback $\bar{u}^j = u^j + r^j(q,\dot{q})$, and do therefore not extend the considered system class with respect to static feedback equivalence.
\end{remark}

\textbf{Classical Lagrangian control systems.}~Substituting the Lagrangian~\eqref{eq:lag:lagrangian} into~\eqref{eq:lag:eom} yields
\begin{equation}\label{eq:lag:eom_2}
	g_{l\beta} \ddot{q}^\beta + \tfrac{1}{2} \left( \partial_{q^\alpha} g_{l\beta} + \partial_{q^\beta} g_{\alpha l} - \partial_{q^l} g_{\alpha \beta} \right) \dot{q}^\alpha \dot{q}^\beta + \partial_{q^l} V = F_{jl} u^j.
\end{equation}
With the Christoffel symbols
\begin{equation*}\label{eq:lag:christoffel}
	\Gamma^k_{\alpha \beta}(q) = \frac{1}{2} g^{k \gamma} \left( \partial_{q^\alpha} g_{\gamma \beta} + \partial_{q^\beta} g_{\alpha \gamma } - \partial_{q^\gamma} g_{\alpha \beta} \right),
\end{equation*}
we can express~\eqref{eq:lag:eom_2} as
\begin{equation}\label{eq:lag:eom_3}
	g_{l\beta} \ddot{q}^\beta + g_{lk} \Gamma^{k}_{\alpha \beta} \dot{q}^\alpha \dot{q}^\beta + \partial_{q^l} V = F_{jl} u^j.
\end{equation}
Because $[g_{kl}]$ is regular by \Cref{def:lag:riemannian}, the equations~\eqref{eq:lag:eom_3} can be solved for $\ddot{q}$.
Introducing the generalized velocities $v^i = \dot{q}^i$, $i = 1, \ldots, p$, as further coordinates, we obtain the classical state-space representation
\begin{equation}
	\label{eq:lag:clcs}
	\begin{aligned}
		\dot{q}^i &= v^i, \\
		\dot{v}^i &= -\Gamma^i_{\alpha \beta}(q) v^\alpha v^\beta - g^{il}(q) \partial_{q^l} V(q) + g^{il}(q) F_{jl}(q) u^j.
	\end{aligned}
\end{equation}
We refer to systems of the form~\eqref{eq:lag:clcs} as \emph{classical LCS} (cLCS). 

\begin{proposition}
	Given a cLCS~\eqref{eq:lag:clcs} with a flat output of the form $y = \varphi(q,v,u_{[0,\nu]})$, the associated flat parameterization is of the form
	\begin{subequations}
		\label{eq:lag:clcs_flat_param}
		\begin{align}
			q & = F_q(y_{[0,R-2]}), 	\label{eq:lag:clcs_flat_param_q} \\
			v & = F_v(y_{[0,R-1]}), 	\label{eq:lag:clcs_flat_param_v} \\
			u & = F_u(y_{[0,R]}), 	\label{eq:lag:clcs_flat_param_u}
		\end{align}
	\end{subequations}
	with the corresponding minimal multi-index $R=(r^1,\ldots,r^m)$.
\end{proposition}

\begin{proof}
	Let $R$ be the minimal multi-index as in \Cref{def:flatness}. Then, the parameterization of the system variables $(q,v,u)$ of a classical LCS~\eqref{eq:lag:clcs} is given by 
	\begin{equation}\label{eq:lag:proof_flat_para_clcs_1}
		q = F_q(y_{[0,R-1]}), \quad v = F_v(y_{[0,R-1]}), \quad u = F_u(y_{[0,R]}). 
	\end{equation}
	Given the structure of~\eqref{eq:lag:clcs}, the parameterization $F_v$ of the generalized velocities is related to the parameterization $F_q$ of the generalized coordinates by
	\begin{equation}\label{eq:lag:proof_flat_para_clcs_2}
		F^i_v = \Lie_{f_y} F^i_q = \sum^{r^j-1}_{\beta^j=0} \frac{\partial F^i_q }{\partial y^j_{[\beta^j]}} y^j_{[\beta^j+1]}, \qquad i=1,\ldots,p, \quad j=1,\ldots,m.
	\end{equation}
	Since $R$ is the unique and minimal multi-index corresponding to the parameterizing map~\eqref{eq:lag:proof_flat_para_clcs_1}, it follows that $F_v$ cannot explicitly depend on time derivatives of $y$ of the order $R$ or higher. 
	Consequently, as indicated by~\eqref{eq:lag:proof_flat_para_clcs_2}, $F_q$ cannot explicitly depend on time derivatives of $y$ of the order $R-1$ or higher. 
	However, $F_q$ must explicitly depend on $y_{[R-2]}$. Otherwise, $F_v$ would not depend on time derivatives of $y$ up to the order $R-1$, and thus $R$ would not be minimal.
\end{proof}

\textbf{Minimally underactuated configuration-flat cLCS.}~With the class of minimally underactuated configuration-flat cLCS, we denote systems of the form~\eqref{eq:lag:clcs} with $m = p-1$ control inputs that possess a flat output
\begin{equation}
	\label{eq:lag:clcs_config_flat_output}
	y^j = \varphi^j(q), \quad j = 1, \ldots, p-1,
\end{equation}
depending only on configuration variables.
Since the map $\varphi \colon \Qc{} \to \bar{\Qc{}}$, $q \mapsto (\varphi^1(q), \ldots, \varphi^{p-1}(q))$ is a submersion, its components can be completed to a chart of $\Qc{}$.
That is, there exists a function $\phi^p_{\bar{q}}(q)$ such that
\begin{equation}\label{eq:lag:diffeo_config_space}
	\begin{alignedat}{1}
		\bar{q}^j & = \varphi^j(q), \qquad \qquad j=1,\ldots,p-1, \\ 
		\bar{q}^p & = \phi^p_{\bar{q}}(q),
	\end{alignedat}
\end{equation}
is a local diffeomorphism, and $(y^1, \ldots, y^{p-1}, \bar{q}^p)$ serve as local coordinates on the configuration space $\Qc{}$.
In these coordinates, the components of the flat output coincide with the first $p-1$ configuration variables.
Since the Jacobian matrix of~\eqref{eq:lag:diffeo_config_space} is regular, the induced transformation
\begin{equation}\label{eq:lag:state_transformation}
	\begin{alignedat}{2}
		\bar{q}^j & = \varphi^j(q), 		&\qquad \bar{v}^j 	& = \pad{q^k}\varphi^j(q)\, v^k, \qquad j = 1, \ldots, p-1, \\
		\bar{q}^p & = \phi^p_{\bar{q}}(q), 	&\qquad \bar{v}^p 	& = \pad{q^k}\phi^p_{\bar{q}}(q)\, v^k,
	\end{alignedat}
\end{equation}
is a regular state transformation for the classical state $(q,v)$ establishing the local coordinates $(\bar{q}, \bar{v})$ on $\T(\Qc{})$.

The following proposition states structural properties of the flat parameterization of a minimally underactuated configuration-flat cLCS.
\begin{proposition}\label{prop:lag:para:mucls}
	Consider a minimally underactuated configuration-flat cLCS.
	The associated flat parameterization of the form~\eqref{eq:lag:clcs_flat_param} has the following properties:
	\begin{enumerate}[label=\roman*)]
		\item The multi-index $R=(r^1,\ldots,r^{p-1})$ meets \mbox{$2 \leq R \leq 4$}.
		\item The parameterization~\eqref{eq:lag:clcs_flat_param_q} depends explicitly on the second-order time derivative of at least one component of the flat output~\eqref{eq:lag:clcs_config_flat_output}.
		
		\item The third-order and fourth-order time derivatives of these components of the flat output (from property ii) appear explicitly in the parameterizations~\eqref{eq:lag:clcs_flat_param_v} and~\eqref{eq:lag:clcs_flat_param_u}, respectively. %
	\end{enumerate}
\end{proposition}

\begin{proof}
	We consider a system of the form~\eqref{eq:lag:clcs} with $m=p-1$ control inputs and a configuration-flat output~\eqref{eq:lag:clcs_config_flat_output}.
	Note that the multi-index $R$ of the associated flat parameterization of the form~\eqref{eq:lag:clcs_flat_param_q} is independent of the choice of coordinates on $\T(\Qc{})$. 
	Accordingly, applying a coordinate transformation of the form~\eqref{eq:lag:state_transformation} results in the flat parameterization
	\begin{equation}
		\label{eq:lag:proof_flat_para_muclcs_1}
		\arraycolsep=2pt
		\begin{array}{rclcrcl}
			\bar{q}^1 &=& y^1, & & 
			\bar{v}^1 &=& y^1_{[1]}, \\
			&\vdots&  & &  &\vdots&  \\
			\bar{q}^{p-1} &=& y^{p-1}, & & 
			\bar{v}^{p-1} &=& y^{p-1}_{[1]}, \\ [0.2cm]
			\bar{q}^{p} &=& F^p_{\bar{q}} ( y_{[0, R-2 ]} ), & & 
			\bar{v}^{p} &=& F^p_{\bar{v}} ( y_{[0, R-1 ]} ). \\
		\end{array}
	\end{equation}
	Next, let us prove each statement of \Cref{prop:lag:para:mucls}:  
	\begin{enumerate}[label=\roman*)] 
		\item First, we analyze the left-hand side column of~\eqref{eq:lag:proof_flat_para_muclcs_1}. 
		The parameterization of the transformed coordinates $\bar{q}$ depends on all components of the flat output $y$. 
		Given the diffeomorphism~\eqref{eq:lag:diffeo_config_space}, the parameterization~\eqref{eq:lag:clcs_flat_param_q} of the generalized coordinates $q$ must also depend explicitly on all components of $y$. 
		Since the highest occurring time derivatives of $y$ in~\eqref{eq:lag:clcs_flat_param_q} are of the order $R-2$, the lower bound for $R$ is given by $R\geq 2$. 
		In \textcite{Kolar:PropertiesFlatSystems:NOLCOS:2016}, a bound for the maximum order of the time derivatives that occur in the flat parameterization of $(x, u_{[0, \nu]})$-flat systems is presented. 
		For the particular class of configuration-flat systems, this bound is given by \mbox{$R \leq n - 2(m-1)$} with $n$ states and  $m$ control inputs. 
		Hence, for configuration-flat Lagrangian control systems~\eqref{eq:lag:clcs_flat_param} with $n=2p$ states and $m=p-1$ control inputs, it follows that $R \leq 4$. 
		
		\item Because $(\bar{q}, \bar{v})$ are coordinates on $\T(\Qc{})$, the differentials $\dif\bar{q}$ and $\dif\bar{v}$ must be linearly independent. 
		Together with~\eqref{eq:lag:proof_flat_para_muclcs_1}, it follows that the flat parameterization $F^p_{\bar{q}}$ of the generalized coordinate $\bar{q}^p$ explicitly depends on the second-order time derivative of at least one component of the flat output $y$. 
		Otherwise, $\dif\bar{q}^p$ could be expressed by linear combination of the differentials $\dif\bar{q}^1, \ldots, \dif\bar{q}^{p-1}, \dif\bar{v}^1, \ldots, \dif\bar{v}^{p-1}$. 
		Since $q$ and $\bar{q}$ are related by the diffeomorphism~\eqref{eq:lag:diffeo_config_space}, the parameterization~\eqref{eq:lag:clcs_flat_param_q} explicitly depends on the second-order time derivative of at least one component of the flat output $y$.
		
		\item From $R \leq 4$ and the fact that~\eqref{eq:lag:clcs_flat_param_q} explicitly depends on the second-order time derivative of at least one component of $y$, it immediately follows that the highest occurring time derivatives of $y$ in~\eqref{eq:lag:clcs_flat_param_q} are exactly of order two. 
		Because of the structure of~\eqref{eq:lag:clcs}, the third-order time derivatives of these components occur explicitly in~\eqref{eq:lag:clcs_flat_param_v}, and the fourth-order time derivatives of these components occur explicitly in~\eqref{eq:lag:clcs_flat_param_u}.
	\end{enumerate}
	\vspace{-2em}
\end{proof}

We conclude this subsection with a representative example of a minimally underactuated configuration-flat cLCS.

\begin{exmpl}
	\label{exa:lag:crane_clcs}
	\Cref{fig:lag:crane_schematic} shows the diagram of a gantry crane that can manipulate a load in a two-dimensional workspace.
	\begin{figure}[htbp]
		\centering
		\includegraphics[width=82mm]{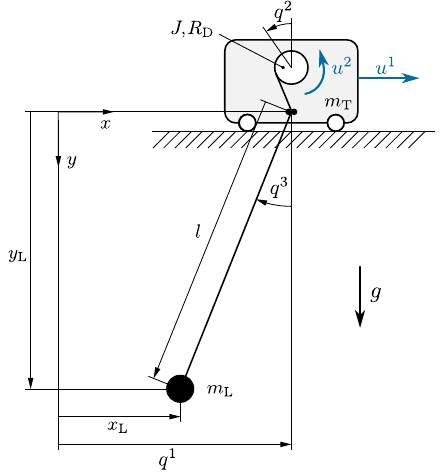}
		\caption{Schematic of a gantry crane.}
		\label{fig:lag:crane_schematic}
	\end{figure}
	
	\noindent The gantry crane has $p=3$ mechanical degrees of freedom $(q^1,q^2,q^3)$, \ie the position of the trolley in $x$-direction $q^1$, the rope drum angle $q^2$, and the swing angle $q^3$.
	The masses of the trolley and the load as well as the inertia of the rope drum are denoted by $m_{\mathrm{T}}$, $m_{\mathrm{L}}$ and $J$, respectively.
	By means of the rope drum angle $q^2$, we define rope length $l$ as $l=R_{\mathrm{D}}q^2$, where $R_{\mathrm{D}}$ indicates the rope drum radius.
	Throughout, we assume that $q^2 > 0$ and thus $l>0$.
	The load position is given by 
	\begin{equation}\label{eq:lag:crane_load_pos}
		x_{\mathrm{L}}=q^1-R_{\mathrm{D}}q^2\sin(q^3), \qquad y_{\mathrm{L}} = R_{\mathrm{D}}q^2\cos(q^3).
	\end{equation}
	The control inputs are the force $u^1$ on the trolley and the torque $u^2$ on the rope drum.
	The gravitational acceleration is denoted by $g$.
	Under the assumption that the rope is always under tension, the gantry crane can be modeled as a rigid body system.
	Consequently, applying the Lagrangian formalism with the Lagrangian \eqref{eq:lag:lagrangian}, determined by the metric
	\begin{equation*}\label{eq:lag:crane_metric}
		[g_{kl}(q)] =
		\begin{pmatrix}
			m_{\mathrm{T}} + m_{\mathrm{L}}         & -m_{\mathrm{L}}R_{\mathrm{D}}\sin(q^3) & -m_{\mathrm{L}}R_{\mathrm{D}}q^2\cos(q^3) \\
			-m_{\mathrm{L}}R_{\mathrm{D}}\sin(q^3)  & J + m_{\mathrm{L}}R_{\mathrm{D}}^2     & 0                   \\
			-m_{\mathrm{L}}R_{\mathrm{D}}q^2\cos(q^3) & 0              & m_{\mathrm{L}}R_{\mathrm{D}}^2(q^2)^2
		\end{pmatrix}
	\end{equation*}
	and the potential energy $V(q) = -m_{\mathrm{L}}gR_{\mathrm{D}}q^2\cos(q^3)$, yields the implicit equations of motion
	\begin{subequations}\label{eq:lag:crane_eom}
		\begin{align}
			(m_{\mathrm{T}} + m_{\mathrm{L}})\ddot{q}^1 - m_{\mathrm{L}}R_{\mathrm{D}}\sin(q^3)\,\ddot{q}^2 - m_{\mathrm{L}}R_{\mathrm{D}}q^2\cos(q^3)\,\ddot{q}^3 & \nonumber \\
			{} + m_{\mathrm{L}}R_{\mathrm{D}}q^2\sin(q^3)(\dot{q}^3)^2 - 2m_{\mathrm{L}}R_{\mathrm{D}}\cos(q^3)\,\dot{q}^2\dot{q}^3 & = u^1 , \label{eq:lag:crane_eom_1} \\
			-m_{\mathrm{L}}R_{\mathrm{D}}\sin(q^3)\,\ddot{q}^1 + (J + m_{\mathrm{L}}R_{\mathrm{D}}^2)\,\ddot{q}^2
			- m_{\mathrm{L}}R_{\mathrm{D}}^2q^2(\dot{q}^3)^2
			- m_{\mathrm{L}}gR_{\mathrm{D}}\cos(q^3) & = u^2 , \label{eq:lag:crane_eom_2} \\
			-\cos(q^3)\,\ddot{q}^1 + R_{\mathrm{D}}q^2\,\ddot{q}^3
			+ 2R_{\mathrm{D}}\,\dot{q}^2\dot{q}^3
			+ g\sin(q^3) & = 0 . \label{eq:lag:crane_eom_3}
		\end{align}
	\end{subequations}
	For $q^2>0$, \eqref{eq:lag:crane_eom} can be solved for $\ddot{q}^i$.
	Substituting $(v^i, \dot v^i)$ for $(\dot q^i, \ddot{q}^i)$ then yields the classical state-space representation
	\begin{equation}\label{eq:lag:crane_clcs}
		\begin{aligned}
			\dot{q}^1 & = v^1 , & \hspace{3em} \dot{v}^1 & = f^1_v(q^2, q^3, v^3, u^1, u^2) , \\
			\dot{q}^2 & = v^2 , & \dot{v}^2 & = f^2_v(q^2, q^3, v^3, u^1, u^2) , \\
			\dot{q}^3 & = v^3 , & \dot{v}^3 & = f^3_v(q^2, q^3, v^2, v^3, u^1, u^2) ,
		\end{aligned}
	\end{equation}
	with the $2p=6$ state variables $(q,v)$ and the two control inputs $(u^1,u^2)$. 
	As shown, \eg by \textcite{FliessLevineMartinRouchon:FlatnessDefect:IJC:1995}, the load position~\eqref{eq:lag:crane_load_pos} is a flat output of the gantry crane, \ie
	\begin{equation}\label{eq:lag:crane_flat_output}
		y = (\varphi^1(q), \varphi^2(q)) = (q^1-R_{\mathrm{D}}q^2\sin(q^3), R_{\mathrm{D}}q^2\cos(q^3)).
	\end{equation}
	In addition to the assumption $q^2>0$, we restrict ourselves to swing angles $q^3 \in (-\tfrac{\pi}{2}, \tfrac{\pi}{2})$.
	In this operating region, a taut rope implies $g-y^2_{[2]}>0$ in terms of the flat output.
	Then, the flat parameterization of the state $(q,v)$ and the input $u$ is given by
	\begin{subequations}\label{eq:lag:crane_F}
		\begin{equation}\label{eq:lag:crane_Fx}
			\begin{aligned}
				q^1 &= y^1+\frac{y^2\,y^1_{[2]}}{g-y^2_{[2]}},\quad
				q^2 = \frac{y^2\Big(\bigl(g-y^2_{[2]}\bigr)^2+\bigl(y^1_{[2]}\bigr)^2\Bigr)^{1/2}}{R_\mathrm{D}\bigl(g-y^2_{[2]}\bigr)},\quad
				q^3 = \arctan\!\left(\frac{y^1_{[2]}}{g-y^2_{[2]}}\right),\\
				v^1 &= y^1_{[1]}+\frac{\bigl(y^2\,y^1_{[3]}+y^2_{[1]}\,y^1_{[2]}\bigr)\bigl(g-y^2_{[2]}\bigr)+y^2\,y^1_{[2]}\,y^2_{[3]}}{\bigl(g-y^2_{[2]}\bigr)^2},\\
				v^2 &= \frac{y^2\,y^1_{[2]}\Bigl(y^1_{[3]}\bigl(g-y^2_{[2]}\bigr)+y^1_{[2]}\,y^2_{[3]}\Bigr)
					+y^2_{[1]}\bigl(g-y^2_{[2]}\bigr)\Bigl(\bigl(g-y^2_{[2]}\bigr)^2+\bigl(y^1_{[2]}\bigr)^2\Bigr)}
				{R_\mathrm{D}\bigl(g-y^2_{[2]}\bigr)^2\Bigl(\bigl(g-y^2_{[2]}\bigr)^2+\bigl(y^1_{[2]}\bigr)^2\Bigr)^{1/2}},\\
				v^3 &= \frac{y^1_{[3]}\bigl(g-y^2_{[2]}\bigr)+y^1_{[2]}\,y^2_{[3]}}{\bigl(g-y^2_{[2]}\bigr)^2+\bigl(y^1_{[2]}\bigr)^2},
			\end{aligned}
		\end{equation}
		and
		\begin{equation}\label{eq:lag:crane_Fu}
			\begin{aligned}
				u^1 & = F^1_u(y^1_{[2,4]}, y^2_{[0,4]}),  \\ %
				u^2 & = F^2_u(y^1_{[2,4]}, y^2_{[0,4]}).  
			\end{aligned}
		\end{equation}
	\end{subequations}
	Note that the flat parameterization possesses a singularity for $y^2_{[2]} = g$, \ie where the vertical acceleration of the load equals the gravitational acceleration in which case the rope is not under tension anymore and the mathematical model of the gantry crane loses its validity.
	However, such vertical accelerations of the load do not occur during regular operation of the crane.
	With $p=3$ degrees of freedom, $m=2$ control inputs and a configuration-flat output~\eqref{eq:lag:crane_flat_output}, the mathematical model~\eqref{eq:lag:crane_clcs} of the gantry crane is a minimally underactuated configuration-flat cLCS.
	Clearly, all three items of \Cref{prop:lag:para:mucls} apply to the flat parameterization~\eqref{eq:lag:crane_F}.
	The multi-index $R=(4,4)$ satisfies $2\leq R \leq 4$ and $F_q$, $F_v$, and $F_u$ depend explicitly on $(y^1_{[2]}, y^2_{[2]})$, $(y^1_{[3]}, y^2_{[3]})$, and $(y^1_{[4]}, y^2_{[4]})$, respectively.
\end{exmpl}

\subsection{LCS in Generalized State-Space Representation (gLCS)}
\label{sec:lag:lcs:glcs}

Generalized LCS arise from the classical state-space representation \eqref{eq:lag:clcs} when, instead of forces and torques, configuration variables, \ie positions or angles, are used as control inputs. 
In practice, the required forces and torques are then provided by low-level control loops, for example PI, PD, or PID controllers. 
Throughout this chapter, we assume that such underlying control loops perform sufficiently well and do not require further consideration.

In general, the configuration variables $(q^1, \ldots, q^k)$ can be introduced as new control inputs by solving the equations for $\dot v$ in \eqref{eq:lag:clcs} for the $k$ original input components $(u^1, \ldots, u^k)$ that one intends to control through low-level loops, together with the remaining accelerations $(\dot{v}^{k+1}, \ldots, \dot{v}^p)$.
Provided a closed-form solution exists, this yields a subsystem
\begin{equation}
	\label{eq:lag:glcs_old_coordinates}
	\begin{aligned}
		\dot{q}^i & = v^i, \\
		\dot{v}^i & = f^i(q, v, \dot{v}^1, \ldots, \dot{v}^k, u^{k+1}, \ldots, u^m), \quad i = k+1, \ldots, p,
	\end{aligned}
\end{equation}
whose dynamics in general depend on time derivatives of the new inputs $(q^1, \ldots, q^k)$ and which is therefore in generalized state-space representation. 
To distinguish the generalized from the classical state-space representation, we mark all variables and multi-indices associated with the generalized representation with a tilde and introduce the substitutions
\begin{equation}
	\label{eq:lag:subs}
	\begin{alignedat}{2}
		(q^i, v^i, \dot{v}^i) & \eqqcolon \Tilde{u}^i_{[0,2]}, & \hspace{3em} i & = 1, \ldots, k, \\[1mm]
		u^l & \eqqcolon \Tilde{u}^l, & l & =  k+1, \ldots, m, \\[1mm]
		(q^j, v^j, \dot{v}^j) & \eqqcolon (\Tilde{q}^{j-k}, \Tilde{v}^{j-k}, \dot{\Tilde{v}}^{j-k}), & j & =  k+1, \ldots, p.
	\end{alignedat}
\end{equation}
Substituting \eqref{eq:lag:subs} into \eqref{eq:lag:glcs_old_coordinates} yields the \emph{generalized LCS} (gLCS)
\begin{equation}
	\label{eq:lag:glcs}
	\begin{aligned}
		\dot{\Tilde{q}}^i & = \Tilde{v}^i, \\
		\dot{\Tilde{v}}^i & = f^i_{\tilde{v}}(\Tilde{q}, \Tilde{v}, \Tilde{u}^1_{[0,2]}, \ldots, \Tilde{u}^k_{[0,2]}, \Tilde{u}^{k+1}, \ldots, \Tilde{u}^m), \quad i = 1, \ldots, p-k,
	\end{aligned}
\end{equation}
with the $2(p-k)$-dimensional generalized state $(\Tilde{q}, \Tilde{v})$ and the input $\Tilde{u} = (\Tilde{u}^1, \ldots, \Tilde{u}^m)$.

If~\eqref{eq:lag:clcs} is differentially flat, then so is the associated generalized system~\eqref{eq:lag:glcs}. 
Indeed, by \eqref{eq:lag:subs}, the generalized state $(\Tilde{q}, \Tilde{v}) = (q^{k+1}, \ldots, q^{p}, v^{k+1}, \ldots, v^{p})$ consists of a subset of the original classical state variables, and the generalized input $\Tilde{u} = (q^1, \ldots, q^k, u^{k+1}, \ldots, u^m)$ comprises the remaining configuration variables together with the original force inputs. 
The flat parameterization of a gLCS therefore takes the form
\begin{subequations}
	\label{eq:lag:glcs_flat_param}
	\begin{align}
		\Tilde{q} & = F_{\Tilde{q}}(y_{[0,\tilde{R}-2]}), \label{eq:lag:glcs_flat_param_q}\\
		\Tilde{v} & = F_{\Tilde{v}}(y_{[0,\tilde{R}-1]}), \label{eq:lag:glcs_flat_param_v}\\
		\Tilde{u} & = F_{\Tilde{u}}(y_{[0,\tilde{S}]}), \label{eq:lag:glcs_flat_param_u}
	\end{align}
\end{subequations}
with multi-indices $\tilde{R} = (\tilde{r}^1, \ldots, \tilde{r}^m)$ and $\tilde{S} = (\tilde{s}^1, \ldots, \tilde{s}^m)$, and is obtained directly from \eqref{eq:lag:clcs_flat_param} by omitting the parameterizations of $(v^1, \ldots, v^k)$ and $(u^1, \ldots, u^k)$.
Recall \Cref{def:flatness_generalized} for the flatness-definition for systems in generalized state-space representation.

If the original system \eqref{eq:lag:clcs} in classical state-space representation possesses a configuration-flat output \eqref{eq:lag:clcs_config_flat_output}, then the associated generalized state-space representation \eqref{eq:lag:glcs} possesses a flat output of the form
\begin{equation}
	\label{eq:lag:glcs_config_flat_output}
	y^j = \varphi^j(\Tilde{q}, \Tilde{u}^1, \ldots, \Tilde{u}^k), \quad j = 1, \ldots, m.
\end{equation}
Since the components $(\Tilde{u}^1, \ldots, \Tilde{u}^k)$ are themselves configuration variables of the original system, we continue to refer to~\eqref{eq:lag:glcs_config_flat_output} as a configuration-flat output and to the corresponding control system~\eqref{eq:lag:glcs} as a minimally underactuated configuration-flat gLCS.

\begin{exmpl}
	\label{exa:lag:crane_glcs}
	Consider the gantry crane shown in \Cref{fig:lag:crane_schematic} and assume that the rope drum angle $q^2$ serves directly as control input in place of the torque $u^2$.
	Solving the equations for $\dot v$ in \eqref{eq:lag:crane_clcs} for $u^2$ and $(\dot v^1, \dot v^3)$ then yields the subsystem
	\begin{equation}\label{eq:lag:crane_glcs}
		\begin{alignedat}{2}
			\dot{\tilde q}^1 & = \tilde v^1 , &\hspace{3em} \dot{\tilde v}^1 & = f^1_{\tilde v}(\tilde{q}^2, \tilde{v}^2, \tilde{u}^1, \tilde{u}^2, \tilde{u}^2_{[2]}) , \\
			\dot{\tilde q}^2 & = \tilde v^2 , & \dot{\tilde v}^2 & = f^2_{\tilde v}(\tilde{q}^2, \tilde{v}^2, \tilde{u}^1, \tilde{u}^2_{[0,2]}) , 
		\end{alignedat}
	\end{equation}
	with the substitutions $(q^1, v^1, \dot v^1) \eqqcolon ( \tilde{q}^1, \tilde{v}^1, \dot{\tilde{v}}^1 )$, $(q^3, v^3, \dot v^3) \eqqcolon ( \tilde{q}^2, \tilde{v}^2, \dot{\tilde{v}}^2 )$, $u^1 \eqqcolon \tilde{u}^1$, and $(q^2, v^2, \dot{v}^2) \eqqcolon \tilde{u}^2_{[0,2]}$.
	Under this substitution, the flat output~\eqref{eq:lag:crane_flat_output} takes the form
	\begin{equation*}
		y = (\tilde{q}^1-R_{\mathrm{D}}\tilde{u}^2\sin(\tilde{q}^2), R_{\mathrm{D}}\tilde{u}^2\cos(\tilde{q}^2)).
	\end{equation*}
	The associated flat parameterization of the $2(p-k)=4$-dimensional generalized state $(\tilde{q}, \tilde{v})$ and the control input $\tilde{u}$ is given by
	\begin{subequations}\label{eq:lag:crane_glcs_F}
		\begin{equation}\label{eq:lag:crane_glcs_Fx}
			\begin{aligned}
				\tilde{q}^1 & =  F^1_{\tilde{q}}(y^1,  y^1_{[2]}, y^2, y^2_{[2]}), \\ %
				\tilde{q}^2 & =  F^2_{\tilde{q}}( y^1_{[2]}, y^2_{[2]} ), \\ %
				\tilde{v}^1 & =  F^1_{\tilde{v}}(y^1_{[1,3]}, y^2_{[0,3]}), \\ 
				\tilde{v}^2 & =  F^2_{\tilde{v}}( y^1_{[2,3]}, y^2_{[2,3]} ), \\ %
			\end{aligned}
		\end{equation}
		and
		\begin{equation}\label{eq:lag:crane_glcs_Fu}
			\hspace{-1.2em}
			\begin{aligned}
				\tilde{u}^1 & = F^1_{\tilde{u}}(y^1_{[2,4]}, y^2_{[0,4]}),  \\ %
				\tilde{u}^2 & = F^2_{\tilde{u}}( y^1_{[2]}, y^2, y^2_{[2]} ). \\ %
			\end{aligned}
		\end{equation}
	\end{subequations}
	The multi-indices collecting the highest derivative orders occurring in~\eqref{eq:lag:crane_glcs_Fx} and~\eqref{eq:lag:crane_glcs_Fu} are given by $\tilde{R}-1 = (3,3)$ and $\tilde{S}=(4,4)$.
	Like in the classical case, the flat parameterization~\eqref{eq:lag:crane_glcs_F} is singular for $y^2_{[2]} = g$.
\end{exmpl}

%% file: MainMatter/05_Lagrangian/02_Lagrangian_exactLinearization_clcs.tex
\section{Exact Linearization and Trajectory Tracking of cLCS}
\label{sec:lag:el_tt_clcs}
This section is devoted to the exact linearization and the trajectory tracking control design of minimally underactuated configuration-flat cLCS.
The main idea is to use the Jacobian matrix of the flat parameterization~\eqref{eq:lag:clcs_flat_param_q}--\eqref{eq:lag:clcs_flat_param_v} of the classical state to determine suitable time derivatives of the flat output that can be chosen as new inputs such that the feedback modified system behaves like decoupled integrator chains.
The proposed procedure ensures that the associated linearizing feedback law exhibits no singularities at equilibrium points, which in turn allows the system to be transferred from one equilibrium point to another via a trajectory tracking controller based on the linear input--output behavior of the feedback-modified system.

\subsection{Preliminaries}
\label{sec:lag:el_tt_clcs:prelim}
In this subsection, we collect three preliminary results for cLCS.
First, we characterize which time derivatives of a flat output can be introduced as a new input by a quasi-static feedback of the classical state $(q,v)$ in terms of a rank condition on the Jacobian matrix of the flat parameterization.
Second, we discuss equilibrium points of flat cLCS and their parameterization by the flat output.
Third, we show that the Jacobian matrix of the flat parameterization of the classical state exhibits a specific structure when evaluated at equilibrium points.

\textbf{A rank condition.}~Before we demonstrate how to select suitable multi-indices $A$, let us transfer \Cref{thm:el:end_fb_of_x} to cLCS~\eqref{eq:lag:clcs} and simplify the condition that the differentials $\dif q$, $\dif v$, $\dif \varphi_{[A,R-1]}$ must be linearly independent.
\begin{proposition}\label{prop:lag:rank_clcs}
	Consider a cLCS~\eqref{eq:lag:clcs} with a flat output $y = \varphi(q,v,u_{[0,\nu]})$ as well as the corresponding flat parameterization~\eqref{eq:lag:clcs_flat_param}.
	An $m$-tuple of time derivatives $y_{[A]} = \varphi_{[A]}(q,v,u_{[0,\nu+a]})$ of this flat output with a multi-index $A \leq R$ satisfying $|A| = 2p$ and $a = \max(A)$ can be introduced as a new input $w$ by a quasi-static feedback law of the classical state $(q,v)$, \ie by a feedback law of the form $u = \Phi_u(q,v,w_{[0,\gamma_w]})$ with some finite integer $\gamma_w \geq 0$, if and only if the $2p \times 2p$ Jacobian matrix
	\begin{equation}
		\label{eq:lag:clcs_jacobian_A}
		\partial_{y_{[0,A-1]}}
		\begin{pmatrix}
			F_q \\ F_v
		\end{pmatrix}
	\end{equation}
	is regular.
\end{proposition}
\begin{proof}
	According to \cref{thm:el:end_fb_of_x}, %
	the $m$-tuple $y_{[A]}$ can be introduced as a new input $w$ by a quasi-static feedback law of the classical state $(q,v)$ if and only if the differentials
	\begin{equation}
		\label{eq:lag:clcs_differentials_A}
		\dif q, \, \dif v, \, \dif \varphi_{[A,R-1]}
	\end{equation}
	are linearly independent.
	By means of the flat parameterization~\eqref{eq:lag:clcs_flat_param}, we express the differentials~\eqref{eq:lag:clcs_differentials_A} in the local coordinates $y_{[0,R-1]}$ of the extended flat-output manifold as
	\begin{equation*}
		\begin{aligned}
			\dif q^i & = \partial_{y^j} F^i_q \, \dif y^j + \partial_{y^j_{[1]}}F^i_q \, \dif y^j_{[1]} + \cdots + \partial_{y^j_{[r^j-2]}}F^i_q \, \dif y^j_{[r^j-2]}, \\
			\dif v^i & = \partial_{y^j} F^i_v \, \dif y^j + \partial_{y^j_{[1]}}F^i_v \, \dif y^j_{[1]} + \cdots + \partial_{y^j_{[r^j-1]}}F^i_v \, \dif y^j_{[r^j-1]}, \\
			\dif \varphi^j_{[k]} & = \dif y^j_{[k]}, \qquad k = a^j, \ldots, r^j-1,
		\end{aligned}
	\end{equation*}
	with $i = 1, \ldots, p$ and $j = 1, \ldots, m$.
	Since the differentials $\dif y^j_{[k]}$ with $a^j \leq k \leq r^j-1$ belong to~\eqref{eq:lag:clcs_differentials_A}, we can subtract from $\dif q^i$ and $\dif v^i$ all terms involving these differentials.
	Hence, the differentials~\eqref{eq:lag:clcs_differentials_A} are linearly independent if and only if the $2p$ truncated one-forms
	\begin{equation*}
		\label{eq:lag:truncated_oneforms}
		\begin{aligned}
			\partial_{y^j} F^i_q \, \dif y^j + \partial_{y^j_{[1]}}F^i_q \, \dif y^j_{[1]} + \cdots + \partial_{y^j_{[a^j-1]}}F^i_q \, \dif y^j_{[a^j-1]}, \\
			\partial_{y^j} F^i_v \, \dif y^j + \partial_{y^j_{[1]}}F^i_v \, \dif y^j_{[1]} + \cdots + \partial_{y^j_{[a^j-1]}}F^i_v \, \dif y^j_{[a^j-1]},
		\end{aligned}
	\end{equation*}
	together with the differentials $\dif y^j_{[k]}$, $a^j \leq k \leq r^j-1$, are linearly independent, \ie if and only if the rows of the Jacobian matrix~\eqref{eq:lag:clcs_jacobian_A} are linearly independent.
	Since~\eqref{eq:lag:clcs_jacobian_A} is a $2p \times 2p$ matrix, this is equivalent to its regularity.
\end{proof}

\textbf{Equilibrium points.}~In the derivation of feedback laws that enable rest-to-rest transitions, equilibrium points are of particular importance.
For a flat cLCS~\eqref{eq:lag:clcs}, equilibrium points $(q_\mathrm{s}, 0, u_\mathrm{s})$ are parameterized by constant values $y_{\mathrm{s}}$ of the flat output $y$, with $y_{\mathrm{s},[1]} = \cdots = y_{\mathrm{s},[R]} = 0$.
Throughout this chapter, we assume that the flat parameterization~\eqref{eq:lag:clcs_flat_param} is well defined in a neighborhood of any considered equilibrium point $y_{\mathrm{s}}$ on the extended flat-output manifold $\Y_{[0,R]}$ with local coordinates $(y, \ldots, y_{[R]})$.

\textbf{The Jacobian matrix at equilibrium points.}~The following lemma refines core results of \textcite{Hartl:ExactLinearizationClassical:LHMNC:2024} by demonstrating that the Jacobian matrix of the flat parameterization $(F_q, F_v)$ exhibits a specific structure when evaluated at equilibrium points.
\begin{lemma}\label{lem:lag:jacobian_ys}
	Consider a cLCS~\eqref{eq:lag:clcs} with $m = p-1$ control inputs and a configuration-flat output~\eqref{eq:lag:clcs_config_flat_output}.
	The Jacobian 
	\begin{equation*}
		\label{eq:lag:clcs_jacobian}
		\begin{aligned}
			\partial_{y_{[0,3]}} 
			\begin{pmatrix}
				F_{q} \\ F_{v}
			\end{pmatrix} = 
			\left( \begin{array}{cccc}
				\partial_{y}F_{q}	& \partial_{y_{[1]}}F_{q} 		& \partial_{y_{[2]}}F_{q} 	& \partial_{y_{[3]}}F_{q} \\
				\partial_{y}F_{v}	& \partial_{y_{[1]}}F_{v} 		& \partial_{y_{[2]}}F_{v} 	& \partial_{y_{[3]}}F_{v} 
			\end{array} \right)
		\end{aligned}
	\end{equation*}
	of the flat parameterization~\eqref{eq:lag:clcs_flat_param_q}--\eqref{eq:lag:clcs_flat_param_v} of the state variables $(q,v)$ evaluated at equilibrium points then takes the form
	\begin{equation}
		\label{eq:lag:clcs_jacobian_ys}
		\begin{aligned}
			\left.
			\partial_{y_{[0,3]}} 
			\begin{pmatrix}
				F_{q} \\ F_{v}
			\end{pmatrix}\right|_{y_{\mathrm{s}}} = 
			\left( \begin{array}{cccc}
				\partial_{y}F_{q}|_{y_{\mathrm{s}}} & 0 & \partial_{y_{[2]}}F_{q}|_{y_{\mathrm{s}}} & 0 \\
				0 & \partial_{y}F_{q}|_{y_{\mathrm{s}}} & 0 & \partial_{y_{[2]}}F_{q}|_{y_{\mathrm{s}}} \\
			\end{array} \right),
		\end{aligned}
	\end{equation}
	with the sub-matrices $\partial_y F_{q}|_{y_{\mathrm{s}}}$ and $\partial_{y_{[2]}}F_{q}|_{y_{\mathrm{s}}}$ satisfying the relations
	\begin{subequations}\label{eq:lag:clcs_jacobian_ys_rank}
		\begin{align}
			\rk\Big( \partial_y F_{q}|_{y_{\mathrm{s}}} \Big) &= p-1, \label{eq:lag:clcs_jacobian_ys_rank_a} \\
			\rk\Big( \partial_{y_{[2]}}F_{q}|_{y_{\mathrm{s}}} \Big) &\leq 1. \label{eq:lag:clcs_jacobian_ys_rank_b}
		\end{align}
	\end{subequations}
\end{lemma}

\begin{proof}
	The proof is based on the results of \textcite[Proof of Theorem 3.1]{Rathinam:MinimallyUnderactuatedLagrangian:SIAM:1998}.
	For a minimally underactuated cLCS, the codistribution $\Fd$ has rank $m = p-1$, and its annihilator $\Fd^\perp = \Spn{\xi}$ is spanned by a single vector field $\xi = \xi^l(q)\, \partial_{q^l}$.
	The $p - m = 1$ ordinary differential equations~\eqref{eq:lag:annihilated_eom} thus reduce to the single equation
	\begin{equation}\label{eq:lag:annihilated_eom_minimally}
		\xi^{l}\left( \frac{\dif}{\dif t} \left( \frac{\partial L(q,\dot{q})}{\partial \dot{q}^l} \right) - \frac{\partial L(q,\dot{q})}{\partial q^l} \right) = 0,
	\end{equation} 
	satisfied by every feasible trajectory.
	By means of~\eqref{eq:lag:eom_3}, the equation~\eqref{eq:lag:annihilated_eom_minimally} takes the form
	\begin{equation}\label{eq:lag:annihilated_eom_minimally_qv}
		\xi^{l} \left( g_{l\beta} \ddot{q}^\beta + g_{lk} \Gamma^{k}_{\alpha \beta} \dot{q}^\alpha \dot{q}^\beta + \partial_{q^l} V \right) = 0.
	\end{equation}
	
	By assumption, the considered system is configuration-flat.
	Hence, we can apply a regular state transformation of the form~\eqref{eq:lag:state_transformation} introducing the local coordinates $(\bar{q}, \bar{v})$, in which the components of the flat output coincide with the first $p-1$ configuration variables.
	The Euler--Lagrange expressions on the left-hand side of~\eqref{eq:lag:eom} transform as the components of a covector field, and $\xi$ is a vector field, so the contracted equation~\eqref{eq:lag:annihilated_eom_minimally} is independent of the choice of coordinates on the configuration space.
	We denote the components of the metric tensor, the Christoffel symbols, the annihilator, and the potential with respect to the coordinates $\bar{q}$ again by $g_{kl}$, $\Gamma^k_{\alpha\beta}$, $\xi^l$, and $V$. 
	Further, we split the summation ranges into $j,\sigma = 1, \ldots, p-1$ and the index $p$, and substitute $\dot{\bar{q}}^\beta = \bar{v}^\beta$ and $\ddot{\bar{q}}^\beta = \dot{\bar{v}}^\beta$ along trajectories.
	The equation~\eqref{eq:lag:annihilated_eom_minimally_qv} then takes the form
	\begin{equation}\label{eq:lag:annihilated_eom_minimally_yq}
		\xi^{l} \left( g_{lj} \dot{\bar{v}}^j + g_{lp} \dot{\bar{v}}^p + g_{lk} \Gamma^{k}_{j\sigma} \bar{v}^j \bar{v}^\sigma + 2\, g_{lk} \Gamma^{k}_{jp} \bar{v}^j \bar{v}^p 
		+ g_{lk} \Gamma^{k}_{pp} \big(\bar{v}^p\big)^2 + \partial_{\bar{q}^l} V \right) = 0,
	\end{equation}
	with $j,\sigma = 1,\ldots,p-1$ and $k,l=1,\ldots,p$, where the symmetry of the Christoffel symbols yields the factor two in the mixed term.
	
	The flatness property implies that $\bar{v}^p$ and $\dot{\bar{v}}^p$ must not occur explicitly in~\eqref{eq:lag:annihilated_eom_minimally_yq}.
	Since the time evolution of a flat output can be assigned arbitrarily, there does not exist any nontrivial relation of the form $\chi(y_{[0,\beta]}) = 0$, for any $\beta \geq 0$, among the flat output components and its time derivatives.
	Along trajectories, we have $\bar{v}^j = y^j_{[1]}$ and $\dot{\bar{v}}^j = y^j_{[2]}$, while $\bar{q}^p$, $\bar{v}^p = \dot{\bar{q}}^p$, and $\dot{\bar{v}}^p = \ddot{\bar{q}}^p$ are given by the flat parameterization $F^p_{\bar{q}}(y_{[0,2]})$ and its time derivatives $F^p_{\bar{q},[1]}(y_{[0,3]})$ and $F^p_{\bar{q},[2]}(y_{[0,4]})$.
	By \Cref{prop:lag:para:mucls}, the parameterization $F^p_{\bar{q}}$ depends explicitly on the second-order time derivative of at least one component of the flat output, and since differentiating along trajectories shifts the coefficient $\partial_{y^j_{[2]}} F^p_{\bar{q}}$ of the highest-order term to the next derivative order, $F^p_{\bar{q},[1]}$ and $F^p_{\bar{q},[2]}$ depend explicitly on the third-order and fourth-order time derivative of these flat-output components, respectively.
	The fourth-order time derivatives of $y$ enter~\eqref{eq:lag:annihilated_eom_minimally_yq} only through the parameterization of $\dot{\bar{v}}^p$.
	If $\dot{\bar{v}}^p$ occurred explicitly, substituting the flat parameterization into~\eqref{eq:lag:annihilated_eom_minimally_yq} would therefore yield a nontrivial relation $\chi(y_{[0,4]}) = 0$ that depends explicitly on fourth-order time derivatives of $y$, in contradiction to the flatness of the system.
	Hence, $\xi^l g_{lp} = 0$.
	With this, the third-order time derivatives of $y$ enter~\eqref{eq:lag:annihilated_eom_minimally_yq} only through the parameterization of $\bar{v}^p$, and the same argument shows that $\bar{v}^p$ must not occur explicitly either.
	Consequently, the coefficient functions $\xi^l g_{lp}$, $\xi^l g_{lk} \Gamma^k_{jp}$, and $\xi^l g_{lk} \Gamma^k_{pp}$ vanish identically.
	The vanishing of these coefficients corresponds to the necessary condition for configuration flatness derived by \textcite{Rathinam:MinimallyUnderactuatedLagrangian:SIAM:1998}.
	
	The equation~\eqref{eq:lag:annihilated_eom_minimally_yq} thus reduces along trajectories to
	\begin{equation}\label{eq:lag:proof_lemma_eq_for_qb}
		\kappa_j(y,\bar{q}^p)\, y^j_{[2]} + \lambda_{j\sigma}(y,\bar{q}^p)\, y^j_{[1]} y^\sigma_{[1]} + \mu(y,\bar{q}^p) = 0,
	\end{equation}
	with the coefficient functions $\kappa_j = \xi^l g_{lj}$, $\lambda_{j\sigma} = \xi^l g_{lk} \Gamma^k_{j\sigma}$, and $\mu = \xi^l \partial_{\bar{q}^l} V$.
	Since $\xi \neq 0$ and $[g_{kl}]$ is regular, the covector $\xi \rfloor g$ with the components $\xi^l g_{l\beta}$, $\beta = 1, \ldots, p$, does not vanish.
	Since its $p$-th component $\xi^l g_{lp}$ vanishes identically, it follows that $(\kappa_1, \ldots, \kappa_{p-1}) \neq 0$ at every point.
	Next, we substitute the flat parameterization $\bar{q}^p = F^p_{\bar{q}}(y_{[0,2]})$ into~\eqref{eq:lag:proof_lemma_eq_for_qb}.
	Subsequent differentiation with respect to $y^j_{[2]}$ for an index $j$ with $\kappa_j \neq 0$ then gives
	\begin{equation*}\label{eq:lag:proof_lemma_identity_y2}
		\kappa_j + \partial_{\bar{q}^p} \big( \kappa_i\, y^i_{[2]} + \lambda_{i\sigma}\, y^i_{[1]} y^\sigma_{[1]} + \mu \big)\, \partial_{y^j_{[2]}} F^p_{\bar{q}} = 0, \qquad i,\sigma = 1,\ldots,p-1.
	\end{equation*}
	Consequently, $\partial_{\bar{q}^p} \big( \kappa_i\, y^i_{[2]} + \lambda_{i\sigma}\, y^i_{[1]} y^\sigma_{[1]} + \mu \big) \neq 0$, thereby uniquely determining $\bar{q}^p$ as a function of $(y, y_{[1]}, y_{[2]})$ via the implicit function theorem.
	By the uniqueness of the flat parameterization, this function coincides with $F^p_{\bar{q}}$.
	Since the left-hand side of~\eqref{eq:lag:proof_lemma_eq_for_qb} depends on the first-order time derivatives of $y$ only through the quadratic products $y^j_{[1]} y^\sigma_{[1]}$, the same applies to its solution, and we indicate this structure by writing $\bar{q}^p = F^p_{\bar{q}}(y, y^j_{[1]} y^\sigma_{[1]}, y_{[2]})$.
	Given the diffeomorphism~\eqref{eq:lag:diffeo_config_space}, the parameterization $F_q$ of the original configuration variables exhibits also this structure, \ie $q = F_q(y, y^j_{[1]} y^\sigma_{[1]}, y_{[2]})$.
	In particular, $F_q$ depends on time derivatives of $y$ at most of order two, and its dependence on the first-order time derivatives is only through the quadratic products $y^j_{[1]} y^\sigma_{[1]}$.
	By the chain rule, every partial derivative $\partial_{y^j_{[1]}} F_q$ carries a factor $y^\sigma_{[1]}$, and we obtain
	\begin{equation*}
		\partial_{y_{[1]}} F_q \big|_{y_{\mathrm{s}}} = 0
		\qquad \text{and} \qquad
		\partial_{y_{[3]}} F_q = 0,
	\end{equation*}
	which establishes the upper $p$ rows of~\eqref{eq:lag:clcs_jacobian_ys}.
	
	Next, we analyze the lower $p$ rows of~\eqref{eq:lag:clcs_jacobian_ys}.
	Since $F_q$ depends on time derivatives of $y$ at most of order two, the relation~\eqref{eq:lag:proof_flat_para_clcs_2} between the parameterizations $F_v$ and $F_q$ reads
	\begin{equation*}
		F^i_v = y^j_{[1]}\,\partial_{y^j}F^i_q + y^j_{[2]}\,\partial_{y^j_{[1]}}F^i_q + y^j_{[3]}\,\partial_{y^j_{[2]}}F^i_q,
	\end{equation*}
	with $i = 1,\ldots,p$ and $j=1,\ldots,p-1$.
	Since all time derivatives $y_{\mathrm{s},[k]}$ with $k \geq 1$ vanish at equilibrium points, differentiating this relation and evaluating at $y_{\mathrm{s}}$ yields
	\begin{equation*}
		\arraycolsep=3pt
		\begin{array}{rclcrcl}
			\partial_{y^j}F^i_v\big|_{y_{\mathrm{s}}} & = & 0, & & \partial_{y^j_{[2]}}F^i_v\big|_{y_{\mathrm{s}}} & = & \partial_{y^j_{[1]}}F^i_q\big|_{y_{\mathrm{s}}} = 0, \\ [0.2cm]
			\partial_{y^j_{[1]}}F^i_v\big|_{y_{\mathrm{s}}} & = & \partial_{y^j}F^i_q\big|_{y_{\mathrm{s}}}, & & \partial_{y^j_{[3]}}F^i_v\big|_{y_{\mathrm{s}}} & = & \partial_{y^j_{[2]}}F^i_q\big|_{y_{\mathrm{s}}}, \\ [0.2cm]
		\end{array}
	\end{equation*}
	which establishes the lower $p$ rows of~\eqref{eq:lag:clcs_jacobian_ys}.
	
	It remains to prove the rank relations~\eqref{eq:lag:clcs_jacobian_ys_rank}.
	The fact that the first $p-1$ rows of the parameterization $F_{\bar{q}}$ in~\eqref{eq:lag:proof_flat_para_muclcs_1} form the identity implies $\Rk{\partial_y F_{\bar{q}}|_{y_{\mathrm{s}}}} = p-1$.
	Only the component $F^p_{\bar{q}}$ of $F_{\bar{q}}$ depends on second-order time derivatives of $y$.
	Consequently, the matrix $\partial_{y_{[2]}}F_{\bar{q}}$ contains at most one nonzero row, and thus $\Rk{\partial_{y_{[2]}}F_{\bar{q}}|_{y_{\mathrm{s}}}} \leq 1$.
	Finally, the parameterizations $F_q$ and $F_{\bar{q}}$ are related by the regular Jacobian matrix of the diffeomorphism~\eqref{eq:lag:diffeo_config_space}, so the same rank relations apply to the Jacobian matrices $\partial_y F_q|_{y_{\mathrm{s}}}$ and $\partial_{y_{[2]}}F_q|_{y_{\mathrm{s}}}$ of the parameterization $F_q$.
\end{proof}

\begin{exmpl}\label{exa:lag:crane_jacobian_clcs}
	We illustrate \Cref{lem:lag:jacobian_ys} and its proof by means of the 2D gantry crane.
	On the configuration manifold $\Qc{}$ with local coordinates $(q^1,q^2,q^3)$, the control-force codistribution and its annihilator read
	$\Fd = \spn\{\dif q^1, \dif q^2\}$ and $\Fd^\perp = \spn\{\pad{q^3}\}$.
	Since the crane is minimally underactuated, contracting the Euler--Lagrange equations with $\Fd^\perp$ yields the single ODE~\eqref{eq:lag:crane_eom_3} satisfied by every feasible trajectory.
	After applying the coordinate transformation
	\begin{equation*}\label{eq:lag:crane_qbar}
		\bar q^1 = \varphi^1(q), \qquad \bar q^2 = \varphi^2(q), \qquad \bar q^3 = q^3 ,
	\end{equation*}
	which is regular wherever the rope hangs below the horizontal, since its Jacobian determinant is given by $R_{\mathrm{D}}\cos(q^3)$, the ODE~\eqref{eq:lag:crane_eom_3} reads
	\begin{equation}\label{eq:lag:crane_single_ODE_qbar}
		-\cos(\bar q^3)\,\ddot{\bar q}^1 - \sin(\bar q^3)\,\ddot{\bar q}^2 + g\sin(\bar q^3) = 0 .
	\end{equation}
	Clearly, \eqref{eq:lag:crane_single_ODE_qbar} is of the form~\eqref{eq:lag:proof_lemma_eq_for_qb}, with the coefficient functions $\kappa_1 = -\cos(\bar q^3)$ and $\kappa_2 = -\sin(\bar q^3)$, the potential term $\mu = g\sin(\bar q^3)$, and vanishing coefficients $\lambda_{j\sigma} = 0$ of the quadratic velocity terms.
	The derivative of the left-hand side of~\eqref{eq:lag:crane_single_ODE_qbar} with respect to $\bar q^3$ equals $g$ at an equilibrium point, so that~\eqref{eq:lag:crane_single_ODE_qbar} determines $\bar q^3$ locally as a function of $(y, y_{[2]})$.
	Evaluated at an equilibrium point $y_{\mathrm{s}}$, the Jacobian matrix of the flat parameterization~\eqref{eq:lag:crane_Fx} of the state variables $(q,v)$ reads
	\begin{equation}\label{eq:lag:crane_jacobian_ys}
		\partial_{y_{[0,3]}}
		\begin{pmatrix} F_q \\ F_v \end{pmatrix}
		\bigg|_{y_{\mathrm{s}}}
		=
		\left(
		\begin{array}{cc:cc:cc:cc}
			1 & 0             & 0 & 0             & \frac{y^2_{\mathrm{s}}}{g} & 0 & 0 & 0 \\
			0 & \frac{1}{R_{\mathrm{D}}} & 0 & 0             & 0 & 0 & 0 & 0 \\
			0 & 0             & 0 & 0             & \frac{1}{g} & 0 & 0 & 0 \\
			0 & 0             & 1 & 0             & 0 & 0 & \frac{y^2_{\mathrm{s}}}{g} & 0 \\
			0 & 0             & 0 & \frac{1}{R_{\mathrm{D}}} & 0 & 0 & 0 & 0 \\
			0 & 0             & 0 & 0             & 0 & 0 & \frac{1}{g} & 0
		\end{array}
		\right) ,
	\end{equation}
	which is exactly of the form~\eqref{eq:lag:clcs_jacobian_ys} established in \Cref{lem:lag:jacobian_ys}, with the submatrices
	\begin{equation*}\label{eq:lag:crane_submatrices}
		\partial_{y} F_q \big|_{y_{\mathrm{s}}} =
		\begin{pmatrix}
			1 & 0 \\ 0 & \frac{1}{R_{\mathrm{D}}} \\ 0 & 0
		\end{pmatrix}
		\quad \text{ and } \quad
		\partial_{y_{[2]}} F_q \big|_{y_{\mathrm{s}}} =
		\begin{pmatrix}
			\frac{y^2_{\mathrm{s}}}{g} & 0 \\ 0 & 0 \\ \frac{1}{g} & 0
		\end{pmatrix}
	\end{equation*}
	of rank $p-1 = 2$ and rank $1$, in accordance with~\eqref{eq:lag:clcs_jacobian_ys_rank_a} and~\eqref{eq:lag:clcs_jacobian_ys_rank_b}.
\end{exmpl}

\subsection{Exact Linearization}
\label{sec:lag:el_tt_clcs:el}

In the following we consider cLCS with $m = p-1$ control inputs and a configuration-flat output. 
We demonstrate how all integrator-chain lengths $A = (a^1, \ldots, a^{p-1})$, to which the system can be transformed by a quasi-static feedback
\begin{equation}
	\label{eq:lag:clcs_fb}
	u = \Phi_u(q, v, w_{[0,R-A]})
\end{equation}
of the classical state $(q,v)$, can be systematically determined, while ensuring that the feedback law remains regular in a neighborhood of equilibrium points.

\begin{theorem}\label{thm:lag:el_clcs}
	Consider a cLCS~\eqref{eq:lag:clcs} with $m = p-1$ control inputs and a configuration-flat output~\eqref{eq:lag:clcs_config_flat_output}.
	A linearizing quasi-static feedback~\eqref{eq:lag:clcs_fb} that is regular around an equilibrium point $y_{\mathrm{s}}$ exists if and only if
	\begin{equation}
		\label{eq:lag:clcs_cond}
		\Rk{\partial_{y_{[2]}} F_q \big|_{y_{\mathrm{s}}} } = 1.
	\end{equation}
	The closed-loop system then exhibits the input--output behavior of $p-1$ integrator chains $y_{[A]} = w$, where the chain lengths $A = (a^1, \ldots, a^{p-1})$ can only take the form
	\begin{equation}
		\label{eq:lag:clcs_chain_lengths}
		a^j =
		\begin{cases}
			4 & \text{for } j = j_4, \\
			2 & \text{for all other } j,
		\end{cases}
	\end{equation}
	with any index $j_4 \in \{1,\ldots,p-1\}$ such that $\partial_{y^{j_4}_{[2]}} F_q \big|_{y_{\mathrm{s}}} \neq 0$.
\end{theorem}
The exactly linearized system thus consists of $p-1$ integrator chains, exactly one of which has length four while all others have length two, so that the total length $|A| = 2p$ matches the dimension of the classical state.
The following proof simultaneously provides a systematic procedure for determining these integrator-chain lengths.

\begin{proof}
	Before we prove each direction of \Cref{thm:lag:el_clcs}, let us recall direct implications of the setting of \Cref{thm:lag:el_clcs}.
	Given \Cref{prop:lag:para:mucls}, the multi-index $R$ of the flat parameterization satisfies $2 \leq R \leq 4$, and with \Cref{thm:el:end_fb_of_x}, one can show that $A \leq R$ holds for any multi-index $A$ associated with a linearizing feedback~\eqref{eq:lag:clcs_fb}.
	Consequently, 
	\begin{equation}
		\label{eq:lag:clcs_jacobian_A_ys}
		\left.\partial_{y_{[0,A-1]}}\begin{pmatrix} F_q \\ F_v \end{pmatrix}\right|_{y_{\mathrm{s}}}
	\end{equation}
	is a submatrix of~\eqref{eq:lag:clcs_jacobian_ys}.
	
	We first show that the condition~\eqref{eq:lag:clcs_cond} is necessary for the existence of a linearizing feedback of the form~\eqref{eq:lag:clcs_fb}. 
	Subsequently, we prove its sufficiency and show that the associated lengths of integrator chains are of the form~\eqref{eq:lag:clcs_chain_lengths}.
	
	\textit{Necessity.}~Assume that a linearizing quasi-static feedback law~\eqref{eq:lag:clcs_fb} exists that is regular around the equilibrium point $y_{\mathrm{s}}$.
	Then $(q,v)$ remains a state with respect to the new input $w$ in a neighborhood of the equilibrium point, according to the notion introduced in \Cref{sec:exactLinearization:statesInputs}.
	Consequently, the differentials~\eqref{eq:lag:clcs_differentials_A} are linearly independent in a neighborhood around $y_{\mathrm{s}}$.
	\Cref{prop:lag:rank_clcs} then implies that the Jacobian matrix~\eqref{eq:lag:clcs_jacobian_A_ys} is regular.
	If condition~\eqref{eq:lag:clcs_cond} were violated, \ie $\Rk{\partial_{y_{[2]}}F_q|_{y_{\mathrm{s}}}} = 0$, then by \Cref{lem:lag:jacobian_ys} the Jacobian matrix~\eqref{eq:lag:clcs_jacobian_ys} would contain at most $2(p-1)$ linearly independent columns, and no regular $2p \times 2p$ submatrix~\eqref{eq:lag:clcs_jacobian_A_ys} would exist.
	Hence, condition~\eqref{eq:lag:clcs_cond} is necessary.
	
	\textit{Sufficiency.}~Let us first discuss the relations between Jacobian matrices of the flat parameterizations of coordinates under a regular state transformation of the form~\eqref{eq:lag:state_transformation}. 
	The rows of the Jacobian matrices $\pad{y_{[0,3]}}F_{q}$ and $\pad{y_{[0,3]}}F_{v}$ of the original coordinates are linear combinations of the rows of the respective Jacobian matrices $\pad{y_{[0,3]}}F_{\bar q}$ and $\pad{y_{[0,3]}}F_{\bar v}$ of the transformed coordinates.
	With \Cref{lem:lag:jacobian_ys}, the associated Jacobian of the transformed coordinates~\eqref{eq:lag:state_transformation} takes the form
	\begin{equation*}
		\label{eq:lag:clcs_jacobian_transformed_ys}
		\begin{aligned}
			\left.
			\partial_{y_{[0,3]}} 
			\begin{pmatrix}
				F_{\bar q} \\ F_{\bar v}
			\end{pmatrix}\right|_{y_{\mathrm{s}}} = 
			\left( \begin{array}{cccc}
				I_{p-1} & 0 & 0 & 0 \\
				\partial_{y}F^p_{\bar q}|_{y_{\mathrm{s}}} & 0 & \partial_{y_{[2]}}F^p_{\bar q}|_{y_{\mathrm{s}}} & 0 \\
				0 & I_{p-1} & 0 & 0 \\
				0 & \partial_{y}F^p_{\bar q}|_{y_{\mathrm{s}}} & 0 & \partial_{y_{[2]}}F^p_{\bar q}|_{y_{\mathrm{s}}} \\
			\end{array} \right),
		\end{aligned}
	\end{equation*}
	with the $(p-1)\times(p-1)$-identity matrix $I_{p-1}$.
	From now on, assume that condition~\eqref{eq:lag:clcs_cond} holds, \ie there exists at least one nonzero column $\partial_{y^j_{[2]}} F_q|_{y_{\mathrm{s}}}$ of the submatrix $\partial_{y_{[2]}} F_{q}|_{y_{\mathrm{s}}}$.
	Since the submatrix $\partial_{y_{[2]}} F_{\bar{q}}|_{y_{\mathrm{s}}}$ has its only nonzero entries in the row complementing the identity block of $\partial_y F_{\bar{q}}|_{y_{\mathrm{s}}}$, any $\partial_{y^j_{[2]}} F_q|_{y_{\mathrm{s}}}\neq 0$ satisfies
	\begin{equation*}
		\Rk{ \begin{matrix}
				\partial_y F_q|_{y_{\mathrm{s}}} & \partial_{y^j_{[2]}} F_q|_{y_{\mathrm{s}}}
		\end{matrix} } = p.
	\end{equation*}
	Given that~\eqref{eq:lag:clcs_jacobian_A_ys} is a submatrix of~\eqref{eq:lag:clcs_jacobian_ys}, we can select $2p$ columns of~\eqref{eq:lag:clcs_jacobian_ys} such that we obtain the regular $2p \times 2p$ submatrix
	\begin{equation*}
		\label{eq:lag:clcs_jacobian_A_ys_reg}
		\left.\partial_{y_{[0,A-1]}}\begin{pmatrix} F_q \\ F_v \end{pmatrix}\right|_{y_{\mathrm{s}}}
		=
		\left(
		\begin{array}{cccc}
			\partial_y F_q|_{y_{\mathrm{s}}} & 0 & \partial_{y^j_{[2]}} F_q|_{y_{\mathrm{s}}} & 0 \\
			0 & \partial_y F_q|_{y_{\mathrm{s}}} & 0 & \partial_{y^j_{[2]}} F_q|_{y_{\mathrm{s}}}
		\end{array}
		\right),
	\end{equation*}
	with the associated multi-index $A$ precisely of the form~\eqref{eq:lag:clcs_chain_lengths}.
	In other words, an admissible multi-index $A$ has been found by systematically choosing columns of a Jacobian matrix that correspond to consecutive time derivatives of flat-output components. 
	
	Once the admissible chain lengths are known, the construction of a linearizing feedback law is straightforward.
	To obtain a linearizing feedback law of the form~\eqref{eq:lag:clcs_fb}, we first substitute $y_{[A, R-1]} = w_{[0, R-A-1]}$ into the flat parameterization of the classical state $(q, v)$, and obtain
	\begin{equation*}
		\begin{pmatrix} q \\ v \end{pmatrix}
		=
		\begin{pmatrix}
			F_q(y_{[0,A-1]}, w_{[0,R-A-2]}) \\
			F_v(y_{[0,A-1]}, w_{[0,R-A-1]})
		\end{pmatrix}.
	\end{equation*}
	This equation can be solved for
	\begin{equation}
		\label{eq:lag:clcs_chi}
		y_{[0,A-1]} = \hat{\varphi}_{[0,A-1]}(q, v, w_{[0,R-A-1]}).
	\end{equation}
	By the implicit function theorem, this is always possible at least locally around an equilibrium point $y_{\mathrm{s}}$, since the multi-index $A$ has been chosen such that the Jacobian matrix~\eqref{eq:lag:clcs_jacobian_A_ys} is regular at $y_{\mathrm{s}}$.
	Substituting~\eqref{eq:lag:clcs_chi} together with $y_{[A, R]} = w_{[0, R-A]}$ into the flat parameterization~\eqref{eq:lag:clcs_flat_param_u} of the input $u$ finally yields the linearizing quasi-static feedback law
	\begin{equation*}
		u = F_u(\hat{\varphi}_{[0,A-1]}(q, v, w_{[0,R-A-1]}), w_{[0,R-A]})
	\end{equation*}
	of the classical state $(q,v)$, which is of the desired form~\eqref{eq:lag:clcs_fb}.
\end{proof}

\subsection{Tracking Control}
\label{sec:lag:el_tt_clcs:tt}
Based on the exact linearization established in \Cref{thm:lag:el_clcs}, we now design a trajectory tracking control law for minimally underactuated configuration-flat cLCS.
The design follows the general procedure of \Cref{sec:exactLinearization:quasistaticFeedbackClassic_tt}, which the configuration-flat structure simplifies considerably.
Throughout this subsection, we assume, after renumbering the components of the flat output if necessary, that the integrator chains established by \Cref{thm:lag:el_clcs} are given by
\begin{equation*}\label{eq:lag:clcs_tt_chains}
	y^1_{[4]} = w^1, \qquad y^j_{[2]} = w^j, \quad j = 2, \ldots, p-1,
\end{equation*}
with the associated multi-index $A = (4, 2, \ldots, 2)$ and $r^1 = 4$.
For a reference trajectory $y^{\mathrm{d}}(t)$ with $y^{j,\mathrm{d}} \in \mathcal{C}^{r^j}$, the control law
\begin{equation}\label{eq:lag:clcs_tt_law}
	w^j = y^{j,\mathrm{d}}_{[a^j]} - \sum_{\beta=0}^{a^j-1} \alpha^{j,\beta} \big( y^j_{[\beta]} - y^{j,\mathrm{d}}_{[\beta]} \big), \qquad j = 1, \ldots, p-1,
\end{equation}
yields the decoupled linear tracking error dynamics $e^j_{[a^j]} + \sum_{\beta=0}^{a^j-1} \alpha^{j,\beta} e^j_{[\beta]} = 0$ for the tracking errors $e^j = y^j - y^{j,\mathrm{d}}$, which are rendered asymptotically stable by choosing the coefficients $\alpha^{j,\beta} \in \mathbb{R}$ such that the associated characteristic polynomials are Hurwitz.
The linearizing feedback law~\eqref{eq:lag:clcs_fb} requires the time derivatives $w_{[0,R-A]}$ of the new input.
For the practical implementation, it therefore remains to express the control law~\eqref{eq:lag:clcs_tt_law} and its required time derivatives in terms of the classical state $(q,v)$ and the reference trajectory.

For a configuration-flat output, the components $y^j = \varphi^j(q)$ and their first-order time derivatives $y^j_{[1]} = \varphi^j_{[1]}(q,v)$ are functions of the classical state for every $j = 1, \ldots, p-1$.
For the integrator chains of length two, the control law~\eqref{eq:lag:clcs_tt_law} is of the form
\begin{equation}\label{eq:lag:clcs_tt_w2}
	w^j = y^{j,\mathrm{d}}_{[2]} - \alpha^{j,1} \big( \varphi^j_{[1]}(q,v) - y^{j,\mathrm{d}}_{[1]} \big) - \alpha^{j,0} \big( \varphi^j(q) - y^{j,\mathrm{d}} \big), \qquad j = 2, \ldots, p-1,
\end{equation}
depending on the classical state and the reference trajectory only.
Given $R\leq 4$, the time derivatives of~\eqref{eq:lag:clcs_tt_w2} required by the feedback law~\eqref{eq:lag:clcs_fb} are given by
\begin{equation}\label{eq:lag:clcs_tt_w2_derivatives}
	\begin{aligned}
		w^j_{[1]} & = y^{j,\mathrm{d}}_{[3]} - \alpha^{j,1} \big( w^j - y^{j,\mathrm{d}}_{[2]} \big) - \alpha^{j,0} \big( \varphi^j_{[1]}(q,v) - y^{j,\mathrm{d}}_{[1]} \big), \\
		w^j_{[2]} & = y^{j,\mathrm{d}}_{[4]} - \alpha^{j,1} \big( w^j_{[1]} - y^{j,\mathrm{d}}_{[3]} \big) - \alpha^{j,0} \big( w^j - y^{j,\mathrm{d}}_{[2]} \big),
	\end{aligned}
\end{equation}
with $j = 2, \ldots, p-1$.
Solving it from top to bottom expresses the derivatives $w^j_{[0,r^j-2]}$, \mbox{$j = 2, \ldots, p-1$}, as functions of the classical state $(q,v)$ and the derivatives of the reference trajectory.

Given~\eqref{eq:lag:clcs_chi} and the fact that $w^1_{[0,r^1-a^1-1]}$ is empty, the control law~\eqref{eq:lag:clcs_tt_law} for the integrator chain of length four is of the form
\begin{equation}\label{eq:lag:clcs_tt_w4}
	\begin{aligned}
		w^1 & = y^{1,\mathrm{d}}_{[4]} 
		- \alpha^{1,0} \big( \hat{\varphi}^1(q) - y^{1,\mathrm{d}} \big) 
		- \alpha^{1,1} \big(\hat{\varphi}^1_{[1]}(q,v) - y^{1,\mathrm{d}}_{[1]} \big) \\
		& \hspace{3em} - \alpha^{1,2} \big( \hat{\varphi}^1_{[2]}(q,v, w^2,\ldots, w^{p-1}) - y^{1,\mathrm{d}}_{[2]} \big)
		- \alpha^{1,3} \big(\hat{\varphi}^1_{[3]}(q,v, w^2_{[0,1]},\ldots, w^{p-1}_{[0,1]}) - y^{1,\mathrm{d}}_{[3]} \big).
	\end{aligned}
\end{equation}
By substituting the solution from~\eqref{eq:lag:clcs_tt_w2} and~\eqref{eq:lag:clcs_tt_w2_derivatives} into~\eqref{eq:lag:clcs_tt_w4}, all time derivatives $w_{[0,R-A]}$ required by the linearizing feedback law~\eqref{eq:lag:clcs_fb} take the form $w_{[0,R-A]} = \Lambda_w(q, v, y^{\mathrm{d}}_{[0,R]})$.
Substituting them into~\eqref{eq:lag:clcs_fb} yields the tracking control law
\begin{equation}\label{eq:lag:clcs_tt_law_final}
	u = \Lambda_u(q, v, y^{\mathrm{d}}_{[0,R]}),
\end{equation}
which requires the classical state $(q,v)$ and the reference trajectory only.
The resulting tracking error dynamics consist of one chain of order four and $p-2$ chains of order two, so their total order $|A| = 2p$ coincides with the dimension of the classical state.
Since the feedback law~\eqref{eq:lag:clcs_fb} and the relation~\eqref{eq:lag:clcs_chi} are regular around equilibrium points, the tracking control law~\eqref{eq:lag:clcs_tt_law_final} is well defined around equilibria and in particular enables rest-to-rest transitions.

%% file: MainMatter/05_Lagrangian/03_Lagrangian_exactLinearization_glcs.tex
\section{Exact Linearization and Trajectory Tracking of gLCS}
\label{sec:lag:el_tt_glcs}
This section is devoted to the exact linearization and the trajectory tracking control design of minimally underactuated configuration-flat gLCS.
Similar to the classical case, we aim to construct a regular Jacobian matrix of the flat parameterization \eqref{eq:lag:glcs_flat_param_q}--\eqref{eq:lag:glcs_flat_param_v}.
The choice of linearly independent columns then determines which time derivatives of the corresponding flat output can be introduced as new inputs by a quasi-static feedback of the generalized state $(\tilde{q}, \tilde{v})$.
Imposing the additional requirement that the constructed Jacobian matrix is regular at equilibrium points ensures that the associated linearizing feedback law exhibits no singularities at these equilibria, which in turn allows the system to be transferred from one equilibrium point to another via a trajectory tracking controller based on the linear input--output behavior of the feedback-modified system.

\subsection{Preliminaries}

This subsection shows two preliminary results for gLCS.
The first result is a rank condition on the Jacobian matrix of the flat parameterization to verify which time derivatives of a flat output can be introduced as a new input by a quasi-static feedback of the generalized state $(\tilde{q}, \tilde{v})$.
The second result shows that the Jacobian matrix of the flat parameterization of the generalized state exhibits a specific structure when evaluated at equilibrium points.

\textbf{A rank condition.}~In the following, we transfer \Cref{thm:el:end_fb_of_generalized_x} to gLCS~\eqref{eq:lag:glcs} and reformulate the condition that the differentials $\dif\tilde{q}$, $\dif\tilde{v}$, $\dif\varphi_{[\tilde{A},\tilde{R}-1]}$ must be linearly independent.
\begin{proposition}\label{prop:lag:rank_glcs}
	Consider a gLCS~\eqref{eq:lag:glcs} with a flat output $y = \varphi(\tilde{q},\tilde{v},\tilde{u}_{[0,\tilde{\nu}]})$ as well as the corresponding flat parameterization~\eqref{eq:lag:glcs_flat_param}.
	An $m$-tuple of time derivatives $y_{[\tilde{A}]} = \varphi_{[\tilde{A}]}(\tilde{q},\tilde{v},\tilde{u}_{[0,\tilde{\nu}+\tilde{a}]})$ of this flat output with a multi-index $\tilde{A} \leq \tilde{R}$ satisfying $|\tilde{A}| = 2(p-k)$ and $\tilde{a} = \max(\tilde{A})$ can be introduced as a new input $\tilde{w}$ by a quasi-static feedback law of the generalized state $(\tilde{q},\tilde{v})$, \ie by a feedback law of the form $\tilde{u} = \Phi_{\tilde{u}}(\tilde{q},\tilde{v},\tilde{w}_{[0,\gamma_{\tilde{w}}]})$ with some finite integer $\gamma_{\tilde{w}} \geq 0$, if and only if the $2(p-k) \times 2(p-k)$ Jacobian matrix
	\begin{equation*}
		\label{eq:lag:glcs_jacobian_A}
		\partial_{y_{[0,\tilde{A}-1]}}
		\begin{pmatrix}
			F_{\tilde{q}} \\ F_{\tilde{v}}
		\end{pmatrix}
	\end{equation*}
	is regular.
\end{proposition}

\begin{proof}
	The proof is conducted analogously to the proof of \Cref{prop:lag:rank_clcs}, with $(q,v)$, $A$, $R$, and $2p$ replaced by $(\tilde{q},\tilde{v})$, $\tilde{A}$, $\tilde{R}$, and $2(p-k)$, respectively.
	For an entry $\tilde{a}^j = 0$, the corresponding component $y^j$ does not contribute to the truncated one-forms, in accordance with the fact that $y^j$ does not occur in $y_{[0,\tilde{A}-1]}$.
\end{proof}

\textbf{The Jacobian matrix at equilibrium points.}~Since the generalized state $(\tilde{q}, \tilde{v})$ consists of a subset of the classical state variables, the structural properties of the Jacobian matrix at equilibrium points carry over from the classical case, as the following lemma shows.
\begin{lemma}
	\label{lem:lag:glcs_jacobian_ys}
	Consider a gLCS~\eqref{eq:lag:glcs} with $m = p-1$ control inputs and a configuration-flat output~\eqref{eq:lag:glcs_config_flat_output}.
	The Jacobian matrix
	\begin{equation*}
		\label{eq:lag:glcs_jacobian}
		\begin{aligned}
			\partial_{y_{[0,3]}} 
			\begin{pmatrix}
				F_{\tilde{q}} \\ F_{\tilde{v}}
			\end{pmatrix} = 
			\left( \begin{array}{cccc}
				\partial_{y}F_{\tilde{q}}	& \partial_{y_{[1]}}F_{\tilde{q}} 	& \partial_{y_{[2]}}F_{\tilde{q}} 	& \partial_{y_{[3]}}F_{\tilde{q}} \\
				\partial_{y}F_{\tilde{v}}	& \partial_{y_{[1]}}F_{\tilde{v}} 	& \partial_{y_{[2]}}F_{\tilde{v}} 	& \partial_{y_{[3]}}F_{\tilde{v}} 
			\end{array} \right)
		\end{aligned}
	\end{equation*}
	of the flat parameterization~\eqref{eq:lag:glcs_flat_param_q}--\eqref{eq:lag:glcs_flat_param_v} of the generalized state variables $(\tilde{q}, \tilde{v})$ takes the form
	\begin{equation}
		\label{eq:lag:glcs_jacobian_ys}
		\begin{aligned}
			\left.
			\partial_{y_{[0,3]}} 
			\begin{pmatrix}
				F_{\tilde{q}} \\ F_{\tilde{v}}
			\end{pmatrix}\right|_{y_{\mathrm{s}}} = 
			\left( \begin{array}{cccc}
				\partial_{y}F_{\tilde{q}}|_{y_{\mathrm{s}}} & 0 & \partial_{y_{[2]}}F_{\tilde{q}}|_{y_{\mathrm{s}}} & 0 \\
				0 & \partial_{y}F_{\tilde{q}}|_{y_{\mathrm{s}}} & 0 & \partial_{y_{[2]}}F_{\tilde{q}}|_{y_{\mathrm{s}}} \\
			\end{array} \right)
		\end{aligned}
	\end{equation}
	when evaluated at equilibrium points, with the sub-matrices $\partial_y F_{\tilde{q}}|_{y_{\mathrm{s}}}$ and $\partial_{y_{[2]}}F_{\tilde{q}}|_{y_{\mathrm{s}}}$ satisfying the relations
	\begin{subequations}\label{eq:lag:glcs_jacobian_ys_rank}
		\begin{align}
			\Rk{\partial_y F_{\tilde{q}}|_{y_{\mathrm{s}}}} &\in \{ p-k-1, p-k \}, \label{eq:lag:glcs_jacobian_ys_rank_a} \\
			\Rk{\partial_{y_{[2]}}F_{\tilde{q}}|_{y_{\mathrm{s}}}} &\leq 1. \label{eq:lag:glcs_jacobian_ys_rank_b}
		\end{align}
	\end{subequations}
\end{lemma}
\begin{proof}
	By the substitutions~\eqref{eq:lag:subs}, the parameterizations $F_{\tilde{q}}$ and $F_{\tilde{v}}$ are obtained from $F_q$ and $F_v$ by omitting the $k$ parameterizations corresponding to $(q^1, \ldots, q^k)$ and $(v^1, \ldots, v^k)$, respectively.
	The block structure~\eqref{eq:lag:glcs_jacobian_ys} thus follows directly from \Cref{lem:lag:jacobian_ys}.
	The $(p-k) \times (p-1)$ matrix $\partial_y F_{\tilde{q}}|_{y_{\mathrm{s}}}$ arises from the $p \times (p-1)$ matrix $\partial_y F_q|_{y_{\mathrm{s}}}$ of full rank $p-1$ by omitting $k$ rows.
	Omitting a single row lowers the rank of a matrix by at most one, so the rank of $\partial_y F_{\tilde{q}}|_{y_{\mathrm{s}}}$ is at least $p-k-1$, and it is at most $p-k$ because the matrix has $p-k$ rows, which proves~\eqref{eq:lag:glcs_jacobian_ys_rank_a}.
	Since omitting rows cannot increase the rank of a matrix, the relation~\eqref{eq:lag:glcs_jacobian_ys_rank_b} follows from~\eqref{eq:lag:clcs_jacobian_ys_rank_b}.
\end{proof}

\begin{exmpl}
	\label{exa:lag:glcs_jacobian_ys}
	We illustrate \Cref{lem:lag:glcs_jacobian_ys} and its proof by means of the gantry crane in generalized state-space representation~\eqref{eq:lag:crane_glcs}.
	Since the generalized state arises from the classical state by omitting $(q^2, v^2)$, the Jacobian matrix of the flat parameterization~\eqref{eq:lag:crane_glcs_Fx} evaluated at an equilibrium point $y_{\mathrm{s}}$ follows from~\eqref{eq:lag:crane_jacobian_ys} by deleting the second and fifth row:
	\begin{equation}\label{eq:lag:glcs_crane_jacobian_ys}
		\partial_{y_{[0,3]}}
		\begin{pmatrix} F_{\tilde q} \\ F_{\tilde v} \end{pmatrix}
		\bigg|_{y_{\mathrm{s}}}
		=
		\left(
		\begin{array}{cc:cc:cc:cc}
			1 & 0             & 0 & 0             & \frac{y^2_{\mathrm{s}}}{g} & 0 & 0 & 0 \\
			0 & 0             & 0 & 0             & \frac{1}{g} & 0 & 0 & 0 \\
			0 & 0             & 1 & 0             & 0 & 0 & \frac{y^2_{\mathrm{s}}}{g} & 0 \\
			0 & 0             & 0 & 0             & 0 & 0 & \frac{1}{g} & 0
		\end{array}
		\right) .
	\end{equation}
	The matrix~\eqref{eq:lag:glcs_crane_jacobian_ys} is exactly of the form~\eqref{eq:lag:glcs_jacobian_ys} established in \Cref{lem:lag:glcs_jacobian_ys}, with the submatrices
	\begin{equation*}\label{eq:lag:crane_glcs_submatrices}
		\partial_{y} F_{\tilde q} \big|_{y_{\mathrm{s}}} =
		\begin{pmatrix} 1 & 0 \\ 0 & 0 \end{pmatrix}
		\quad \text{ and } \quad
		\partial_{y_{[2]}} F_{\tilde q} \big|_{y_{\mathrm{s}}} =
		\begin{pmatrix} \frac{y^2_{\mathrm{s}}}{g} & 0 \\ \frac{1}{g} & 0 \end{pmatrix} ,
	\end{equation*}
	of rank $p-k-1 = 1$ and rank $1$, in accordance with~\eqref{eq:lag:glcs_jacobian_ys_rank_a} and~\eqref{eq:lag:glcs_jacobian_ys_rank_b}.
\end{exmpl}

\subsection{Exact Linearization}
\label{sec:lag:el_tt_glcs:el}
This section is devoted to the systematic determination of the multi-index \mbox{$\tilde{A} = (\tilde{a}^1, \ldots, \tilde{a}^{p-1})$} of the linear input--output behavior $y_{[\tilde{A}]} = \tilde{w}$ of a minimally underactuated configuration-flat gLCS that has been exactly linearized by a quasi-static feedback
\begin{equation}
	\label{eq:lag:phi_utilde}
	\tilde{u} = \Phi_{\tilde{u}}(\tilde{q}, \tilde{v}, \tilde{w}_{[0, \tilde{B}]}),
\end{equation}
of the generalized state $(\tilde{q},\tilde{v})$ that is regular around an equilibrium point $y_{\mathrm{s}}$.\footnote{It will be shown in the sequel that the multi-index $\tilde{B} = (\tilde{b}^1, \ldots, \tilde{b}^{p-1})$ satisfies $\tilde{b}^j = \max(\tilde{r}^j - \tilde{a}^j - 1, \tilde{s}^j - \tilde{a}^j)$.} 

\begin{theorem}
	\label{thm:lag:el_glcs}
	Consider a gLCS \eqref{eq:lag:glcs} with $m = p-1$ control inputs and a configuration-flat output~\eqref{eq:lag:glcs_config_flat_output}. 
	Applying a linearizing quasi-static feedback~\eqref{eq:lag:phi_utilde} that is regular around an equilibrium point $y_{\mathrm{s}}$ results in a linear input--output behavior $y_{[\tilde{A}]} = \tilde{w}$, where the multi-index $\tilde{A}$ can, up to a renumbering of the flat-output components, only take one of the following forms:
	\begin{enumerate}[label=\roman*)]
		\item
		Consider any rearrangement of the flat-output components
		\begin{equation}\label{eq:lag:thm_glcs_arrangement_1}
			y = (\underbrace{y^1, \ldots, y^{p-k}}_{\eqqcolon\overline{y}}, y^{p-k+1}, \ldots, y^{p-1}).
		\end{equation}
		Then there exists a linearizing feedback~\eqref{eq:lag:phi_utilde} that is regular around $y_{\mathrm{s}}$ such that the input--output behavior of the exactly linearized system takes the form $y_{[\tilde{A}]} = \tilde{w}$ with chain lengths $\tilde{A} = (\tilde{a}^1, \ldots, \tilde{a}^{p-1})$ given by
		\begin{equation}
			\label{eq:lag:thm_glcs_A1}
			\tilde{a}^j =
			\begin{cases}
				2 & \text{for every } j \in \{1, \ldots, p-k\}, \\
				0 & \text{for all other } j,
			\end{cases}
		\end{equation}
		if and only if
		\begin{equation}
			\label{eq:lag:thm_glcs_cond1}
			\Rk{\partial_{\overline{y}} F_{\tilde{q}} \big|_{y_{\mathrm{s}}}} = p-k.
		\end{equation}
		\item
		Consider any rearrangement of the flat-output components
		\begin{equation}\label{eq:lag:thm_glcs_arrangement_2}
			y = (\underbrace{y^1, \ldots, y^{p-k-1}}_{\eqqcolon\overline{y}}, y^{p-k}, \ldots, y^{p-1}),
		\end{equation}
		and any index $j_4 \in \{1, \ldots, p-k-1\}$.
		Then there exists a linearizing feedback~\eqref{eq:lag:phi_utilde} that is regular around $y_{\mathrm{s}}$ such that the input--output behavior of the exactly linearized system takes the form $y_{[\tilde{A}]} = \tilde{w}$ with chain lengths $\tilde{A} = (\tilde{a}^1, \ldots, \tilde{a}^{p-1})$ given by
		\begin{equation}
			\label{eq:lag:thm_glcs_A2}
			\tilde{a}^j =
			\begin{cases}
				4 & \text{for } j=j_4 , \\
				2 & \text{for all other } j \in \{1, \ldots, p-k-1\}, \\
				0 & \text{for every } j \in \{p-k, \ldots, p-1\},
			\end{cases}
		\end{equation}
		if and only if 
		\begin{equation}
			\label{eq:lag:thm_glcs_cond2}
			\Rk{
				\begin{matrix}
					\partial_{\overline{y}} F_{\tilde{q}}\big|_{y_{\mathrm{s}}} & \partial_{\overline{y}^{j_4}_{[2]}} F_{\tilde{q}}\big|_{y_{\mathrm{s}}}
				\end{matrix}
				} = p-k.
		\end{equation}
	\end{enumerate}
\end{theorem}
The first possible form thus consists of $p-k$ integrator chains of length 2. 
A chain of length 0 means that there is no integrator between a component of the new input $\tilde{w}$ and the corresponding component of the flat output $y$. 
The second possible form consists of $p-k-1$ integrator chains, exactly one of which has length 4 while all others have length 2. 
These $p-k$ or $p-k-1$ integrator chains correspond to those components of the flat output collected in $\overline{y}$. 
As in \Cref{sec:lag:el_tt_clcs}, the following proof simultaneously serves as a systematic procedure for determining the multi-index $\tilde{A}$.

\begin{proof}
	Let us first recall direct implications of the setting of \Cref{thm:lag:el_glcs}.
	The flat parameterization~\eqref{eq:lag:glcs_flat_param} is obtained directly from~\eqref{eq:lag:clcs_flat_param} by omitting the parameterizations of $(v^1, \ldots, v^k)$ and $(u^1, \ldots, u^k)$.
	Hence, the multi-index $\tilde{R}$ satisfies $\tilde{R} \leq R$.
	Given \Cref{prop:lag:para:mucls}, we thus have $\tilde{R} \leq 4$, and with \Cref{thm:el:end_fb_of_generalized_x}, $\tilde{A} \leq \tilde{R}$ holds for any multi-index $\tilde{A}$ associated with a linearizing feedback~\eqref{eq:lag:phi_utilde}.
	Consequently, the Jacobian matrix
	\begin{equation}
		\label{eq:lag:glcs_jacobian_A_ys}
		\left.\partial_{y_{[0,\tilde{A}-1]}}\begin{pmatrix} F_{\tilde{q}} \\ F_{\tilde{v}} \end{pmatrix}\right|_{y_{\mathrm{s}}}
	\end{equation}
	is a submatrix of~\eqref{eq:lag:glcs_jacobian_ys} for any such multi-index $\tilde{A}$.
	
	Before we prove necessity and sufficiency of each item of \Cref{thm:lag:el_glcs}, we show that~\eqref{eq:lag:thm_glcs_A1} and~\eqref{eq:lag:thm_glcs_A2} are indeed the only possible forms of $\tilde{A}$.
	By \Cref{prop:lag:rank_glcs}, a multi-index $\tilde{A}$ is admissible if and only if the $2(p-k) \times 2(p-k)$ matrix~\eqref{eq:lag:glcs_jacobian_A_ys} is regular, and as shown above,~\eqref{eq:lag:glcs_jacobian_A_ys} is a submatrix of~\eqref{eq:lag:glcs_jacobian_ys}.
	Finding an admissible multi-index $\tilde{A}$ therefore amounts to selecting $2(p-k)$ linearly independent columns of the Jacobian matrix~\eqref{eq:lag:glcs_jacobian_ys} that correspond to consecutive time derivatives of the flat-output components.
	Given the block structure of~\eqref{eq:lag:glcs_jacobian_ys}, in which the two block rows repeat the same submatrices $\partial_y F_{\tilde{q}}|_{y_{\mathrm{s}}}$ and $\partial_{y_{[2]}} F_{\tilde{q}}|_{y_{\mathrm{s}}}$ shifted by one derivative order, selecting these $2(p-k)$ columns is the same as selecting $p-k$ linearly independent columns of
	\begin{equation*}
		\label{eq:lag:glcs_proof_selection}
		\left( \begin{array}{cc}
			\partial_y F_{\tilde{q}}|_{y_{\mathrm{s}}} & \partial_{y_{[2]}} F_{\tilde{q}}|_{y_{\mathrm{s}}}
		\end{array} \right),
	\end{equation*}
	each selected column contributing a chain length of two or four to the corresponding flat-output component.
	Because of~\eqref{eq:lag:glcs_jacobian_ys_rank_b}, any two columns of $\partial_{y_{[2]}} F_{\tilde{q}}|_{y_{\mathrm{s}}}$ are linearly dependent, so at most one column can be selected from $\partial_{y_{[2]}} F_{\tilde{q}}|_{y_{\mathrm{s}}}$, and we obtain exactly two cases.
	
	\noindent In the first case, all $p-k$ columns are selected from $\partial_y F_{\tilde{q}}|_{y_{\mathrm{s}}}$, which requires~\eqref{eq:lag:thm_glcs_cond1}.
	Collecting the corresponding $p-k$ components of the flat output in $\overline{y}$, we obtain the regular matrix
	\begin{equation}
		\label{eq:lag:glcs_jacobian_A_ys_reg_1}
		\left.\partial_{y_{[0,\tilde{A}-1]}}\begin{pmatrix} F_{\tilde{q}} \\ F_{\tilde{v}} \end{pmatrix}\right|_{y_{\mathrm{s}}}
		=
		\left(
		\begin{array}{cc}
			\partial_{\overline{y}} F_{\tilde{q}}|_{y_{\mathrm{s}}} & 0 \\
			0 & \partial_{\overline{y}} F_{\tilde{q}}|_{y_{\mathrm{s}}}
		\end{array}
		\right),
	\end{equation}
	with a multi-index $\tilde{A}$ of the form~\eqref{eq:lag:thm_glcs_A1}.
	
	\noindent In the second case, $p-k-1$ columns are selected from $\partial_y F_{\tilde{q}}|_{y_{\mathrm{s}}}$.
	The corresponding $p-k-1$ components of the flat output are then collected in $\overline{y}$.
	To construct a regular matrix of the form~\eqref{eq:lag:glcs_jacobian_A_ys}, there must exist one column $\partial_{\overline{y}^{j_4}_{[2]}} F_{\tilde{q}}|_{y_{\mathrm{s}}}$ from $\partial_{y_{[2]}} F_{\tilde{q}}|_{y_{\mathrm{s}}}$ such that~\eqref{eq:lag:thm_glcs_cond2}.
	Consequently, we obtain the regular matrix
	\begin{equation}
		\label{eq:lag:glcs_jacobian_A_ys_reg_2}
		\left.\partial_{y_{[0,\tilde{A}-1]}}\begin{pmatrix} F_{\tilde{q}} \\ F_{\tilde{v}} \end{pmatrix}\right|_{y_{\mathrm{s}}}
		=
		\left(
		\begin{array}{cccc}
			\partial_{\overline{y}} F_{\tilde{q}}|_{y_{\mathrm{s}}} & 0 & \partial_{\overline{y}^{j_4}_{[2]}} F_{\tilde{q}}|_{y_{\mathrm{s}}} & 0 \\
			0 & \partial_{\overline{y}} F_{\tilde{q}}|_{y_{\mathrm{s}}} & 0 & \partial_{\overline{y}^{j_4}_{[2]}} F_{\tilde{q}}|_{y_{\mathrm{s}}}
		\end{array}
		\right),
	\end{equation}
	with a multi-index $\tilde{A}$ of the form~\eqref{eq:lag:thm_glcs_A2}.
	Selecting fewer than $p-k-1$ columns from $\partial_y F_{\tilde{q}}|_{y_{\mathrm{s}}}$ cannot yield a regular matrix, since by~\eqref{eq:lag:glcs_jacobian_ys_rank_b} the remaining columns would have to be selected from $\partial_{y_{[2]}} F_{\tilde{q}}|_{y_{\mathrm{s}}}$, which contributes at most one linearly independent column.
	Up to a renumbering of the flat-output components, the forms~\eqref{eq:lag:thm_glcs_A1} and~\eqref{eq:lag:thm_glcs_A2} are therefore the only possible ones.
	
	\textit{Necessity of i).}~Assume that a linearizing feedback~\eqref{eq:lag:phi_utilde} exists that is regular around $y_{\mathrm{s}}$, with a multi-index $\tilde{A}$ of the form~\eqref{eq:lag:thm_glcs_A1} for the prescribed arrangement~\eqref{eq:lag:thm_glcs_arrangement_1}.
	The associated selection is the first case above, where regularity of the matrix~\eqref{eq:lag:glcs_jacobian_A_ys_reg_1} implies condition~\eqref{eq:lag:thm_glcs_cond1}.
	
	\textit{Necessity of ii).}~Assume that a linearizing feedback~\eqref{eq:lag:phi_utilde} exists that is regular around $y_{\mathrm{s}}$, with a multi-index $\tilde{A}$ of the form~\eqref{eq:lag:thm_glcs_A2} for the prescribed arrangement~\eqref{eq:lag:thm_glcs_arrangement_2} and index $j_4$.
	The associated selection is the second case above, where regularity of the matrix~\eqref{eq:lag:glcs_jacobian_A_ys_reg_2} implies condition~\eqref{eq:lag:thm_glcs_cond2}.
	
	\textit{Sufficiency of i).}~Assume that condition~\eqref{eq:lag:thm_glcs_cond1} holds for the given arrangement~\eqref{eq:lag:thm_glcs_arrangement_1}.
	Hence, there exists a regular matrix of the form~\eqref{eq:lag:glcs_jacobian_A_ys_reg_1} with an admissible multi-index of the form~\eqref{eq:lag:thm_glcs_A1}. 
	The proof is completed in the paragraph \textit{Continuation of sufficiency of i) and ii)} below.
	
	\textit{Sufficiency of ii).}~Assume that condition~\eqref{eq:lag:thm_glcs_cond2} holds for the given arrangement~\eqref{eq:lag:thm_glcs_arrangement_2} and a given index $j_4$.
	Hence, there exists a regular matrix of the form~\eqref{eq:lag:glcs_jacobian_A_ys_reg_2} with an admissible multi-index of the form~\eqref{eq:lag:thm_glcs_A2}. 
	The proof is completed in the paragraph \textit{Continuation of sufficiency of i) and ii)} below.

	\textit{Continuation of sufficiency of i) and ii).}~As in the classical case, we complete the sufficiency part with the construction of a linearizing feedback law for generalized systems.
	Having determined an admissible multi-index $\tilde{A}$, we first substitute $y_{[\tilde{A}, \tilde{R}-1]} = \tilde{w}_{[0, \tilde{R}-\tilde{A}-1]}$ into the flat parameterization \eqref{eq:lag:glcs_flat_param_q}--\eqref{eq:lag:glcs_flat_param_v} and obtain
	\begin{equation*}
		\begin{pmatrix} \tilde{q} \\ \tilde{v} \end{pmatrix}
		=
		\begin{pmatrix}
			F_{\tilde{q}}(y_{[0,\tilde{A}-1]}, \tilde{w}_{[0,\tilde{R}-\tilde{A}-2]}) \\
			F_{\tilde{v}}(y_{[0,\tilde{A}-1]}, \tilde{w}_{[0,\tilde{R}-\tilde{A}-1]})
		\end{pmatrix}.
	\end{equation*}
	Solving this equation for
	\begin{equation}
		\label{eq:lag:gen:chi}
		y_{[0,\tilde{A}-1]} = \hat{\varphi}_{[0,\tilde{A}-1]}(\tilde{q}, \tilde{v}, \tilde{w}_{[0,\tilde{R}-\tilde{A}-1]})
	\end{equation}
	is always possible at least locally around an equilibrium $y_{\mathrm{s}}$ by the implicit function theorem, since the multi-index $\tilde{A}$ has been chosen such that the Jacobian matrix \eqref{eq:lag:glcs_jacobian_A_ys} is regular at $y_{\mathrm{s}}$. Substituting \eqref{eq:lag:gen:chi} together with $y_{[\tilde{A}, \tilde{S}]} = \tilde{w}_{[0, \tilde{S}-\tilde{A}]}$ into the flat parameterization \eqref{eq:lag:glcs_flat_param_u} of the input $\tilde{u}$ finally yields the quasi-static linearizing feedback law
	\begin{equation*}
		\tilde{u} = F_{\tilde{u}}(\hat{\varphi}_{[0,\tilde{A}-1]}(\tilde{q}, \tilde{v}, \tilde{w}_{[0,\tilde{R}-\tilde{A}-1]}), \tilde{w}_{[0,\tilde{S}-\tilde{A}]})
	\end{equation*}
	of the generalized state $(\tilde{q}, \tilde{v})$, which is exactly of the form~\eqref{eq:lag:phi_utilde} with $\tilde{B} = (\tilde{b}^1,\ldots,\tilde{b}^{p-1})$, $\tilde{b}^j=\max(\tilde{r}^j - \tilde{a}^j - 1, \tilde{s}^j-\tilde{a}^j)$ for $1\leq j \leq p-1$.
\end{proof}

\subsection{Trajectory Tracking}
\label{sec:lag:el_tt_glcs:tt}
This section presents flatness-based trajectory tracking control design for minimally underactuated configuration-flat gLCS.
Throughout this subsection, we consider a given arrangement of the flat-output components together with an admissible multi-index $\tilde{A}$ of one of the two forms~\eqref{eq:lag:thm_glcs_A1} and~\eqref{eq:lag:thm_glcs_A2}, and we recall that $\overline{y}$ collects the components with $\tilde{a}^j \geq 2$.
The construction of the control law via linear methods is based on the input--output behavior $y_{[\tilde{A}]}=\tilde{w}$ obtained by applying the linearizing feedback \mbox{$\tilde{u} = \Phi_{\tilde{u}}(\tilde{q},\tilde{v},\tilde{w}_{[0,\tilde{B}]})$}, where $\tilde{b}^j=\max(\tilde{r}^j - \tilde{a}^j - 1, \tilde{s}^j-\tilde{a}^j)$ for $1\leq j \leq p-1$.
For a sufficiently differentiable reference trajectory $y^{\mathrm{d}}(t)$, the control law
\begin{equation}\label{eq:lag:glcs_tt_law}
	\tilde{w}^j = y^{j,\mathrm{d}}_{[\tilde{a}^j]} - \sum_{\beta=0}^{\tilde{a}^j-1} \alpha^{j,\beta} \big( y^j_{[\beta]} - y^{j,\mathrm{d}}_{[\beta]} \big), \qquad j = 1, \ldots, p-1,
\end{equation}
yields the decoupled linear tracking error dynamics $e^j_{[\tilde{a}^j]} + \sum_{\beta=0}^{\tilde{a}^j-1} \alpha^{j,\beta} e^j_{[\beta]} = 0$ for the tracking errors $e^j = y^j - y^{j,\mathrm{d}}$, which are rendered asymptotically stable by choosing the coefficients $\alpha^{j,\beta} \in \mathbb{R}$ such that the associated characteristic polynomials are Hurwitz.
Since the linearizing feedback depends on derivatives of $\tilde{w}$ up to the orders $\tilde{B}$, implementing the tracking controller by solely feeding back the generalized state $(\tilde{q},\tilde{v})$ requires expressing the derivatives $\tilde{w}_{[0,\tilde{B}]}$ in terms of $\tilde{q}$, $\tilde{v}$, and derivatives of the reference trajectory $y^{\mathrm{d}}$.
This is trivial for the input components $\tilde{w}^j$ with $\tilde{a}^j = 0$, \ie{} for those components of the flat output that are not collected in $\overline{y}$.
The exactly linearized system yields the algebraic relation $y^j = \tilde{w}^j$, and~\eqref{eq:lag:glcs_tt_law} reduces to the feedforward control
\begin{equation}\label{eq:lag:glcs_tt_feedforward}
	\tilde{w}^j = y^{j,\mathrm{d}},
\end{equation}
and all time derivatives $\tilde{w}^j_{[1,\tilde{b}^j]} = y^{j,\mathrm{d}}_{[1,\tilde{b}^j]}$ follow directly from the reference trajectory.

For the components collected in $\overline{y}$, the control law~\eqref{eq:lag:glcs_tt_law} involves the time derivatives $y_{[0,\tilde{A}-1]}$ of the flat output.
Substituting~\eqref{eq:lag:gen:chi} into~\eqref{eq:lag:glcs_tt_law} and into its time derivatives up to the orders $\tilde{B}$ required by the linearizing feedback~\eqref{eq:lag:phi_utilde}, and replacing the remaining derivatives $y_{[\tilde{A},\tilde{R}-1]}$ by $\tilde{w}_{[0,\tilde{R}-\tilde{A}-1]}$, results in the system of equations
\begin{equation}\label{eq:lag:glcs_tt_system}
	\begin{aligned}
		\tilde{w}^j_{[k]} = y^{j,\mathrm{d}}_{[\tilde{a}^j+k]}
		& - \sum_{\beta=0}^{\tilde{a}^j-k-1} \alpha^{j,\beta} \big( \hat{\varphi}^j_{[\beta+k]}(\tilde{q}, \tilde{v}, \tilde{w}_{[0,\tilde{R}-\tilde{A}-1]}) - y^{j,\mathrm{d}}_{[\beta+k]} \big) \\
		& - \sum_{\beta=\max(\tilde{a}^j-k,\,0)}^{\tilde{a}^j-1} \alpha^{j,\beta} \big( \tilde{w}^j_{[\beta+k-\tilde{a}^j]} - y^{j,\mathrm{d}}_{[\beta+k]} \big),
		\qquad k = 0, \ldots, \tilde{b}^j,
	\end{aligned}
\end{equation}
for the unknowns $\tilde{w}_{[0,\tilde{B}]}$.

In contrast to the classical case, the system~\eqref{eq:lag:glcs_tt_system} is in general implicit in its unknowns, since the relation~\eqref{eq:lag:gen:chi} depends on the derivatives $\tilde{w}_{[0,\tilde{R}-\tilde{A}-1]}$ themselves.
The admissible multi-indices established by \Cref{thm:lag:el_glcs} confine this implicit dependence to a small number of unknowns.
The derivatives $\tilde{w}^j_{[0,\tilde{r}^j-1]}$ of the components with $\tilde{a}^j = 0$ are known from~\eqref{eq:lag:glcs_tt_feedforward}, and the range $\tilde{w}^{j_4}_{[0,\tilde{r}^{j_4}-5]}$ of the component with $\tilde{a}^{j_4} = 4$ is empty because of $\tilde{R} \leq 4$.
Only the components with $\tilde{a}^j = 2$ therefore contribute the unknowns $\tilde{w}^j_{[0,\tilde{r}^j-3]}$ to the arguments of~\eqref{eq:lag:gen:chi}, and this contribution is empty whenever $\tilde{r}^j \leq 2$.
In particular, if $\tilde{r}^j \leq 2$ holds for every component with $\tilde{a}^j = 2$, then~\eqref{eq:lag:gen:chi} depends on the generalized state and the reference trajectory only.
The system~\eqref{eq:lag:glcs_tt_system} is then triangular with respect to the derivative order $k$ and can be solved from top to bottom, exactly as in the classical case.
Otherwise, the system~\eqref{eq:lag:glcs_tt_system} can be solved locally around the equilibrium point $y_{\mathrm{s}}$ by the implicit function theorem, if its Jacobian matrix with respect to the unknowns $\tilde{w}_{[0,\tilde{B}]}$ is regular there, which has to be verified for the system at hand.

If the system~\eqref{eq:lag:glcs_tt_system} can be solved for the derivatives
\begin{equation*}\label{eq:lag:glcs_tt_system_solved}
	\tilde{w}_{[0,\tilde{B}]} = \Lambda_{\tilde{w}, [0,\tilde{B}]}(\tilde{q}, \tilde{v}, y^{\mathrm{d}}_{[0,\tilde{S}]}),
\end{equation*}
substituting this solution into the linearizing feedback~\eqref{eq:lag:phi_utilde} finally results in the tracking control law
\begin{equation}\label{eq:lag:glcs_tt_law_final}
	\tilde{u} = \Lambda_{\tilde{u}}(\tilde{q}, \tilde{v}, y^{\mathrm{d}}_{[0,\tilde{S}]}),
\end{equation}
which requires the generalized state $(\tilde{q}, \tilde{v})$ and the reference trajectory only.
Provided that~\eqref{eq:lag:glcs_tt_system} is solvable around $y_{\mathrm{s}}$, and since both the feedback~\eqref{eq:lag:phi_utilde} and the relation~\eqref{eq:lag:gen:chi} are regular around equilibrium points, the tracking control law~\eqref{eq:lag:glcs_tt_law_final} is well defined around equilibria and in particular applies to rest-to-rest transitions.

%% file: MainMatter/05_Lagrangian/04_Lagrangian_FBC_gantry_crane.tex
\section{Exact Linearization and Tracking Control of a Gantry Crane }
\label{sec:lag:el_tt_crane}
To support the theoretical results of the previous sections, we use the two-dimensional gantry crane in classical and generalized state-space representation as introduced in \Cref{exa:lag:crane_clcs} and \Cref{exa:lag:crane_glcs}, respectively.
The capabilities of the designed tracking control laws are then illustrated by simulations based on a real-world setup.

\subsection{A Gantry Crane in Classical State-Space Representation:\\Exact Linearization and Tracking Control Design}
\label{sec:lag:el_tt_clcs:gantry}

We continue with the gantry crane in classical state-space representation~\eqref{eq:lag:crane_clcs}.

\textbf{Exact linearization.}~By means of \Cref{thm:lag:el_clcs}, we derive suitable derivatives $y_{[A]} = \varphi_{[A]}$ of the flat output~\eqref{eq:lag:crane_flat_output} that can be introduced as a new input $w$ via a quasi-static feedback of the classical state $(q,v)$ that is regular around an equilibrium point $y_{\mathrm{s}}$.
Next, consider the results of \Cref{exa:lag:crane_jacobian_clcs}.
Given $\Rk{\partial_{y_{[2]}}F_q|_{y_{\mathrm{s}}}} = 1$, a linearizing feedback~\eqref{eq:lag:clcs_fb} that is regular around $y_{\mathrm{s}}$ exists.
Since the second column of $\partial_{y_{[2]}}F_q|_{y_{\mathrm{s}}}$ vanishes, $j_4 = 1$ is the only admissible index, and the derivative orders are uniquely determined as $A = (4,2)$.
Replacing $y^2_{[2,3]}$ with $w^2_{[0,1]}$ in the equations~\eqref{eq:lag:crane_Fx} yields
\begin{equation*}\label{eq:lag:crane_clcs_yAm1}
	\begin{pmatrix} q \\ v \end{pmatrix}
	=
	\begin{pmatrix}
		F_q(y^1, y^1_{[2]}, y^2, w^2) \\
		F_v(y^1_{[1,3]}, y^2_{[0,1]}, w^2_{[0,1]})
	\end{pmatrix},
\end{equation*}
which can be solved locally around an equilibrium point for $y_{[0,A-1]} = (y^1_{[0,3]}, y^2_{[0,1]})$.
Substituting the solution
\begin{equation*}
	y_{[0,A-1]} = \hat{\varphi}_{[0,A-1]}(q, v, w^2_{[0,1]})
\end{equation*}
into the parameterization~\eqref{eq:lag:crane_Fu} of the control input $u$ results in the linearizing quasi-static feedback
\begin{equation*}
	u = \Phi_u(q^2, q^3, v^2, v^3, w^1, w^2_{[0,2]}),
\end{equation*}
of the classical state $(q,v)$, which can be factorized as
\begin{equation}\label{eq:lag:crane_clcs_qustfb}
	u^j = \frac{\bar \Phi^j_u(q^2, q^3, v^2, v^3, w^1, w^2_{[0,2]})}{g-w^2}, \quad j=1,2,
\end{equation}
with smooth functions $\bar\Phi^1_u, \bar\Phi^2_u$ in the operating region $q^3 \in (-\frac{\pi}{2}, \frac{\pi}{2})$.
Both feedback laws are singular at $g-w^2=0$.
Because of $w^2=y^2_{[2]}$, this singularity coincides with the singularity of the flat parameterization~\eqref{eq:lag:crane_F}.
Applying the feedback~\eqref{eq:lag:crane_clcs_qustfb} then yields the linear input--output behavior $y_{[A]} = w$, on which we base the construction of a trajectory tracking control law.

\textbf{Tracking control design.}~First, we establish the control law for the new input component corresponding to the integrator chain of length two, together with the time derivatives required by~\eqref{eq:lag:crane_clcs_qustfb},
\begin{equation}\label{eq:lag:crane_clcs_eq_sys_w2}
	\begin{aligned}
		w^2       & = y^{2,\mathrm{d}}_{[2]} - \alpha^{2,0}\big( \varphi^2(q)        - y^{2,\mathrm{d}}     \big) - \alpha^{2,1}\big( \varphi^2_{[1]}(q,v) - y^{2,\mathrm{d}}_{[1]} \big), \\
		w^2_{[1]} & = y^{2,\mathrm{d}}_{[3]} - \alpha^{2,0}\big( \varphi^2_{[1]}(q,v) - y^{2,\mathrm{d}}_{[1]} \big) - \alpha^{2,1}\big( w^2              - y^{2,\mathrm{d}}_{[2]} \big), \\
		w^2_{[2]} & = y^{2,\mathrm{d}}_{[4]} - \alpha^{2,0}\big( w^2                 - y^{2,\mathrm{d}}_{[2]} \big) - \alpha^{2,1}\big( w^2_{[1]}         - y^{2,\mathrm{d}}_{[3]} \big).
	\end{aligned}
\end{equation}
As shown in the previous section, such systems of equations can always be solved from top to bottom.
Solving~\eqref{eq:lag:crane_clcs_eq_sys_w2} for $w^2_{[0,2]}$ and substituting the solution into the control law
\begin{equation*}\label{eq:lag:crane_clcs_eq_w1}
	\begin{aligned}
		w^1 = y^{1,\mathrm{d}}_{[4]}
		& - \alpha^{1,0}\big( \hat{\varphi}^1(q,v,w^2)            - y^{1,\mathrm{d}}     \big)
		- \alpha^{1,1}\big( \hat{\varphi}^1_{[1]}(q,v,w^2)      - y^{1,\mathrm{d}}_{[1]} \big) \\
		& - \alpha^{1,2}\big( \hat{\varphi}^1_{[2]}(q,v,w^2)      - y^{1,\mathrm{d}}_{[2]} \big)
		- \alpha^{1,3}\big( \hat{\varphi}^1_{[3]}(q,v,w^2_{[0,1]}) - y^{1,\mathrm{d}}_{[3]} \big)
	\end{aligned}
\end{equation*}
for the remaining input component finally yields a tracking control law of the form
\begin{equation}\label{eq:lag:crane_clcs_tt_law}
	u = \Lambda_u(q, v, y^{\mathrm{d}}_{[0,R]}),
\end{equation}
which requires the classical state $(q,v)$ and the reference trajectory only.
Since singularities and their avoidance play a crucial role in nonlinear control, we aim to analyze this tracking control law in more detail.
More explicitly, the control law~\eqref{eq:lag:crane_clcs_tt_law} can be written as
\begin{equation}
	\label{eq:lag:crane_clcs_tt_law_explicit}
	u^j = \frac{ \bar \Lambda^j_{u}( q,v,y^{\mathrm{d}}_{[0,R]} ) }{ \alpha^{2,0}e^2 + \alpha^{2,1}e^2_{[1]} + (g-y^{2,\mathrm{d}}_{[2]}) } , \quad j=1,2,
\end{equation}
with $e^2 = \varphi^2(q) - y^{2,\mathrm{d}}$ and $e^2_{[1]} = \varphi^2_{[1]}(q,v) - y^{2,\mathrm{d}}_{[1]}$.
In the operating region $q^3\in(-\frac{\pi}{2}, \frac{\pi}{2})$, both expressions $\bar \Lambda^j_{u}( q,v,y^{\mathrm{d}}_{[0,R]} )$, $j=1,2$, are smooth, and thus both control laws $u^1$ and $u^2$ are singular only where $\alpha^{2,0}e^2 + \alpha^{2,1}e^2_{[1]} + (g-y^{2,\mathrm{d}}_{[2]})=0$.
Note that the location of these singularities depends on the coefficients $\alpha^{2,0}$ and $\alpha^{2,1}$ of the tracking error dynamics as long as the tracking error $e^2$ has not decayed to zero.

\subsection{A Gantry Crane in Generalized State-Space Representation:\\Exact Linearization and Tracking Control Design}
\label{sec:lag:el_tt_glcs:gantry}

We continue with the gantry crane in generalized state-space representation~\eqref{eq:lag:crane_glcs}.

\textbf{Exact linearization.}~Consider the results of \Cref{exa:lag:glcs_jacobian_ys}.
Because \mbox{$\Rk{\partial_{y}F_{\tilde q}|_{y_{\mathrm{s}}}} = 1 < p-k = 2$}, case~(i) of \Cref{thm:lag:el_glcs} does not apply.
For case~(ii), the single component collected in $\bar y$ must be $y^1$, since the choice $\bar y = (y^2)$ yields two vanishing columns, whereas
\begin{equation*}\label{eq:lag:crane_glcs_rank}
	\Rk{ \begin{matrix}
			\partial_{y^1} F_{\tilde q}|_{y_{\mathrm{s}}} & \partial_{y^1_{[2]}} F_{\tilde q}|_{y_{\mathrm{s}}}
	\end{matrix} }
	= \Rk{ \begin{matrix} 1 & \frac{y^2_{\mathrm{s}}}{g} \\ 0 & \frac{1}{g} \end{matrix} }
	= 2 = p-k .
\end{equation*}
Consequently, $j_4 = 1$, and the only admissible derivative orders are given by $\tilde A = (4,0)$, with the associated regular Jacobian matrix
\begin{equation*}\label{eq:lag:crane_glcs_jacobian_A_ys}
	\left. \partial_{y_{[0,\tilde A - 1]}}
	\begin{pmatrix} F_{\tilde q} \\ F_{\tilde v} \end{pmatrix}
	\right|_{y_{\mathrm{s}}}
	=
	\begin{pmatrix}
		1 & 0 & \frac{y^2_{\mathrm{s}}}{g} & 0 \\
		0 & 0 & \frac{1}{g}     & 0 \\
		0 & 1 & 0               & \frac{y^2_{\mathrm{s}}}{g} \\
		0 & 0 & 0               & \frac{1}{g}
	\end{pmatrix} .
\end{equation*}
\noindent Replacing $y^2_{[0,3]}$ with $\tilde w^2_{[0,3]}$ in the equations~\eqref{eq:lag:crane_glcs_Fx} yields
\begin{equation*}\label{eq:lag:crane_glcs_yAm1}
	\begin{pmatrix} \tilde q \\ \tilde v \end{pmatrix}
	=
	\begin{pmatrix}
		F_{\tilde q}(y^1, y^1_{[2]}, \tilde w^2, \tilde w^2_{[2]}) \\
		F_{\tilde v}(y^1_{[1,3]}, \tilde w^2_{[0,3]})
	\end{pmatrix} ,
\end{equation*}
which can be solved locally around an equilibrium point for $y_{[0,\tilde A - 1]} = y^1_{[0,3]}$.
Substituting the closed-form solution
\begin{equation*}\label{eq:lag:crane_glcs_phihat}
	y_{[0,\tilde{A}-1]} = \hat{\varphi}(\tilde{q},\tilde{v},\tilde{w}^2_{[0,3]})
\end{equation*}
together with $y_{[\tilde A, \tilde S]} = \tilde w_{[0, \tilde S - \tilde A]}$ into the parameterization~\eqref{eq:lag:crane_glcs_Fu} of the input results in the linearizing quasi-static feedback
\begin{equation}\label{eq:lag:crane_glcs_qustfb}
	\tilde u^1 = \frac{\bar \Phi^1_{\tilde u}(\tilde q, \tilde v, \tilde w^1, \tilde w^2_{[0,4]})}{g-\tilde{w}^2_{[2]}} , \qquad
	\tilde u^2 = \frac{\tilde w^2}{R_{\mathrm{D}} \cos(\tilde q^2)}
\end{equation}
of the generalized state $(\tilde q, \tilde v)$.
In the operating region $\tilde{q}^2 \in (-\frac{\pi}{2}, \frac{\pi}{2})$, $\bar \Phi^1_{\tilde u}$ and $\tilde u^2$ are smooth, and thus $\tilde u^1$ has its only singularity at $g-\tilde w^2_{[2]}=0$, \ie where the flat parameterization~\eqref{eq:lag:glcs_flat_param} is undefined as well.
The feedback~\eqref{eq:lag:crane_glcs_qustfb} is of the form~\eqref{eq:lag:phi_utilde} with $\tilde B = (0,4)$.

\textbf{Tracking control design.}~Applying the feedback~\eqref{eq:lag:crane_glcs_qustfb} yields the linear input--output behavior $y_{[\tilde A]} = \tilde w$, on which we base the construction of a trajectory tracking control law.
For the component with $\tilde a^2 = 0$, the control law~\eqref{eq:lag:glcs_tt_law} reduces to the feedforward control
\begin{equation}\label{eq:lag:crane_glcs_w2}
	\tilde w^2 = y^{2,\mathrm{d}} ,
\end{equation}
and all time derivatives $\tilde w^2_{[1,4]} = y^{2,\mathrm{d}}_{[1,4]}$ required by~\eqref{eq:lag:crane_glcs_qustfb} follow directly from the reference trajectory.
Substituting $\tilde w^2_{[0,3]} = y^{2,\mathrm{d}}_{[0,3]}$ into the control law for the first input
\begin{equation*}\label{eq:lag:crane_glcs_w1}
	\tilde w^1 = y^{1,\mathrm{d}}_{[4]} - \sum_{\beta = 0}^{3} \alpha^{1,\beta} \big( \hat\varphi^1_{[\beta]}(\tilde q, \tilde v, \tilde w^2_{[0,3]}) - y^{1,\mathrm{d}}_{[\beta]} \big),
\end{equation*}
yields a relation of the form
\begin{equation}\label{eq:lag:crane_glcs_w1_sol}
	\tilde w^1 = \Lambda_{\tilde w^1}( \tilde{q}, \tilde{v}, y^{1,\mathrm{d}}_{[0,4]}, y^{2,\mathrm{d}}_{[0,3]} ).
\end{equation}
Substituting~\eqref{eq:lag:crane_glcs_w1_sol} and $\tilde w^2_{[0,4]} = y^{2,\mathrm{d}}_{[0,4]}$ into the linearizing feedback~\eqref{eq:lag:crane_glcs_qustfb} yields a static tracking control law of the form
\begin{equation}\label{eq:lag:crane_glcs_tt_law}
	\tilde u = \Lambda_{\tilde u}(\tilde q, \tilde v, y^{\mathrm{d}}_{[0,\tilde S]}) ,
\end{equation}
which requires the generalized state $(\tilde q, \tilde v)$ and the reference trajectory only.
The control law~\eqref{eq:lag:crane_glcs_tt_law} can also be written as
\begin{equation}
	\label{eq:lag:crane_glcs_tt_law_explicit}
	\tilde u^1  = \frac{\bar \Lambda^1_{\tilde{u}}(\tilde{q},\tilde{v}, y^\mathrm{d}_{[0,\tilde S]})}{g-y^{2,\mathrm{d}}_{[2]}}, \quad
	\tilde{u}^2 = \frac{y^{2,\mathrm{d}}}{\cos(\tilde{q}^2)R_{\mathrm{D}}},
\end{equation}
where the expression $\bar \Lambda^1_{\tilde{u}}(\tilde{q},\tilde{v}, y^\mathrm{d}_{[0,\tilde S]})$ and  the control law $\tilde{u}^2$ are smooth in the operating region $\tilde{q}^2 \in (-\frac{\pi}{2}, \frac{\pi}{2})$.
Hence, $\tilde u^1$ has its only singularity at $g-y^{2,\mathrm{d}}_{[2]} = 0$.
In contrast to the tracking control law~\eqref{eq:lag:crane_clcs_tt_law_explicit}, the singularity of~\eqref{eq:lag:crane_glcs_tt_law_explicit} can be easily avoided via suitable trajectory planning. Furthermore, the tracking error $e^2$ does not influence the singularity of~\eqref{eq:lag:crane_glcs_tt_law_explicit}.

\subsection{Comparison of the Tracking Control Laws}
\label{sec:lag:simulation}

In this section, we compare the tracking control laws derived in \Cref{sec:lag:el_tt_clcs:gantry,sec:lag:el_tt_glcs:gantry} in a simulation of the gantry crane subject to friction.
Both control loops act on the same plant model and are evaluated for the same reference trajectory.

\textbf{Laboratory model.}~The parameters correspond to the laboratory model of the gantry crane described in \textcite{Kolar:FBCGantryCrane:NOLCOS:2013}.
The trolley, which carries a hoist for lifting and lowering the load, is moved along a horizontal rail by a cable drive, and the rope that carries the load is driven by a second hoist.
Both hoists are actuated by gear motors, and the trolley force $u^1$ acting on the trolley and the drum torque $u^2$ acting on the rope drum are the control inputs.
The trolley force and torque are limited to $\pm \SI{37}{\newton}$ and $\pm$\num{320e-3}\si{N.m}, respectively.
As long as no external disturbances act on the load, the load moves in a vertical plane, and the crane can be treated as a planar system.
For the modeling it is assumed that the rope is always stretched, which allows the rope together with the load to be modeled as a pendulum of variable length $l = R_{\mathrm{D}} q^2$.
This assumption holds as long as the vertical acceleration of the load stays below the gravitational acceleration, which we ensure by an appropriate choice of the reference trajectory.
The numerical values of the model parameters are collected in \Cref{tab:lag:sim_para}.

\begin{table}[htb]
	\centering
	\caption{Parameters of the laboratory model \parencite{Kolar:FBCGantryCrane:NOLCOS:2013}.}
	\label{tab:lag:sim_para}
	\begin{tabular}{llll}
		\toprule
		\multicolumn{2}{l}{rigid body} & \multicolumn{2}{l}{friction} \\
		\midrule
		$m_{\mathrm{T}}$ & \SI{2.5806}{kg}        & $r_{v,\mathrm{T}+},\, r_{v,\mathrm{T}-}$ & \num{4.974}, \num{4.4465} \si{N.s/m} \\
		$m_{\mathrm{L}}$ & \SI{0.5437}{kg}        & $r_{\mathrm{C,T}+},\, r_{\mathrm{C,T}-}$ & \num{3.3865},\ \num{3.0610} \si{N} \\
		$R_{\mathrm{D}}$ & \SI{0.0102}{m}         & $r_{v,\mathrm{D}+},\, r_{v,\mathrm{D}-}$ & \num{1.1e-3},\ \num{1.2e-3} \si{N.m.s} \\
		$J$   & \SI{1.2827e-4}{kg.m^2} & $r_{\mathrm{C,D}+},\, r_{\mathrm{C,D}-}$ & \num{19e-3},\ \num{21.5e-3} \si{N.m} \\
		$g$   & \SI{9.81}{m/s^2}       &                        & \\
		\bottomrule
	\end{tabular}
\end{table}

\textbf{Friction.}~Due to the small scale of the laboratory model, the friction acting on the trolley and on the rope drum is not negligible in proportion to the trolley force and the drum torque.
We use a friction model that consists of Coulomb and viscous friction, where, because of a slight dependence of the friction on the direction of the movement, we distinguish between positive and negative velocities.
For the trolley, the friction force is given by
\begin{equation*}\label{eq:lag:sim_friction_T}
	F_R(v^1) \in
	\begin{cases}
		\{ r_{v,\mathrm{T}+}\, v^1 + r_{\mathrm{C,T}+} \} , & v^1 > 0 \\
		[ -r_{\mathrm{C,T}-} ,\, r_{\mathrm{C,T}+} ] ,      & v^1 = 0 \\
		\{ r_{v,\mathrm{T}-}\, v^1 - r_{\mathrm{C,T}-} \} , & v^1 < 0
	\end{cases}
\end{equation*}
and, analogously, the friction torque acting on the rope drum reads
\begin{equation*}\label{eq:lag:sim_friction_D}
	M_R(v^2) \in
	\begin{cases}
		\{ r_{v,\mathrm{D}+}\, v^2 + r_{\mathrm{C,D}+} \} , & v^2 > 0 \\
		[ -r_{\mathrm{C,D}-} ,\, r_{\mathrm{C,D}+} ] ,      & v^2 = 0 \\
		\{ r_{v,\mathrm{D}-}\, v^2 - r_{\mathrm{C,D}-} \} , & v^2 < 0 .
	\end{cases}
\end{equation*}
At a vanishing velocity, the friction is not determined by the velocity alone, which is expressed by the intervals $[ -r_{\mathrm{C,T}-} ,\, r_{\mathrm{C,T}+} ]$ and $[ -r_{\mathrm{C,D}-} ,\, r_{\mathrm{C,D}+} ]$, respectively.
In contrast to \textcite{Kolar:FBCGantryCrane:NOLCOS:2013}, the friction is not compensated in the feedforward part of the control laws, so it acts as an unmodeled disturbance.
For the numerical integration, the sticking condition is regularized in the sense of \textcite{Karnopp:ComputerSimulationStickSlip:1985} by velocity bands of $\SI{e-3}{m/s}$ and $\SI{e-1}{rad/s}$ around zero.

\textbf{Reference trajectory.}~Both control loops are evaluated for the same rest-to-rest transition of the load from $(x_{\mathrm{L},0}, y_{\mathrm{L},0}) = (\SI{0.2}{m}, \SI{0.5}{m})$ to $(x_{\mathrm{L,E}}, y_{\mathrm{L,E}}) = (\SI{1}{m}, \SI{0.7}{m})$, starting at $t = \SI{1}{s}$ and completed within $\SI{3}{s}$.
Each component of the reference trajectory $y^d$ is parameterized by a polynomial of degree nine whose first four derivatives vanish at both ends of the transition.
Hence, $y^d$ is four times continuously differentiable on the whole time axis and all derivatives required by the control laws are available in closed form.
The desired trajectory $y^{2,\mathrm{d}}$ is planned such that the singularity at $g-y^{2,\mathrm{d}}_{[2]}=0$ is safely avoided.

\textbf{Tracking control parameters.}
For tracking control of the cLCS, we introduce the tracking errors $e^j = y^j - y^{j,\mathrm{d}}$, $j=1,2$, and the integrator states $e^j_{\mathrm{I}}$, $j=1,2$, satisfying $\dot e^j_{\mathrm{I}} = e^j$, to compensate the stationary tracking error caused by the uncompensated Coulomb friction.
The control law for the first component reads
\begin{equation*}\label{eq:lag:sim_w1_int}
	w^1 = y^{1,\mathrm{d}}_{[4]} - \alpha^{1,\mathrm{I}} e^1_{\mathrm{I}} - \sum_{\beta = 0}^{3} \alpha^{1,\beta} \big( y^1_{[\beta]} - y^{1,\mathrm{d}}_{[\beta]} \big) ,
\end{equation*}
which results in a tracking error dynamics of order five.
The coefficients are chosen such that the characteristic polynomials of the error dynamics become
\begin{equation*}\label{eq:lag:sim_polys}
	p_1(s) = (s+5.5)^4 (s+1.5) .
\end{equation*}
The second component is stabilized by
\begin{equation}\label{eq:lag:sim_w2}
	w^2 = y^{2,\mathrm{d}}_{[2]} - \alpha^{2,\mathrm{I}} e^2_{\mathrm{I}} - \sum_{\beta = 0}^{1} \alpha^{2,\beta} \big( y^2_{[\beta]} - y^{2,\mathrm{d}}_{[\beta]} \big)
\end{equation}
with the coefficients corresponding to 
\begin{equation}
	\label{eq:lag:sim_polys_2}
	p_2 = (s+15)^2(s+1.5).
\end{equation}

We design the tracking control law for $\tilde{w}^1$ for the gantry crane as gLCS analogously to the classical case with the same pole placement.
For the new input $\tilde w^2$ in the generalized representation, the vanishing chain length $\tilde a^2 = 0$ leaves no error dynamics to be assigned, and $\tilde w^2 = y^{2,\mathrm{d}}$ is a pure feedforward control according to~\eqref{eq:lag:crane_glcs_w2}.
The drum friction must therefore be entirely compensated by the low-level control loop.

\textbf{Low-level PID control design.}~In the generalized representation, the drum angle $\tilde u^2 = q^2$ is a control input, which in practice is provided by an underlying control loop.
In the following, we derive the parameters of the low-level PID controller.
The second equation of motion~\eqref{eq:lag:crane_eom_2} can be written as
\begin{equation}\label{eq:lag:sim_drum}
	J_\mathrm{eff} \, \ddot q^2 = u^2 + M_\Sigma ,
	\qquad J_\mathrm{eff} = J + m_{\mathrm{L}} R_{\mathrm{D}}^2 ,
\end{equation}
where $M_\Sigma$ collects the remaining terms of the equation of motion.
With the loop error $\varepsilon = \tilde u^2 - q^2$, we formulate the PID control law
\begin{equation}\label{eq:lag:sim_pid}
	u^2 = u^{2,\mathrm{d}} + k_{\mathrm{P}} \varepsilon + k_{\mathrm{D}} \dot\varepsilon + k_{\mathrm{I}} \int_0^t \varepsilon \, \dif \tau ,
\end{equation}
where the feedforward part $u^{2,\mathrm{d}}$ is evaluated along the reference trajectory $y^{\mathrm{d}}$ via its flat parameterization.
Substituting~\eqref{eq:lag:sim_drum} and~\eqref{eq:lag:sim_pid} into the second time derivative of the loop error yields
\begin{equation}\label{eq:lag:sim_drum_err}
	J_\mathrm{eff} \, \ddot\varepsilon + k_{\mathrm{D}} \dot\varepsilon + k_{\mathrm{P}} \varepsilon + k_{\mathrm{I}} \int_0^t \varepsilon \, \dif \tau
	= J_\mathrm{eff} \, \ddot{\tilde{u}}^2 - M_\Sigma - u^{2,\mathrm{d}} =: M_{\mathrm{res}} ,
\end{equation}
where $M_{\mathrm{res}}$ is the part of the disturbance that is not accounted for by the feedforward $u^{2,\mathrm{d}}$, and thus contains the friction torque.
Differentiating~\eqref{eq:lag:sim_drum_err} with respect to time results in an error dynamics of order three with the characteristic polynomial $J_\mathrm{eff} s^3 + k_{\mathrm{D}} s^2 + k_{\mathrm{P}} s + k_{\mathrm{I}}$.
Assigning the twofold root $-\lambda$ together with the root $-\mu$ results in the PID controller gains
\begin{equation*}
	k_{\mathrm{D}} = J_\mathrm{eff} (2\lambda + \mu) , \qquad
	k_{\mathrm{P}} = J_\mathrm{eff} \lambda (\lambda + 2\mu) , \qquad
	k_{\mathrm{I}} = J_\mathrm{eff} \lambda^2 \mu .
\end{equation*}
In particular, we choose $\lambda = 15$ and $\mu = 1.5$.
Thereby, the characteristic polynomial of the error dynamics becomes $J_\mathrm{eff}(s+15)^2(s+1.5)$, whose roots coincide with those of the characteristic polynomial~\eqref{eq:lag:sim_polys_2} of the tracking error of the vertical load position in the classical case.

\begin{figure}[htbp]
	\centering
	\includegraphics{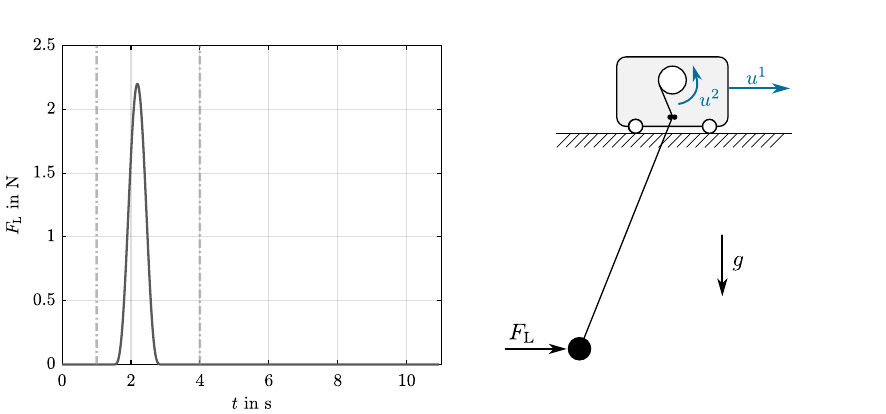}
	\caption{Horizontal disturbance force on the load.}
	\label{fig:lag:FL_with_crane}
\end{figure}

\textbf{Disturbance force.}~In order to assess the robustness of the two control loops, a horizontal force $F_{\mathrm{L}}$ is applied to the load.
It is modeled as a smooth pulse of peak amplitude $A$, supported on the interval $[t_{\mathrm{d}}, t_{\mathrm{d}} + T_{\mathrm{p}}]$,
\begin{equation*}
	\label{eq:lag:sim_pulse}
	F_{\mathrm{L}}(t) = A \Bigl( 4 \tau(t) \bigl(1-\tau(t)\bigr) \Bigr)^{4} ,
	\qquad \tau(t) = \min \Bigl( \max \bigl( \tfrac{t - t_{\mathrm{d}}}{T_{\mathrm{p}}} ,\, 0 \bigr) ,\, 1 \Bigr) .
\end{equation*}
The applied disturbance force with $A = \SI{2.2}{N}$, $t_{\mathrm{d}} = \SI{1.5}{s}$ and $T_{\mathrm{p}} = \SI{1.4}{s}$ is shown in \Cref{fig:lag:FL_with_crane}.
Here, the vertical dash-dot lines mark the beginning and the end of the reference rest-to-rest transition.
Since the force acts on the load, it enters the equations of motion through the generalized force
\begin{equation*}
	\label{eq:lag:sim_pulse_Q}
	Q_{F_{\mathrm{L}}} = F_{\mathrm{L}}\dif q^1 - R_{\mathrm{D}} \sin(q^3) \dif q^2 - R_{\mathrm{D}} q^2 \cos(q^3) \dif q^3 .
\end{equation*}

\textbf{Simulation results.}~Both control designs are compared in two scenarios, which are implemented in \textsc{Matlab}/Simulink.
Recall that the inputs $u^1$ and $u^2$, \ie the trolley force and drum torque, are limited to $\pm \SI{37}{\newton}$ and $\pm\SI{320e-3}{N.m}$, respectively.
Actuator windup is taken into account via the same anti-windup strategy as used in \textcite{Kolar:FBCGantryCrane:NOLCOS:2013}, where integration is stopped as soon as one of the inputs reaches its limit.
In contrast to \textcite{Kolar:FBCGantryCrane:NOLCOS:2013}, the friction is not accounted for in the control laws and therefore acts as an unmodeled disturbance.

\begin{figure}[p]
	\centering
	\includegraphics{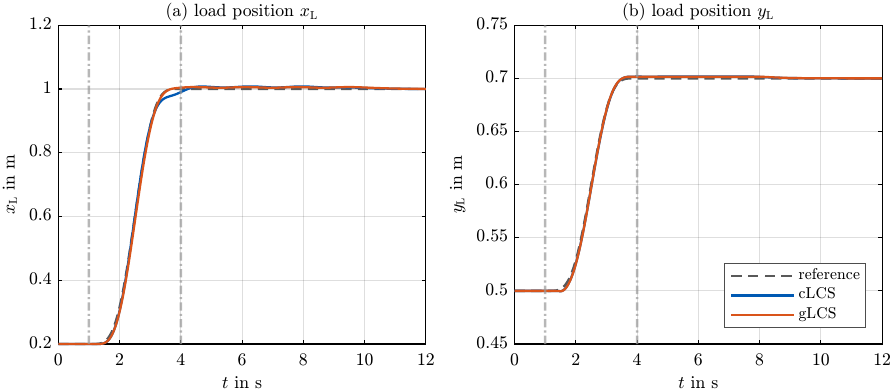}
	\caption{Scenario I (friction only): load positions.}
	\label{fig:lag:sim_outputs}
	\vspace{3em}
	\includegraphics{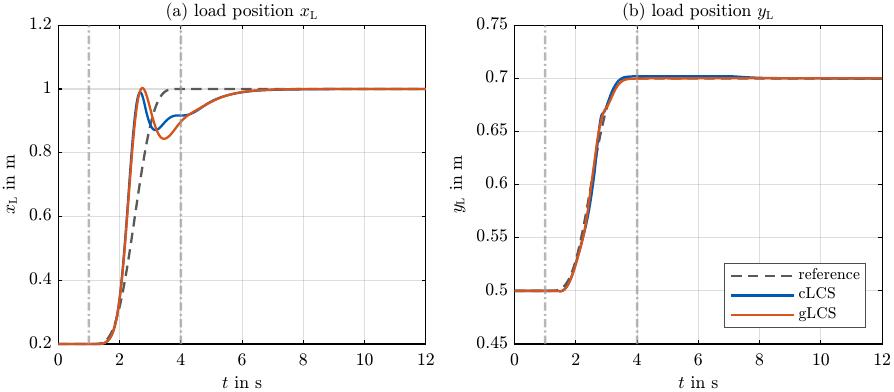}
	\caption{Scenario II (friction + disturbance force): load positions.}
	\label{fig:lag:sim_outputs_with_FL}
\end{figure}

\begin{figure}[p]
	\centering
	\includegraphics{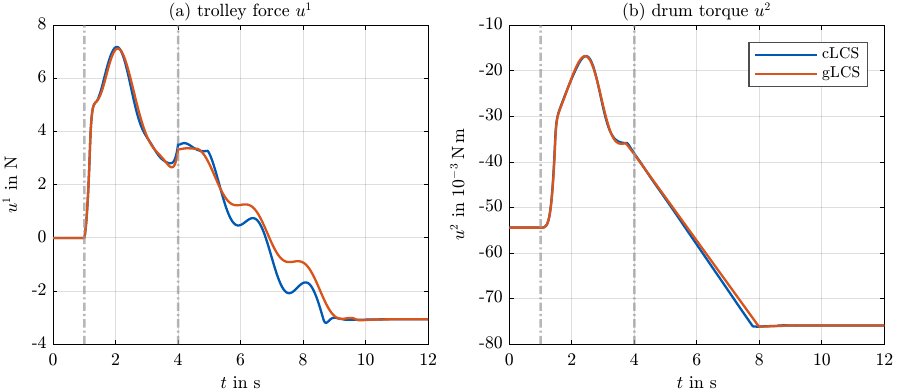}
	\caption{Scenario I (friction only): control inputs.}
	\label{fig:lag:sim_inputs}
	\vspace{3em}
	\includegraphics{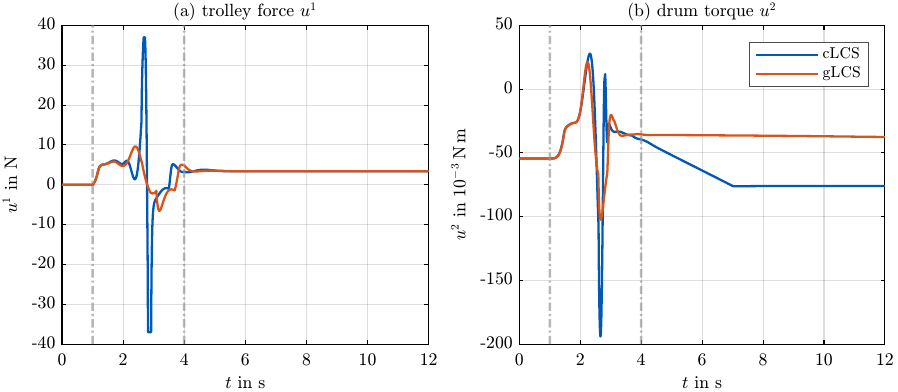}
	\caption{Scenario II (friction + disturbance force): control inputs.}
	\label{fig:lag:sim_inputs_with_FL}
\end{figure}

\begin{figure}[p]
	\centering
	\includegraphics{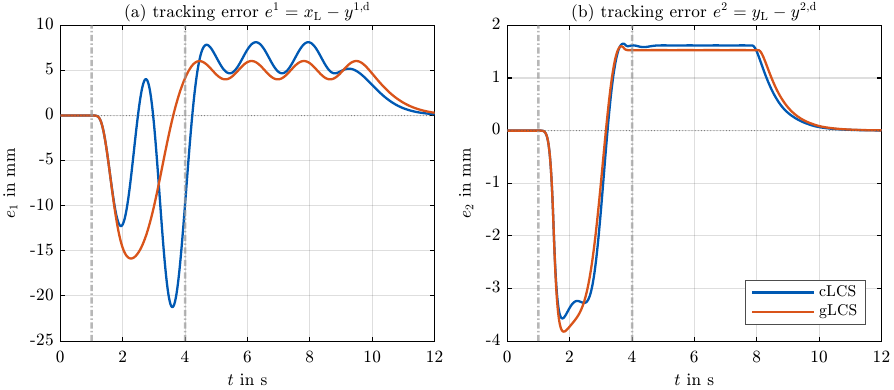}
	\caption{Scenario I (friction only): tracking errors.}
	\label{fig:lag:sim_errors}
	\vspace{3em}
	\includegraphics{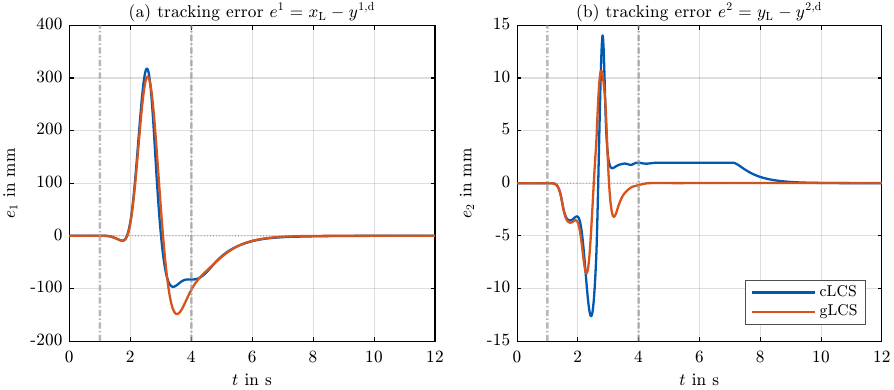}
	\caption{Scenario II (friction + disturbance force): tracking errors.}
	\label{fig:lag:sim_errors_with_FL}
\end{figure}

The first scenario is the tracking of the reference trajectory, where merely the uncompensated friction acts as disturbance.
The load position, the control inputs, and the tracking errors can be seen in \Cref{fig:lag:sim_outputs,fig:lag:sim_inputs,fig:lag:sim_errors}.
For both control concepts, the resulting load position follows the reference closely.
The largest deviations are approximately $\SI{-21}{mm}$ (cLCS) and $\SI{-16}{mm}$ (gLCS) in the horizontal and $\SI{-3.5}{mm}$ in the vertical load position.
Around $t = \SI{4}{s}$, when the reference reaches its final rest position, the rope drum sticks in both cases with a residual error of approximately $\SI{1.6}{mm}$.
The integral parts of both controllers increase the drum torque linearly.
The rate is proportional to the error and the integral coefficient, which coincide up to the factor $J_{\mathrm{eff}}$.
Hence, for equal errors the rates of both controllers are identical.
The drum sticks until the torque exceeds the holding torque of the load by the Coulomb torque, \ie until $u^2 \leq -m_{\mathrm{L}} g R_{\mathrm{D}} - r_{\mathrm{C,D}-} = \SI{-75.9e-3}{N.m}$.
Similarly, the force $u^1$ acting on the trolley approaches $-r_{\mathrm{C,T}-} = \SI{-3.06}{N}$ while the tracking error of the horizontal load position decays.
Overall, the two control loops perform comparably, with a slight advantage of the generalized representation in $e^1=x_{\mathrm{L}} - y^{1,\mathrm{d}}$.

In the second scenario, the force $F_{\mathrm{L}}$, see \Cref{fig:lag:FL_with_crane}, acts on the load as an additional disturbance.
\Cref{fig:lag:sim_outputs_with_FL,fig:lag:sim_inputs_with_FL,fig:lag:sim_errors_with_FL} show the corresponding results.
Given that $F_{\mathrm{L}}$ acts directly on the load, it excites the pendulum.
Hence, the deviations, especially the horizontal position deviating up to $\SI{315}{mm}$, are much larger compared to the first scenario.
While the resulting tracking errors of both closed-loop systems are in the same order of magnitude, the corresponding control forces $u^1$ and $u^2$ differ significantly.
On the one hand, the trolley force $u^1$ required by the tracking controller designed for the gantry crane in classical state-space representation reaches the actuator limit of $\pm\SI{37}{N}$ and the drum torque reaches its largest absolute value at nearly $\SI{-200e-3}{N.m}$.
The forces required by the tracking controller in combination with the low-level PID drum torque controller designed for the gantry crane in generalized state-space representation, on the other hand, reach at most approximately $\SI{10}{N}$ and $\SI{-100e-3}{N.m}$.
The behavioral differences between the control concepts can be easily explained by analyzing the respective linearizing feedback laws~\eqref{eq:lag:crane_clcs_qustfb} and~\eqref{eq:lag:crane_glcs_qustfb}.
Plugging~\eqref{eq:lag:sim_w2} into the linearizing feedback law~\eqref{eq:lag:crane_clcs_qustfb} of the gantry crane in classical representation, results in singularities at 
\begin{equation*}
	g - \left(y^{2,\mathrm{d}}_{[2]} - \alpha^{2,\mathrm{I}} e^2_{\mathrm{I}} - \sum_{\beta = 0}^{1} \alpha^{2,\beta} \big( y^2_{[\beta]} - y^{2,\mathrm{d}}_{[\beta]} \big) \right) = 0.
\end{equation*}
Hence, a  disturbance may drive the resulting tracking control law towards its singularity.
Exact linearization of the crane as gLCS, however, results in the tracking control law~\eqref{eq:lag:crane_glcs_tt_law_explicit}, where $\tilde u^1$ has its only singularity at $g - y^{2,\mathrm{d}}_{[2]}=0$, and the low-level control loop for the drum has no such singularity at all.
The tracking error $e^2=y_{\mathrm{L}} - y^{2,\mathrm{d}}$ thus cannot drive the corresponding tracking control law towards a singularity, and we can easily bypass this singularity by suitable trajectory planning.
Finally, we briefly analyze the behavior of $u^2$ in the gLCS case.
The controller manages to position the load nearly accurately on its reference trajectory.
However, a rather small error remains, which is integrated.
Given the small error, the slope is barely visible and $u^2$ appears to be constant, but it is still integrating until the Coulomb friction is overcome.

\newpage

%% file: MainMatter/05_Lagrangian/05_Lagrangian_conclusion.tex
\clearpage
\section{Concluding Remarks}
\label{sec:lag:conclusion}

In \Cref{sec:lag:el_tt_clcs,sec:lag:el_tt_glcs}, it has been demonstrated how the integrator-chain lengths achievable by a quasi-static feedback of the classical state $(q, v)$ or of the generalized state $(\Tilde{q}, \Tilde{v})$ can be systematically determined, while ensuring that the resulting feedback law exhibits no singularities at an equilibrium $y_{\mathrm{s}}$.
The presented approach uses neither successive coordinate transformations nor Brunovský states.
The methods apply to every minimally underactuated configuration-flat Lagrangian control system, irrespective of whether it is formulated in classical or generalized state-space representation.
For the gantry crane, trajectory tracking controllers have been designed for both representations.
An analysis of the control law based on the generalized state-space representation suggested a more robust behavior than that of the classical design, which was confirmed by simulations.

A natural direction for future work is the analysis of the next, more involved case, namely configuration-flat Lagrangian control systems with $p - 2$ control inputs.
Open questions for this case include the structure of the flat parameterization of the classical state and of its Jacobian matrix, as well as how this Jacobian matrix determines the integrator-chain lengths achievable by a quasi-static feedback.

%% file: MainMatter/06_prolongations/00_prolongations_intro.tex
So far, we have primarily discussed how flatness can be exploited for trajectory tracking control design.
The presented methods, however, can only be applied once a flat output of the given control system is known.
The remainder of this work therefore addresses the computation of flat outputs by examining structural properties of flat systems.
Computing a flat output remains a challenging task without a general solution, as highlighted, \eg by~\textcite{Gstottner:TFBasedOnECF:IJC:2022, Gstottner:NecSuffCondDiffTwo:IJC:2023, Nicolau:FlatnessMultiInputDiffOne:SIAM:2017, Nicolau:NormalFormsMinimalDiff:IJRNC:2019, Schoberl:ImplicitTriangularDecomposition:AUT:2014}.

Let us therefore briefly recall some key insights of \Cref{ch:exactLin}.
A well-known subclass of flat systems with a comprehensive solution~\parencite{Jakubczyk:Linearization:1980} are SFL systems, \ie systems that can be feedback modified towards a linear input--output behavior $y_{[r^j]}=w^j$, $j=1,\ldots,m$, by a static state feedback $u=\Phi_u(x,w)$.
The corresponding flat output is then a \emph{linearizing output}, and throughout, we refer to such systems as $\varphi$-SFL.
In general, flat systems admit exact linearization by endogenous dynamic feedback which can be interpreted as static feedback linearization of a suitably dynamically extended control system.
The minimal order of a dynamic extension required to render a system SFL with $\varphi$ as a linearizing output is called the differential difference of~$\varphi$, denoted by~$\ddiff{\varphi}$, and the differential difference of a system, denoted by $\ddif$, is the smallest differential difference among all possible flat outputs.

The simplest endogenous dynamic feedback arises from prolongations of the original input components $u$---consider, for example, the one-fold prolongation of each input component \mbox{$\dot x = f(x,u), \dot u = w$}.
Hence, \emph{original input prolongations}, \ie dynamic extensions obtained by finitely many derivatives of the original control inputs $u$, are a well-studied class of endogenous dynamic feedback laws.
Flat systems that become SFL after a finite number of prolongations of original input components have been investigated in depth by, \eg\textcite{Charlet:SuffCondDynLin:1991, Sluis:BoundOnDiff:1996, Battilotti:ConstructiveDynamicLin:2004, Franch:LinByProlong:2005}.
Necessary and sufficient conditions for this property have been established by~\textcite{Levine:PureProlongations:2025}.

Taking a more general perspective, however, one may ask whether a system can be rendered SFL by prolongations of suitably chosen components of a transformed input $\hat u=\Phi_{\hat u}(x,u)$.
We call this problem \emph{SFL via prolongations}.
Further, we refer to systems with a flat output $\varphi$ that can be rendered SFL with $\varphi$ being a linearizing output via a minimal number of prolongations as \emph{$\varphi$-SFL via minimal prolongations}.
As shown by~\textcite{Nicolau:FlatnessMultiInputDiffOne:SIAM:2017}, every flat system with $\ddif=1$ becomes SFL after a one-fold prolongation of a suitably transformed input.
Control-affine systems with differential difference of one have been fully characterized with respect to flatness by \textcite{Nicolau:FlatnessMultiInputDiffOne:SIAM:2017}.
This result extends to general nonlinear systems, as prolonging all inputs preserves the differential difference while yielding a control-affine system.

Previous work \parencite{Gstottner:LinFlatTwoInput:IFACWC:2020} shows that every $(x,u)$-flat system with two inputs becomes SFL after a $\ddif$-fold prolongation of a suitably chosen control input, thereby establishing algebraic relations between the state dimension, relative degrees, highest derivative orders in the flat parameterization, and the differential difference.
By additionally establishing procedures to identify such suitable input transformations without explicitly requiring a flat output, it has been shown that the gap to SFL systems can be systematically reduced.
Building on these results, necessary and sufficient conditions have been established for flatness of two-input systems with $\ddif\leq2$~\parencite{Nicolau:FlatnessTwoInputDiffTwo:CDC:2016, Gstottner:NecSuffCondDiffTwo:IJC:2023}.

Towards generalizing the results for $(x,u)$-flat two-input systems, we study static feedback linearizability via prolongations for systems with arbitrarily many inputs, and derive particular results for the $(x,u)$-flat three-input case.
The main contributions of this chapter are three-fold and published in~\textcite{Hartl:Prolongations:CDC:2026}:
\begin{enumerate}[label=\Roman*)]
	\item First, we consider general multi-input systems
	\begin{equation}
		\label{eq:prolong:fxu}
		\dot x = f(x,u)
	\end{equation}
	with $n$ states $x$, $m$ inputs $u$ and a flat output of the form
	\begin{equation}
		\label{eq:prolong:fo}
		y^j = \varphi^j(x,u_{[0,\nu]}), \qquad j=1,\ldots,m.
	\end{equation}
	We present sufficient conditions under which a control system of this class is $\varphi$-SFL via minimal prolongations in terms of the given flat output~\eqref{eq:prolong:fo}.

	\item Second, we consider three-input systems of the form
	\begin{equation}
		\label{eq:prolong:fxu_3}
		\dot x = f(x,u^1,u^2,u^3)
	\end{equation}
	with $n$ states and an $(x,u)$-flat output, \ie a flat output of the form
	\begin{equation}
		\label{eq:prolong:fo_3}
		y = (\varphi^1(x,u), \varphi^2(x,u), \varphi^3(x,u)),
	\end{equation}
	and describe the structure of the time derivatives of the flat-output components under suitable input transformations and characterize \mbox{$\varphi$-SFL} via minimal prolongations in terms of the relative degrees, the highest derivative orders of the flat parameterization, and the differential difference.

	\item We present a procedure to verify whether a given candidate triple \mbox{$\varphi(x,u)=(\varphi^1(x,u), \varphi^2(x,u), \varphi^3(x,u))$} is a valid flat output.
\end{enumerate}

This chapter is structured as follows.
\Cref{sec:prolong:knownResults} recalls key results for SFL of two-input systems.
Our main results are presented in \Cref{sec:prolong:multiInput}, which treats the general multi-input case, in \Cref{sec:prolong:threeInput}, which is devoted to $(x,u)$-flat three-input systems, and in \Cref{sec:prolong:verification}, which derives a procedure for verifying flat-output candidates.
Illustrative examples are presented in \Cref{sec:prolong:examples}, followed by \Cref{sec:prolong:conclusion} providing a conclusion and an outlook.

%% file: MainMatter/06_prolongations/01_prolongations_knownResults.tex
\section{Preliminaries and Known Results}
\label{sec:prolong:knownResults}

Our results build on several notions related to the differential-geometric treatment of flat systems introduced in \Cref{ch:foundations,ch:flatness}.
Time derivatives of functions of $x$ and $u_{[0,l_u-1]}$ are given by the Lie derivative along the vector field \eqref{eq:flatness:extended_vector_field}, where $l_u$ is assumed to be chosen sufficiently large.
All functions, vector fields, and covector fields are assumed to be smooth, and all codistributions are assumed to be of locally constant rank.
Unless stated otherwise, any given transformation is considered invertible, and the analysis is restricted to generic points only.

\textbf{Relative degrees.}~Considering a control system~\eqref{eq:prolong:fxu} with an $(x,u)$-flat output
\begin{equation*}
	y^j=\varphi^j(x,u), \qquad j=1,\ldots,m,
\end{equation*}
we characterize each component by its relative degree $k^j$.
The relative degrees $K=(k^1,\ldots,k^m)$ are defined by
\begin{equation}\label{eq:prolong:def_K}
	\Lie_{f_u}^{k^j-1}\varphi^j=\varphi^j_{[k^j-1]}(x), \qquad \Lie_{f_u}^{k^j}\varphi^j=\varphi^j_{[k^j]}(x,u),
\end{equation}
where $k^j$, $j=1,\ldots,m$, are the lowest orders of the time derivatives at which $\varphi^j_{[k^j]}$ depends explicitly on at least one component of $u$.
Note that for any $\varphi^j(x,u)$ that already depends explicitly on some input component, the corresponding relative degree is given by $k^j=0$.

\textbf{SFL via dynamic extensions.}~Let us briefly recall the essentials of \Cref{sec:exactLinearization:dynamicFeedback}.
For a given flat output $\varphi$, the flat parameterization $F_x$ is a submersion, and can thus be extended to a diffeomorphism \mbox{$(F_x, F_z): \mathbb{R}^{\idxsum{R}} \to \mathbb{R}^{\idxsum{R}}$} by adjoining $\idxsum{R} - n$ functions \mbox{$z = F_z(y_{[0,R-1]})$}.
Then the quantity $\ddiff{\varphi} = \idxsum{R} - n = \Dim{z}$ is called the \emph{differential difference} of $\varphi$.
Adjoining $z$ as additional state variables, whose dynamics follow from differentiating \mbox{$z = F_z(y_{[0,R-1]})$} along trajectories, yields an extended system with state \mbox{$(x,z)$}.
Choosing the new input as \mbox{$w=\varphi_{[R]}(x,z,u)$}, which is a static input transformation for the extended system, and solving for $u$ yields the regular feedback $u=\Phi_u(x,z,w)$, under which the input--output behavior is given by $m$ decoupled integrator chains $y_{[R]}=w$.

\textbf{SFL via prolongations.}~A central question for flat systems is whether they can be exactly linearized via static feedback after prolongations of suitably transformed control inputs.
We formalize this property in the following definition.
\begin{definition}\label{def:prolong:SFL_via_prolong}
	Consider a system~\eqref{eq:prolong:fxu} with a flat output~\eqref{eq:prolong:fo}.
	The given system is \textit{$\varphi$-SFL via prolongations} if there exist an invertible static input transformation $(\hat u_1, \hat u_2) = \Phi_{\hat u}(x,u)$ where $\Dim{\hat u_1}=m_1$, and a multi-index~\mbox{$D=(d^1,\ldots,d^{m_1})$}, with each $d^j >0$, such that the prolonged system
	\begin{equation}\label{eq:prolong:fxu_prolonged}
		\begin{aligned}
			\dot x = \hat{f}(x,\hat u_1, \hat u_2),\;
			\dot {\hat u}_1 = \hat u_{1,[1]},\; \ldots \;
			\dot {\hat u}_{1,[D-1]} = \hat u_{1,[D]},
		\end{aligned}
	\end{equation}
	with the state $x_{\mathrm{p}}=(x,\hat u_{1,[0,D-1]})$ and the input $u_{\mathrm{p}}=( \hat{u}_{1,[D]}, \hat u_2 )$, is SFL with the given flat output $\varphi$ being a linearizing output.
	If $\idxsum{D} = \ddiff{\varphi}$ holds additionally, then we call the given system $\varphi$\textit{-SFL via minimal prolongations}.
\end{definition}

\begin{remark}\label{rem:prolong:SFL_via_min_prolong}
	A general dynamic extension~\eqref{eq:el:endogenous_classical_fb} that renders a flat system SFL is determined by the variables $z = F_z(y_{[0,R-1]})$ given by any functions of $y_{[0,R-1]}$ that render $(x,z)=(F_x(y_{[0,R-1]}), F_z(y_{[0,R-1]}))$ a diffeomorphism.
	For prolongations, however, these variables are constrained to be derivatives of transformed inputs, \ie $z = \hat{u}_{1,[0,D-1]}$.
Minimality then requires that the parameterization of the prolonged inputs $\hat{u}_{1,[0,D-1]} = F_{\hat u_1, [0,D-1]}(y_{[0,R-1]})$ still depends only on $y_{[0,R-1]}$.
	In contrast, non-minimal prolongations would imply that \mbox{$\hat{u}_{1,[0,D-1]} = F_{\hat{u}_1,[0,D-1]}(y_{[0,R-1+k]})$} with some $k > 0$, thereby increasing the required derivative orders of the flat output to parameterize the extended system.
\end{remark}

The following example demonstrates how the choice of the input transformation \mbox{$(\hat u_1, \hat u_2) = \Phi_{\hat u}(x,u)$} influences the number of prolongations required to render a system SFL with respect to its given flat output $\varphi$.

\begin{exmpl}
	Consider the system
	\begin{equation}\label{eq:prolong:example_1}
		\begin{alignedat}{2}
			\dot x^1 & = u^1 + 2x^3u^2, & \hspace{2em}
			\dot x^4 & = x^5 + u^1 - 2x^6(u^2)^2 + 2x^6u^3, \\
			\dot x^2 & = x^3 + u^1, &
			\dot x^5 & = x^6 + u^2, \\
			\dot x^3 & = u^2, &  \dot x^6 & = u^3 - (u^2)^2 .
		\end{alignedat}
	\end{equation}
	In the following, we consider the flat output \mbox{$y = \varphi(x)=(x^1-(x^3)^2,\, x^2,\, x^4-(x^6)^2)$} with relative degrees \mbox{$K=(1,1,1)$}. The corresponding flat
	parameterization is given by
	\begin{equation*}
		\label{eq:prolong:example_1_flat_para_x}
		\begin{alignedat}{2}
			x^1 & = y^1 + (y^2_{[1]}-y^1_{[1]})^2, & \hspace{2em}
			x^4 & = y^3 + (y^3_{[2]}-y^2_{[2]})^2, \\[-1ex]
			x^2 & = y^2, &
			x^5 & = y^3_{[1]} - y^1_{[1]}, \\[-1ex]
			x^3 & = y^2_{[1]} - y^1_{[1]}, &
			x^6 & = y^3_{[2]} - y^2_{[2]},
		\end{alignedat}
	\end{equation*}
	and
	\begin{equation*}
		\label{eq:prolong:example_1_flat_para_u}
		\begin{alignedat}{1}
			u^1 & = y^1_{[1]}, \\
			u^2 & = y^2_{[2]} - y^1_{[2]}, \\
			u^3 & = y^3_{[3]} - y^2_{[3]} + (y^2_{[2]} - y^1_{[2]})^2 .
		\end{alignedat}
	\end{equation*}
	Hence, for the given flat output, the multi-index $R$ and the differential difference $\ddiff{\varphi}$ are given by $R=(2,3,3)$ and \mbox{$\ddiff{\varphi}=2$}.
	It follows that $F_x$ extended by $u^1 = y^1_{[1]}$, $u^1_{[1]} = y^1_{[2]}$, and \mbox{$u^2 = y^2_{[2]} - y^1_{[2]}$}, corresponding to a two-fold prolongation of $u^1$ and a one-fold prolongation of $u^2$, becomes a diffeomorphism.
	The prolonged system is then of the form~\eqref{eq:prolong:fxu_prolonged} with $\hat u_1=(u^1,u^2)$ and $D=(2,1)$.
	Since \mbox{$\idxsum{D}=3>\ddiff{\varphi}$}, the proposed prolongations are not of minimal order.
		On the other hand, applying the input transformation \mbox{$\hat u^1=\varphi^2_{[1]}(x,u)=x^3+u^1$} and extending $F_x$ by \mbox{$\hat u^1 = y^2_{[1]}$} and $\hat u^1_{[1]} = y^2_{[2]}$ also results in a diffeomorphism.
	The extended system is then of the form~\eqref{eq:prolong:fxu_prolonged} with \mbox{$\hat u^1=\varphi^2_{[1]}(x,u)$} and $D=d^1=2=\ddiff{\varphi}$.
	Hence, the system is \mbox{$\varphi$-SFL} via minimal prolongations.
	Observe that \mbox{$\hat u^1 = y^2_{[1]} = y^2_{[r^2-d^1]}$}, which, in accordance with \Cref{rem:prolong:SFL_via_min_prolong}, ensures that a $d^1$-fold prolongation of $\hat u^1$ does not increase the highest derivative order $R$.
\end{exmpl}

\textbf{SFL via prolongations for two-input systems.}~We now focus on $(x,u)$-flat systems with two inputs, recalling structural results from \textcite{Gstottner:LinFlatTwoInput:IFACWC:2020, Gstottner:FlatSystemPossessing:CSL:2023}.
Consider a nonlinear two-input system
\begin{equation}
	\label{eq:prolong:fxu_2}
	\dot x = f(x,u^1,u^2)
\end{equation}
with $n$ states $x$ and a flat output of the form
\begin{equation}
	\label{eq:prolong:fo_2}
	y=(\varphi^1(x,u),\varphi^2(x,u))
\end{equation}
characterized by the multi-index \mbox{$R=(r^1,r^2)$} of the corresponding flat parameterization, its relative degrees $K=(k^1,k^2)$, and the differential difference $\ddiff{\varphi}$.
By applying an invertible input transformation of the form \mbox{$(\hat{u}^1, \hat{u}^2) = (\varphi^1_{[k^1]}(x,u), u^2)$}, relabeling the input components if necessary, the derivatives of both flat-output components up to order $R$ exhibit the specific structure
\begin{equation}
	\label{eq:prolong:two_input_derivatives}
	\tag{DS$_2$}
	\begin{alignedat}{2}
		y^1_{[0,k^1-1]} & = \varphi^1_{[0,k^1-1]}(x), & \hspace{3em}
		y^2_{[0,k^2-1]} & = \varphi^2_{[0,k^2-1]}(x), \\
		y^1_{[k^1]} & = \hat{u}^1, &
		y^2_{[k^2]} & = \varphi^2_{[k^2]}(x,\hat{u}^1), \\
		& \hspace{0.5em} \vdots & & \hspace{0.5em} \vdots \\
		y^1_{[r^1-1]} & = \hat{u}^1_{[r^1-k^1-1]}, &
		y^2_{[r^2-1]} & = \varphi^2_{[r^2-1]}(x, \hat{u}^1_{[0,r^2-k^2-1]}), \\
		y^1_{[r^1]} & = \hat{u}^1_{[r^1-k^1]}, &
		y^2_{[r^2]} & = \varphi^2_{[r^2]}(x, \hat{u}^1_{[0,r^2-k^2]}, \hat{u}^2) .
	\end{alignedat}
\end{equation}
The derivatives $\varphi^2_{[k^2,r^2]}$ in~\eqref{eq:prolong:two_input_derivatives} depend solely on $x$ and $\hat{u}^1_{[0,r^2-k^2]}$, with $\hat{u}^2$ appearing exclusively in $\varphi^2_{[r^2]}$.
Consequently, for every two-input system~\eqref{eq:prolong:fxu_2} with a flat output of the form~\eqref{eq:prolong:fo_2}, the relations
\begin{subequations}\label{eq:prolong:R_K_d_two_input}
	\begin{equation}\label{eq:prolong:R_K_d_two_input_rkd}
		r^1-k^1 = r^2-k^2 = \ddiff{\varphi} ,
	\end{equation}
	\begin{equation}\label{eq:prolong:R_K_d_two_input_rkn}
		r^1 + k^2 = n, \quad
		r^2 + k^1 = n, \quad
		n - k^1 - k^2 = \ddiff{\varphi},
	\end{equation}
\end{subequations}
hold \parencite[see also][Proposition 3.19]{Gstottner:PhDThesis:2023}.
The structure~\eqref{eq:prolong:two_input_derivatives} establishes a diffeomorphism, implying that every $(x,u)$-flat two-input system is \mbox{$\varphi$-SFL} via minimal prolongations.
Moreover, the structure~\eqref{eq:prolong:two_input_derivatives} together with the relations~\eqref{eq:prolong:R_K_d_two_input} have proven valuable in several contexts: deriving necessary and sufficient flatness conditions for systems with $\ddif \leq 2$~\parencite{Gstottner:NecSuffCondDiffTwo:IJC:2023}, designing flatness-based tracking controls using quasi-static feedback of the original state $x$~\parencite{Gstottner:LinFlatTwoInput:IFACWC:2020,Gstottner:TrackingControl:SIGMA:2024}, constructing algorithms to identify flat-output components~\parencite{Hartl:AlgoGTF2:ICSTCC:2025}.

According to \textcite[][Proposition 3.20]{Gstottner:PhDThesis:2023}, such simple relations can even be found for a two-input system~\eqref{eq:prolong:fxu_2} with a flat output of the more general form
\begin{equation}\label{eq:prolong:fo_2_general}
	y^1 = \varphi^1(x,u_{[0,\nu^1]}), \qquad y^2 = \varphi^2(x,u_{[0,\nu^2]}) \, ,
\end{equation}
provided that the relative degrees are extended to negative values, which we refer to as \emph{generalized relative degrees} throughout.
If $\varphi^j$ depends explicitly on $u_{[\nu^j]}$ with $\nu^j\geq1$, we set $k^j=-\nu^j$, whereas for a component that does not depend on derivatives of the input, $k^j\geq0$ denotes its relative degree as before.
With this convention, the relations~\eqref{eq:prolong:R_K_d_two_input} hold for every flat output~\eqref{eq:prolong:fo_2_general} of a two-input system~\eqref{eq:prolong:fxu_2}.
Consequently, the multi-index $R$ and the differential difference $\ddiff{\varphi}$ are already determined by the state dimension $n$ and the relative degrees $K$ alone.

Another useful result from \textcite{Gstottner:PhDThesis:2023} is that two-input systems, where one flat-output component does not explicitly depend on time derivatives of $u$, are always $\varphi$-SFL via minimal prolongations, as the following theorem states.
\newpage
\begin{theorem}\label{thm:prolong:two_input_SFL}
	Let $y=(\varphi^1(x,u),\varphi^2(x,u_{[0,\nu^2]}))$ be a flat output of the two-input system~\eqref{eq:prolong:fxu_2}, let $k^1$ denote the relative degree of $\varphi^1$, and let $d=\ddiff{\varphi}$.
	Then, after applying the input transformation $(\hat u^1,\hat u^2)=(\varphi^1_{[k^1]}(x,u),u^2)$, with the inverse $u=\Phi_u(x,\hat u)$, and prolonging $\hat u^1$ $d$-fold, the resulting system
	\begin{equation}\label{eq:prolong:two_input_prolonged}
		\dot x = f\big(x,\Phi_u(x,\hat u)\big) \, , \qquad \dot{\hat u}^1_{[0,d-1]} = \hat u^1_{[1,d]} \, ,
	\end{equation}
	with the state $(x,\hat u^1_{[0,d-1]})$ and the input $(\hat u^1_{[d]},\hat u^2)$, is $\varphi$-SFL.
\end{theorem}

A proof of \Cref{thm:prolong:two_input_SFL} can be found in \parencite[][Theorem 3.22]{Gstottner:PhDThesis:2023}.
Note that the first component of the flat output must not depend on derivatives of the input, since it determines the input transformation.
\Cref{thm:prolong:two_input_SFL} provides a systematic test for candidates of flat-output components of two-input systems.
Given a candidate $\varphi^1(x,u)$, one applies the input transformation, prolongs $\hat u^1$, and checks the prolonged system for static feedback linearizability.
For a more detailed discussion of such procedures, see \Cref{sec:prolong:verification}.

Motivated by these applications, we aim to extend the structural results~\eqref{eq:prolong:two_input_derivatives} and~\eqref{eq:prolong:R_K_d_two_input} to systems with more than two inputs.
However, as the following example shows, the rather simple results for two-input systems cannot be generalized in a straightforward manner towards systems with more than two inputs \parencite[see also][Example 3.21]{Gstottner:PhDThesis:2023}.

\begin{exmpl}
	\label{ex:prolong:LTI_three_input_comparison}
	Consider the three-input systems
	\begin{equation}\label{eq:prolong:three_input_systems}
		\begin{aligned}
			&\text{(I)} & \hspace{0em}
			\dot x^1 &= u^1, &
			\dot x^2 &= u^2, &
			\dot x^3 &= x^4 + u^1, &
			\dot x^4 &= u^3, \\[1ex]
			&\text{(II)} & \hspace{0em}
			\dot x^1 &= u^1, &
			\dot x^2 &= u^2, &
			\dot x^3 &= x^4 + u^1 + u^2, &
			\dot x^4 &= u^3.\vspace{-1ex}
		\end{aligned}
	\end{equation}
	Both systems have $n=4$ states and the flat output \mbox{$\varphi = (x^1, x^2, x^3)$} with relative degrees \mbox{$K=(1,1,1)$}.
	However, for system (I) we have $R = (2,1,2)$ and thus \mbox{$\ddiff{\varphi} = 1$}, whereas for system (II) we have \mbox{$R = (2,2,2)$} and thus \mbox{$\ddiff{\varphi} = 2$}.
	This demonstrates that, unlike in the two-input case, the differential difference is not uniquely determined by $n$ and $K$ alone.
\end{exmpl}

%% file: MainMatter/06_prolongations/02_prolongations_mainResults.tex
\section{Static Feedback Linearizability via Minimal Prolongations}\label{sec:prolong:multiInput}

First, we present sufficient conditions for \mbox{$\varphi$-SFL} via minimal prolongations applicable to systems with an arbitrary number of inputs.
\begin{theorem}\label{thm:prolong:sufficient}
	A system~\eqref{eq:prolong:fxu} with a flat output~\eqref{eq:prolong:fo} and the associated differential difference $\ddiff{\varphi}$ is \mbox{$\varphi$-SFL} via minimal prolongations if there exists a partitioning of the components of the flat output \mbox{$y=(\varphi_1(x,u),\varphi_2(x,u_{[0,\nu]}))$} with corresponding multi-indices $K_1$ and \mbox{$R=(R_1, R_2)$}, such that the $m_1$ components $\varphi_1$ satisfy \mbox{$\rk \bigl(\pad{u}\varphi_{1,[K_1]}(x,u)\bigr)=m_1$}, \mbox{$R_1 > K_1$} and \mbox{$\idxsum{R_1} - \idxsum{K_1} = \ddiff{\varphi}$}.
	Applying any invertible input transformation of the form \mbox{$(\hat u_1, \hat u_2)=(\varphi_{1,[K_1]}(x,u),\Phi_{\hat u_2}(x,u))$} with a subsequent prolongation of $\hat u_1$ of order $D=R_1-K_1$ yields a system of the form~\eqref{eq:prolong:fxu_prolonged} that is SFL.
\end{theorem}
\begin{proof}
	Consider a system~\eqref{eq:prolong:fxu} with a flat output~\eqref{eq:prolong:fo} that satisfies the assumptions of \Cref{thm:prolong:sufficient}.
	Apply the input transformation \mbox{$(\hat u_1, \hat u_2)=(\varphi_{1,[K_1]}(x,u), u_2)$}, allow for permutations of the input components, and subsequently perform an \mbox{$(R_1-K_1)$-fold} prolongation of the transformed input components $\hat u_1$.
	Expressing the state $x_{\mathrm{p}}=(x, \hat u_{1,[0,R_1-K_1-1]})$ and input $u_{\mathrm{p}}=(\hat u_{1,[R_1-K_1]},\hat u_2)$ of the extended system in terms of the flat output yields the parameterization
	\begin{equation}\label{eq:prolong:thm_sufficient}
		\begin{aligned}
			(x, \hat u_{1,[0,R_1-K_1-1]}) & = \bigl(F_x(y_{[0,R-1]}), y_{1,[K_1,R_1-1]}\bigr), \\
			(\hat u_{1,[R_1-K_1]}, \hat u_2) & =  \bigl(y_{1,[R_1]}, F_{\hat u_2}(y_{[0,R]})\bigr) .
		\end{aligned}
	\end{equation}
	Despite the $(R_1-K_1)$-fold prolongation of the input components $\hat u_1$ in~\eqref{eq:prolong:thm_sufficient}, only derivatives of $y$ up to the orders $R$ occur.
	Given that \mbox{$\dim(x_{\mathrm{p}})=n+\idxsum{R_1}-\idxsum{K_1}=\idxsum{R}$} holds by assumption, it follows that~\eqref{eq:prolong:thm_sufficient} is a local diffeomorphism.
\end{proof}

\Cref{thm:prolong:sufficient} shows that if a suitable partition of the flat-output components exists, the derivatives $\varphi_{1,[K_1]}$ directly provide those transformed inputs whose prolongations yield a minimal extension for $\varphi$-SFL.
For $(x,u)$-flat systems, this yields the following derivative structure.
\begin{corollary}\label{cor:prolong:multiInputDerivatives}
	For $(x,u)$-flat systems of the form~\eqref{eq:prolong:fxu} that satisfy \Cref{thm:prolong:sufficient}, the derivatives of the flat-output components $\varphi_1$, with $\dim(\varphi_1)=m_1$, and $\varphi_2$, with $\dim(\varphi_2)=m-m_1$, up to the orders $R_1$ and $R_2$ are of the form
	\begin{equation}\label{eq:prolong:derivStructMultiInput}
		\begin{alignedat}{2}
			y_{1,[0,K_1-1]} & = \varphi_{1,[0,K_1-1]}(x), & \hspace{3em}
			y_{2,[0,K_2-1]} & =  \varphi_{2, [0,K_2-1]}(x), \\
			y_{1,[K_1]} & = \hat u_1, &
			y_{2,[K_2]} & =  \varphi_{2,[K_2]}(x,\hat u_{1}) , \\
			& \hspace{0.5em} \vdots && \hspace{0.5em} \vdots \\
			y_{1,[R_1-1]} & = \hat u_{1,[D-1]}, &
			y_{2,[R_2-1]} & = \varphi_{2,[R_2-1]}(x, \hat u_{1,[0,D-1]}), \\
			y_{1,[R_1]} & = \hat u_{1,[D]}, &
			y_{2,[R_2]} & = \varphi_{2,[R_2]}(x, \hat u_{1,[0,D]}, \hat u_{2})
		\end{alignedat}
	\end{equation}
	with $D=R_1-K_1$ satisfying $\idxsum{D}=\ddiff{\varphi}$ and $\rk \bigl(\pad{\hat u_2}\varphi_{2,[R_2]}\bigr)=m - m_1$.
\end{corollary}
\begin{proof}
	\Cref{cor:prolong:multiInputDerivatives} follows directly from~\eqref{eq:prolong:thm_sufficient}.
\end{proof}

The derivative structure given above generalizes the two-input case~\eqref{eq:prolong:two_input_derivatives} to multi-input systems for suitable partitions of the flat-output components.
Not all components of $\hat u_1$ need to appear explicitly in $\varphi_{2,[K_2]}$.
However, since $F_{\hat u_2}$ must depend explicitly on $y_{[R]}$ by~\eqref{eq:prolong:thm_sufficient}, all of $\hat u_{1,[0,D]}$ must occur among the arguments of $\varphi_{2,[K_2,R_2]}$.

\section[The \texorpdfstring{$(x,u)$}{(x,u)}-Flat Three-Input Case]%
{\boldmath The $(x,u)$-Flat Three-Input Case}
\label{sec:prolong:threeInput}

Having treated the general multi-input case, we now study \mbox{$\varphi$-SFL} of three-input systems~\eqref{eq:prolong:fxu_3} with an $(x,u)$-flat output~\eqref{eq:prolong:fo_3}.
Let \mbox{$K=(k^1,k^2,k^3)$} denote its relative degrees, \mbox{$R=(r^1,r^2,r^3)$} the highest derivative orders appearing in the corresponding flat parameterization, and $\ddiff{\varphi}$ its differential difference.
Since $\idxsum{K}=n$ would imply that the system is already \mbox{$\varphi$-SFL}, we assume \mbox{$\idxsum{K}<n$} and \mbox{$1 \leq \rk \bigl(\pad{u}\varphi_{[K]}\bigr)\leq 2$}, where the latter follows from the definition of flatness, specifically from~\eqref{eq:flatness:span_inclusions}.
We present our findings in form of three Theorems.
\Cref{thm:prolong:derivativeStructure} establishes the structure of the flat-output derivatives after a suitable input transformation, \Cref{thm:prolong:indexRelations} derives from this structure relations between $K$, $R$, and the differential difference in the sense of~\eqref{eq:prolong:R_K_d_two_input}, and \Cref{thm:prolong:characterization} builds on both to characterize \mbox{$\varphi$-SFL} via minimal prolongations.

\begin{theorem}\label{thm:prolong:derivativeStructure}
	Consider a system~\eqref{eq:prolong:fxu_3} with a flat output~\eqref{eq:prolong:fo_3}.
	After a possible relabeling of the inputs, let \mbox{$\hat u^1 = \varphi^1_{[k^1]}(x,u)$} replace $u^1$.
	The derivatives $\varphi_{[0,R]}$ then take the form
	\begin{equation}\label{eq:prolong:DS3}
		\tag{DS$_3$}
		\begin{alignedat}{2}
				y^1_{[0,k^1-1]} & = \varphi^1_{[0,k^1-1]}(x), & & \\
				y^1_{[k^1, r^1]} & = \hat{u}^1_{[0, r^1-k^1]}, & & \\[3ex]
				y^{2}_{[0,k^2-1]} & = \varphi^{2}_{[0,k^2-1]}(x), & \hspace{1em}
				y^{3}_{[0,k^3-1]} & = \varphi^{3}_{[0,k^3-1]}(x), \\
				y^{2}_{[k^2]} &
				= \varphi^{2}_{[k^2]}( x, \hat u^1 ), &
				y^{3}_{[k^3]} &
				= \varphi^{3}_{[k^3]}( x, \hat u^1 ), \\[-1ex]
				& \hspace{0.5em} \vdots
				&& \hspace{0.5em} \vdots \\[-1ex]
				y^{2}_{[p^2]} &
				= \varphi^2_{[p^2]}(x, \hat u^1_{[0,p^2-k^2]}, u^2), &
				y^{3}_{[p^3]} &
				= \varphi^{3}_{[p^3]}( x, \hat u^1_{[0,p^3-k^3]}, u^2), \\
				& \hspace{0.5em} \vdots
				&& \hspace{0.5em} \vdots \\[-1ex]
				y^{2}_{[p^2+s]} & =
				\varphi^2_{[p^2+s]}(x, \hat u^1_{[0,p^2-k^2+s]}, u^2_{[0,s]}, u^3), &
				y^{3}_{[p^3+s]} & =
				\varphi^{3}_{[p^3+s]}( x, \hat u^1_{[0,p^3-k^3+s]}, u^2_{[0,s]}, u^3), \\
				& \hspace{0.5em} \vdots
				&& \hspace{0.5em} \vdots \\
				y^{2}_{[r^2-1]} & =
				\varphi^2_{[r^2-1]}(x, \hat u^1_{[0,r^2-k^2-1]}, &
				y^{3}_{[r^3-1]} & =
				\varphi^{3}_{[r^3-1]}( x, \hat u^1_{[0,r^3-k^3-1]}, \\
				&
				\hspace{1.5em} u^2_{[0,r^2-p^2-1]}, u^3_{[0,r^2-p^2-s-1]}), & &
				\hspace{1.5em} u^2_{[0,r^3-p^3-1]}, u^3_{[0,r^3-p^3-s-1]} ), \\
				y^{2}_{[r^2]} & =
				\varphi^2_{[r^2]}(x, \hat u^1_{[0,r^2-k^2]}, &
				y^{3}_{[r^3]} & =
				\varphi^{3}_{[r^3]}( x, \hat u^1_{[0,r^3-k^3]}, \\
				& \hspace{1.5em} u^2_{[0,r^2-p^2]}, u^3_{[0,r^2-p^2-s]}), & &
				\hspace{1.5em} u^2_{[0,r^3-p^3]}, u^3_{[0,r^3-p^3-s]} ) \, .
			\end{alignedat}
	\end{equation}
	Here, after a possible relabeling of $u^2$ and $u^3$, $p^2$ and $p^3$ denote the smallest derivative orders at which $\varphi^j_{[p^j]}$, \mbox{$j\in\{2,3\}$}, explicitly depend on $u^2$, and $s \geq 0$ is the smallest integer such that $\varphi^j_{[p^j+s]}$, \mbox{$j\in\{2,3\}$}, explicitly depend on $u^3$.
\end{theorem}

\begin{proof}
	By definition of the relative degree, $\varphi^1_{[k^1]}$ depends explicitly on at least one input component, which, after relabeling, can be taken as $u^1$.
	Replacing $u^1$ by \mbox{$\hat u^1 = \varphi^1_{[k^1]}(x,u)$} is therefore always possible, and the derivatives of $\varphi^1$ take the form \mbox{$y^1_{[0,k^1-1]} = \varphi^1_{[0,k^1-1]}(x)$} and \mbox{$y^1_{[k^1,r^1]} = \hat u^1_{[0,r^1-k^1]}$}.
	Relabeling $u^2$ and $u^3$ if necessary, let $p^2$ denote the smallest derivative order at which $\varphi^2_{[p^2]}$ explicitly depends on $u^2$.
	For the rank-two case, the flat-output components can always be relabeled such that \mbox{$p^2=k^2$}.
	Consider the prolonged system
	\begin{equation}\label{eq:prolong:proofProlonged}
		\dot x = f(x, \hat u^1, u^2, u^3), \qquad
		\dot{\hat u}^1_{[0,r^1-k^1-1]} = \hat u^1_{[1,r^1-k^1]}
	\end{equation}
	with the state \mbox{$x_{\mathrm{p}}=(x,\hat u^1_{[0,r^1-k^1-1]})$} and the input \mbox{$u_{\mathrm{p}}=(\hat u^1_{[r^1-k^1]},u^2,u^3)$}.
	Note that the prolonged system~\eqref{eq:prolong:proofProlonged} is still flat with the original (minimal) multi-index $R$.
	Next, we apply the input transformation \mbox{$\hat u^2 = \varphi^2_{[p^2]}$}, which is static for~\eqref{eq:prolong:proofProlonged}, and thereby replace $u^2$.
	Consequently, the derivatives $\varphi^1_{[0,r^1]}$ remain unchanged, whereas the derivatives $\varphi^j_{[0,r^j]}$, \mbox{$j\in\{2,3\}$}, take the form
	\begin{equation}\label{eq:prolong:proofDerivatives}
		\begin{alignedat}{2}
			y^2_{[0,p^2-1]} & = \varphi^2_{[0,p^2-1]}(x_{\mathrm{p}}), & \hspace{3em}
			y^3_{[0,p^3-1]} & = \varphi^3_{[0,p^3-1]}(x_{\mathrm{p}}), \\
			y^{2}_{[p^2]} & = \hat u^2, &
			y^{3}_{[p^3]} & = \varphi^{3}_{[p^3]}( x_{\mathrm{p}}, \hat u^2 ), \\
			& \hspace{0.5em} \vdots && \hspace{0.5em} \vdots \\
			y^{2}_{[r^2-1]} & = \hat u^2_{[r^2-p^2-1]}, &
			y^{3}_{[r^3-1]} & = \varphi^{3}_{[r^3-1]}( x_{\mathrm{p}}, \hat u^2_{[0,r^3-p^3-1]}), \\
			y^{2}_{[r^2]} & = \hat u^2_{[r^2-p^2]}, &
			y^{3}_{[r^3]} & = \varphi^{3}_{[r^3]}( x_{\mathrm{p}}, \hat u^1_{[r^1-k^1]}, \hat u^2_{[0,r^3-p^3]}, u^3 ),
		\end{alignedat}
	\end{equation}
	where $p^3$ is the smallest derivative order such that $\varphi^3_{[p^3]}$ explicitly depends on $\hat u^2$.
	Since \mbox{$\hat u^2 = \varphi^2_{[p^2]}(x_{\mathrm{p}},u^2)$} is invertible with respect to $u^2$, this order coincides with the smallest order at which $\varphi^3_{[p^3]}$ explicitly depends on $u^2$.
	The functions $\varphi^3_{[p^3,r^3-1]}$ depend solely on $x_{\mathrm{p}}$ and $\hat u^2_{[0,r^3-p^3-1]}$, since $R$ is by assumption the minimal multi-index for which~\eqref{eq:flatness:defn_flat_para} holds.
	Indeed, if the first occurrence of $u^3$ were in $\varphi^3_{[q]}$ for some \mbox{$p^3 \leq q \leq r^3-1$}, then the differentials $\dif\varphi^3_{[q,r^3-1]}$ contain nonzero components in the directions $\dif u^3_{[0,r^3-q-1]}$ that do not appear in $\dif\varphi^1_{[0,r^1-1]}$ or $\dif\varphi^2_{[0,r^2-1]}$.
	Hence, these components cannot be canceled by linear combinations within \mbox{$\spn\bigl(\dif\varphi_{[0,R-1]}\bigr)$}, contradicting \mbox{$\spn\bigl(\dif x_{\mathrm{p}}\bigr) \subset \spn\bigl(\dif \varphi_{[0,R-1]}\bigr)$}.
	For the case that $\varphi^2_{[p^2+s]}$ explicitly depends on $u^3$, plugging \mbox{$\hat u^2_{[0,s]} = \varphi^2_{[p^2,p^2+s]}(x_{\mathrm{p}}, u^2_{[0,s]}, u^3)$} into \mbox{$\varphi^3_{[p^3+s]}(x_{\mathrm{p}}, \hat u^2_{[0,s]})$} implies that $\varphi^3_{[p^3+s]}$ also explicitly depends on $u^3$.
	Conversely, if none of the functions $\varphi^2_{[k^2,r^2]}$ explicitly depends on $u^3$, then, by an analogous argument, it follows that $u^3$ must exclusively appear in $\varphi^3_{[r^3]}$.
	Finally, by the chain rule we obtain~\eqref{eq:prolong:DS3}.
\end{proof}

Accordingly,~\eqref{eq:prolong:DS3} describes the general structure of the flat-output derivatives of any $(x,u)$-flat three-input system once the input transformation \mbox{$\hat u^1 = \varphi^1_{[k^1]}(x,u)$} replacing $u^1$ has been applied.
Based on this structure, the following theorem relates the multi-indices $K$ and $R$ and the differential difference in the sense of~\eqref{eq:prolong:R_K_d_two_input}.

\begin{theorem}\label{thm:prolong:indexRelations}
	Consider a system~\eqref{eq:prolong:fxu_3} with a flat output~\eqref{eq:prolong:fo_3} whose derivatives $\varphi_{[0,R]}$ take the form~\eqref{eq:prolong:DS3}.
	Then the multi-indices $R$, $K$, and $(p^2,p^3)$ satisfy the following relations:
	\begin{enumerate}[label=\roman*)]
		\item \label{thm:prolong:indexRelations:rp}$r^2-p^2 = r^3-p^3$,
		\item \label{thm:prolong:indexRelations:ddiff}$\ddiff{\varphi} = (r^1-k^1)+(r^2-p^2)$,
		\item \label{thm:prolong:indexRelations:n}$n=k^1 + p^2 + r^3$, and
		\item \label{thm:prolong:indexRelations:rkcoincide}among the three differences $r^i-k^i$, \mbox{$1 \leq i \leq 3$}, the two largest always coincide.
	\end{enumerate}
\end{theorem}

\begin{proof}
	We prove each item of the theorem.
	For items~\ref{thm:prolong:indexRelations:rp}--\ref{thm:prolong:indexRelations:n}, we consider the exterior derivative of \mbox{$\varphi^1_{[0,r^1]}=(\varphi^1_{[0,k^1-1]}(x), \hat u^1_{[0,r^1-k^1]})$} and of~\eqref{eq:prolong:proofDerivatives}.

	\emph{Item~\ref{thm:prolong:indexRelations:rp}:}
	It follows that the components in directions $\dif \hat u^2_{[1,r^j-p^j]}$, \mbox{$j\in\{2,3\}$}, can only cancel within \mbox{$\spn\bigl(\dif\varphi_{[0,R]}\bigr)$} if \mbox{$r^2-p^2 = r^3-p^3$}.
	Otherwise,~\eqref{eq:flatness:span_inclusions} would be contradicted.

	\emph{Items~\ref{thm:prolong:indexRelations:ddiff} and~\ref{thm:prolong:indexRelations:n}:}
	By eliminating all terms involving \mbox{$\dif \hat u^1_{[0,r^1-k^1-1]}$} and \mbox{$\dif \hat u^2_{[0,r^2-p^2-1]}$} in \mbox{$\dif \varphi_{[0,R-1]}$} one obtains a total of \mbox{$k^1 + p^2 + r^3$} one-forms contained in $\spn\bigl(\dif x\bigr)$.
	Hence, \mbox{$n < k^1 + p^2 + r^3$} would imply linear dependence, contradicting flatness.
	Conversely, \mbox{$n > k^1 + p^2 + r^3$} would imply \mbox{$\spn\bigl(\dif x\bigr) \not\subset \spn\bigl(\dif \varphi_{[0,R-1]}\bigr)$}.
	Consequently, the state dimension is given by \mbox{$n = k^1 + p^2 + r^3$}, and from \mbox{$\ddiff{\varphi}=\idxsum{R}-n$} the relation \mbox{$\ddiff{\varphi} = (r^1-k^1)+(r^2-p^2)$} follows directly.

	\emph{Item~\ref{thm:prolong:indexRelations:rkcoincide}:}
	Let us take the exterior derivative of~\eqref{eq:prolong:DS3}.
	First assume without loss of generality that \mbox{$r^1-k^1 < r^2-k^2$}.
	If additionally \mbox{$r^2-k^2 \neq r^3-k^3$}, say \mbox{$r^2-k^2 < r^3-k^3$}, then \mbox{$p^2-k^2 < p^3-k^3$} because of item~\ref{thm:prolong:indexRelations:rp}.
	As a result, $\dif \varphi^3_{[r^3]}$ would contain components in the directions \mbox{$\dif \hat u^1_{[r^2-k^2+1, r^3-k^3]}$} that cannot be canceled by any linear combination within \mbox{$\spn\bigl(\dif \varphi_{[0,R]}\bigr)$}, contradicting~\eqref{eq:flatness:span_inclusions}.
	The case \mbox{$r^2-k^2 > r^3-k^3$} is ruled out analogously.
	Thus \mbox{$r^1-k^1 < r^2-k^2$} implies \mbox{$r^2-k^2 = r^3-k^3$}.
	Hence, among the differences \mbox{$r^i-k^i$}, only one can be strictly smaller while the two largest coincide.
\end{proof}

The relations of \Cref{thm:prolong:indexRelations} generalize the two-input identities~\eqref{eq:prolong:R_K_d_two_input} and will prove useful, \eg for verifying flat-output candidates in \Cref{sec:prolong:verification}.
Moreover, item~\ref{thm:prolong:indexRelations:rkcoincide} implies that the flat-output components can always be relabeled such that
\begin{equation}\label{eq:prolong:arrangement}
	r^1-k^1 = r^3-k^3 \geq r^2-k^2
\end{equation}
holds.
For components arranged in this way, the following theorem characterizes \mbox{$\varphi$-SFL} via minimal prolongations.

\begin{theorem}\label{thm:prolong:characterization}
	Consider a system~\eqref{eq:prolong:fxu_3} with a flat output~\eqref{eq:prolong:fo_3} whose components are arranged such that~\eqref{eq:prolong:arrangement} holds.
	The system is \mbox{$\varphi$-SFL} via minimal prolongations with
	\begin{equation}\label{eq:prolong:inputTrf}
		(\hat u^1,\hat u^2,\hat u^3)=
		\bigl(\varphi^1_{[k^1]}(x,u),
		\Phi_{\hat u^2}(x,u),
		\Phi_{\hat u^3}(x,u)\bigr)
	\end{equation}
	if and only if one of the following conditions holds:
	\begin{enumerate}[label=\roman*)]
		\item \label{thm:prolong:characterization:a} \mbox{$r^1-k^1 = \ddiff{\varphi}$}, in which case \mbox{$\hat u_1 = (\hat u^1)$} and \mbox{$D = (r^1-k^1)$} for any invertible transformation~\eqref{eq:prolong:inputTrf}.
		\item \label{thm:prolong:characterization:b} \mbox{$r^1-k^1 < \ddiff{\varphi}$} and there exists a transformation \mbox{$\hat u^2 = \Phi_{\hat u^2}(x, u)$} such that, after applying~\eqref{eq:prolong:inputTrf}, the derivatives $\varphi_{[0,R]}$ take the form~\eqref{eq:prolong:DS3} with $u^2, u^3$ replaced by $\hat u^2, \hat u^3$ and with \mbox{$s = r^2-p^2$}, \ie $\hat u^3$ appears exclusively in $\varphi^2_{[r^2]}$ and/or $\varphi^3_{[r^3]}$.
		Then the system is \mbox{$\varphi$-SFL} with \mbox{$\hat u_1 = (\hat u^1, \hat u^2)$} and \mbox{$D = (r^1-k^1,\, r^2-p^2)$}.
	\end{enumerate}
\end{theorem}

\begin{proof}
	Consider an invertible input transformation of the form~\eqref{eq:prolong:inputTrf}.

	\emph{Case~\ref{thm:prolong:characterization:a}:}
	If \mbox{$r^1 - k^1 = \ddiff{\varphi}$}, then item~\ref{thm:prolong:indexRelations:ddiff} of \Cref{thm:prolong:indexRelations} yields \mbox{$r^2 - p^2 = r^3 - p^3 = 0$}, meaning \mbox{$p^2 = r^2$} and \mbox{$p^3 = r^3$}.
	Thus, $u^2$ and $u^3$ first appear at the orders $r^2$ and $r^3$, respectively.
	The structure~\eqref{eq:prolong:DS3} then shows that the map \mbox{$(x, \hat u^1_{[0,r^1-k^1]}, \hat u^2, \hat u^3) \mapsto \varphi_{[0,R]}$} is a diffeomorphism, as the number of variables on both sides coincides and $\dif \varphi_{[0,R]}$ are linearly independent.
	Hence, extending the original system by \mbox{$d^1 = r^1 - k^1$} prolongations of $\hat u^1$ renders the system \mbox{$\varphi$-SFL} via minimal prolongations with \mbox{$D = (r^1 - k^1)$} for any invertible transformation~\eqref{eq:prolong:inputTrf}.

	\emph{Case~\ref{thm:prolong:characterization:b}:}
	If \mbox{$r^1 - k^1 < \ddiff{\varphi}$}, then \mbox{$r^2 - p^2 = r^3 - p^3 > 0$}.
	For the system to be \mbox{$\varphi$-SFL} via minimal prolongations with an input transformation of the form~\eqref{eq:prolong:inputTrf}, there must exist a transformation \mbox{$\hat u^2 = \Phi_{\hat u^2}(x, \hat u^1, u^2, u^3)$} such that $\varphi^2_{[p^2,r^2-1]}$ and $\varphi^3_{[p^3,r^3-1]}$ can be expressed entirely in terms of $x$, $\hat u^1_{[0,r^1-k^1-1]}$, and $\hat u^2_{[0,r^2-p^2-1]}$.
	That means, after such a transformation, the integer $s$ in~\eqref{eq:prolong:DS3} is given by \mbox{$s = r^2-p^2$}.
	If such a $\hat u^2$ exists, the map \mbox{$(x, \hat u^1_{[0,r^1-k^1]}, \hat u^2_{[0,r^2-p^2]}, \hat u^3) \mapsto \varphi_{[0,R]}$} is a diffeomorphism, and \mbox{$D = (r^1-k^1, r^2-p^2)$}.
	Conversely, if no such $\hat u^2$ exists, then the dependence of $u^2, u^3$ and their derivatives in $\varphi_{[0,R-1]}$ cannot be captured by a single prolonged input, and the system is not \mbox{$\varphi$-SFL} via minimal prolongations for any transformation of the form~\eqref{eq:prolong:inputTrf}.
\end{proof}

While \Cref{thm:prolong:derivativeStructure,thm:prolong:indexRelations,thm:prolong:characterization} hold regardless of \mbox{$\rk \bigl(\pad{u}\varphi_{[K]}\bigr)$}, the following propositions address the cases \mbox{$\rk \bigl(\pad{u}\varphi_{[K]}\bigr) = 1$} and \mbox{$\rk \bigl(\pad{u}\varphi_{[K]}\bigr) = 2$} separately.
For rank one, \Cref{prop:prolong:rearrangement} clarifies that~\eqref{eq:prolong:inputTrf} is only meaningful when the flat-output components are arranged according to~\eqref{eq:prolong:arrangement}.

\begin{proposition}\label{prop:prolong:rearrangement}
	Consider a system~\eqref{eq:prolong:fxu_3} with a flat output~\eqref{eq:prolong:fo_3} satisfying \mbox{$\rk \bigl(\pad{u}\varphi_{[K]}\bigr)=1$}.
	If the flat-output components are arranged such that \mbox{$r^1-k^1 < r^2-k^2 = r^3-k^3$}, \ie such that~\eqref{eq:prolong:arrangement} is not met, then there exists no input transformation of the form~\eqref{eq:prolong:inputTrf} such that the given system can be rendered \mbox{$\varphi$-SFL} via minimal prolongations of the newly chosen inputs.
\end{proposition}

\begin{proof}
	Independently of the differences \mbox{$r^i-k^i$}, after applying the input transformation \mbox{$\hat u^1 = \varphi^1_{[k^1]}$}, the time derivatives $\varphi_{[0,R]}$ take the form~\eqref{eq:prolong:DS3}.
	Rendering the system \mbox{$\varphi$-SFL} via minimal prolongations requires extending the state $x$ by time derivatives of suitably transformed inputs $\hat u^1, \hat u^2$ such that the map
	\begin{equation}\label{eq:prolong:mapRankOne}
		(x, \hat u^1_{[0,d^1-1]}, \hat u^2_{[0,d^2-1]}) \mapsto \varphi_{[0,R-1]},
	\end{equation}
	with local codomain coordinates $y_{[0,R-1]}$, becomes a diffeomorphism, \ie such that the number of variables matches on both sides.
	The assumption \mbox{$r^1-k^1 < r^2-k^2 = r^3-k^3$} implies that the functions $\varphi^j_{[k^j,r^j]}$, \mbox{$j\in\{2,3\}$}, depend explicitly on $\hat u^1_{[0,r^2-k^2]}$.
	Thus, $\hat u^1$ must be prolonged by at least \mbox{$r^2-k^2 > r^1-k^1$}, which implies \mbox{$r^1-k^1 < \ddiff{\varphi}$} and consequently \mbox{$r^2-p^2 > 0$} by item~\ref{thm:prolong:indexRelations:ddiff} of \Cref{thm:prolong:indexRelations}.
	Moreover, there must exist a suitable transformation \mbox{$\hat u^2 = \Phi_{\hat u^2}(x, \hat u^1, u^2, u^3)$} as described in item~\ref{thm:prolong:characterization:b} of \Cref{thm:prolong:characterization}, implying \mbox{$d^2 = r^2-p^2$}.
	Hence,
	\begin{equation*}
		n + (r^2-k^2) + (r^2-p^2) > n + (r^1-k^1) + (r^2-p^2) = \idxsum{R}
	\end{equation*}
	holds for the total number of variables and thereby contradicts the requirement that~\eqref{eq:prolong:mapRankOne} is a diffeomorphism.
\end{proof}

For rank two, the following proposition shows that \mbox{$\varphi$-SFL} via minimal prolongations is always achievable, with the input transformation given directly by flat-output derivatives.

\begin{proposition}\label{prop:prolong:rankTwo}
	Consider a system~\eqref{eq:prolong:fxu_3} with a flat output~\eqref{eq:prolong:fo_3} whose components are arranged such that~\eqref{eq:prolong:arrangement} holds.
	If \mbox{$\rk \bigl(\pad{u}\varphi_{[K]}\bigr) = 2$}, then
	\begin{enumerate}[label=\roman*)]
		\item \label{prop:prolong:rankTwo:a} the system and $\varphi$ satisfy the assumptions of \Cref{thm:prolong:sufficient} with \mbox{$\varphi_1=(\varphi^1, \varphi^2)$}, \mbox{$\varphi_2=\varphi^3$}, \mbox{$\rk \bigl(\pad{u}\varphi_{1,[K_1]}(x,u)\bigr)=2$} and \mbox{$(r^1-k^1) + (r^2-k^2) = \ddiff{\varphi}$},
		\item \label{prop:prolong:rankTwo:b} after applying any invertible input transformation of the form \mbox{$(\hat u^1, \hat u^2, \hat u^3)=(\varphi^1_{[k^1]}(x,u), \varphi^2_{[k^2]}(x,u), \Phi_{\hat u^3}(x,u))$} the flat-output derivatives take the form~\eqref{eq:prolong:derivStructMultiInput} with \mbox{$\hat u_1 = (\hat u^1, \hat u^2)$}, \mbox{$\hat u_2 = \hat u^3$}, and \mbox{$D=(r^1-k^1, r^2 - k^2)$}, and
		\item \label{prop:prolong:rankTwo:c} a prolongation of \mbox{$\hat u_1=(\hat u^1, \hat u^2)$} of order \mbox{$D=(r^1-k^1, r^2 - k^2)$} yields a system~\eqref{eq:prolong:fxu_prolonged} that is \mbox{$\varphi$-SFL}.
	\end{enumerate}
\end{proposition}

\begin{proof}
	Consider an $(x,u)$-flat three-input system~\eqref{eq:prolong:fxu_3} with \mbox{$\rk \bigl(\pad{u}\varphi_{[K]}\bigr) = 2$} where~\eqref{eq:prolong:arrangement} holds and the input transformation \mbox{$\hat u^1 = \varphi^1_{[k^1]}$} has been applied.
	Using item~\ref{thm:prolong:indexRelations:rkcoincide} of \Cref{thm:prolong:indexRelations} we distinguish two cases.

	\emph{Case \mbox{$r^2-k^2=r^3-k^3$}:}
	Since \mbox{$p^2=k^2$} and \mbox{$p^3=k^3$}, the function $\varphi^2_{[k^2]}$ depends explicitly on $u^2$, which together with \mbox{$\hat u^1 = \varphi^1_{[k^1]}$} yields \mbox{$\rk \bigl(\pad{u}\varphi_{1,[K_1]}\bigr) = 2$}.

	\emph{Case \mbox{$r^2-k^2 < r^3-k^3$}:}
	With \mbox{$p^2-k^2 < p^3-k^3$}, it follows that \mbox{$p^2=k^2$} and thus \mbox{$\rk \bigl(\pad{u}(\varphi^1_{[k^1]}, \varphi^2_{[k^2]})\bigr) = 2$}.

	In both cases, the proposition follows from \Cref{thm:prolong:sufficient,thm:prolong:indexRelations}.
\end{proof}

\section{Verification and Completion of Flat-Output Candidates}
\label{sec:prolong:verification}

Finding flat outputs remains a nontrivial task.
In some cases, a flat output can be found by physical insight.
In others, algorithmic procedures or geometric characterizations---such as those discussed in \Cref{ch:2GTF,ch:MCTF}---yield flat outputs or at least candidate functions for their components.
In the latter case, it remains to verify whether these functions are indeed components of a flat output and, if they do not already constitute a full $m$-tuple, to complete them accordingly.
In general, this is not straightforward, since the multi-index $R$ of the associated flat parameterization is not known in advance.
In the following, we show that the property of being \mbox{$\varphi$-SFL} via minimal prolongations simplifies this task considerably.

\subsection{Two-Input Systems}

A given pair of candidate functions $\big(\varphi^1(x,u_{[0,\nu^1]}),\varphi^2(x,u_{[0,\nu^2]})\big)$ for a two-input system~\eqref{eq:prolong:fxu_2} can be verified directly.
For this purpose, one first determines the generalized relative degrees $K$ and computes $R$ according to~\eqref{eq:prolong:R_K_d_two_input}.
It then suffices to prove that
\begin{equation}\label{eq:prolong:nec_suf_flat}
	\spnb{\dif x} \subset \spnb{\dif \varphi_{[0,R-1]}},
\end{equation}
which ensures that the state can be reconstructed from the flat output and its derivatives.\footnote{That the input $u$ can then be expressed in terms of $\varphi_{[0,R]}$ follows from \eqref{eq:flatness:fxu}, provided that $\rk \bigl(\pad{u} f\bigr)=m$.}

Verifying whether a single candidate function $\varphi^1(x,u)$ is a component of a flat output \mbox{$y=\big(\varphi^1(x,u), \varphi^2(x,u_{[0,\nu^2]})\big)$} is more involved, since the order $\nu^2$ of the input derivatives in the second component is unknown.
For a fixed $\nu^2$, however, the generalized relative degree $k^2=-\nu^2$ is determined, and \eqref{eq:prolong:R_K_d_two_input} yields the differential difference $\ddiff{\varphi}=n-k^1+\nu^2$.
\Cref{thm:prolong:two_input_SFL} then yields the following test \parencite[see also][for a similar approach for $m$-input systems, where $m-1$ candidate functions are completed to a flat output]{Rathinam:TestDiffFlatness:IFACWC:1996}.

\begin{algorithm}\label{alg:prolong:ident_second_comp}
	Consider a two-input system~\eqref{eq:prolong:fxu_2}.
	Let $\varphi^1(x,u)$ be a candidate for a component of a flat output
	\begin{equation}\label{eq:prolong:two_input_candidate}
		y=\big(\varphi^1(x,u), \varphi^2(x,u_{[0,\nu^2]})\big)
	\end{equation}
	with some $\nu^2 \geq 0$.
	Then, proceed as follows.
	\begin{enumerate}[label=\arabic*)]
		\item Determine the relative degree $k^1$ of $\varphi^1$ and compute $d = \ddiff{\varphi} = n-k^1+\nu^2$ from~\eqref{eq:prolong:R_K_d_two_input} with $k^2=-\nu^2$.
		Introduce the invertible input transformation $(\hat u^1, \hat u^2) = \big( \varphi^1_{[k^1]}(x,u), u^2 \big)$, relabeling the inputs if necessary, which results in a system of the form $\dot x = \hat{f}(x,\hat u^1, \hat u^2)$.

		\item Prolong the new input $\hat u^1$ $d$-fold, which leads to the prolonged system
		\begin{equation}\label{eq:prolong:prolonged_candidate}
			\dot{x} = \hat f(x,\hat u^1, \hat u^2) \, , \qquad
			\dot{\hat u}^1_{[0,d-1]} = \hat u^1_{[1,d]} \, ,
		\end{equation}
		with the state $(x, \hat u^1_{[0,d-1]})$ and the input $(\hat u^1_{[d]}, \hat u^2)$.
		If~\eqref{eq:prolong:prolonged_candidate} is not control-affine, prolong both of its inputs once more, which yields a control-affine system and leaves the differential difference unchanged.

		\item Denote the drift and the input vector fields of the resulting control-affine system by $f_\mathrm{p}$, $g_{\mathrm{p},1}$, and $g_{\mathrm{p},2}$, and apply the well-known test for static feedback linearizability.
		To this end, compute the distributions
		\begin{equation*}
			\Ed_1 = \spn\{g_{\mathrm{p},1}, g_{\mathrm{p},2}\} \, , \qquad \Ed_{i} = \Ed_{i-1} + [f_\mathrm{p}, \Ed_{i-1}] \, , \quad i \geq 2 \, ,
		\end{equation*}
		and check their involutivity and ranks \parencite[see \eg][]{Nijmeijer:NonlinearSystems:1990}.

		\item If the prolonged system is static feedback linearizable, then each of its linearizing outputs is a flat output of~\eqref{eq:prolong:fxu_2}, and a second component compatible with $\varphi^1$ is obtained from any such output.

		\item If the prolonged system is not static feedback linearizable, then $\varphi^1$ is not the first component of a flat output of the form~\eqref{eq:prolong:two_input_candidate}.
		Either increase $\nu^2$ or repeat the procedure with a different candidate.
	\end{enumerate}
\end{algorithm}

\begin{remark}
	Since $\nu^2$ may also serve as an upper bound for the time derivatives of $u$ in $\varphi^2$, applying the presented algorithm completes candidate functions $\varphi^1$ to a flat output $\varphi$ with $\ddiff{\varphi} \leq n - k^1 + \nu^2$.
\end{remark}

\subsection{Three-Input Systems}

Next, we demonstrate how the structural results of \Cref{thm:prolong:derivativeStructure,thm:prolong:indexRelations} can be used to verify flat-output candidates.
To this end, we first establish how the multi-index $R$ can be determined from $K$, $p^2$, and $p^3$ alone.

\begin{lemma}\label{lem:prolong:multiIndexR}
	Consider a system~\eqref{eq:prolong:fxu_3} with a flat output~\eqref{eq:prolong:fo_3} whose derivatives $\varphi_{[0,R]}$ take the form~\eqref{eq:prolong:DS3}.
	If the flat-output components are arranged such that~\eqref{eq:prolong:arrangement} holds, then the multi-index $R$ is given by
	\begin{equation}\label{eq:prolong:R_from_KP}
		R = (n-k^3-p^2,\;
		n-k^1-p^3,\;
		n-k^1-p^2).
	\end{equation}
\end{lemma}

\begin{proof}
	Combining items~\ref{thm:prolong:indexRelations:rp} and~\ref{thm:prolong:indexRelations:n} of \Cref{thm:prolong:indexRelations} yields
	\begin{equation*}\label{eq:prolong:n_eq_kpr}
		n = k^1 + p^2 + r^3 = k^1 + p^3 + r^2 \, ,
	\end{equation*}
	from which $r^2 = n - k^1 - p^3$ and $r^3 = n - k^1 - p^2$ follow directly.
	For $r^1$, using $\ddiff{\varphi} = \idxsum{R} - n$ together with item~\ref{thm:prolong:indexRelations:ddiff} of \Cref{thm:prolong:indexRelations} gives $r^1 = n - k^3 - p^2$, where the arrangement~\eqref{eq:prolong:arrangement}, \ie $r^1-k^1 = r^3-k^3$, was used.
\end{proof}

Since the multi-index $R$ need no longer be guessed, the derivative structure~\eqref{eq:prolong:DS3} together with \Cref{lem:prolong:multiIndexR} yields a systematic verification procedure.

\begin{algorithm}\label{alg:prolong:verify_three_input}
	Let $\varphi(x,u)=(\varphi^1,\varphi^2,\varphi^3)$ be a candidate triple for a flat output of~\eqref{eq:prolong:fxu_3}.
	Steps~1)--7) determine the multi-index $R$ that $\varphi$ necessarily possesses if it is a flat output, and step~8) decides whether it is one.%
	\footnote{Steps~\ref{alg:prolong:step2} and~\ref{alg:prolong:step3} may require a relabeling of the inputs $(u^1,u^2,u^3)$.}
	\begin{enumerate}[label=\arabic*)]
		\item \label{alg:prolong:step1} Compute the relative degrees $K = (k^1, k^2, k^3)$.

		\item \label{alg:prolong:step2} Apply the input transformation $\hat u^1 = \varphi^1_{[k^1]}(x,u)$ to replace $u^1$.

		\item \label{alg:prolong:step3} Differentiate $\varphi^2$ and $\varphi^3$ with respect to time until $u^2$ explicitly appears, thereby determining $p^2$ and $p^3$.

		\item \label{alg:prolong:step4} If $p^2-k^2 < p^3-k^3$, the components already satisfy~\eqref{eq:prolong:arrangement}.
		Proceed with step~\ref{alg:prolong:step7}.

		\item \label{alg:prolong:step5} If $p^2-k^2 > p^3-k^3$, permute $\varphi^2$ and $\varphi^3$.
		Once permuted, $p^2-k^2 < p^3-k^3$ and thus the components satisfy~\eqref{eq:prolong:arrangement}.
		Proceed with step~\ref{alg:prolong:step7}.

		\item \label{alg:prolong:step6} If $p^2-k^2 = p^3-k^3$, permute $\varphi^1$ and $\varphi^2$.
		Since this changes $\hat u^1$, repeat steps~\ref{alg:prolong:step2} and~\ref{alg:prolong:step3} for the permuted components with the original inputs $u$ in order to obtain the new orders $p^2$ and $p^3$.
		Proceed with step~\ref{alg:prolong:step7}.

		\item \label{alg:prolong:step7} By \Cref{lem:prolong:multiIndexR}, the multi-index $R$ is given by~\eqref{eq:prolong:R_from_KP}.

		\item \label{alg:prolong:step8} Compute $\varphi_{[0,R-1]}$ and check~\eqref{eq:prolong:nec_suf_flat}.
		If it holds, $\varphi$ is a flat output with multi-index $R$, otherwise it is not a flat output of~\eqref{eq:prolong:fxu_3}.
	\end{enumerate}
\end{algorithm}

The case distinction in steps~\ref{alg:prolong:step4}--\ref{alg:prolong:step6} is decisive.
By item~\ref{thm:prolong:indexRelations:rp} of \Cref{thm:prolong:indexRelations}, the identity $r^2-p^2 = r^3-p^3$ implies that the difference $(r^2-k^2)-(r^3-k^3)$ coincides with $(p^2-k^2)-(p^3-k^3)$.
Together with item~\ref{thm:prolong:indexRelations:rkcoincide}, the ordering of the differences $r^i-k^i$ is therefore already determined by $K$, $p^2$, and $p^3$, so that the arrangement~\eqref{eq:prolong:arrangement} can be established without knowing $R$.

%% file: MainMatter/06_prolongations/03_prolongations_examples.tex
\section{Examples}\label{sec:prolong:examples}

This section illustrates \Cref{thm:prolong:derivativeStructure}--\Cref{thm:prolong:characterization} via an academic example followed by a physically inspired example demonstrating \Cref{prop:prolong:rankTwo}.

\begin{exmpl}
	\label{exa:prolong:exa_academic}
	Consider the following system from~\parencite[Sec.~4.4.2]{Kolar:PhDThesis:2017}:
	\begin{equation}\label{eq:prolong:exa_academic}
		\begin{alignedat}{1}
			\dot x^1 &= u^1, \\
			\dot x^2 &= x^3 + x^4 u^1, \\
			\dot x^3 &= u^2 - u^1 u^3, \\
			\dot x^4 &= u^3, \\
			\dot x^5 &= -x^6 + x^4 x^7 u^1, \\
			\dot x^6 &= -x^5 u^1 + x^7(u^1 u^3 - u^2 - 1) + (x^4 + u^1)x^4 u^1, \\
			\dot x^7 &= x^4 + u^1.
		\end{alignedat}
	\end{equation}
	System~\eqref{eq:prolong:exa_academic} admits the flat output $y=\varphi(x)=(x^2,x^1,x^5)$ with relative degrees $K=(1,1,1)$ and multi-index \mbox{$R=(4,3,4)$}, yielding \mbox{$\ddiff{\varphi}=4$}.

	\emph{\Cref{thm:prolong:derivativeStructure}:}
	After applying the input transformation $\hat u^1=\varphi^1_{[1]}(x,u)= x^3 + u^1x^4$, the time derivatives $y_{[0,R]}=\varphi_{[0,R]}$ given by
	\begin{equation}\label{eq:prolong:derivStructAcademic}
		\begin{alignedat}{3}
			y^1 & =  x^2, & \hspace{3em}
			y^2 & =  x^1, & \hspace{3em}
			y^3 & =  x^5, \\
			y^1_{[1]} & = \hat u^1, &
			y^2_{[1]} & = (\hat u^1 - x^3)/x^4, &
			y^3_{[1]} & =  (\hat u^1 - x^3)x^7 - x^6, \\
			y^1_{[2]} & = \hat u^1_{[1]}, &
			y^2_{[2]} & = (\hat u^1_{[1]} - u^2)/x^4, &
			y^3_{[2]} & = \varphi^3_{[2]}(x, \hat u^1_{[0,1]}), \\
			y^1_{[3]} & = \hat u^1_{[2]}, &
			y^2_{[3]} & = \varphi^2_{[3]}(x, \hat u^1_{[1,2]}, u^2_{[0,1]}, u^3), &
			y^3_{[3]} & = \varphi^3_{[3]}(x, \hat u^1_{[0,2]}, u^2), \\
			y^1_{[4]} & = \hat u^1_{[3]}, &
			& &
			y^3_{[4]} & = \varphi^3_{[4]}(x, \hat u^1_{[0,3]}, u^2_{[0,1]}, u^3)\, ,
		\end{alignedat}
	\end{equation}
	take the form~\eqref{eq:prolong:DS3} with $p^2=2$, $p^3=3$, and $s=1$.

	\emph{\Cref{thm:prolong:indexRelations}:}
	With $R - K = (3,2,3)$ and \mbox{$r^2-p^2 = r^3-p^3 = 1$}, item~\ref{thm:prolong:indexRelations:rp} and item~\ref{thm:prolong:indexRelations:rkcoincide} are readily verified.
	Item~\ref{thm:prolong:indexRelations:ddiff} and item~\ref{thm:prolong:indexRelations:n} follow from \mbox{$\ddiff{\varphi}=(r^1-k^1)+(r^2-p^2)=4$} and \mbox{$n=k^1+p^2+r^3=7$}.

	\emph{\Cref{thm:prolong:characterization}:}
	The flat-output components are arranged such that~\eqref{eq:prolong:arrangement} holds.
	Since \mbox{$r^1-k^1=3<\ddiff{\varphi}$}, item~\ref{thm:prolong:characterization:b} applies.
	With~\eqref{eq:prolong:derivStructAcademic} already meeting the conditions of item~\ref{thm:prolong:characterization:b} of \Cref{thm:prolong:characterization}, it remains to apply the input transformation
	\[
	(\hat u^1,\hat u^2,\hat u^3)=\bigl(\varphi^1_{[1]}(x,u),\,u^2,\,u^3\bigr),
	\]
	with a subsequent three-fold prolongation of $\hat u^1$ and a one-fold prolongation of $\hat u^2$.
	Then, the extended system
	\begin{equation*}
		\begin{aligned}
			\dot{x} & = f(x,u), \\
			\dot{\hat u}^1_{[0,d^1-1]} & = \hat u^1_{[1,d^1]}, \\
			\dot{\hat u}^2_{[0,d^2-1]} & = \hat u^2_{[1,d^2]}
		\end{aligned}
	\end{equation*}
	with $D=(r^1-k^1, r^2-p^2)=(3,1)$ satisfying \mbox{$\idxsum{D}=\ddiff{\varphi}=4$} is \mbox{$\varphi$-SFL}.
	Thus,~\eqref{eq:prolong:exa_academic} is \mbox{$\varphi$-SFL} via minimal prolongations.
\end{exmpl}

\begin{exmpl}
	\label{exa:prolong:aerial_manip}
	Consider a model of a planar aerial manipulator as shown in \Cref{fig:prolong:aerial_manip}.
	\begin{figure}[htbp]
		\centering
		\includegraphics{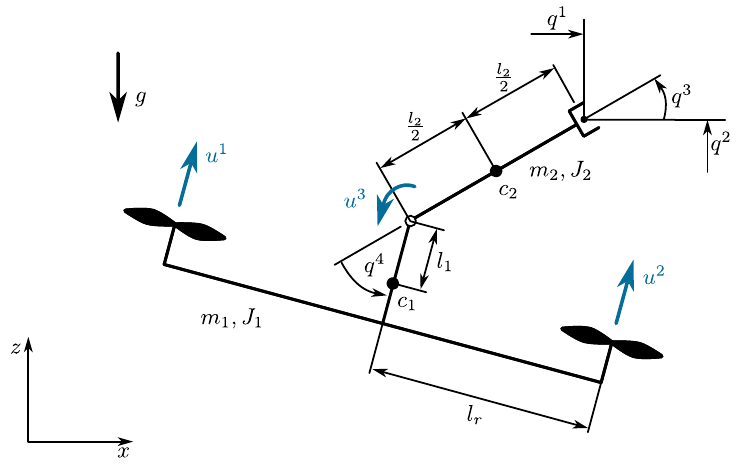}
		\caption{Schematic of an aerial manipulator.}
		\label{fig:prolong:aerial_manip}
	\end{figure}
	The aerial manipulator consists of two rigid bodies, the rotorcraft and the gripper, with the centers of gravity $c_1$ and $c_2$, the masses $m_1$ and $m_2$, and the moments of inertia $J_1$ and $J_2$ related to the respective centers of gravity.
	It is driven by the two rotor forces $u^1$ and $u^2$ and the torque $u^3$ acting on the joint connecting the rotorcraft and the gripper.
	Minimal coordinates of the manipulator are the position of the end effector $(q^1,q^2)$, the angle $q^3$ of the gripper relative to the horizontal, and the angle $q^4$ between the rotorcraft and the gripper.
	The system dynamics in classical state-space representation is given by
	\begin{equation}\label{eq:prolong:plan_man_dynamics}
		\begin{array}{rclcrcl}
			\dot{q}^1 & = & v^1, & & \dot{v}^1 & = & f^1(q^3,q^4,v^3,v^4) + g^1_1(q^3,q^4)u^1 + g^1_2(q^3,q^4)u^2 + g^1_3(q^3,q^4)u^3, \\
			\dot{q}^2 & = & v^2, & & \dot{v}^2 & = & f^2(q^3,q^4,v^3,v^4) + g^2_1(q^3,q^4)u^1 + g^2_2(q^3,q^4)u^2 + g^2_3(q^3,q^4)u^3, \\
			\dot{q}^3 & = & v^3, & & \dot{v}^3 & = & f^3(q^4,v^3,v^4) + g^3_1(q^4)u^1 + g^3_2(q^4)u^2 + g^3_3(q^4)u^3, \\
			\dot{q}^4 & = & v^4, & & \dot{v}^4 & = & f^4(q^4,v^3,v^4) + g^4_1(q^4)u^1 + g^4_2(q^4)u^2 + g^4_3(q^4)u^3 ,
		\end{array}
	\end{equation}
	with the configuration variables $q=(q^1,\ldots,q^4)$, the corresponding velocities $v=(v^1,\ldots,v^4)$, and the control inputs $u=(u^1,u^2,u^3)$.
	As shown by~\textcite{Welde:Symmetry:2023}, a flat output of~\eqref{eq:prolong:plan_man_dynamics} is given by
	\begin{equation}\label{eq:prolong:plan_man_fo}
		y = (q^3, \; q^2 - r_{\mathrm{e}}\sin(q^3+q^4), \; q^1 - r_{\mathrm{e}}\cos(q^3+q^4)),
	\end{equation}
	where $r_{\mathrm{e}} = \tfrac{m_1}{m_1+m_2}l_1 > 0$ is a constant parameter.
	Note that~\eqref{eq:prolong:plan_man_dynamics} is a minimally underactuated configuration-flat classical Lagrangian control system as discussed in \Cref{ch:Lagrangian}.
	Thus, the relative degrees of~\eqref{eq:prolong:plan_man_fo} are given by $K=(2,2,2)$.
	Given the flat output~\eqref{eq:prolong:plan_man_fo}, the corresponding flat parameterization of the state $(q,v)$ and the input $u$ is given by
	\begin{subequations}\label{eq:prolong:plan_man_F}
		\begin{equation*}\label{eq:prolong:plan_man_Fx}
			\begin{alignedat}{2}
				q^1 & =  F^1_q( y^1, y^1_{[2]}, y^2_{[2]}, y^3_{[0,2]} ), & \hspace{3em} v^1 & =  F^1_v( y^1_{[1,3]}, y^2_{[2,3]}, y^3_{[0,3]} ), \\
				q^2 & =  F^2_q( y^1_{[2]}, y^2, y^2_{[2]}, y^3_{[0,2]} ), & v^2 & =  F^2_v( y^1_{[2,3]}, y^2_{[1,3]}, y^3_{[0,3]} ), \\
				q^3 & =  F^3_q( y^3 ), & v^3 & =  F^3_v( y^3_{[1]} ), \\
				q^4 & =  F^4_q( y^1_{[2]}, y^2_{[2]}, y^3_{[0,2]} ), & v^4 & =  F^4_v( y^1_{[2,3]}, y^2_{[2,3]}, y^3_{[0,3]} ),
			\end{alignedat}
		\end{equation*}
		and
		\begin{equation*}\label{eq:prolong:plan_man_Fu}
			\begin{aligned}
				u^1 & = F^1_u( y^1_{[2,4]}, y^2_{[2,4]}, y^3_{[0,4]} ),  \\
				u^2 & = F^2_u( y^1_{[2,4]}, y^2_{[2,4]}, y^3_{[0,4]} ), \\
				u^3 & = F^3_u( y^1_{[2,4]}, y^2_{[2,4]}, y^3_{[0,4]} ),
			\end{aligned}
		\end{equation*}
	\end{subequations}
	with the multi-index $R=(4,4,4)$.
	Hence, \eqref{eq:prolong:arrangement} holds.
	Next, let us verify each part of \Cref{prop:prolong:rankTwo}:

	\emph{Item \ref{prop:prolong:rankTwo:a}:} With $\rk \bigl(\pad{u}(\varphi^1_{[k^1]},\varphi^2_{[k^2]})\bigr)=2$ and \mbox{$(r^1-k^1) + (r^2-k^2) = 4 = \ddiff{\varphi}$}, the conditions of \Cref{thm:prolong:sufficient} are met with $\varphi_1=(\varphi^1,\varphi^2)$, $\varphi_2=\varphi^3$.

	\emph{Item \ref{prop:prolong:rankTwo:b}:}
	Applying the regular input transformation
	\begin{equation*}
		(\hat u^1, \hat u^2, \hat u^3)
		= \bigl( \varphi^1_{[2]}(q^4, v^3, v^4, u),\;
		\varphi^2_{[2]}(q^3, q^4, v^3, v^4, u),\; u^3 \bigr)
	\end{equation*}
	the time derivatives take the form
	\begin{equation}\label{eq:prolong:derivAerialManip}
		\begin{alignedat}{3}
			y^1 & = q^3, & \hspace{2em}
			y^2 & = \varphi^2(q^2, q^3, q^4), & \hspace{2em}
			y^3 & = \varphi^3(q^1, q^3, q^4), \\
			y^1_{[1]} & = v^3, &
			y^2_{[1]} & = \varphi^2_{[1]}(q^3, q^4, v^2, v^3, v^4), &
			y^3_{[1]} & = \varphi^3_{[1]}(q^3, q^4, v^1, v^3, v^4), \\
			y^1_{[2]} & = \hat u^1, &
			y^2_{[2]} & = \hat u^2, &
			y^3_{[2]} & = \varphi^3_{[2]}(q^3, q^4, v^3, v^4, \hat u^1, \hat u^2), \\
			y^1_{[3]} & = \hat u^1_{[1]}, &
			y^2_{[3]} & = \hat u^2_{[1]}, &
			y^3_{[3]} & = \varphi^3_{[3]}(q^3, q^4, v^3, v^4, \hat u^1_{[0,1]}, \hat u^2_{[0,1]}), \\
			y^1_{[4]} & = \hat u^1_{[2]}, &
			y^2_{[4]} & = \hat u^2_{[2]}, &
			y^3_{[4]} & = \varphi^3_{[4]}(q^3, q^4, v^3, v^4, \hat u^1_{[0,2]}, \hat u^2_{[0,2]}, \hat u^3).
		\end{alignedat}
	\end{equation}
	The derivatives~\eqref{eq:prolong:derivAerialManip} are of the form~\eqref{eq:prolong:derivStructMultiInput} with $\hat u_1 = (\hat u^1, \hat u^2)$, $\hat u_2 = \hat u^3$ and $D=(2,2)$.

	\emph{Item \ref{prop:prolong:rankTwo:c}:} Since the mapping defined by~\eqref{eq:prolong:derivAerialManip} is a diffeomorphism, extending the original state by the prolongations $\hat u^1_{[0,1]}$ and $\hat u^2_{[0,1]}$ renders the system \mbox{$\varphi$-SFL}.
	Thus, the aerial manipulator~\eqref{eq:prolong:plan_man_dynamics} is \mbox{$\varphi$-SFL} via minimal prolongations with $D=(r^1-k^1, r^2-k^2)=(2,2)$.
\end{exmpl}

%% file: MainMatter/06_prolongations/04_prolongations_conclusion.tex
\section{Concluding Remarks}\label{sec:prolong:conclusion}

Our work has introduced sufficient conditions for flat multi-input systems to be \mbox{$\varphi$-SFL} via minimal prolongations.
Furthermore, for $(x,u)$-flat three-input systems, \mbox{$\varphi$-SFL} via minimal prolongations has been characterized in terms of $K$, $R$, and the structure of the time derivatives of the flat-output components after applying suitable static input transformations.
Distinguishing cases according to $\rk \bigl(\pad{u}\varphi_{[K]}\bigr)$, systems with rank two can always be rendered $\varphi$-SFL via a minimal number of prolongations (\Cref{prop:prolong:rankTwo}), while systems with rank one require an additional structural condition (\Cref{thm:prolong:characterization}).
These findings extend the two-input results to the three-input case and establish explicit relationships between the state dimension, the differential difference, $K$, and $R$.
Given that prolongations of suitably chosen inputs systematically reduce the distance to static feedback linearizability, future work toward solving the flatness problem for the broader class of three-input systems could address the following open problems: characterizing when item~\ref{thm:prolong:characterization:b} of \Cref{thm:prolong:characterization} can be satisfied, identifying system classes that are guaranteed \mbox{$\varphi$-SFL} via minimal prolongations, and developing constructive procedures for computing suitable input transformations that do not require a given flat output.
This would in turn make algorithmic flatness tests more feasible.

%% file: MainMatter/07_2GTF/00_2GTF_intro.tex
Structurally flat triangular forms provide an effective framework for the analysis of flat systems and for determining flat outputs.
For instance, a driftless control-affine system with two inputs is flat if and only if it is (locally) static feedback equivalent to a system of the form
\begin{equation}\label{eq:multiChained:CF} %
	\tag{CF}
	\hspace{-4.5em}
	\arraycolsep=1.5pt
	\begin{array}{rclcrcl}
		\dot{\hat{x}}^1_1 & = & \hat{u}^1,& & \hspace{3.5em}
		\dot{\hat{x}}^1_2 & = & \hat{x}^2_2\hat{u}^1, \\
		&&&&& \vdots & \\
		&&&&
		\dot{\hat{x}}^{n-2}_2 & = & \hat{x}^{n-1}_2\hat{u}^1, \\
		&&&&
		\dot{\hat{x}}^{n-1}_2 & = & \hat{u}^2,
	\end{array}
\end{equation}
which is called the \emph{chained form} \cite{Martin:DriftlessSystems:1994}, see also \cite{Murray:NilpotentBasesNonIntegrableDistributions:1994}.
In \cite{Li:CharacterizationECF:2013}, this normal form was extended by a drift compatible with the triangular structure yielding the \emph{extended chained form} (ECF).
A system in ECF takes the form
\begin{equation}\label{eq:2GTF:ECF}
	\tag{ECF}
	\begin{alignedat}{2}
		\dot{\hat{x}}^1_1 & = \hat{u}^1, &\hspace{4em} \dot{\hat{x}}^{1}_2 & = a^{1}_2( \overline{\hat{x}}_{2} ) + \hat{x}^{2}_2 \hat{u}^1, \\
		& & \dot{\hat{x}}^{2}_2 & = a^{2}_2( \overline{\hat{x}}_{3} ) + \hat{x}^{3}_2 \hat{u}^1, \\
		& & & \hspace{0.5em} \vdots \\
		& & \dot{\hat{x}}^{n-2}_2 & = a^{n-2}_2( \hat{x} ) + \hat{x}^{n-1}_2 \hat{u}^1, \\
		& & \dot{\hat{x}}^{n-1}_2 & = \hat{u}^2,
	\end{alignedat}
\end{equation}
where $\overline{\hat x}_i = (\hat x^1_1, \hat x^1_2, \ldots, \hat x^i_2)$, $i=1,\ldots,n-1$ and $\overline{\hat x}_{n-1}=\hat x$, that is, the chained form augmented by drift-terms $a^l_2$, $l=1,\ldots,n-2$, compatible with its triangular structure \parencite[see, \eg][]{Kai:ECF:2006, Li:CharacterizationECF:2013, Silveira:TwoInputTriangForm:2015, Li:MultiChainedWithDrift:2016}.
More general triangular forms presented in \textcite{Bououden:TriangularZeroFlat:2011, Gstottner:TFBasedOnECF:MTNS:2021, Gstottner:TFBasedOnECF:IJC:2022, Gstottner:TwoInputGTF:MMAR:2024} were motivated by the extended chained form and enable constructive procedures for the computation of flat outputs.

\newpage
In this chapter, we consider control-affine two-input systems of the form
\begin{equation}\label{eq:2GTF:ai_sys}
	\dot{x} = f(x) + g_1(x)u^1 + g_2(x)u^2,
\end{equation}
with $n$ states, that admit an $x$-flat output
\begin{equation}\label{eq:2GTF:flat_output}
	y = (\varphi^1(x), \varphi^2(x)).
\end{equation}
We examine properties of a triangular form introduced by \textcite{Gstottner:TwoInputGTF:MMAR:2024}, which admits a highly general structure and which we therefore refer to as the \emph{general triangular form for two-input systems} (2GTF).
Building on the 2GTF, we contribute the following three main results, which have been published in \textcite{Hartl:AlgoGTF2:ICSTCC:2025}:
\begin{enumerate}[label = \Roman*)]
	\item We show that the 2GTF not only covers a wide range of established normal forms, but also contains a triangular form that is based on the \emph{extended chained form} (ECF) \parencite[see, \eg ][]{Gstottner:TFBasedOnECF:MTNS:2021, Gstottner:TFBasedOnECF:IJC:2022}.
	\item We prove that every general two-input system \eqref{eq:flatness:fxu} with an $(x,u)$-flat output is static feedback equivalent to the 2GTF after a finite number of input prolongations.
	\item We introduce a refined, distribution-based algorithm for identifying candidates for flat output components, which extends the capabilities of existing approaches based on triangular forms.
\end{enumerate}

This chapter is structured as follows:
\Cref{sec:2GTF:knownResults} is devoted to the 2GTF and its relation to a triangular form based on the ECF.
In \Cref{sec:2GTF:structuralResults}, we show structural properties of the 2GTF and its relation to several completely characterized triangular forms.
\Cref{sec:2GTF:algorithm} presents a refined algorithm for identifying candidates of flat-output components, followed by \Cref{sec:2GTF:examples}, which illustrates the main contributions by several examples.
The proofs of the main results are provided in \Cref{app:2GTF:proofs}, and concluding remarks are presented in \Cref{sec:2GTF:conclusion}.

%% file: MainMatter/07_2GTF/01_2GTF_knownResults.tex
\section{Preliminaries and Known Results}
\label{sec:2GTF:knownResults}

\textbf{Preliminaries.}~Our results build on several notions related to the differential-geometric treatment of dynamical systems introduced in \Cref{ch:foundations}.
We repeatedly use static feedback equivalence (SFE), see \Cref{sec:foundations:controlSystems:SFE}, as well as the notion of feedback invariance, see \Cref{sec:foundations:controlSystems:ControlAffine}.
Time derivatives of functions of $x$ and $u_{[0,l_u-1]}$ are given by the Lie derivative along the vector field \eqref{eq:flatness:extended_vector_field}, where $l_u$ is assumed to be chosen sufficiently large.
All functions, vector fields, and covector fields are assumed to be smooth, all distributions and codistributions are assumed to be of locally constant rank, and the analysis is restricted to generic points.
We consider two-input control-affine systems \eqref{eq:2GTF:ai_sys}, evolving on an $n$-dimensional state space and possessing an $x$-flat output \eqref{eq:2GTF:flat_output}.
The corresponding drift and input vector fields are given by
\begin{equation}\label{eq:2GTF:vec_fields_f_g}
	f=f^i(x)\pad{x^i}, \qquad g_1 = g^i_1(x)\pad{x^i}, \qquad g_2 = g^i_2(x)\pad{x^i}.
\end{equation}

\textbf{The general triangular form for two-input systems.}~Consider a system of the form~\eqref{eq:2GTF:ai_sys} with a flat output~\eqref{eq:2GTF:flat_output}.
By the relations~\eqref{eq:prolong:R_K_d_two_input}, the associated multi-indices $K$ and $R$ differ by the differential difference $d = \ddiff{\varphi}$ in each component, \ie $R=K+d$.
With every $x$-flat output \eqref{eq:2GTF:flat_output}, we therefore associate a corresponding sequence of codistributions, defined as
\begin{equation}\label{eq:2GTF:seq_codist_P}
	\begin{aligned}
		\Pc{K-1} & = \spn\{\dif \varphi_{[0,K-1]}\}, \\
		\Pc{K} & = \spn\{\dif \varphi_{[0,K]}\}, \\
		& \hspace{1ex} \vdots \\
		\Pc{K+d-1} = \Pc{R-1} & = \spn\{\dif \varphi_{[0,R-1]}\},
	\end{aligned}
\end{equation}
where the multi-indices $K-1+i$, $i=0,\ldots,d$, are computed component-wise according to the convention of \Cref{sec:flatness:indexNotation}.
The intersections of the codistributions \eqref{eq:2GTF:seq_codist_P} with $\spn\{\dif x\}$,
\begin{equation}\label{eq:2GTF:codist_Q}
	\Qc{K+i} = \Pc{K+i} \cap \spn\{\dif x\} \, , \qquad i=-1,\ldots,d-1 \, ,
\end{equation}
then form the sequence
\begin{equation}\label{eq:2GTF:seq_codist_Q}
	\Qc{K-1} \crkone \Qc{K} \crkone \cdots \crkone \Qc{K+d-1} = \Qc{R-1} = \spn\{\dif x\} \, .
\end{equation}

Next, consider the the structurally flat triangular form
\begin{equation}
	\label{eq:2GTF:2GTF}
	\tag{2GTF}
	\begin{alignedat}{2}
		\dot{\hat{x}}^1_1 & =  \hat{x}^2_1, &\hspace{4em} \dot{\hat{x}}^{1}_2 & =  \hat{x}^{2}_2, \\
		& \hspace{0.5em} \vdots & & \hspace{0.5em} \vdots \\
		\dot{\hat{x}}^{k^1-1}_1 & =  \hat{x}^{k^1}_1, & \dot{\hat{x}}^{k^2-1}_2 & =  \hat{x}^{k^2}_2, \\
		\dot{\hat{x}}^{k^1}_1 & = \hat{u}^1, & \dot{\hat{x}}^{k^2}_2 & =  a^{k^2}_2( \overline{\hat{x}}_{k^2+1} ) + b^{k^2}_{2,1}( \overline{\hat{x}}_{k^2+1} )\hat{u}^1, \\
		& & \dot{\hat{x}}^{k^2+1}_2 & =  a^{k^2+1}_2( \overline{\hat{x}}_{k^2+2} ) + b^{k^2+1}_{2,1}( \overline{\hat{x}}_{k^2+2} )\hat{u}^1, \\
		& & & \hspace{0.5em} \vdots \\
		& & \dot{\hat{x}}^{r^2-1}_2 & =  a^{r^2-1}_2(\hat{x}) + b^{r^2-1}_{2,1}(\hat{x})\hat{u}^1, \\
		& & \dot{\hat{x}}^{r^2}_2 & =  \hat{u}^2,
	\end{alignedat}
\end{equation}
which we refer to as the general triangular form for two-input systems abbreviated by 2GTF.
Here, $\overline{\hat{x}}_j = (\hat{x}_1, \hat{x}^1_2, \ldots, \hat{x}^j_2)$ for $k^2+1 \leq j \leq r^2-1$, and $\overline{\hat{x}}_{r^2} = \hat{x}$.
Further, $b^{k^2}_{2,1}\neq 0$, and for every $l=k^2,\ldots,r^2-1$ at least one of the functions $a^l_2$ and $b^l_{2,1}$ depends explicitly on $\hat{x}^{l+1}_2$, \ie $\pad{\hat{x}^{l+1}_2}a^l_2\neq 0$ and/or $\pad{\hat{x}^{l+1}_2}b^l_{2,1}\neq 0$ holds.
An $x$-flat output of~\eqref{eq:2GTF:flat_output} is clearly given by $\varphi=(\hat{x}^1_1,\hat{x}^1_2)$.
The drift and the input vector fields are given by
\begin{equation}\label{eq:2GTF:vec_fields_a_b}
	\begin{aligned}
		a & = \hat{x}^2_1\pad{\hat{x}^1_1} + \ldots + \hat{x}^{k^1}_1\pad{\hat{x}^{k^1-1}_1} + \hat{x}^{2}_2\pad{\hat{x}^{1}_2} + \ldots + \hat{x}^{k^2}_2\pad{\hat{x}^{k^2-1}_2} + a^{k^2}_2\pad{\hat{x}^{k^2}_2} + \cdots + a^{r^2-1}_2\pad{\hat{x}^{r^2-1}_2}, \\
		b_1 & = \pad{\hat{x}^{k^1}_1} + b^{k^2}_{2,1}\pad{\hat{x}^{k^2}_2}+ \cdots +b^{r^2-1}_{2,1}\pad{\hat{x}^{r^2-1}_2}, \\
		b_2 & = \pad{\hat{x}^{r^2}_2}.
	\end{aligned}
\end{equation}
The system \eqref{eq:2GTF:2GTF} consists of the $\hat{x}_1$- and the $\hat{x}_2$-subsystem.
The $\hat{x}_1$-subsystem consists solely of an integrator chain of length $k^1$, whereas the $\hat{x}_2$-subsystem consists of an integrator chain of length $k^2$ followed by a part that resembles, but is not identical to, the extended chained form (ECF).
The differences between the ECF and the 2GTF are that \eqref{eq:2GTF:2GTF} additionally contains the two integrator chains of the lengths $k^1$ and $k^2$, whose states may enter the functions $a^l_2$ and $b^l_{2,1}$, and that \eqref{eq:2GTF:ECF} requires $\pad{\hat{x}^{l+1}_2}b^l_{2,1}\neq 0$, whereas in \eqref{eq:2GTF:2GTF} it suffices that $\pad{\hat{x}^{l+1}_2}a^l_2\neq 0$ and/or $\pad{\hat{x}^{l+1}_2}b^l_{2,1}\neq 0$ holds.\footnote{If $\pad{\hat{x}^{l+1}_2}b^l_{2,1}\neq 0$ holds for all $l=k^2,\ldots,r^2-1$, then all functions $b^l_{2,1}$ can be normalized to $b^l_{2,1}=\hat{x}^{l+1}_2$.}
Due to this general structure, \eqref{eq:2GTF:2GTF} captures several well-known normal forms, as discussed in \textcite{Gstottner:TwoInputGTF:MMAR:2024}.
For $k^1+k^2=n$, and hence $d=0$, the form \eqref{eq:2GTF:2GTF} reduces to the Brunovsk{\'y} normal form \parencite{Brunovsky:ClassificationLinearSystems:1970}, which consists of two integrator chains of the lengths $k^1$ and $k^2$.
If the integrator chains $\dot{\hat{x}}^1_1 = \hat{x}^2_1, \ldots, \dot{\hat{x}}^{k^1-1}_1 = \hat{x}^{k^1}_1$ and $\dot{\hat{x}}^1_2 = \hat{x}^2_2, \ldots, \dot{\hat{x}}^{k^2-1}_2 = \hat{x}^{k^2}_2$ are absent instead, that is, $k^1 = k^2 = 1$, and all functions $b^l_{2,1}$ are normalized, then \eqref{eq:2GTF:2GTF} reduces to \eqref{eq:2GTF:ECF}, and if the functions $a^l_2$ vanish identically as well, to the \emph{chained form} (CF) \parencite[see, \eg][]{Tilbury:GoursatForms:1994, Tilbury:TrajectoryGenerationNtrailer:1995, Murray:SteeringNonholonomicSystems:1991, Murray:NonholonomicMotionPlanning:1993, Martin:DriftlessSystems:1994, LiRespondek:FlatnessDriftlessTwoInputs:2012}.

\textcite{Gstottner:TwoInputGTF:MMAR:2024} established the following theorem, relating~\eqref{eq:2GTF:2GTF} with the sequence~\eqref{eq:2GTF:codist_Q}.

\begin{theorem}\label{thm:2GTF:2GTF}
	A control-affine two input system~\eqref{eq:2GTF:ai_sys} with an $x$-flat output $\varphi=(\varphi^1(x),\varphi^2(x))$ is SFE to~\eqref{eq:2GTF:2GTF} such that $\varphi$ appears as $\varphi=(\hat x^1_1, \hat x^1_2)$ in the coordinates of~\eqref{eq:2GTF:2GTF} if and only if the associated sequence~\eqref{eq:2GTF:seq_codist_Q} consists solely of integrable codistributions.
\end{theorem}

\begin{remark}\label{rem:2GTF:integrability}
	The sequence \eqref{eq:2GTF:seq_codist_Q} admits the following interpretation, which also explains the role of its integrability.
	By the definition \eqref{eq:prolong:def_K} of the relative degrees, the functions $\varphi_{[0,K-1]}$ depend on the state alone, and hence $\Qc{K-1}=\Pc{K-1}$ holds, whereas flatness implies $\spn\{\dif x\}\subset\Pc{R-1}$ and therefore $\Qc{R-1}=\spn\{\dif x\}$.
	Each subsequent codistribution in \eqref{eq:2GTF:seq_codist_Q} adds exactly one direction, and if $\Qc{K-1+i}$ is integrable, this direction is the differential of a function $g^{k^2+i}(x)$ of the state alone.
	The $d$ functions obtained in this way complete $\varphi_{[0,K-1]}$ to a state transformation
	\begin{equation}\label{eq:2GTF:state_trf}
		\begin{alignedat}{2}
			\hat{x}^1_1 & = \varphi^1(x), & \hspace{3em} 
			\hat{x}^1_2 & = \varphi^2(x), \\
			\hat{x}^2_1 & = \varphi^1_{[1]}(x), & 
			\hat{x}^2_2 & = \varphi^2_{[1]}(x), \\
			& \vdots & & \vdots \\
			\hat{x}^{k^1}_1 & = \varphi^1_{[k^1-1]}(x), & 
			\hat{x}^{k^2}_2 & = \varphi^2_{[k^2-1]}(x), \\[1ex]
			& & \hat{x}^{k^2+1}_2 & = g^{k^2+1}(x), \\
			& & &\vdots \\
			& &\hat{x}^{r^2}_2 & = g^{r^2}(x) \, ,
		\end{alignedat}
	\end{equation}
	in which all codistributions \eqref{eq:2GTF:seq_codist_Q} are straightened out simultaneously, \ie
	\begin{equation*}
		\Qc{K-1} = \spn\{\dif \hat{x}^1_1, \ldots, \dif \hat{x}^{k^1}_1, \dif \hat{x}^1_2, \ldots, \dif \hat{x}^{k^2}_2\} \, , \qquad
		\Qc{K-1+i} = \Qc{K-1} + \spn\{\dif \hat{x}^{k^2+1}_2, \ldots, \dif \hat{x}^{k^2+i}_2\} \, ,
	\end{equation*}
	for $i=1,\ldots,d$.
	The triangular structure of the resulting system equations is then a consequence of \mbox{$\Pc{A+1}=\Pc{A}+\Lie_{f_u}\Pc{A}$}.
\end{remark}

%% file: MainMatter/07_2GTF/02_2GTF_mainResults.tex
\section{Structural Results on a Flat Triangular Form for Two-Input Systems}\label{sec:2GTF:structuralResults}

In this section, we establish two structural results on \eqref{eq:2GTF:2GTF}.
We show that \eqref{eq:2GTF:2GTF} contains a structurally flat triangular form that is explicitly based on the ECF.
Subsequently, we establish that every general two-input system \eqref{eq:flatness:fxu} with a flat output of the form $\varphi=(\varphi^1(x,u),\varphi^2(x,u))$ becomes SFE to \eqref{eq:2GTF:2GTF} after a finite number of input prolongations, so that $\varphi$ is given by the states $\hat x^1_1, \hat x^1_2$ of the prolonged system in~\eqref{eq:2GTF:2GTF}.
Let us first present the triangular form that is explicitly based on the ECF and takes the form
\begin{equation}
	\label{eq:2GTF:CTF}
	\tag{CTF$_s$}
	\arraycolsep = 1.5pt
	\begin{array}{rl}
		\Sigma_\xi : \myleftbrace{7ex} & \hspace{1.02em}
		\begin{array}{rclcrcl}
			\dot{\xi}^1_{1} & = & \xi^2_{1}, & &\hspace{4em} \dot{\xi}^1_{2} & = & \xi^2_{2}, \\
			& \vdots & & & & \vdots & \\
			\dot{\xi}^{k^{\xi}_1}_{1} & = & \chi^1_1, & & \dot{\xi}^{k^{\xi}_2}_{2} & = & \chi^1_2, \\
		\end{array} \\[6ex]
		\Sigma_\chi : \myleftbrace{10ex} & \hspace{1.28em}
		\begin{array}{rclcrcl}
			\dot{\chi}^1_1 & = & \zeta^1_1, &&\hspace{3.95em} \dot{\chi}^1_{2} & = & \chi^2_{2}\zeta^1_1 + a^1_2(\xi, \overline{\chi}_2), \\
			&&&&\dot{\chi}^{2}_{2} & = & \chi^{3}_{2}\zeta^1_1 + a^{2}_2(\xi, \overline{\chi}_3), \\
			&&&&& \vdots &  \\
			&&&&\dot{\chi}^{k^\chi-1}_{2} & = & \chi^{k^\chi}_{2}\zeta^1_1 + a^{k^\chi-1}_2(\xi, \chi), \\
			&&&&\dot{\chi}^{k^\chi}_{2} & = & \zeta^1_2 + b^{k^\chi}_{2,1}(\xi, \chi)\zeta^1_1, \\
		\end{array} \\[8ex]
		\Sigma_\zeta : \myleftbrace{10ex} & \hspace{0em}
		\begin{array}{rclcrcl}
			\dot{\zeta}^{1}_{1} & = & \zeta^{2}_{1}, & & \hspace{4em} \dot{\zeta}^{1}_{2} & = & \zeta^{2}_{2}, \\
			& \vdots & & & & \vdots & \\
			\dot{\zeta}^{k^\zeta-s}_{1} & = & \hat u^1, & & \dot{\zeta}^{k^\zeta-s}_{2} & = & \zeta^{k^\zeta-s+1}_{2}, \\
			&&&&& \vdots & \\
			&&& & \dot{\zeta}^{k^\zeta}_{2} & = & \hat u^2, \\
		\end{array}
	\end{array}
\end{equation}
where $\overline{\chi}_j = (\chi^1_1, \chi^1_2, \chi^2_2, \ldots, \chi^j_2)$ for any $2 \leq j \leq k^\chi-1$, and $\overline{\chi}_{k^\chi} = \chi$.
We refer to \eqref{eq:2GTF:CTF} as the structurally flat triangular form based on the chained form with compatible drift, where the subscript $s$ denotes the offset by which the first integrator chain of the subsystem $\Sigma_\zeta$ is shorter than the second one.
The subsystem $\Sigma_\xi$ is in Brunovsk\'y normal form and consists of two integrator chains of the arbitrary lengths $k^\xi_1$ and $k^\xi_2$.
The subsystem $\Sigma_\chi$ is essentially in ECF, with the minor differences that the functions $a^i_2$, $i=1,\ldots,k^\chi-1$, may additionally depend on the states $\xi$ of $\Sigma_\xi$, and that the last equation may include an additional term of the form $b^{k^\chi}_{2,1}(\xi,\chi)\zeta^1_1$.
The subsystem $\Sigma_\zeta$ comprises two integrator chains whose lengths differ by the integer $s$, \ie the lengths are $k^\zeta-s$ and $k^\zeta$ with $k^\zeta\geq s$.
Note that for $k^\zeta=s$ the left-hand side integrator chain of $\Sigma_\zeta$ vanishes.
Complete characterizations for the cases $s=0$ and $s=1$ have been established in \textcite{Gstottner:TFBasedOnECF:MTNS:2021} and \textcite{Gstottner:TFBasedOnECF:IJC:2022}, respectively.
The following proposition formalizes the relationship between the triangular forms \eqref{eq:2GTF:2GTF} and \eqref{eq:2GTF:CTF}.

\begin{proposition}\label{prop:2GTF:2GTF_to_CTF}
	Let system \eqref{eq:2GTF:ai_sys} be flat with~\eqref{eq:2GTF:flat_output} and SFE to \eqref{eq:2GTF:CTF}.
	Then it is also SFE to \eqref{eq:2GTF:2GTF}, and the flat output $\varphi=(\xi^1_1, \xi^1_2)$ of \eqref{eq:2GTF:CTF} is compatible with \eqref{eq:2GTF:2GTF}, in the sense that the variables $\xi^1_1$ and $\xi^1_2$ from \eqref{eq:2GTF:CTF} appear as $\hat{x}^1_1$ and $\hat{x}^1_2$ in \eqref{eq:2GTF:2GTF}.
	The corresponding relative degrees $k^1$ and $k^2$, as explicitly represented in \eqref{eq:2GTF:2GTF}, are then given by
	\begin{equation}\label{eq:2GTF:relative_degrees}
		k^1 = k^\xi_1 + k^\zeta - s + 1, \qquad k^2 = k^\xi_2 + k^\zeta - s + 1 \, .
	\end{equation}
\end{proposition}

The proof of \Cref{prop:2GTF:2GTF_to_CTF}, along with the corresponding transformation from \eqref{eq:2GTF:CTF} to \eqref{eq:2GTF:2GTF}, is provided in \Cref{app:2GTF:proofs}.
The following proposition highlights that \eqref{eq:2GTF:2GTF} is indeed a highly general structurally flat triangular form.
\begin{proposition}\label{prop:2GTF:prolongations}
	Let $\varphi=(\varphi^1(x,u),\varphi^2(x,u))$ be an $(x,u)$-flat output of a two-input system $\dot{x}=f(x,u^1,u^2)$ with $n$ states, and let $\ddiff{\varphi}$ denote its differential difference.
	Then, after at most $\ddiff{\varphi}$-fold prolonging each input, the prolonged system becomes SFE to \eqref{eq:2GTF:2GTF} so that the components of $\varphi$ appear as $\hat{x}^1_1$ and $\hat{x}^{1}_2$ in \eqref{eq:2GTF:2GTF}.
\end{proposition}
For the proof of \Cref{prop:2GTF:prolongations} we refer to \Cref{app:2GTF:proofs}.
\begin{remark}
	In \textcite{Hartl:AlgoGTF2:ICSTCC:2025}, \Cref{prop:2GTF:prolongations} has been stated for control-affine systems \eqref{eq:2GTF:ai_sys} with an $x$-flat output only.
	The proof in \Cref{app:2GTF:proofs} shows that neither the control-affine structure nor the restriction to $x$-flat outputs is required.
\end{remark}
In the sense of \Cref{prop:2GTF:prolongations}, the proposed triangular form is a universal structurally flat triangular form for $x$-flat two-input systems.
This motivates the search for computationally tractable necessary and sufficient conditions characterizing~\eqref{eq:2GTF:2GTF} based solely on the system dynamics, without requiring prior knowledge of a flat output.

\begin{remark}
	With such conditions and \Cref{prop:2GTF:prolongations} one would obtain an iterative flatness test, whose termination is guaranteed by an a priori bound on the differential difference.
	For two-input systems with an $(x,u)$-flat output $\varphi=(\varphi^1(x,u),\varphi^2(x,u))$ we have relative degrees $k^1,k^2\geq0$, and \eqref{eq:prolong:R_K_d_two_input} therefore yields the bound
	\begin{equation}\label{eq:2GTF:d_bound}
		\ddiff{\varphi} \leq n\, .
	\end{equation}
	Since $\ddiff{\varphi}$ is invariant under simultaneous prolongations of all inputs, it suffices to evaluate this bound for the original system.
	If computationally tractable necessary and sufficient conditions for SFE to~\eqref{eq:2GTF:2GTF} were available, a flatness test would be as follows:
	\begin{enumerate}[label=\arabic*)]
		\item Verify SFE to~\eqref{eq:2GTF:2GTF}. If the test succeeds, the system is flat, and a flat output is given by the states $\hat{x}^1_1$ and $\hat{x}^1_2$ of the associated triangular form.
		\item Otherwise, extend the system by a one-fold prolongation of each input and return to~1).
	\end{enumerate}
	For any $(x,u)$-flat system $\dot{x}=f(x,u)$ this procedure terminates after at most $n$ prolongations.\footnote{Alternatively, one could prolong each input $n$ times and then check whether the prolonged system is SFE to \eqref{eq:2GTF:2GTF}.}
	If the test fails after $n$ prolongations, the system is not $(x,u)$-flat.
\end{remark}

Although no systematic test that checks SFE to \eqref{eq:2GTF:2GTF} in the general case has
been developed yet, there exist algorithms that cover various subcases, for example the
algorithm presented in \textcite{Gstottner:TwoInputGTF:MMAR:2024}.
An essential contribution of this chapter is to refine the algorithm of \textcite{Gstottner:TwoInputGTF:MMAR:2024}, in particular for cases where it is known to be insufficient.
In the following section, we first review the algorithm from \textcite{Gstottner:TwoInputGTF:MMAR:2024}, referred to as \Cref{alg:2GTF:original}.
We then analyze its limitations and introduce an improved version, referred to as \Cref{alg:2GTF:refined}, which extends \Cref{alg:2GTF:original} and provides a straightforward method to find flat outputs for systems that are SFE to \eqref{eq:2GTF:CTF} for $s\leq 1$.

\section{An Algorithm for Identifying Flat-Output Candidates}\label{sec:2GTF:algorithm}

Within a differential-geometric framework, distribution-based methods are a well-established approach for determining flat outputs.
In this section, we refine the distribution-based approach presented in \textcite{Gstottner:TwoInputGTF:MMAR:2024}.
Considering a system \eqref{eq:2GTF:ai_sys} with the associated vector fields \eqref{eq:2GTF:vec_fields_f_g} that is SFE to \eqref{eq:2GTF:2GTF}, we aim to construct a sequence of \emph{feedback-invariant} distributions
\begin{equation}\label{eq:2GTF:alg_sequence}
	\Dd_1 \subset \Dd_2 \subset \ldots \subset \Dd_{\sigma-1} \underset{\geq1}{\subset} \Dd_\sigma= \TX \, ,
\end{equation}
starting with $\Dd_1=\spn\{g_1,g_2\}$ and some finite integer $\sigma \geq 2$.
Based on this sequence, we define
\begin{equation}\label{eq:2GTF:alg_F}
	\Fd^{\perp}=\spn\{\dif h^1, \ldots, \dif h^c\} \, ,
\end{equation}
with $\Dim{\Fd^\perp}=c$ and functions $h^1(x), \ldots,h^c(x)$, where $\Fd=\Dd_{\sigma-1}$ if $\Dd_{\sigma-1}$ is involutive, and $\Fd=\Cauchy{\Dd_{\sigma-1}}$ otherwise.
Consequently, candidates for flat-output components are of the form $\varphi^j(x)=\psi^j(h^1(x),\ldots,h^c(x))$ with functions \mbox{$\psi^j\colon\mathbb{R}^c\to\mathbb{R}$}.
How such a candidate is completed to a flat output, and how a given pair of functions is verified to be one, is addressed at the end of this section.

As in \textcite{Gstottner:TwoInputGTF:MMAR:2024}, the feedback-invariant distributions \eqref{eq:2GTF:alg_sequence}---see \Cref{lem:foundations:feedback_invariant_distributions}---can be computed according to the following algorithm.

\begin{algorithm}\label{alg:2GTF:original}
	A sequence \eqref{eq:2GTF:alg_sequence} is computed by:
	\begin{enumerate}[label=\Alph*)]
		\item If $\Dd_i$ is involutive, then $\Dd_{i+1} = \Dd_i + [f, \Dd_i]$.
		\item If $\Dd_i$ is non-involutive, then $\Dd_{i+1} = \Dd_i + [\Dd_i, \Dd_i]$.
	\end{enumerate}
\end{algorithm}

In the following, we refer to the equations of $\hat{x}^{k^2}_2,\ldots,\hat{x}^{r^2}_2$ in \eqref{eq:2GTF:2GTF} as the \emph{chained part} of the $\hat{x}_2$-subsystem.
Further, the symbols $\inv$ and $\notinv$ denote involutive and non-involutive distributions, respectively.
When \eqref{eq:2GTF:2GTF} reduces to \eqref{eq:2GTF:ECF}, applying \Cref{alg:2GTF:original} yields a sequence \eqref{eq:2GTF:alg_sequence} of the form
\begin{equation*}
	\underset{\notinv}{\Dd_{1}} \underset{1}{\subset} \underset{\notinv}{\Dd_{2}} \underset{1}{\subset} \ldots \underset{\notinv}{\Dd_{n-2}} \underset{1}{\subset} \TX \, .
\end{equation*}
As explained, \eg in \textcite{LiRespondek:FlatnessDriftlessTwoInputs:2012}, $x$-flat outputs are then obtained from $\Cauchy{\Dd_{n-2}}^{\perp}$.
When the integrator chains of the lengths $k^1$ and $k^2$ are present and the chained part is essentially in ECF, we obtain the sequence
\begin{equation*}
	\begin{aligned}
		\underset{\notinv}{\Dd_1} \underset{1}{\subset} \underset{\notinv}{\Dd_2} \underset{1}{\subset} & \ldots \underset{1}{\subset} \underset{\inv}{\Dd_{n-(k^1+k^2)+1}} \crktwo \underset{\inv}{\Dd_{n-(k^1+k^2)+2}} \crktwo \ldots \\
		&\ldots \crktwo \underset{\inv}{\Dd_{n-k_{\max}}} \underset{1}{\subset} \ldots \underset{1}{\subset} \underset{\inv}{\Dd_{n-k_{\min}-1}} \underset{1}{\subset} \Dd_{n-k_{\min}} = \TX \; ,
	\end{aligned}
\end{equation*}
with $k_{\max}=\max(k^1,k^2)$ and $k_{\min}=\min(k^1,k^2)$.
Candidates for components of flat outputs can then be found via \mbox{$\Dd^{\perp}_{n-k_{\min}-1}$}.

However, by applying \Cref{alg:2GTF:original} to systems that are SFE to \eqref{eq:2GTF:2GTF}, it is not always possible to identify functions which are flat-output components, that is, functions which can indeed appear as $\hat{x}^1_1$ and $\hat{x}^1_2$ in \eqref{eq:2GTF:2GTF}, as the following considerations show.
Consider a system of the form \eqref{eq:2GTF:2GTF}, where the chained part is not in ECF and $\Dd_1$ is involutive.
Following \Cref{alg:2GTF:original}, we obtain the distributions $\Dd_i$, \mbox{$i=1,\ldots,p+1$}, where $p$ is the smallest integer such that $\Dd_{p+1}$ is non-involutive.
Given the vector fields as defined in \eqref{eq:2GTF:vec_fields_a_b}, these distributions are of the form
\begin{equation*}
	\Dd_{i} = \spn\big\{b_1, \pad{\hat{x}^{r^2}_2}, \ldots, \Ad{i-1}{a}{b_1}, \pad{\hat{x}^{r^2-(i-1)}_2} \big\} \, ,
\end{equation*}
with the vector fields
\begin{equation}\label{eq:2GTF:vec_fields_b1}
	\Ad{i}{a}{b_1} = (-1)^{i}\pad{\hat{x}^{k^1 - i}_1} + (-1)^{i}b^{k^2}_{2,1}\pad{\hat{x}^{k^2 - i}_2} + \cdots \; ,
\end{equation}
where $b^{k^2}_{2,1} \neq 0$.
Consequently, the vector fields \eqref{eq:2GTF:vec_fields_b1} contain nonzero components in the directions $\pad{\hat{x}^{k^1}_1},\pad{\hat{x}^{k^1-1}_1},\ldots,\pad{\hat{x}^{k^1-p}_1}$ and $\pad{\hat{x}^{k^2}_2},\pad{\hat{x}^{k^2-1}_2},\ldots,\pad{\hat{x}^{k^2-p}_2}$.
For $p \geq k^1-1$ or $p \geq k^2-1$, \ie for $p$ too large, it can be concluded that one or even both of the differentials $(\dif \varphi^1(\hat{x}), \dif \varphi^2(\hat{x}))=(\dif \hat{x}^1_1, \dif \hat{x}^1_2)$ might not be contained in \eqref{eq:2GTF:alg_F}.
\Cref{sec:2GTF:examples} presents examples where this is the case and thus \Cref{alg:2GTF:original} does not succeed.

To motivate our refined algorithm, we consider an ideal scenario described as follows.
Starting from an involutive distribution $\Dd_1$, one constructs distributions via
\begin{equation*}
	\Dd_{i+1} = \Dd_i + \spn\big\{[a, \pad{\hat{x}^{r^2 - (i - 1)}_2}]\big\}, \quad i=1,\ldots,p,
\end{equation*}
where $p$ is the smallest integer such that $\Dd_{p+1}$ is non-involutive.
After computing the involutive closure $\overline{\Dd}_{p+1}$, the procedure continues by successively adding directions obtained through Lie brackets between the drift vector field $a$ and suitable unit vector fields associated with the chained part, until another non-involutive distribution is reached.
These two steps are repeated until all directions of the chained part are spanned.
Finally, the remaining directions associated with the integrator chains of the lengths $k^1$ and $k^2$ can be added following case A) of \Cref{alg:2GTF:original}.

However, in the original coordinates, identifying suitable unit vector fields associated with the chained part is a non-trivial task.
Nevertheless, we show that such vector fields can be determined under certain conditions.
To this end, we recall the key findings from Lemmas A.5 and A.6 given in the appendix of \textcite{Gstottner:PhDThesis:2023}, which form the basis for a refined procedure for constructing sequences of the form \eqref{eq:2GTF:alg_sequence}.

\begin{lemma}\label{lem:2GTF:solution_candidate}
	Consider a distribution sequence \mbox{$\Dd_0 \crktwo \Dd_1 \crktwo \Dd_2$}, where $\Dd_1$ is involutive and $\Dd_1 \not\subset \Cauchy{\Dd_2}$, and a vector field $f$ such that $[f, \Dd_0] \subset \Dd_1$ and $\Dd_2 = \Dd_1 + [f, \Dd_1]$.
	Suppose that \mbox{$\Dd_1 = \Dd_0 + \spnb{v_1, v_2}$} and let $\Ed_1 = \Dd_0 + \spnb{v_c}$ and \mbox{$\Ed_2 = \Dd_1 + \spnb{[v_c, f]}$}.
	If there exists a vector field \mbox{$v_c \in \Dd_1$}, \mbox{$v_c \notin \Dd_0$}, that satisfies $\Ed_1 \subset \Cauchy{\Ed_2}$, then it can only be of the form
	\begin{equation*}
		v_c = \alpha^1 v_1 + \alpha^2 v_2 \Mod \Dd_0 ,
	\end{equation*}
	and its coefficient functions $\alpha^1, \alpha^2$, not both zero, must satisfy
	\begin{equation}\label{eq:2GTF:lem_cond}
		(\alpha^1)^2[v_1,[v_1,f]] + 2\alpha^1\alpha^2[v_1,[v_2,f]] + (\alpha^2)^2[v_2,[v_2,f]] \in \Dd_2 .
	\end{equation}
	Consequently, candidates for $v_c$ can only be constructed from nontrivial solutions of~\eqref{eq:2GTF:lem_cond}.
\end{lemma}

\Cref{lem:2GTF:solution_candidate} is the special case $m=2$ of \Cref{prop:multiChained:TFCCS_1} in \Cref{ch:MCTF}, with $c_2 = v_c$ and $\alpha^k_2 = \alpha^k$, $k=1,2$. 
For two-input systems, the result was originally established in \textcite[Lemma~A.5]{Gstottner:PhDThesis:2023}, where it is also shown that \eqref{eq:2GTF:lem_cond} admits at most two independent nontrivial solutions.
Consequently, there exist at most two independent vector fields of the form $v_c = \alpha^1 v_1 + \alpha^2 v_2$ that meet \eqref{eq:2GTF:lem_cond} and that are not collinear modulo $\Dd_0$.\footnote{Recall that two vector fields $v,w$ are called collinear modulo a distribution $\Dd$ if there exist functions $\alpha_1,\alpha_2$, not both identically zero, such that $\alpha_1 v + \alpha_2 w \in \Dd$.}
Next, we show that the vector field $v_c$ of \Cref{lem:2GTF:solution_candidate} plays a key role in the refined algorithm introduced below.
Formulated in the adapted coordinates corresponding to \eqref{eq:2GTF:2GTF}, the following lemma highlights this role by linking $v_c$ to the unit vector fields associated with the chained part of \eqref{eq:2GTF:2GTF}.

\begin{lemma}\label{lem:2GTF:adapted_coordinates}
	Consider a system of the form \eqref{eq:2GTF:2GTF} with vector fields \eqref{eq:2GTF:vec_fields_a_b}.
	Define $\Dd_1 = \spn\{b_1, b_2\}$ and $\Dd_{i+1}=\Dd_i+[a,\Dd_i]$, $i=1,\ldots,p$, and assume that $\Dd_1,\ldots,\Dd_p$ are involutive and $\Dd_{p+1}$ is non-involutive.
	Further, let \mbox{$\underset{\inv}{\Dd_{p-1}} \crktwo \underset{\inv}{\Dd_{p}} \crktwo \underset{\notinv}{\Dd_{p+1}}$} satisfy the assumptions of \Cref{lem:2GTF:solution_candidate}.
	Then a suitable choice for the vector field $v_c$ from \Cref{lem:2GTF:solution_candidate} is given by $v_c = \pad{\hat{x}^{r^2 - (p - 1)}_2}$.
\end{lemma}

\begin{proof}
	Since the vector field $f$ from \Cref{lem:2GTF:solution_candidate} corresponds to the drift vector field $a$ of \eqref{eq:2GTF:2GTF}, a possible choice for the vector fields $v_1,v_2$ from \Cref{lem:2GTF:solution_candidate} is given by $v_1 = \Ad{p-1}{a}{b_1}$ and $v_2 = \pad{\hat{x}^{r^2 - (p - 1)}_2}$, respectively.
	Substituting $v_2$ in the third term of \eqref{eq:2GTF:lem_cond} yields
	\begin{equation*}
		[\pad{\hat{x}^{r^2 - (p - 1)}_2}, [\pad{\hat{x}^{r^2 - (p - 1)}_2}, a]]  \in \Dd_{p+1} \, ,
	\end{equation*}
	which directly follows from the triangular structure of $a$ as indicated in \eqref{eq:2GTF:vec_fields_a_b}.
	Hence, the choice $\alpha^1 = 0$, $\alpha^2 = 1$ satisfies condition \eqref{eq:2GTF:lem_cond}, and a candidate for $v_c$ is given by $v_c = \pad{\hat{x}^{r^2 - (p - 1)}_2}$.
\end{proof}

We present a refined procedure for constructing a sequence of feedback-invariant distributions \eqref{eq:2GTF:alg_sequence}.
That the following procedure indeed produces feedback invariant objects can easily be verified by means of~\Cref{lem:foundations:control_affine}.

\begin{algorithm}\label{alg:2GTF:refined}
	A sequence \eqref{eq:2GTF:alg_sequence} is computed as follows:
	\begin{enumerate}[label=\Alph*)]
		\item If $\Dd_i$ is involutive, then $\Dd_{i+1}=\Dd_i+[f,\Dd_i]$.
		\item If $\Dd_i$ is non-involutive and $\Cauchy{\Dd_i} = \Dd_{i-1}$, then \mbox{$\Dd_{i+1}=\overline{\Dd}_i$}.
		\item If $\Dd_i$ is non-involutive, $\Cauchy{\Dd_i} \neq \Dd_{i-1}$, and
		\begin{equation}\label{eq:2GTF:dist_case_C}
			\left(\Cauchy{\Dd_i}\cap \Dd_{i-2} \right)\crktwo \underset{\inv}{\Dd_{i-1}} \crktwo \underset{\notinv}{\Dd_i}
		\end{equation}
		satisfy the assumptions of \Cref{lem:2GTF:solution_candidate}, then proceed with:
		\begin{enumerate}[label=\roman*)]
			\item If a vector field $v_c$ with $\alpha^1,\alpha^2$ as a nontrivial solution of \eqref{eq:2GTF:lem_cond} exists, then replace $\Dd_i$ with $\Dd_{i} = \Dd_{i-1} + \spn\{[f, v_c]\}$.
			If $\Dd_i$ is involutive, continue with $\Dd_{i+1}=\Dd_i+[f,\Dd_i]$, otherwise continue with $\Dd_{i+1}=\overline{\Dd}_i$.
			\item If no vector field $v_c$ exists, then $\Dd_{i+1}=\overline{\Dd}_i$.
		\end{enumerate}
		\item If $\Dd_i$ is non-involutive, $\Cauchy{\Dd_i} \neq \Dd_{i-1}$, and there exists no sequence of the form \eqref{eq:2GTF:dist_case_C} satisfying the assumptions of \Cref{lem:2GTF:solution_candidate}, then $\Dd_{i+1}=\overline{\Dd}_i$.
	\end{enumerate}
\end{algorithm}

Essentially, \Cref{alg:2GTF:refined} extends \Cref{alg:2GTF:original} by introducing the update step C) i), which replaces the set of directions $[f,\Dd_{i-1}]$ by selectively adding only $\spn\{[f,v_c]\}$.
This refinement is advantageous in cases with small relative degrees, since it delays the inclusion of the directions $\pad{\hat{x}^{k^1}_1}$ and $\pad{\hat{x}^{k^2}_2}$, see the discussion after \eqref{eq:2GTF:vec_fields_b1}.
Therefore, it significantly broadens the class of systems for which $x$-flat output candidates can be identified, \eg to systems SFE to \eqref{eq:2GTF:CTF} with $s\leq 1$, and to systems that are static feedback linearizable after a one-fold or two-fold prolongation of a suitably transformed input.
Nevertheless, \Cref{alg:2GTF:refined} does not provide a complete solution for identifying $x$-flat outputs of systems SFE to \eqref{eq:2GTF:2GTF} in the general case.

\begin{remark}
	\Cref{lem:multiChained:D0_D1_D2} explains in detail why the intersection $\left(\Cauchy{\Dd_i}\cap \Dd_{i-2} \right)$ in step C) is indeed meaningful.
\end{remark}

\Cref{alg:2GTF:refined} yields candidates for a single flat-output component that depends solely on the state $x$.
In general, the identified function $\varphi^1(x)$ is a candidate for a component of a flat output of the form $y=(\varphi^1(x), \varphi^2(x,u_{[0,\nu^2]}))$.
Hence, it remains to verify whether $\varphi^1(x)$ is indeed a valid flat-output component and, if so, to complete the flat output.
For the completion, the method presented in \Cref{sec:prolong:verification} can be used.

%% file: MainMatter/07_2GTF/03_2GTF_examples.tex
\section{Examples}\label{sec:2GTF:examples}

This section presents examples that illustrate our main contributions.
First, we show that an $x$-flat system that is not SFE to \eqref{eq:2GTF:2GTF} can be rendered SFE by prolonging the inputs, as stated in \Cref{prop:2GTF:prolongations}.
In the following example, a one-fold prolongation of each input already suffices.

\begin{exmpl}\label{exa:2GTF:five_states}
	Consider the system
	\begin{equation}\label{eq:2GTF:exa_five_states}
		\begin{aligned}
			\dot{x}^1 & = u^1, \\
			\dot{x}^2 & = x^3 + x^4 u^1, \\
			\dot{x}^3 & = \varrho^1( x^1, \ldots, x^4) + \big(\varrho^2(x^1, \ldots, x^4) - x^5\big) u^1, \\
			\dot{x}^4 & = x^5 + \varrho^3(x^1, \ldots, x^4) u^1, \\
			\dot{x}^5 & = u^2
		\end{aligned}
	\end{equation}
	from \textcite{Nicolau:TwoInputFiveStates:MTNS:2022}, where the functions $\varrho^1,\varrho^2,\varrho^3$ may depend on $x^1,\ldots,x^4$.
	The system admits the $x$-flat output $\varphi=(x^1,x^2)$ with the relative degrees $K=(1,1)$, and \eqref{eq:prolong:R_K_d_two_input} yields the differential difference $d=3$.
	As shown in \textcite{Gstottner:TwoInputGTF:MMAR:2024}, system \eqref{eq:2GTF:exa_five_states} is not SFE to \eqref{eq:2GTF:2GTF}, since the codistribution
	\begin{equation*}
		\Qc{K} = \Qc{(1,1)} = \spn\{\dif x^1, \dif x^2, \dif x^3 + u^1\dif x^4\}
	\end{equation*}
	of the sequence \eqref{eq:2GTF:seq_codist_Q} is not integrable.
	Prolonging each input once, however, provides a system that is SFE to \eqref{eq:2GTF:2GTF}.
	Denoting the state of the prolonged system by $x_\mathrm{p}=(x^1,\ldots,x^5,u^1,u^2)$, the relative degrees of $\varphi$ with respect to the prolonged system are $K_\mathrm{p}=(2,2)$, and since the differential difference is invariant under prolongations of both inputs, $R_\mathrm{p}=K_\mathrm{p}+d=(5,5)$ follows.
	The corresponding sequence \eqref{eq:2GTF:seq_codist_Q} reads
	\begin{equation*}
		\begin{aligned}
			\Qc{K_\mathrm{p}-1} = \Qc{(1,1)} & = \spn\{\dif x^1, \dif x^2, \dif u^1, \dif x^3 + u^1 \dif x^4\}, \\
			\Qc{(2,2)} & = \spn\{\dif x^1, \dif x^2, \dif x^3, \dif x^4, \dif u^1\}, \\
			\Qc{(3,3)} & = \spn\{\dif x^1, \dif x^2, \dif x^3, \dif x^4, \dif x^5, \dif u^1\}, \\
			\Qc{R_\mathrm{p}-1} = \Qc{(4,4)} & = \spn\{\dif x_\mathrm{p}\},
		\end{aligned}
	\end{equation*}
	and all of these codistributions are integrable.
	Consequently, the one-fold prolonged system with $\varphi=(x^1,x^2)$ satisfies~\Cref{thm:2GTF:2GTF}.
\end{exmpl}

We proceed with a well-known example, namely the planar VTOL aircraft, as considered, \eg by \textcite{FliessLevineMartinRouchon:LieBacklundEquivalence:TAC:1999}.

\begin{exmpl}\label{exa:2GTF:VTOL}
	Consider the model of the planar VTOL aircraft
	\begin{equation}\label{eq:2GTF:vtol}
		\begin{alignedat}{2}
			\dot{x} & = v_{x}, &\hspace{3em} \dot{v}_{x} & = \epsilon\cos(\theta)u^2 - \sin(\theta)u^1, \\
			\dot{z} & = v_{z}, & \dot{v}_{z} & = \cos(\theta)u^1 + \epsilon\sin(\theta)u^2 - 1, \\
			\dot{\theta} & = \omega, & \dot{\omega} & = u^2,
		\end{alignedat}
	\end{equation}
	with the drift vector field $f = v_x\pad{x} +  v_z\pad{z} + \omega\pad{\theta} - \pad{v_{z}}$ and the input vector fields $g_1 = -\sin(\theta)\pad{v_{x}} + \cos(\theta)\pad{v_{z}}$ and $g_2 = \epsilon\cos(\theta)\pad{v_{x}} + \epsilon\sin(\theta)\pad{v_{z}} + \pad{\omega}$.
	Applying \Cref{alg:2GTF:original} yields the sequence of distributions
	\begin{equation*}
		\underset{\inv}{\Dd_1} \crktwo \underset{\notinv}{\Dd_2} \crktwo \Dd_3 = \TX,
	\end{equation*}
	with $\Cauchy{\Dd_2}=\{0\}$, which provides no information for identifying flat outputs.
	In contrast, applying \Cref{alg:2GTF:refined} yields a sequence \eqref{eq:2GTF:alg_sequence} that enables the identification of flat-output components.
	Since $\Dd_1$ is involutive, we begin with case A).
	
	\emph{Step 1, case A).}
	We compute $\Dd_2 = \Dd_1 + [f, \Dd_1]$.
	Since $\Dd_2$ is non-involutive, $\Cauchy{\Dd_2} \neq \Dd_1$, and the distributions \eqref{eq:2GTF:dist_case_C} given by \mbox{$\{0\} \crktwo \Dd_1 \crktwo \Dd_2$} satisfy the assumptions of \Cref{lem:2GTF:solution_candidate}, we continue with case C).
	
	\emph{Step 2, case C).}
	Condition \eqref{eq:2GTF:lem_cond} reduces to $\alpha^1\alpha^2 = 0$.
	Thus, with $\alpha^1=1$, $\alpha^2=0$ and $\alpha^1=0$, $\alpha^2=1$, we obtain the two candidates $v_{c,1}=g_1$ and $v_{c,2}=g_2$.
	The algorithm therefore branches, and we have to continue with the two distributions $\Dd_{2,i}=\Dd_1+\spn\{[f,v_{c,i}]\}$, $i=1,2$, that replace $\Dd_2$ from Step 1.
	Both are non-involutive, and we set $\Dd_{3,i}=\overline{\Dd}_{2,i}$.
	We proceed with case A).
	
	\emph{Step 3, case A).}
	For both distributions, $\Dd_{4,i}=\Dd_{3,i}+[f,\Dd_{3,i}]=\TX$ holds.
	Finally, we obtain the two sequences
	\begin{equation*}
		\underset{\inv}{\Dd_1} \underset{1}{\subset} \underset{\notinv}{\Dd_{2,i}} \underset{1}{\subset} \underset{\inv}{\Dd_{3,i}} \crktwo \TX, \quad i=1,2,
	\end{equation*}
	with the annihilators
	\begin{equation*}
		\Dd^{\perp}_{3,1} = \spn\{\dif\theta, \cot(\theta)\dif x + \dif z\} \quad \text{and} \quad \Dd^{\perp}_{3,2} = \spn\{\dif x - \epsilon \cos(\theta)\dif\theta, \dif z - \epsilon \sin(\theta)\dif\theta\}.
	\end{equation*}
	Let us first consider the pair of functions $\varphi=(\theta, x\cot(\theta) + z)$ corresponding to $\Dd^{\perp}_{3,1}$, with the relative degrees $K=(2,2)$.
	Assuming that $\varphi$ is an $x$-flat output of \eqref{eq:2GTF:vtol}, we obtain $R=(4,4)$ from \eqref{eq:prolong:R_K_d_two_input}.
	However, it can be verified that $\spn\{\dif x\} \subset \spn\{\dif \varphi_{[0,R-1]} \}$ is not satisfied, which implies that $\varphi$ is not a flat output.\footnote{However, as shown in \textcite{Schoberl:CalculatingFlatOutputs:ICCA:2011}, the component $\theta$ belongs to a flat output whose second component depends on the input $u$.}
	In contrast, the functions 
	\begin{equation}
		\label{eq:2GTF:fo_vtol}
		\varphi=(x-\epsilon\sin(\theta), z+\epsilon\cos(\theta))
	\end{equation}
	corresponding to $\Dd^{\perp}_{3,2}$ form a configuration-flat (and thus $x$-flat) output.
	This configuration-flat output has been derived in \textcite{Martin:TrackingControlVTOL:CDC:1994, Martin:TrackingControlVTOL:1996} via physical considerations.
	The same flat output has also been obtained by constructive algorithms, \eg in \textcite{Schoberl:AffineDerivativeSystems:MTNS:2010, Schoberl:CalculatingFlatOutputs:ICCA:2011}.
	The flat output~\eqref{eq:2GTF:fo_vtol} is not only compatible with \eqref{eq:2GTF:2GTF}, but also with \eqref{eq:2GTF:CTF} for $s=1$, as shown in \textcite{Gstottner:TFBasedOnECF:IJC:2022}, where~\eqref{eq:2GTF:fo_vtol} has been derived as a flat output by means of the geometric characterization provided therein.
\end{exmpl}

The subsequent example demonstrates the capability of \Cref{alg:2GTF:refined} to identify $x$-flat output candidates even for systems that are SFE to \eqref{eq:2GTF:2GTF}, but not to a triangular form with a known comprehensive characterization such as \eqref{eq:2GTF:CTF} with $s=0$ or $s=1$.

\begin{exmpl}\label{exa:2GTF:academic}
	Consider the system
	\begin{equation}\label{eq:2GTF:exa_academic}
		\begin{alignedat}{2}
			\dot{\hat{x}}^1_1 & = \hat{x}^2_1, &\hspace{4em} \dot{\hat{x}}^1_2 & = \hat{x}^2_2, \\
			\dot{\hat{x}}^2_1 & = \hat u^1, & \dot{\hat{x}}^2_2 & = \hat{x}^3_2(1+\hat u^1), \\
			& & \dot{\hat{x}}^3_2 & = \hat{x}^4_2 + \hat{x}^2_1\hat u^1, \\
			& & \dot{\hat{x}}^4_2 & = \hat{x}^5_2, \\
			& & \dot{\hat{x}}^5_2 & = \hat u^2,
		\end{alignedat}
	\end{equation}
	which for illustrative purposes is already given in the form \eqref{eq:2GTF:2GTF}.
	It admits the $x$-flat output $\varphi=(\hat{x}^1_1,\hat{x}^1_2)$ with the relative degrees $K=(2,2)$, and thus $r^2=5$ and $d=3$.
	In these coordinates the flat output is evident by inspection, whereas in general coordinates it cannot be determined without a complete geometric characterization.
	The system \eqref{eq:2GTF:exa_academic} is a representative of the case in which the functions $b^i_{2,1}$ cannot be normalized, since $\pad{\hat{x}^4_2}b^3_{2,1}=0$ and $\pad{\hat{x}^5_2}b^4_{2,1}=0$ hold and the dependence on the subsequent state resides in $a^3_2$ and $a^4_2$ instead.
	The drift vector field and the input vector fields \eqref{eq:2GTF:vec_fields_a_b} are given by
	\begin{equation}\label{eq:2GTF:exa_academic_vec_fields}
		\begin{aligned}
			a & = \hat{x}^2_1\pad{\hat{x}^1_1} + \hat{x}^2_2\pad{\hat{x}^1_2} + \hat{x}^3_2\pad{\hat{x}^2_2} + \hat{x}^4_2\pad{\hat{x}^3_2} + \hat{x}^5_2\pad{\hat{x}^4_2} , \\
			b_1 & = \pad{\hat{x}^2_1} + \hat{x}^3_2\pad{\hat{x}^2_2} + \hat{x}^2_1\pad{\hat{x}^3_2} , \qquad b_2 = \pad{\hat{x}^5_2} \; .
		\end{aligned}
	\end{equation}
	Since \Cref{alg:2GTF:original} applied to \eqref{eq:2GTF:exa_academic} does not yield valid candidates for $x$-flat output components, we proceed with \Cref{alg:2GTF:refined}.
	Since $\Dd_1=\spn\{b_1,b_2\}$ is involutive, we again start with case A).
	
	\emph{Step 1, case A).}
	We compute
	\begin{equation*}
		\Dd_2 = \spn\{b_1,\, \pad{\hat{x}^5_2},\, \pad{\hat{x}^1_1} + \hat{x}^3_2\pad{\hat{x}^1_2} + (\hat{x}^2_1 - \hat{x}^4_2)\pad{\hat{x}^2_2},\, \pad{\hat{x}^4_2}\},
	\end{equation*}
	which is non-involutive.
	Its Cauchy characteristic distribution is $\Cauchy{\Dd_2} = \spn\{\pad{\hat{x}^5_2}\} \neq \Dd_1$.
	Since the assumptions of \Cref{lem:2GTF:solution_candidate} are satisfied for the sequence $\{0\} \crktwo \Dd_1 \crktwo \Dd_2$, we proceed with case C).
	
	\emph{Step 2, case C).}
	With the vector fields $f = a$, $v_1 = b_1$, and $v_2 = b_2$ as defined in \eqref{eq:2GTF:exa_academic_vec_fields}, condition \eqref{eq:2GTF:lem_cond} reduces to $\alpha^1\big(\hat{x}^2_1\pad{\hat{x}^1_2} + \pad{\hat{x}^2_2}\big) \in \Dd_2$.
	This yields the---up to a multiplicative factor---unique solution $\alpha^1 = 0$, $\alpha^2 = 1$, and hence $v_c = v_2 = \pad{\hat{x}^5_2}$.
	Next, we replace $\Dd_2$ from Step 1 with \mbox{$\Dd_2 = \Dd_1 + \spn\{[a, v_c]\} = \spn\{b_1,\, \pad{\hat{x}^5_2},\, \pad{\hat{x}^4_2}\}$}, which is involutive.
	Hence, we compute $\Dd_3=\Dd_2+[a,\Dd_2]$, which is non-involutive.
	Since $\Cauchy{\Dd_3} \neq \Dd_2$ holds and the sequence \eqref{eq:2GTF:dist_case_C} takes the form $\spn\{\pad{\hat{x}^5_2}\} \crktwo \Dd_2 \crktwo \Dd_3$, satisfying the assumptions of \Cref{lem:2GTF:solution_candidate}, we proceed with case C).
	
	\emph{Step 3, case C).}
	With the vector fields $f=a$, $v_1 = b_1$, and $v_2 = \pad{\hat{x}^4_2}$, condition \eqref{eq:2GTF:lem_cond} takes the form
	\begin{equation*}
		\begin{aligned}
			\alpha^1\big(\hat{x}^2_1\pad{\hat{x}^1_2} + \pad{\hat{x}^2_2}\big) - \alpha^1\alpha^2\pad{\hat{x}^2_2} \in \hspace{12em} \\
			\spn\{b_1,\, \pad{\hat{x}^5_2},\, \pad{\hat{x}^4_2},\, \pad{\hat{x}^3_2},\, \hat{x}^3_2\pad{\hat{x}^1_1} - (\hat{x}^2_1 - \hat{x}^4_2)\pad{\hat{x}^2_1} + (\hat{x}^3_2)^2\pad{\hat{x}^1_2}\}.
		\end{aligned}
	\end{equation*}
	Up to a multiplicative factor, its only solution is $\alpha^1 = 0$, $\alpha^2 = 1$, yielding $v_c = v_2 = \pad{\hat{x}^4_2}$.
	The distribution $\Dd_3$ from Step 2 is then replaced with $\Dd_3 = \Dd_2 + \spn\{[a, v_c]\} = \spn\{b_1,\, \pad{\hat{x}^5_2},\, \pad{\hat{x}^4_2},\, \pad{\hat{x}^3_2}\}$, whose involutive closure reads $\Dd_4 = \overline{\Dd}_3 = \spn\{\pad{\hat{x}^2_1},\, \pad{\hat{x}^2_2},\, \pad{\hat{x}^3_2},\, \pad{\hat{x}^4_2},\, \pad{\hat{x}^5_2}\}$.
	
	\emph{Step 4, case A).}
	Finally, we compute $\Dd_5 = \Dd_4 + [a, \Dd_4] = \TX$, which completes the sequence
	\begin{equation*}
		\underset{\inv}{\Dd_1} \underset{1}{\subset} \underset{\inv}{\Dd_2} \underset{1}{\subset} \underset{\notinv}{\Dd_3} \underset{1}{\subset} \underset{\inv}{\Dd_4} \crktwo \Dd_5 = \TX.
	\end{equation*}
	Since $\Dd_4^{\perp} = \spn\{\dif \hat{x}^1_1,\, \dif \hat{x}^1_2\}$, the flat-output candidates are of the form $\varphi^j = \psi^j(\hat{x}^1_1, \hat{x}^1_2)$, and the pair $\varphi = (\hat{x}^1_1, \hat{x}^1_2)$ is indeed an $x$-flat output of \eqref{eq:2GTF:exa_academic}.
\end{exmpl}

Finally, we demonstrate flatness of the general surface vessel.
The question whether the considered model of a vessel is flat has long been considered open. 
The general underactuated surface vessel has even been described as not flat.\footnote{See, \eg \textcite{Degorre:GuidanceControlUSV:IFAC:2025}, where the model is described as notoriously not flat, as well as \textcite[Section 12.10.3]{Sira-Ramirez:FlatSystems:2004}. The model considered in the latter reference additionally contains a coupling between the sway and the yaw damping.}
Applying \Cref{alg:2GTF:refined} together with \Cref{alg:prolong:ident_second_comp} yields an $(x,u)$-flat output of the vessel. 
Moreover, the system is SFE to \eqref{eq:2GTF:2GTF} after a one-fold prolongation of each input.

\begin{exmpl}\label{exa:2GTF:surfaceVessel}
	We consider the horizontal motion of an underactuated surface vessel as depicted in \Cref{fig:2GTF:usv}.
	The configuration $q=(q^1,q^2,q^3)$ collects the position of the center of gravity in the earth-fixed frame together with the heading, and $v=(v^1,v^2,v^3)$ denotes the surge, sway, and yaw velocity with respect to the body-fixed frame.
	The vessel is actuated by two parallel thrusters that provide a surge force $\tau^1$ and a yaw moment $\tau^2$, whereas no force acts in the sway direction.
	Following \textcite{Fossen:GuidanceControlOcean:1994}, we neglect the motion in heave, roll, and pitch, we approximate the added mass and the linear hydrodynamic damping by diagonal matrices, and we place the origin of the body-fixed frame in the center of gravity.
	The equations of motion then read
	\begin{equation}\label{eq:2GTF:usv}
		\begin{alignedat}{2}
			\dot{q}^1 & = v^1\cos q^3 - v^2\sin q^3, &\hspace{3em} \dot{v}^1 & = \alpha v^2v^3 - \gamma_1 v^1 + u^1, \\
			\dot{q}^2 & = v^1\sin q^3 + v^2\cos q^3, & \dot{v}^2 & = -\tfrac{1}{\alpha} v^1v^3 - \gamma_2 v^2, \\
			\dot{q}^3 & = v^3, & \dot{v}^3 & = \beta v^1v^2 - \gamma_3 v^3 + u^2 \, ,
		\end{alignedat}
	\end{equation}
	with the coefficients $\alpha = \tfrac{m_{22}}{m_{11}}$, $\beta = \tfrac{m_{11}-m_{22}}{m_{33}}$, and $\gamma_i = \tfrac{d_{ii}}{m_{ii}}$ for $i=1,\ldots,3$ \parencite[see also][]{Pettersen:UnderactuatedShipTracking:IJC:2001}.
	Here, the ship inertia and the added mass effects are taken into account by the parameters $m_{ii}>0$, and the hydrodynamic damping effects enter the dynamics via $d_{ii}>0$.
	The inputs are the normalized surge force and yaw moment
	\begin{equation*}\label{eq:2GTF:usv_inputs}
		u^1 = \frac{\tau^1}{m_{11}} \, , \qquad u^2 = \frac{\tau^2}{m_{33}} \, .
	\end{equation*}
	For surface vessels one has in general $m_{11} \neq m_{22}$, so that $\alpha \neq 1$ and $\beta \neq 0$ hold and the coefficient of $v^1v^2$ never vanishes.
	The limiting case $m_{11}=m_{22}$, in which the yaw dynamics decouple from the surge and sway dynamics, corresponds to a circular hull shape and is commonly referred to as the hovercraft.
	As shown in \textcite{Sira-Ramirez:FlatSystems:2004}, the hovercraft is flat with the flat output $\varphi=(q^1,q^2)$.
	In the following, we consider the general case $\alpha\neq1$.
	
	\begin{figure}[htbp]
		\centering
		\includegraphics{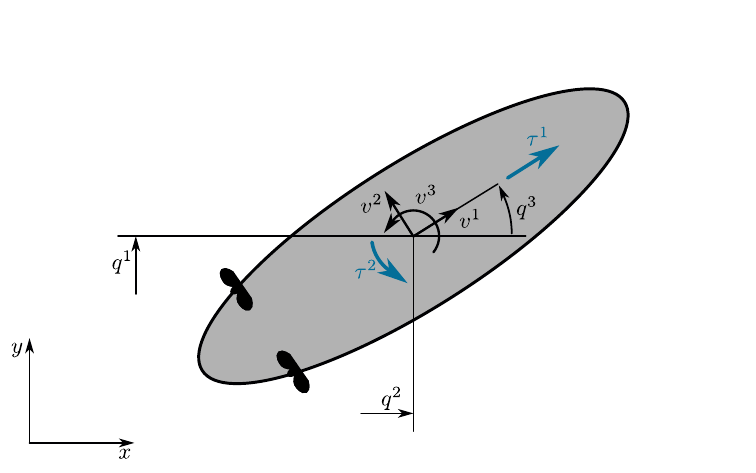}
		\caption{Schematic of a surface vessel.}
		\label{fig:2GTF:usv}
	\end{figure}
	
	With the drift vector field $f$ of \eqref{eq:2GTF:usv} and the input vector fields $g_1=\pad{v^1}$ and $g_2=\pad{v^3}$, we apply \Cref{alg:2GTF:refined}.
	Since $\Dd_1=\spn\{g_1,g_2\}$ is involutive, we start with case A).
	
	\emph{Step 1, case A).}
	We compute
	\begin{equation*}
		\Dd_2 = \spn\Big\{\pad{v^1},\, \pad{v^3},\, \cos(q^3)\pad{q^1} + \sin(q^3)\pad{q^2} - \tfrac{v^3}{\alpha}\pad{v^2},\, \pad{q^3} - \tfrac{v^1}{\alpha}\pad{v^2} \Big\},
	\end{equation*}
	which is non-involutive with $\Cauchy{\Dd_2}\neq\Dd_1$.
	Since the distributions \eqref{eq:2GTF:dist_case_C} given by $\{0\}\crktwo\Dd_1\crktwo\Dd_2$ satisfy the assumptions of \Cref{lem:2GTF:solution_candidate}, we continue with case C).
	
	\emph{Step 2, case C).}
	With $[g_1,[g_1,f]]=0$, $[g_2,[g_2,f]]=0$, and $[g_1,[g_2,f]]=-\tfrac{1}{\alpha}\pad{v^2}\notin\Dd_2$, condition \eqref{eq:2GTF:lem_cond} reduces to $\alpha^1\alpha^2=0$.
	As in \Cref{exa:2GTF:VTOL}, the algorithm therefore branches, and with $\alpha^1=1$, $\alpha^2=0$ and $\alpha^1=0$, $\alpha^2=1$ we obtain the two candidates $v_{c,1}=g_1$ and $v_{c,2}=g_2$.
	Both distributions $\Dd_{2,i}=\Dd_1+\spn\{[f,v_{c,i}]\}$, $i=1,2$, are non-involutive, and we set $\Dd_{3,i}=\overline{\Dd}_{2,i}$.
	
	\emph{Step 3, case A).}
	For both branches, $\Dd_{4,i}=\Dd_{3,i}+[f,\Dd_{3,i}]=\TX$ holds, which completes the two sequences
	\begin{equation*}
		\underset{\inv}{\Dd_1} \underset{1}{\subset} \underset{\notinv}{\Dd_{2,i}} \underset{1}{\subset} \underset{\inv}{\Dd_{3,i}} \crktwo \TX, \quad i=1,2,
	\end{equation*}
	with the annihilators
	\begin{equation*}
		\Dd^{\perp}_{3,1} = \spn\{\dif q^3,\, \tan(q^3)\dif q^1 - \dif q^2\} \quad \text{and} \quad \Dd^{\perp}_{3,2} = \spn\{\dif q^1,\, \dif q^2\} \, .
	\end{equation*}
	The two branches thus provide the candidate pairs $\varphi_1 = \bigl(q^3,\, q^2 - q^1\tan(q^3)\bigr)$ and $\varphi_2 = (q^1,q^2)$.
	Computing the corresponding multi-indices $R_1$ and $R_2$, we can show that $\spn\{\dif x\} \not \subset \spn\{\dif \varphi_{j,[0,R_j-1]}\}$, $j=1,2$.
	Hence, neither pair is a flat output.
	
	As a next step, we can apply \Cref{alg:prolong:ident_second_comp} to verify each of the four candidate functions.
	We assume that we complete an $(x,u)$-flat output and thus set $\nu^2=0$ in the sense of \Cref{alg:prolong:ident_second_comp}.
	It can be shown that only $q^3$ is a component of an $(x,u)$-flat output of \eqref{eq:2GTF:usv}, the remaining three candidates being ruled out by step~5).
	We therefore demonstrate how to complete the candidate $\varphi^1=q^3$ by means of \Cref{alg:prolong:ident_second_comp} with $\nu^2=0$.
	Since
	\begin{equation*}
		\varphi^1_{[1]} = v^3 \, , \qquad \varphi^1_{[2]} = \beta v^1v^2 - \gamma_3v^3 + u^2 \, ,
	\end{equation*}
	the relative degree is $k^1=2$, and as $\varphi^1_{[2]}$ depends on $u^2$, we relabel the inputs and apply the input transformation
	\begin{equation*}\label{eq:2GTF:usv_input_trf}
		\hat u^1 = \beta v^1v^2 - \gamma_3v^3 + u^2 \, , \qquad \hat u^2 = u^1 \, .
	\end{equation*}
	Prolonging $\hat u^1$ $d$-fold with $d=n-k^1+\nu^2=4$ provides the prolonged system \eqref{eq:prolong:prolonged_candidate} with the ten-dimensional state $(q,v,\hat u^1_{[0,3]})$ and the input $(\hat u^1_{[4]},\hat u^2)$.
	Its linearizability distributions are all involutive and satisfy
	\begin{equation*}
		\Ed_1 \crktwo \Ed_2 \crktwo \Ed_3 \crktwo \Ed_4 \underset{1}{\subset} \Ed_5 \underset{1}{\subset} \Ed_6 = \mathcal{T}(\X_\mathrm{p}) \, ,
	\end{equation*}
	so that the prolonged system is static feedback linearizable.
	Accordingly, $\dif\varphi^1$ spans $\Ed_5^{\perp}$, and the second flat-output component follows from $\Ed_3^{\perp}$ as
	\begin{equation}\label{eq:2GTF:usv_flat_output}
		\varphi^2 = \frac{v^3}{\alpha}\,\hat q^1 + \frac{\gamma_2v^3 + \hat u^1}{(\alpha+1)v^3}\,\hat q^2 + v^2 \, ,
	\end{equation}
	where
	\begin{equation*}\label{eq:2GTF:usv_body_position}
		\hat q^1 = q^1\cos q^3 + q^2\sin q^3 \, , \qquad \hat q^2 = - q^1\sin q^3 + q^2\cos q^3
	\end{equation*}
	denote the position of the vessel expressed in the body-fixed frame.
	The flat output 
	\begin{equation*}
		\varphi = \left(q^3, \frac{v^3}{\alpha}\,\hat q^1 + \frac{\gamma_2v^3 + \hat u^1}{(\alpha+1)v^3}\,\hat q^2 + v^2 \right)
	\end{equation*}
	is valid at all points where $v^3\neq0$, that is, along trajectories with a non-vanishing yaw rate.\footnote{Independently, a flat output of~\eqref{eq:2GTF:usv} that spans the same codistribution $\spnb{\dif \varphi}$ has been derived in \textcite{Klotz:FlatnessUSV:arXiv:2026} by means of Lie symmetries and dynamic feedback linearization.}
	
	Since $\varphi^2$ depends on the input via $\hat u^1$, the pair $\varphi$ is an $(x,u)$-flat output of \eqref{eq:2GTF:usv}.
	The relative degrees are $K=(2,0)$, and \eqref{eq:prolong:R_K_d_two_input} yields $\ddiff{\varphi}=4$ and $R=(6,4)$.
	It can be verified that $\spn\{\dif x\} \subset \spn\{ \dif \varphi_{[0,R-1]} \}$ holds, which confirms that $\varphi$ is indeed a flat output of \eqref{eq:2GTF:usv}.
	
	Finally, we illustrate \Cref{prop:2GTF:prolongations}.
	Prolonging each input of \eqref{eq:2GTF:usv} once renders $\varphi$ an $x$-flat output of the prolonged system, whose state is $x_\mathrm{p}=(q,v,\hat u^1,\hat u^2)$ with $\Dim{x_\mathrm{p}}=8$.
	The relative degrees and the multi-index increase to $K_\mathrm{p}=(3,1)$ and $R_\mathrm{p}=(7,5)$, whereas the differential difference remains $\ddiff{\varphi}=4$.
	We proceed by computing the associated sequence \eqref{eq:2GTF:seq_codist_Q}.
	Since all five codistributions of the sequence
	\begin{equation*}
		\Qc{K_\mathrm{p}-1} \crkone \Qc{K_\mathrm{p}} \crkone \ldots \crkone \Qc{R_\mathrm{p}-1}
	\end{equation*}
	are integrable, with $\Rk{\Qc{K_\mathrm{p}-1}}=4, \ldots, \Rk{\Qc{R_\mathrm{p}-1}}=8$, the prolonged system is SFE to \eqref{eq:2GTF:2GTF}.
	The corresponding state transformation reads
	\begin{equation*}\label{eq:2GTF:usv_trf_2GTF}
		\begin{alignedat}{2}
			\hat{x}^1_1 & = q^3, &\hspace{3em} \hat{x}^1_2 & = \varphi^2, \\
			\hat{x}^2_1 & = v^3, & \hat{x}^2_2 & = \tfrac{q^1v^3}{\alpha\cos q^3} + v^2, \\
			\hat{x}^3_1 & = \hat u^1, & \hat{x}^3_2 & = v^2, \\
			& & \hat{x}^4_2 & = v^1, \\
			& & \hat{x}^5_2 & = \hat u^2 \, ,
		\end{alignedat}
	\end{equation*}
	which is valid for $\cos q^3\neq0$.
	In these coordinates, the prolonged system takes the form
	\begin{equation}\label{eq:2GTF:usv_2GTF}
		\begin{alignedat}{2}
			\dot{\hat{x}}^1_1 & = \hat{x}^2_1, &\hspace{2em} \dot{\hat{x}}^1_2 & = a^1_2(\overline{\hat{x}}_2) + b^1_{2,1}(\overline{\hat{x}}_2)\,\hat u^1_{[1]}, \\
			\dot{\hat{x}}^2_1 & = \hat{x}^3_1, & \dot{\hat{x}}^2_2 & = (\hat{x}^2_2 - \hat{x}^3_2)\Big(\tfrac{\hat{x}^3_1}{\hat{x}^2_1} + \hat{x}^2_1\tan (\hat{x}^1_1)\Big) - \tfrac{\hat{x}^2_1\hat{x}^3_2\tan(\hat{x}^1_1)}{\alpha} - \gamma_2 \hat{x}^3_2, \\
			\dot{\hat{x}}^3_1 & = \hat u^1_{[1]}, & \dot{\hat{x}}^3_2 & = -\gamma_2 \hat{x}^3_2 - \tfrac{\hat{x}^2_1\hat{x}^4_2}{\alpha}, \\
			& & \dot{\hat{x}}^4_2 & = \alpha \hat{x}^2_1\hat{x}^3_2 - \gamma_1 \hat{x}^4_2 + \hat{x}^5_2, \\
			& & \dot{\hat{x}}^5_2 & = \hat u^2_{[1]} \, ,
		\end{alignedat}
	\end{equation}
	where the inputs $\hat u^1_{[1]}$ and $\hat u^2_{[1]}$ of the prolonged system play the role of $\hat u^1$ and $\hat u^2$ in \eqref{eq:2GTF:2GTF}.
	The $\hat{x}_1$-subsystem is an integrator chain of the length $k^1=3$, whereas the integrator chain of the $\hat{x}_2$-subsystem degenerates due to $k^2=1$, so that the chained part comprises all five equations of the $\hat{x}_2$-subsystem.
	As required, the function
	\begin{equation*}
		b^1_{2,1} = \frac{\alpha(\hat{x}^1_2 - \hat{x}^2_2)\cos (\hat{x}^1_1)}{\alpha(\gamma_2\hat{x}^2_1 + \hat{x}^3_1)\cos (\hat{x}^1_1) + (\alpha+1)(\hat{x}^2_1)^2\sin (\hat{x}^1_1)} = \frac{\hat q^2}{(\alpha+1)v^3}
	\end{equation*}
	is non-zero, provided that $\hat q^2\neq0$, whereas $b^i_{2,1}=0$ holds for $i=2,3,4$.
	
	Finally, we discuss why \Cref{alg:2GTF:refined} provides $q^3$ as a component of a flat output, whereas the second component cannot be identified.
	According to \eqref{eq:2GTF:alg_F}, all candidates are functions of the state only.
	Since the relative degrees of the flat output \eqref{eq:2GTF:usv_flat_output} are $K=(2,0)$, the component $\varphi^2$ depends explicitly on the new input $\hat u^1$, and thus $\dif\varphi^2\notin\spn\{\dif x\}$ holds.
	Consequently, $\varphi^2$ cannot be contained in \eqref{eq:2GTF:alg_F} for any sequence \eqref{eq:2GTF:alg_sequence}.
	The same applies to the prolonged system with the relative degrees $K_\mathrm{p}=(3,1)$, which is SFE to \eqref{eq:2GTF:usv_2GTF} with an involutive distribution $\Dd_1$ and a chained part that is not in ECF.
	According to the discussion after \eqref{eq:2GTF:vec_fields_b1}, the differential $\dif \hat{x}^1_2$ is in general not contained in \eqref{eq:2GTF:alg_F}, since $p\geq k^2_\mathrm{p}-1$ with $k^2_\mathrm{p}=1$ is met for every $p\geq0$.
	The component $\varphi^1=q^3$, in contrast, is a function of the state with the relative degrees $k^1=2$ and $k^1_\mathrm{p}=3$, which are large enough for $\dif\varphi^1$ to be contained in \eqref{eq:2GTF:alg_F}.
\end{exmpl}

%% file: MainMatter/07_2GTF/04_2GTF_proofs.tex
\newpage
\section{Proofs}
\label{app:2GTF:proofs}

\subsection{Proof of \texorpdfstring{\Cref{prop:2GTF:2GTF_to_CTF}}{the proposition relating the CTF to the 2GTF}}
We demonstrate that a system \eqref{eq:2GTF:CTF} can be transformed into \eqref{eq:2GTF:2GTF} by reordering the states and applying invertible state transformations.
Throughout, we write $\zeta_1 = (\zeta^1_1, \ldots, \zeta^{k^\zeta-s}_1)$ and $\zeta_2 = (\zeta^1_2, \ldots, \zeta^{k^\zeta}_2)$ for the two integrator chains of $\Sigma_\zeta$, and $\overline{\hat{\chi}}_j$ denotes the tuple $\overline{\chi}_j$ in which the states $\chi^i_2$ are replaced by the transformed states $\hat{\chi}^i_2$ introduced below.
All transformations are local and carried out on the open and dense subset on which the respective invertibility conditions hold, in particular $\zeta^1_1 \neq 0$.
First, we reorder the equations of the subsystem $\Sigma_\xi$ and those of the first integrator chain of $\Sigma_\zeta$ so that
\begin{equation}\label{eq:2GTF:proof_triang_1}
	\begin{alignedat}{2}
		\dot{\xi}^1_{1} & = \xi^2_{1}, & \hspace{4em} 
		\dot{\xi}^1_{2} & = \xi^2_{2}, \\[-0.5ex]
		& \hspace{0.5em} \vdots && \hspace{0.5em} \vdots \\[-0.5ex]
		\dot{\xi}^{k^\xi_1}_{1} & = \chi^1_1, &
		\dot{\xi}^{k^\xi_2}_{2} & = \chi^1_2, \\
		\dot{\chi}^1_1 & =\zeta^1_{1} , &&  \\
		\dot{\zeta}^1_{1} & = \zeta^2_{1}, && \\[-0.5ex]
		& \hspace{0.5em} \vdots &&\\[-0.5ex]
		\dot{\zeta}^{k^\zeta-s}_{1} & = \hat u^1. & &
	\end{alignedat}
\end{equation}
Next, consider the second equation of $\Sigma_\chi$.
Given the triangular structure of the system, we introduce the state transformation $\hat{\chi}^2_2 = \chi^2_2 \zeta^1_1 + a^1_2(\xi, \overline{\chi}_2)$, which is invertible with respect to $\chi^2_2$ wherever $\zeta^1_1 + \pad{\chi^2_2}a^1_2 \neq 0$, with its inverse $\chi^2_2 = \hat{\psi}^2_\chi(\xi, \overline{\hat{\chi}}_2, \zeta^1_1)$.
Differentiating $\hat{\chi}^2_2$ with respect to time gives
\begin{equation*}
	\dot{\hat{\chi}}^2_2 = \alpha^2_\chi(\xi, \overline{\hat{\chi}}_2, \chi^3_2, \zeta^1_1) + \hat{\psi}^2_\chi \zeta^2_1 \, ,
\end{equation*}
with $\pad{\chi^3_2}\alpha^2_\chi \neq 0$.
We now apply a further state transformation $\hat{\chi}^3_2 = \alpha^2_\chi + \hat{\psi}^2_\chi\zeta^2_1$, which is invertible with respect to $\chi^3_2$, and differentiate $\hat{\chi}^3_2$ with respect to time.
Hence, we construct an integrator chain by successively introducing state transformations and computing their time derivatives. 
After $i-1$ steps, we obtain
\begin{equation*}
		\dot{\hat{\chi}}^i_2 = \alpha^i_\chi(\xi, \overline{\hat{\chi}}_i, \chi^{i+1}_2, \zeta^1_1, \ldots, \zeta^{i-1}_1) + \hat{\psi}^2_\chi \zeta^i_1 \, , \qquad \pad{\chi^{i+1}_2}\alpha^i_\chi \neq 0 \, .
\end{equation*}
To demonstrate that the length $k^\chi$ of the chained part of $\Sigma_\chi$ and the length $k^\zeta-s$ of the first integrator chain of $\Sigma_\zeta$ affect neither SFE to \eqref{eq:2GTF:2GTF} nor the relative degrees \eqref{eq:2GTF:relative_degrees}, we consider the following case distinction.

\emph{Case 1, $k^\chi \geq k^\zeta-s+1$.}
The process outlined above is applied to the states of $\Sigma_\chi$ until $\hat u^1$ occurs explicitly, that is, until
\begin{equation*}
	\begin{aligned}
		\dot{\hat{\chi}}^{k^\zeta-s}_2 & 
		= \alpha^{k^\zeta-s}_\chi(\xi, \overline{\hat{\chi}}_{k^\zeta-s}, \chi^{k^\zeta-s+1}_2, \zeta^1_1, \ldots, \zeta^{k^\zeta-s-1}_1) + \hat{\psi}^2_\chi\zeta^{k^\zeta-s}_1= \hat{\chi}^{k^\zeta-s+1}_2 , \\
		\dot{\hat{\chi}}^{k^\zeta-s+1}_2 & 
		= \alpha^{k^\zeta-s+1}_\chi(\xi, \overline{\hat{\chi}}_{k^\zeta-s+1}, \chi^{k^\zeta-s+2}_2, \zeta_1) + \hat{\psi}^2_\chi\hat u^1 \, ,
	\end{aligned}
\end{equation*}
with $\pad{\chi^{k^\zeta-s+2}_2}\alpha^{k^\zeta-s+1}_\chi \neq 0$.
Accordingly, the resulting equations are of the form\footnote{Note that for $k^\chi=k^\zeta-s+1$, the last equation of \eqref{eq:2GTF:proof_triang_2} is of the form $\dot{\hat{\chi}}^{k^\chi}_2=\alpha^{k^\chi}_\chi(\xi, \hat{\chi}, \zeta_1, \zeta^1_2) + \hat{\psi}^2_\chi\hat u^1$, with $\pad{\zeta^1_2}\alpha^{k^\chi}_\chi\neq0$.}
\begin{equation}\label{eq:2GTF:proof_triang_2}
	\begin{aligned}
		\dot{\chi}^1_2 & 
		= \hat{\chi}^2_2, \\[-0.5ex]
		& \hspace{0.5em} \vdots  \\[-0.5ex]
		\dot{\hat{\chi}}^{k^\zeta-s+1}_2 & 
		= \alpha^{k^\zeta-s+1}_\chi(\xi, \overline{\hat{\chi}}_{k^\zeta-s+1}, \chi^{k^\zeta-s+2}_2, \zeta_1) + \hat{\psi}^2_\chi\hat u^1, \\
		\dot{\chi}^{k^\zeta-s+2}_2 & 
		= \chi^{k^\zeta-s+3}_2\zeta^1_1 + \hat{a}^{k^\zeta-s+2}_2(\xi, \overline{\hat{\chi}}_{k^\zeta-s+3}, \zeta_1), \\[-0.5ex]
		& \hspace{0.5em} \vdots & \\[-0.5ex]
		\dot{\chi}^{k^\chi}_2 & 
		= \zeta^1_2 + \hat{b}^{k^\chi}_{2,1}(\xi, \hat{\chi}, \zeta_1)\zeta^1_1, \\
	\end{aligned}
\end{equation}
with $\hat{\chi}=(\chi^1_1, \chi^1_2, \hat{\chi}^2_2, \ldots, \hat{\chi}^{k^\zeta-s+1}_2, \chi^{k^\zeta-s+2}_2, \ldots, \chi^{k^\chi}_2)$.
Consequently, by appending \eqref{eq:2GTF:proof_triang_2} and the second integrator chain of $\Sigma_\zeta$ to \eqref{eq:2GTF:proof_triang_1}, we obtain a system in \eqref{eq:2GTF:2GTF} with the coordinates
\begin{equation}\label{eq:2GTF:proof_coords_1}
	\begin{aligned}
		\hat{x}_1 & = (\xi^1_1, \ldots, \xi^{k^\xi_1}_1, \chi^1_1, \zeta^1_1, \ldots, \zeta^{k^\zeta-s}_1) \, , \\
		\hat{x}_2 & = (\xi^1_2, \ldots, \xi^{k^\xi_2}_2, \chi^1_2, \hat{\chi}^2_2, \ldots, \hat{\chi}^{k^\zeta-s+1}_2, \chi^{k^\zeta-s+2}_2, \ldots, \chi^{k^\chi}_2, \zeta^1_2, \ldots, \zeta^{k^\zeta}_2) \, .
	\end{aligned}
\end{equation}

\emph{Case 2, $k^\chi \leq k^\zeta-s$.}
We proceed by successively introducing state transformations and computing their first-order time derivatives, until we reach
\begin{equation*}
	\dot{\hat{\chi}}^{k^\chi}_2 = \alpha^{k^\chi}_\chi(\xi, \hat{\chi}, \zeta^1_1, \ldots, \zeta^{k^\chi-1}_1, \zeta^1_2 ) + \hat{\psi}^2_\chi \zeta^{k^\chi}_1 \, ,
\end{equation*}
where $\hat{\chi}=(\chi^1_1, \chi^1_2, \hat{\chi}^2_2, \ldots, \hat{\chi}^{k^\chi}_2)$ and $\pad{\zeta^1_2}\alpha^{k^\chi}_\chi\neq 0$.
Next, we introduce the state transformation $\hat{\zeta}^1_2 = \alpha^{k^\chi}_\chi + \hat{\psi}^2_\chi \zeta^{k^\chi}_1$.
Repeating the procedure of introducing state transformations and computing their time derivatives, we continue for the first $k^\zeta-s-k^\chi+1$ states of $\zeta_2$, until we reach
\begin{equation*}
	\dot{\hat{\zeta}}^{k^\zeta-s-k^\chi+1}_{2} =  \alpha^{k^\zeta-s-k^\chi+1}_{\zeta}\bigl(\xi, \hat{\chi}, \zeta_1, \hat{\zeta}^1_{2},\ldots, \hat{\zeta}^{k^\zeta-s-k^\chi+1}_{2}, \zeta^{k^\zeta-s-k^\chi+2}_{2}\bigr) + \hat{\psi}^2_\chi \hat u^1 \, ,
\end{equation*}
where $\alpha^{k^\zeta-s-k^\chi+1}_{\zeta}$ satisfies $\pad{\zeta^{k^\zeta-s-k^\chi+2}_{2}}\alpha^{k^\zeta-s-k^\chi+1}_{\zeta} \neq 0$.
As a result, we obtain
\begin{equation}\label{eq:2GTF:proof_triang_3}
	\begin{alignedat}{2}
		&& \dot{\hat{\zeta}}^1_{2} & = \hat{\zeta}^2_{2}, \\
		\dot{\chi}^1_2 & = \hat{\chi}^2_2, & \hspace{7em} 
		& \hspace{0.5em} \vdots \\
		\dot{\hat{\chi}}^2_2 & = \hat{\chi}^3_2, & \dot{\hat{\zeta}}^{k^\zeta-s-k^\chi}_{2} & 
		= \hat{\zeta}^{k^\zeta-s-k^\chi+1}_{2}, \\
		& \hspace{0.5em} \vdots & 
		\dot{\hat{\zeta}}^{k^\zeta-s-k^\chi+1}_{2} & = \alpha^{k^\zeta-s-k^\chi+1}_{\zeta} + \hat{\psi}^2_\chi \hat u^1, \\
		\dot{\hat{\chi}}^{k^\chi}_2 & = \hat{\zeta}^1_{2}, &
		\dot{\zeta}^{k^\zeta-s-k^\chi+2}_{2} & = \zeta^{k^\zeta-s-k^\chi+3}_{2}, \\
		&&& \hspace{0.5em} \vdots \\
		&& \dot{\zeta}^{k^\zeta}_{2} & = \hat u^2. \\
	\end{alignedat}
\end{equation}
By appending \eqref{eq:2GTF:proof_triang_3} to \eqref{eq:2GTF:proof_triang_1}, the overall system is given in \eqref{eq:2GTF:2GTF}, where $\hat{x}_1$ is again given by \eqref{eq:2GTF:proof_coords_1} and\vspace{-1ex}
\begin{equation}\label{eq:2GTF:proof_coords_2}
	\hat{x}_2 = (\xi^1_2, \ldots, \xi^{k^\xi_2}_2, \chi^1_2, \hat{\chi}^2_2, \ldots, \hat{\chi}^{k^\chi}_2, \hat{\zeta}^1_2, \ldots, \hat{\zeta}^{k^\zeta-s-k^\chi+1}_2, \zeta^{k^\zeta-s-k^\chi+2}_2, \ldots, \zeta^{k^\zeta}_2) \, .
\end{equation}

Finally, given the lengths of the integrator chains in both cases, we conclude that the relative degrees are given by \eqref{eq:2GTF:relative_degrees}. 
In both cases, the first components are $\hat{x}^1_1=\xi^1_1$ and $\hat{x}^1_2=\xi^1_2$, which proves the asserted compatibility.
The chain of $\hat{x}_1$ ends with $\dot{\hat{x}}^{k^1}_1=\dot{\zeta}^{k^\zeta-s}_1=\hat u^1$, and the integrator chain of the $\hat{x}_2$-subsystem ends with the first equation in which $\hat u^1$ occurs, that is, with $\hat{\chi}^{k^\zeta-s+1}_2$ in the first case and with $\hat{\zeta}^{k^\zeta-s-k^\chi+1}_2$ in the second one.
Counting the entries of \eqref{eq:2GTF:proof_coords_1} and \eqref{eq:2GTF:proof_coords_2} up to these positions yields the relative degrees \eqref{eq:2GTF:relative_degrees} in both cases, together with $r^2=k^\xi_2+k^\chi+k^\zeta$ and hence the differential difference $\ddiff{\varphi}=k^\chi+s-1$ for the flat output $\varphi = (\xi^1_1, \xi^1_2)$. 

\subsection{Proof of \texorpdfstring{\Cref{prop:2GTF:prolongations}}{the proposition on input prolongations}}
Consider a two-input system~\eqref{eq:flatness:fxu} with a flat output $\varphi=(\varphi^1(x,u),\varphi^2(x,u))$, associated multi-indices $K$, $R$, and differential difference $\ddiff{\varphi}$, which we, for the following, briefly denote by $d$.
After an invertible input transformation of the form \mbox{$(\hat u^1, \hat u^2)=(\varphi^1_{[k^1]}, u^2)$}---relabeling the input components if necessary---has been applied, followed by a $d$-fold input prolongation, we obtain the prolonged system\vspace{-1ex}
\begin{equation}\label{eq:2GTF:proof_prolong_system}
	\begin{alignedat}{2}
		\dot{x} 					& = \hat{f}(x,\hat u^1, \hat u^2), && \\
		\dot{\hat{u}}^1_{[0,d-1]} 	& = \hat{u}^1_{[1,d]}, & \dot{\hat{u}}^2_{[0,d-1]} 	& = \hat{u}^2_{[1,d]},
	\end{alignedat}
\end{equation}
with the new input $\hat{u}_{[d]}$.
The relative degrees and the multi-index of \Cref{def:flatness} are then given by $K+d$ and $R+d$, respectively.
To prove that \eqref{eq:2GTF:proof_prolong_system} is SFE to \eqref{eq:2GTF:2GTF}, we have to verify that the codistributions $\Qc{R-1}, \ldots, \Qc{R+d-1}$, see \eqref{eq:2GTF:codist_Q}, are all integrable, where we used $K+d-1=R-1$ according to \eqref{eq:prolong:R_K_d_two_input}.
The derivatives of the flat output up to the order $R+d-1$ follow the structure of \eqref{eq:prolong:two_input_derivatives}, extended by
\begin{equation*}
	\begin{alignedat}{2}
		\varphi^1_{[r^1+1]} & = \hat{u}^1_{[d+1]}, & \hspace{4em} \varphi^2_{[r^2+1]} & = \varphi^2_{[r^2+1]}(x,\hat{u}^1_{[0,d+1]}, \hat{u}^2_{[0,1]}), \\[-0.5ex]
		& \hspace{0.5em} \vdots &
		& \hspace{0.5em} \vdots \\[-0.5ex]
		\varphi^1_{[r^1+d-1]} & = \hat{u}^1_{[2d-1]}, &
		\varphi^2_{[r^2+d-1]} & = \varphi^2_{[r^2+d-1]}(x,\hat{u}^1_{[0,2d-1]}, \hat{u}^2_{[0,d-1]}). \\
	\end{alignedat}
\end{equation*}
Given that flatness of the original system implies $\spn\{\dif x\} \subset \spn\{\dif \varphi_{[0,R-1]}\}$ and $\dim\bigl( \spn\{\dif \varphi_{[0,R-1]} \} \bigr) = r^1+r^2= n + d$, it follows that
\begin{equation*}
	\begin{aligned}
		\spnb{ \dif\varphi_{[0,R-1]}} & = \spnb{ \dif x,  \dif \hat{u}^1_{[0,d-1]}}, \\
		\spnb{ \dif \varphi_{[0,R]}} & = \spnb{ \dif x,  \dif \hat{u}^1_{[0,d]},  \dif \hat{u}^2}, \\[-0.5ex]
		& \hspace{0.5em} \vdots \\[-0.5ex]
		\spnb{ \dif \varphi_{[0,R+d-1]}} & = \spnb{ \dif x,  \dif \hat{u}^1_{[0,2d-1]},  \dif \hat{u}^2_{[0,d-1]}} \; . \\
	\end{aligned}
\end{equation*}
Since each of these codistributions is spanned by coordinate differentials of the prolonged system \eqref{eq:2GTF:proof_prolong_system}, so is its intersection with $\spn\{\dif x_{\mathrm{p}}\}$, where $x_{\mathrm{p}}=(x,\hat{u}_{[0,d-1]})$ denotes the state of \eqref{eq:2GTF:proof_prolong_system}.
Consequently, the associated codistributions $\Qc{R-1}, \ldots, \Qc{R+d-1}$ are indeed all integrable, and the prolonged system~\eqref{eq:2GTF:proof_prolong_system} with the flat output $\varphi=(\varphi^1(x,u),\varphi^2(x,u))$ satisfies \Cref{thm:2GTF:2GTF}.

%% file: MainMatter/07_2GTF/05_2GTF_conclusion.tex
\section{Concluding Remarks}\label{sec:2GTF:conclusion}

In this chapter, we studied the general triangular form \eqref{eq:2GTF:2GTF} for $x$-flat control-affine two-input systems.
We showed that it contains the structurally flat triangular form \eqref{eq:2GTF:CTF} based on the chained form with compatible drift.
Additionally, we demonstrated that every two-input system $\dot x= f(x,u^1,u^2)$ with $n$ states and a flat output $\varphi(x,u)$ becomes SFE to \eqref{eq:2GTF:2GTF} after at most $n$-fold prolongations of each input so that $\varphi(x,u)$ appears as $\hat x^1_1, \hat x^1_2$ in the triangular form~\eqref{eq:2GTF:2GTF} of the prolonged system.
A complete characterization of \eqref{eq:2GTF:2GTF} would therefore provide a systematic flatness test for two-input systems.

Since such a characterization is not available, we proposed a refined algorithm for identifying flat-output candidates, which extends the known distribution-based approach and covers, in particular, systems SFE to \eqref{eq:2GTF:CTF} with $s\leq1$ as well as systems that become SFL after at most two prolongations of suitably (statically) transformed inputs.
Its capabilities and limitations were demonstrated for the planar VTOL aircraft, an academic example, and an underactuated surface vessel.
For the latter, the algorithm identifies the heading as a flat-output component, whereas the second component depends on the input, so that the vessel is $(x,u)$-flat but not $x$-flat.

Future work could address the characterization of \eqref{eq:2GTF:CTF} for $s>1$, and conditions under which the refined algorithm always succeeds.

%% file: MainMatter/08_3GTF/00_3GTF_intro.tex
The previous chapter has demonstrated that structurally flat triangular forms are useful for the flatness-based analysis of two-input systems \parencite[see also][]{Martin:DriftlessSystems:1994, Li:MultiChainedWithDrift:2016, Silveira:TwoInputTriangForm:2015, Gstottner:TFBasedOnECF:IJC:2022,Gstottner:TFBasedOnECF:MTNS:2021}.
For systems with more than two inputs, however, the situation is considerably less developed \parencite[see, \eg][]{Murray:NonholonomicMotionPlanning:1993, Murray:NilpotentBasesNonIntegrableDistributions:1994, Respondek:TransformingNonholonomicSystems:CDC:2001, Respondek:CanonicalContactSystems:2002, Li:MultiChainedWithDrift:2016}.
In this chapter, we consider \mbox{$x$-flat} control-affine three-input systems of the form
\begin{equation}\label{eq:3GTF:fxu}
	\dot x = f(x) + g_1(x)u^1 + g_2(x)u^2 + g_3(x)u^3,
\end{equation}
that admit an \mbox{$x$-flat} output
\begin{equation}\label{eq:3GTF:fo}
	y = (\varphi^1(x), \varphi^2(x), \varphi^3(x)) \, .
\end{equation}
Building on the results of \Cref{ch:prolong} for the derivative structure of flat outputs, we define the general structurally flat triangular form for $x$-flat three-input systems~\eqref{eq:3GTF:fxu} together with regularity conditions that guarantee structural flatness, and derive necessary and sufficient conditions for a system with a given \mbox{$x$-flat} output to be SFE to this form.
Further, we present sufficient conditions under which a three-input system \eqref{eq:prolong:fxu_3} with a flat output~\eqref{eq:prolong:fo_3} can be rendered SFE to the proposed triangular form after a finite number of input prolongations.

The proposed form encompasses several previously characterized structurally flat triangular forms.
Our contributions, published in~\textcite{Hartl:ThreeInputGTF:CDC:2026}, are as follows:
\begin{enumerate}[label=\Roman*)]
	\item We introduce the general structurally flat triangular form for \mbox{$x$-flat} control-affine three-input systems (3GTF).
	\item We present necessary and sufficient conditions for a three-input system with a given \mbox{$x$-flat} output to be static feedback equivalent (SFE) to this form. 
	\item We prove that every three-input system \eqref{eq:prolong:fxu_3} that possesses an $(x,u)$-flat output $\varphi(x,u)$ and is $\varphi$-SFL via minimal prolongations can be transformed into 3GTF after a finite number of input prolongations.
\end{enumerate}

This chapter begins with \Cref{sec:3GTF:prelim} recalling structural properties of $(x,u)$-flat three-input systems~\eqref{eq:prolong:fxu_3} from \Cref{ch:prolong}.
Our main results are presented in \Cref{sec:3GTF:mainResults}.
Illustrating examples are given in \Cref{sec:3GTF:examples}, followed by \Cref{sec:3GTF:proofs} providing proofs of the main results.
Finally, \Cref{sec:3GTF:conclusion} gives a conclusion and an outlook for further research.

%% file: MainMatter/08_3GTF/01_3GTF_preliminaries.tex
\section{Preliminaries}\label{sec:3GTF:prelim}

This chapter builds on the structural properties of \mbox{$(x,u)$-flat} outputs and on the relations between the multi-indices $K$ and $R$ and the differential difference $\ddiff{\varphi}$ established in \Cref{ch:prolong}.
Since these results include control-affine three-input systems of the form~\eqref{eq:3GTF:fxu} with an $x$-flat output~\eqref{eq:3GTF:fo}, we briefly recall the essentials that are used to characterize the presented general triangular form, and establish the notation used throughout this chapter:
\begin{itemize}
	\item By \Cref{sec:prolong:threeInput}, the components of an $x$-flat output of a three-input system can always be rearranged such that~\eqref{eq:prolong:arrangement} holds, \ie
	\begin{equation}
		\label{eq:3GTF:arrangement}
		r^1-k^1 = r^3-k^3 \geq r^2-k^2.
	\end{equation}
	To keep the notation compact, we additionally introduce
	\begin{equation}
		\dmax \coloneqq r^1-k^1 = r^3-k^3, \quad
		\dmin \coloneqq r^2-k^2, \quad \text{and} \quad
		\delta \coloneqq \dmax - \dmin \, .
	\end{equation}
	\item We assume this arrangement throughout and replace $u^1$ by \mbox{$\hat u^1 = \varphi^1_{[k^1]}(x,u)$} after a possible relabeling of the inputs.
	Under this input transformation, the derivatives $\varphi_{[0,R]}$ take the form~\eqref{eq:prolong:DS3}.
	Via the derivative structure~\eqref{eq:prolong:DS3}, we determine the integers $p^2$ and $p^3$, \ie the smallest orders such that $\varphi^j_{[p^j]}$, \mbox{$j\in\{2,3\}$}, explicitly depend on $u^2$, and the smallest integer $s \geq 0$ such that $\varphi^j_{[p^j+s]}$ explicitly depend on $u^3$.
	\item According to \Cref{thm:prolong:indexRelations}, the relation $r^2-p^2 = r^3-p^3$ holds, which we further denote by
	\begin{equation}
		\label{eq:3GTF:drp}
		\drp \coloneqq r^2-p^2 = r^3-p^3 .
	\end{equation}
	We further define the multi-index $P = (p^1, p^2, p^3)$, where $p^1$ is chosen such that $r^1-p^1=\drp$.
	Given the relations~\eqref{eq:3GTF:arrangement} and~\eqref{eq:3GTF:drp}, it follows that
	\begin{equation*}
		\label{eq:3GTF:pk_inequality}
		p^3-k^3 \geq p^2-k^2
	\end{equation*}
	holds, and more precisely that
	\begin{equation*}\label{eq:3GTF:pk_gap}
		(p^3 - k^3) - (p^2 - k^2) = \delta \, .
	\end{equation*}
	\item By means of the notation introduced above, the differential difference takes the form	$\ddiff{\varphi} = \dmax+\drp$, while the state dimension reads as before, \ie $n = k^1+p^2+r^3$.
	Furthermore, the system is \mbox{$\varphi$-SFL} via minimal prolongations, see \Cref{def:prolong:SFL_via_prolong}, if and only if there exists an invertible input transformation \mbox{$(\hat u^1,\hat u^2) = \bigl(\varphi^1_{[k^1]}(x,u), \phi_{\hat u^2}(x,u)\bigr)$}, replacing $(u^1,u^2)$, such that \mbox{$s = \drp$}.
	For $\drp>0$, $\hat u_1 = (\hat u^1, \hat u^2)$ and $D=(\dmax, \drp)$, whereas for $\drp=0$, $\hat u_1 = \hat u^1$ and $D=(\dmax)$.
	For $p^2=k^2$, \ie for \mbox{$\Rk{\pad{u}(\varphi_{[K]})}=2$}, a possible input transformation satisfying $s=\drp$ is given by \mbox{$\phi_{\hat u^2} = \varphi^2_{[k^2]}$}.
\end{itemize}

With the notation fixed above, we reproduce the derivative structure~\eqref{eq:prolong:DS3}.
Once the input transformation $\hat u^1 = \varphi^1_{[k^1]}(x,u)$ that replaces $u^1$ has been applied, the derivatives of the first flat-output component are given by
\begin{tikzpicture}[remember picture,overlay]
	\fill[zone,rounded corners=3pt]
	let \p1=(pic cs:L), \p2=(pic cs:y1Ia), \p3=(pic cs:R), \p4=(pic cs:y1Ib) in
	(\x1-2em,\y2+2.5ex) rectangle (\x3+2em,\y4-1.5ex);
	\fill[zone,rounded corners=3pt]
	let \p1=(pic cs:L), \p2=(pic cs:y1IIIa), \p3=(pic cs:R), \p4=(pic cs:y1IIIb) in
	(\x1-2em,\y2+2.5ex) rectangle (\x3+2em,\y4-1.5ex);
	\fill[zone,rounded corners=3pt]
	let \p1=(pic cs:L), \p2=(pic cs:zIa), \p3=(pic cs:R), \p4=(pic cs:zIb) in
	(\x1-2em,\y2+2.5ex) rectangle (\x3+2em,\y4-1.5ex);
	\fill[zone,rounded corners=3pt]
	let \p1=(pic cs:L), \p2=(pic cs:zIIIa), \p3=(pic cs:R), \p4=(pic cs:zIIIb) in
	(\x1-2em,\y2+2.5ex) rectangle (\x3+2em,\y4-1.5ex);
\end{tikzpicture}
\begin{subequations}\label{eq:3GTF:DS3}
	\begin{alignat}{3}
		y^1_{[0,k^1-1]} & = \varphi^1_{[0,k^1-1]}(x) & & & & \nonumber \\
		\tikzmark{y1Ia}y^1_{[k^1, k^1+\delta-1]} & = \hat{u}^1_{[0,\delta-1]} & & & & \tikzmark{y1Ib}\text{(I)} \nonumber \\
		y^1_{[k^1+\delta,p^1-1]} & = \hat{u}^1_{[\delta,p^1-k^1-1]} & & & & \text{(II)} \nonumber \\
		\tikzmark{y1IIIa}y^1_{[p^1,r^1-1]} & = \hat{u}^1_{[p^1-k^1,\dmax-1]} & & & & \tikzmark{y1IIIb}\text{(III)} \nonumber \\
		y^1_{[r^1]} & = \hat{u}^1_{[\dmax]}, & & & & \label{eq:3GTF:DS3_a} \\
		\intertext{whereas the remaining derivatives take the form}
		\tikzmark{L}y^{2}_{[0,k^2-1]} & = \varphi^{2}_{[0,k^2-1]}(x) &\hspace{3em}
		y^{3}_{[0,k^3-1]} & = \varphi^{3}_{[0,k^3-1]}(x) &\hspace{2em} & \nonumber \\
		& & \tikzmark{zIa}y^{3}_{[k^3]} & = \varphi^{3}_{[k^3]}( x, \hat u^1 ) & & \text{(I)} \nonumber \\[-1ex]
		& & & \hspace{0.5em} \vdots & & \nonumber \\[-1ex]
		& & y^{3}_{[k^3+\delta-1]} & = \tikzmark{zIb}\varphi^{3}_{[k^3+\delta-1]}( x, \hat u^1_{[0,\delta-1]} ) & & \nonumber \\
		\tikzmark{zIIa}y^{2}_{[k^2]} & = \varphi^{2}_{[k^2]}( x, \hat u^1 ) &
		y^{3}_{[k^3+\delta]} & = \varphi^{3}_{[k^3+\delta]}( x, \hat u^1_{[0,\delta]} ) & & \text{(II)} \nonumber \\[-1ex]
		& \hspace{0.5em} \vdots && \tikzmark{zIIb}\hspace{0.5em} \vdots & & \nonumber \\
		y^{2}_{[p^2-1]} & = \varphi^2_{[p^2-1]}(x, \hat u^1_{[0,p^2-k^2-1]}) &
		y^{3}_{[p^3-1]} & = \varphi^{3}_{[p^3-1]}( x, \hat u^1_{[0,p^3-k^3-1]}) & & \nonumber \\
		\tikzmark{zIIIa}y^{2}_{[p^2]} & = \varphi^2_{[p^2]}(x, \hat u^1_{[0,p^2-k^2]}, u^2) &
		y^{3}_{[p^3]} & = \varphi^{3}_{[p^3]}( x, \hat u^1_{[0,p^3-k^3]}, u^2) & & \tikzmark{R} \text{(III)} \nonumber \\
		& \hspace{0.5em} \vdots && \hspace{0.5em} \vdots & & \nonumber \\[-1ex]
		y^{2}_{[p^2+s]} & =
		\varphi^2_{[p^2+s]}(x, \hat u^1_{[0,p^2-k^2+s]},  &
		y^{3}_{[p^3+s]} & =
		\varphi^{3}_{[p^3+s]}( x, \hat u^1_{[0,p^3-k^3+s]},  \nonumber\\
		& \hspace{1.5em} u^2_{[0,s]}, u^3), & 
		& \hspace{1.5em} u^2_{[0,s]}, u^3), & & \nonumber\\[-1ex]
		& \hspace{0.5em} \vdots
		&& \hspace{0.5em} \vdots \nonumber \\[-1ex]
		y^{2}_{[r^2-1]} & = \varphi^2_{[r^2-1]}(x, \hat u^1_{[0,\dmin-1]}, &
		y^{3}_{[r^3-1]} & = \varphi^{3}_{[r^3-1]}( x, \hat u^1_{[0,\dmax-1]}, & & \nonumber \\
		& \hspace{1.5em} u^2_{[0,\drp-1]}, u^3_{[0,\drp-s-1]}) & &
		\tikzmark{zIIIb}\hspace{1.5em} u^2_{[0,\drp-1]}, u^3_{[0,\drp-s-1]} ) & & \nonumber \\
		y^{2}_{[r^2]} & = \varphi^2_{[r^2]}(x, \hat u^1_{[0,\dmin]}, &
		y^{3}_{[r^3]} & = \varphi^{3}_{[r^3]}( x, \hat u^1_{[0,\dmax]}, & & \nonumber \\
		& \hspace{1.5em} u^2_{[0,\drp]}, u^3_{[0,\drp-s]}) & &
		\hspace{1.5em} u^2_{[0,\drp]}, u^3_{[0,\drp-s]} ) \, . & & \label{eq:3GTF:DS3_b}
	\end{alignat}
\end{subequations}

In~\eqref{eq:3GTF:DS3}, we separate the derivatives $\varphi_{[K,R-1]}$ into three zones (I), (II), and (III).
In zone (I), only the first and the third flat-output component contribute to new derivatives, while the second flat-output component exhibits a gap of length $\delta$.
In zone (II), all three components advance evenly by one order per step until the orders $P-1$ are reached.
In zone (III), the derivative orders continue to grow evenly, where the input $u^2$ enters at the orders $p^2$ and $p^3$, and after $s$ further differentiations also $u^3$ appears.
We use the multi-index
\begin{equation}\label{eq:3GTF:Ki}
	K(i) = (k^1 + i,\; k^2,\; k^3 + i) \, , \qquad \text{for } i=0,\ldots,\delta \, ,
\end{equation}
with $K(0)=K$, to describe the growth of the derivative orders in zone (I).
The zones (II) and (III) are then described via the multi-indices collected in \Cref{tab:3GTF:indexMap}.
\begin{table}[htbp]
	\begin{tikzpicture}[remember picture,overlay]
		\fill[zone,rounded corners=3pt]
		let \p1=(pic cs:tabIa), \p2=(pic cs:tabIb) in
		(\x1-3.1em,\y1+2.3ex) rectangle (\x2+4em,\y2-1ex);
		\fill[zone,rounded corners=3pt]
		let \p1=(pic cs:tabIIIa), \p2=(pic cs:tabIIIb) in
		(\x1-2em,\y1+2.3ex) rectangle (\x2+3.4em,\y2-1ex);
	\end{tikzpicture}%
	\centering
	\caption{Growth of the derivative orders separated into three zones.}
	\label{tab:3GTF:indexMap}
	\small
	\setlength{\tabcolsep}{11pt}
	\begin{tabular}{@{}rccc@{}}
		\toprule
		& \tikzmark{tabIa}(I) & (II) & \tikzmark{tabIIIa}(III) \\
		\midrule
		$\varphi^1$-orders
		& $k^1, \ldots, (k^1{-}1){+}\delta$
		& $k^1{+}\delta, \ldots, p^1{-}1$
		& $p^1, \ldots, r^1{-}1$ \\
		$\varphi^2$-orders
		& ---
		& $k^2, \ldots, p^2{-}1$
		& $p^2, \ldots, r^2{-}1$ \\
		$\varphi^3$-orders
		& $k^3, \ldots, (k^3{-}1){+}\delta$
		& $k^3{+}\delta, \ldots, p^3{-}1$
		& $p^3, \ldots, r^3{-}1$ \\
		\midrule
		$i$
		& $1, \ldots, \delta$
		& $0, \ldots, p^2{-}k^2-1$
		& $0, \ldots, \drp-1$ \\
		multi-indices
		& $K(i)-1$
		& $K(\delta)+i$
		& $P+i$ \\
		steps
		& \tikzmark{tabIb}$\delta$
		& $p^2-k^2$
		& \tikzmark{tabIIIb}$\drp$ \\
		\bottomrule
	\end{tabular}
\end{table}

Let us further define the notation
\begin{equation*}
	\Pc{A} = \spnb{ \dif \varphi_{[0,A]}} \, , \qquad
	\Qc{A} = \Pc{A} \cap \spnb{ \dif x} \, ,
\end{equation*}
for an arbitrary multi-index $A=(a^1,a^2,a^3)$.
For any system with a given $x$-flat output, there exists a corresponding sequence of codistributions
\begin{subequations}\label{eq:3GTF:Psequ}
	\begin{equation}\label{eq:3GTF:Psequ_I}
		\begin{alignedat}{1}
			\Pc{K(1)-1} &= \spnb{ \dif \varphi^1_{[0,k^1]}, \dif \varphi^2_{[0,k^2-1]}, \dif \varphi^3_{[0,k^3]}}, \\
			\Pc{K(2)-1} &= \spnb{ \dif \varphi^1_{[0,k^1+1]}, \dif \varphi^2_{[0,k^2-1]}, \dif \varphi^3_{[0,k^3+1]}}, \\[-0.6ex]
			& \hspace{0.5em} \vdots \\[-0.6ex]
			\Pc{K(\delta)-1} &= \spnb{ \dif \varphi^1_{[0,(k^1 - 1) + \delta]}, \dif \varphi^2_{[0, k^2-1]}, \dif \varphi^3_{[0,(k^3 - 1) + \delta]}},
		\end{alignedat}
	\end{equation}
	describing zone (I), where $\dif \varphi^2_{[k^2]}$ does not appear, since $K(i)$ only increments the first and third components for $1 \leq i \leq \delta$.
	The codistributions associated with zone (II) are then of the form
	\begin{equation*}\label{eq:3GTF:Psequ_II}
		\begin{alignedat}{1}
			\Pc{K(\delta)} &= \spnb{ \dif \varphi^1_{[0,k^1 + \delta]}, \dif \varphi^2_{[0,k^2]}, \dif \varphi^3_{[0,k^3 + \delta]}}, \\
			\Pc{K(\delta)+1} &= \spnb{ \dif \varphi^1_{[0,k^1 + \delta+1]}, \dif \varphi^2_{[0,k^2+1]}, \dif \varphi^3_{[0,k^3 + \delta+1]}}, \\[-0.6ex]
			& \hspace{0.5em} \vdots \\[-0.6ex]
			\Pc{P-1} &= \spnb{ \dif \varphi^1_{[0,p^1-1]}, \dif \varphi^2_{[0,p^2-1]}, \dif \varphi^3_{[0,p^3-1]}} \, ,
		\end{alignedat}
	\end{equation*}
	where $K(\delta)+p^2-k^2-1 = P-1$, and all derivative orders grow evenly.
	Similarly, the codistributions associated with zone (III) are given by
	\begin{equation*}\label{eq:3GTF:Psequ_III}
		\begin{alignedat}{1}
			\Pc{P} &= \spnb{ \dif \varphi^1_{[0,p^1]}, \dif \varphi^2_{[0,p^2]}, \dif \varphi^3_{[0,p^3]}}, \\
			\Pc{P+1} &= \spnb{ \dif \varphi^1_{[0,p^1 + 1]}, \dif \varphi^2_{[0,p^2 + 1]}, \dif \varphi^3_{[0,p^3+1]}}, \\[-0.6ex]
			& \hspace{0.5em} \vdots \\[-0.6ex]
			\Pc{R-1} &= \spnb{ \dif \varphi^1_{[0,r^1-1]}, \dif \varphi^2_{[0,r^2-1]}, \dif \varphi^3_{[0,r^3-1]}} \, .
		\end{alignedat}
	\end{equation*}
\end{subequations}
Intersecting $\Pc{K(0)-1}$ and each codistribution of~\eqref{eq:3GTF:Psequ} with the span of the state differentials then yields the sequence
\begin{equation}\label{eq:3GTF:Qsequ}
	\begin{aligned}
		\Qc{K(0)-1} &\crksub{1} \Qc{K(1)-1} \crksub{1} \cdots \crksub{1} \Qc{K(\delta)-1} && \text{(I)}, && \text{ grows by } \delta, \\
		&\crksub{2} \Qc{K(\delta)} \crksub{2} \Qc{K(\delta)+1} \crksub{2} \cdots \crksub{2} \Qc{P-1} && \text{(II)}, && \text{ grows by } 2(p^2-k^2), \\
		&\crksub{1} \Qc{P} \crksub{1} \Qc{P+1} \crksub{1} \cdots \crksub{1} \Qc{R-1} = \spnb{  \dif x} \, && \text{(III)}, && \text{ grows by } \drp \, .
	\end{aligned}
\end{equation}

\begin{remark}
	The codistributions $\Qc{K(0)-1} = \spnb{ \dif \varphi_{[0,K-1]}}$ and \mbox{$\Qc{R-1}$} are always integrable, because $\varphi_{[0,K-1]}(x)$ depends solely on the state $x$, whereas \mbox{$\Qc{R-1} = \spnb{ \dif x}$} is directly implied by~$\spnb{ \dif x} \subset \spnb{ \dif \varphi_{[0,R-1]}}$.
\end{remark}

%% file: MainMatter/08_3GTF/02_3GTF_mainResults.tex
\section{The General Flat Triangular Form for Three-Input Systems (3GTF)}\label{sec:3GTF:mainResults}

This section introduces the general triangular form for \mbox{$x$-flat} three-input systems (3GTF) and provides a geometric characterization based on a given flat output $\varphi(x)$.
Throughout, we adopt the arrangement and the notation fixed in \Cref{sec:3GTF:prelim}.

\subsection{Characterizing the 3GTF in Terms of a Given Flat Output}\label{sec:3GTF:characterization}

\begin{figure}[htbp]
	\centering
	\includegraphics[width=\textwidth]{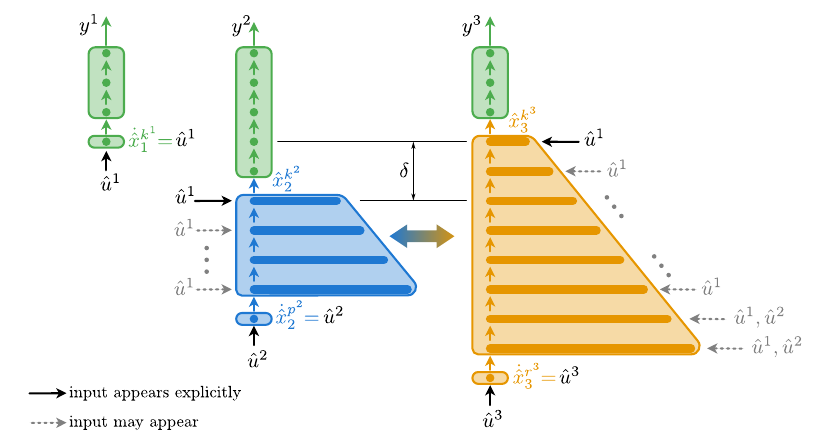}
	\caption{Block structure of~\eqref{eq:3GTF:3GTF} for $p^2>k^2$ and $p^3-k^3>0$. 
		Each row represents one level of differential equations.
		The top states form a flat output compatible with this triangular form.
		The green subsystems are integrator chains.
		The blue and orange subsystems are triangular, \ie each bar represents a single ODE that may depend on the states at or above its level and on the next states one level below.
		}
		\label{fig:3GTF:3GTF}
\end{figure}

The following definition formally introduces the 3GTF, where we use the abbreviations $\overline{\hat{x}}^i_j = (\hat x^1_j, \hat x^2_j, \ldots, \hat x^i_j)$ to indicate dependencies on state variables compactly.
\Cref{fig:3GTF:3GTF} illustrates the concept of the general triangular form for three-input systems.

\begin{definition}\label{def:3GTF:TF}
	Consider a three-input system
	\begin{equation}\label{eq:3GTF:3GTF}
		\tag{3GTF}
		\begin{alignedat}{2}
			\dot{\hat{x}}^1_1 & \!=\! \hat{x}^2_1, &
			& \\
			& \hspace{0.5em} \vdots &
			& \\
			\dot{\hat{x}}^{k^1-1}_1 & \!=\! \hat{x}^{k^1}_1, &
			& \\
			\dot{\hat{x}}^{k^1}_1 & \!=\! \hat u^1, &
			& \\[2ex]
			\dot{\hat{x}}^1_2 & \!=\! \hat{x}^2_2, & \hspace{3em}
			\dot{\hat{x}}^1_3 & \!=\! \hat{x}^2_3, \\
			& \hspace{0.5em} \vdots & 
			& \hspace{0.5em} \vdots \\
			\dot{\hat{x}}^{k^2-\delta-1}_2 & \!=\! \hat{x}^{k^2-\delta}_2, &
			\dot{\hat{x}}^{k^3-1}_3 & \!=\! \hat{x}^{k^3}_3, \\
			\dot{\hat{x}}^{k^2-\delta}_2 & \!=\! \hat{x}^{k^2-\delta+1}_2, &
			\dot{\hat{x}}^{k^3}_3 & \!=\! a^{k^3}_3( \hat{x}_1, \overline{\hat{x}}_2^{k^2-\delta\!+\!1},	\overline{\hat{x}}_3^{k^3\!+\!1} ) \!+\! b^{k^3}_{3,1}( \ldots )\hat u^1, \\
			& \hspace{0.5em} \vdots & 
			& \hspace{0.5em} \vdots \\
			\dot{\hat{x}}^{k^2-1}_2 & \!=\! \hat{x}^{k^2}_2, & 
			\dot{\hat{x}}^{k^3\!+\!\delta-1}_3 & \!=\! a^{k^3\!+\!\delta-1}_3( \hat{x}_1, \overline{\hat{x}}_2^{k^2\!}, \overline{\hat{x}}_3^{k^3 \!+\! \delta} ) \!+\! b^{k^3\!+\!\delta-1}_{3,1}( \ldots )\hat u^1, \\
			\dot{\hat{x}}^{k^2}_2 & \!=\! a^{k^2}_2( \hat{x}_1, \overline{\hat{x}}_2^{k^2\!+\!1}, \overline{\hat{x}}_3^{k^3 \!+\! \delta \!+\! 1} ) \!+\! b^{k^2}_{2,1}( \ldots )\hat u^1, &
			\dot{\hat{x}}^{k^3\!+\!\delta}_3 & \!=\! a^{k^3\!+\!\delta}_3( \hat{x}_1, \overline{\hat{x}}_2^{k^2\!+\!1}, \overline{\hat{x}}_3^{k^3 \!+\! \delta \!+\! 1} ) \!+\! b^{k^3\!+\!\delta}_{3,1}( \ldots )\hat u^1, \\
			& \hspace{0.5em} \vdots &
			& \hspace{0.5em} \vdots \\
			\dot{\hat{x}}^{p^2-1}_2 & \!=\! a^{p^2-1}_2( \hat{x}_1,\hat{x}_2, \overline{\hat{x}}_3^{p^3} ) \!+\! b^{p^2-1}_{2,1}( \ldots )\hat u^1, &
			\dot{\hat{x}}^{p^3-1}_3 & \!=\! a^{p^3 - 1}_3( \hat{x}_1,  \hat{x}_2, \overline{\hat{x}}_3^{p^3}  ) \!+\! b^{p^3 - 1}_{3,1}( \ldots )\hat u^1, \\
			\dot{\hat{x}}^{p^2}_2 & \!=\! \hat u^2, &
			\dot{\hat{x}}^{p^3}_3 & \!=\! a^{p^3}_3( \hat{x}_1,  \hat{x}_2, \overline{\hat{x}}_3^{p^3\!+\!1} ) \!+\! b^{p^3}_{3,1}( \ldots )\hat u^1 \!+\! b^{p^3}_{3,2}( \ldots )\hat u^2, \\
			& &
			& \hspace{0.5em} \vdots \\
			& &
			\dot{\hat{x}}^{r^3-1}_3 & \!=\! a^{r^3-1}_3(\hat{x}) \!+\! b^{r^3-1}_{3,1}(\hat{x})\hat u^1 \!+\! b^{r^3-1}_{3,2}(\hat{x})\hat u^2, \\
			& & 
			\dot{\hat{x}}^{r^3}_3 & \!=\! \hat u^3,
		\end{alignedat}
	\end{equation}
	with $n=k^1+p^2+r^3$ states \mbox{$\hat{x}=(\hat{x}_1, \hat{x}_2, \hat{x}_3)$}.
	Suppose that $\dot{\hat{x}}^{k^2}_{2}$ and $\dot{\hat{x}}^{k^3}_{3}$ each depend on at least one input---for $p^2>k^2$ and $p^3>k^3$ that means $b^{k^2}_{2,1}\neq 0$ and $b^{k^3}_{3,1} \neq 0$---and that the regularity conditions
	\begin{equation}\label{eq:3GTF:regCond1}
		\pad{\hat{x}^{k^3+i+1}_3}(a^{k^3+i}_3
		+b^{k^3+i}_{3,1} \hat u^1) \neq 0
	\end{equation}
	for $0 \leq i \leq \delta-1$, 
	\begin{equation}\label{eq:3GTF:regCond2}
		\det\left(
		\pad{(\hat{x}^{k^2+i+1}_{2}, \hat{x}^{k^3+\delta+i+1}_{3})}
		\begin{pmatrix}
			a^{k^2+i}_2+b^{ k^2+i }_{ 2,1 } \hat u^1 \\
			a^{k^3+\delta+i}_3+b^{ k^3+\delta+i }_{ 3,1 } \hat u^1 
		\end{pmatrix}
		\right) \neq 0
	\end{equation}   
	for $0 \leq i \leq p^2-k^2-1$, and
	\begin{equation}\label{eq:3GTF:regCond3}
		\pad{\hat{x}^{k^3+i+1}_3}(a^{k^3+i}_3
		+b^{k^3+i}_{3,1} \hat u^1
		+b^{k^3+i}_{3,2} \hat u^2) \neq 0
	\end{equation}
	for $(p^3-k^3) \leq i \leq r^3 - k^3-1$ hold.
	Then we refer to~\eqref{eq:3GTF:3GTF} as the \emph{general structurally flat triangular form} for \mbox{$x$-flat} three-input systems with the corresponding flat output
	\begin{equation}\label{eq:3GTF:foTF}
		\varphi = (\hat{x}^1_1, \hat{x}^1_2, \hat{x}^1_3).
	\end{equation} 
\end{definition}
\smallskip
The triangular form~\eqref{eq:3GTF:3GTF} consists of three coupled subsystems: the $\hat{x}_1$-subsystem given by an integrator chain of dimension $k^1$ with the input $\hat u^1$, the $\hat{x}_2$-subsystem of dimension $p^2$ where $\hat u^1$ and $\hat u^2$ act as inputs, and the \mbox{$\hat{x}_3$-subsystem} of dimension $r^3$ in which all three inputs enter in a triangular way.

Given a system of the form~\eqref{eq:3GTF:3GTF}, the regularity conditions ensure that each level of the dynamics uniquely determines the parameterization of the succeeding set of state variables in terms of the flat output~\eqref{eq:3GTF:foTF} and finitely many of its time derivatives.
The flat parameterization~\eqref{eq:flatness:param_map} can then be computed from top to bottom as follows:
\begin{enumerate}[label=\arabic*)]
	\item The integrator chains yield $\overline{\hat{x}}_j^{k^j} = y^j_{[0,k^j-1]}$ for \mbox{$j \in \{1,2,3\}$}, and $\hat u^1 = y^1_{[k^1]}$.
	\item The states $\hat{x}_3^{k^3+1}, \ldots, \hat{x}_3^{k^3+\delta}$ are determined from $\dot{\hat{x}}_3^{k^3}, \ldots, \dot{\hat{x}}_3^{k^3+\delta-1}$, guaranteed by~\eqref{eq:3GTF:regCond1}.
	\item By~\eqref{eq:3GTF:regCond2}, the states $\hat{x}_2^{k^2+1}, \ldots, \hat{x}_2^{p^2}$ and $\hat{x}_3^{k^3+\delta+1}, \ldots, \hat{x}_3^{p^3}$ are determined from $\dot{\hat{x}}_2^{k^2}, \ldots, \dot{\hat{x}}_2^{p^2-1}$ and $\dot{\hat{x}}_3^{k^3+\delta}, \ldots, \dot{\hat{x}}_3^{p^3-1}$.
	The input $\hat u^2$ follows from \mbox{$\dot{\hat{x}}_2^{p^2} = \hat u^2$}.
	\item The remaining states $\hat{x}_3^{p^3+1}, \ldots, \hat{x}_3^{r^3}$ are determined from $\dot{\hat{x}}_3^{p^3}, \ldots, \dot{\hat{x}}_3^{r^3-1}$, guaranteed by~\eqref{eq:3GTF:regCond3}.
	The input $\hat u^3$ follows from $\dot{\hat{x}}_3^{r^3} = \hat u^3$.
\end{enumerate}

In the following, we establish necessary and sufficient geometric conditions for static feedback equivalence to~\eqref{eq:3GTF:3GTF} formulated in terms of a sequence of integrable codistributions associated with a given $x$-flat output.
Using~\eqref{eq:3GTF:Qsequ}, the following theorem provides a geometric characterization of the structurally flat triangular form~\eqref{eq:3GTF:3GTF}.

\begin{theorem}\label{thm:3GTF:SFE}
	A system~\eqref{eq:3GTF:fxu} with a flat output~\eqref{eq:3GTF:fo} is SFE to~\eqref{eq:3GTF:3GTF} such that~\eqref{eq:3GTF:fo} appears as $(\hat{x}^1_1, \hat{x}^1_2, \hat{x}^1_3)$ in~\eqref{eq:3GTF:3GTF} if and only if the sequence~\eqref{eq:3GTF:Qsequ} consists solely of integrable codistributions.
\end{theorem}

\Cref{sec:3GTF:prfTF} provides a proof of \Cref{thm:3GTF:SFE}.

\subsection{Rendering a System Feedback Equivalent to the 3GTF}\label{sec:3GTF:SFE_to_3GTF}

Given a system~\eqref{eq:prolong:fxu_3} with an $(x,u)$ flat output $\varphi(x,u)$ that is not SFE to~\eqref{eq:3GTF:3GTF}, there exist sufficient conditions to render it SFE to~\eqref{eq:3GTF:3GTF} by prolongations of the original control inputs.

\begin{proposition}\label{prop:3GTF:prolong}
Let $\varphi=(\varphi^1(x,u),\varphi^2(x,u),\varphi^3(x,u))$ be an \mbox{$(x,u)$-flat} output of a three-input system $\dot{x}=f(x,u^1,u^2,u^3)$ with $n$ states, and let $\ddiff{\varphi}$ denote its differential difference. 
If the given system is $\varphi$-SFL via minimal prolongations, then the system becomes SFE to~\eqref{eq:3GTF:3GTF} after at most $\ddiff{\varphi}$-fold prolongations of each input.
Further, the components of the flat output $\varphi(x,u)$ appear as $(\hat{x}_1^1, \hat{x}_2^1, \hat{x}_3^1)$ in the corresponding triangular form~\eqref{eq:3GTF:3GTF} of the prolonged system.
\end{proposition}
\Cref{sec:3GTF:prfProlong} provides a proof of \Cref{prop:3GTF:prolong}.
As discussed in \Cref{ch:prolong}, whether $(x,u)$-flatness implies $\varphi$-SFL via minimal prolongations remains an open question.
Since no counterexample has been found to date and since $(x,u)$-flat systems that are $\varphi$-SFL via minimal prolongations always become SFE to~\eqref{eq:3GTF:3GTF} after finitely many input prolongations in the sense of \Cref{prop:3GTF:prolong}, the proposed triangular form is a candidate for a universal structurally flat triangular form.
This motivates the search for computationally tractable necessary and sufficient conditions characterizing~\eqref{eq:3GTF:3GTF} based solely on the system dynamics, without requiring prior knowledge of a flat output.

\begin{remark}
	With such conditions and \Cref{prop:3GTF:prolong} one would obtain an iterative flatness test.
	Its termination is guaranteed by an a~priori bound on the differential difference.
	Given the upper bound $\max(R) \leq n$ from \textcite[Theorem~4]{Kolar:PropertiesFlatSystems:NOLCOS:2016} for an $(x,u)$-flat output of an $m$-input system, we have $\idxsum{R} \leq 3n$ for an $(x,u)$-flat output of a three-input system.
	Together with $\ddiff{\varphi} = \idxsum{R} - n$, we obtain the upper bound $\ddiff{\varphi} \leq 2n$ for the differential difference of a flat output $\varphi(x,u)$.
	Since $\ddiff{\varphi}$ is invariant under simultaneous prolongations of all inputs, we determine this bound for the original system and proceed with a flatness test as follows:
	\begin{enumerate}[label=\arabic*)]
		\item Verify SFE to~\eqref{eq:3GTF:3GTF}. If the test succeeds, the system is flat, and a flat output is given by the top states of the associated triangular form.
		\item Otherwise, extend the system by a one-fold prolongation of each input and return to~1).
	\end{enumerate}
	For any three-input system that possesses a flat output $\varphi(x,u)$ and is $\varphi$-SFL via minimal prolongations, this procedure terminates after at most $2n$ iterations.
	If the test fails after $2n$ prolongations, the system is either not $(x,u)$-flat or it is $(x,u)$-flat but not $\varphi$-SFL via minimal prolongations.
\end{remark}

%% file: MainMatter/08_3GTF/03_3GTF_examples.tex
\section{Examples}\label{sec:3GTF:examples}

We illustrate our results on two examples.
The first is an academic example that requires input prolongations before SFE to~\eqref{eq:3GTF:3GTF} can be achieved, while the second is a physical system that is directly SFE to the proposed triangular form.

\smallskip

\begin{exmpl}
	\label{exa:3GTF:academic}
	Consider the system~\eqref{eq:prolong:exa_academic} from~\parencite[Sec.~4.4.2]{Kolar:PhDThesis:2017}.
	System~\eqref{eq:prolong:exa_academic} admits the flat output $\varphi = (x^2, x^1, x^5)$ with $K=(1,1,1)$, $R=(4,3,4)$, and $\ddiff{\varphi} = 4$.
	Given \mbox{$R-K=(3,2,3)$}, the components are already arranged such that~\eqref{eq:3GTF:arrangement} holds.
	Since~\eqref{eq:prolong:exa_academic} does not admit a control-affine representation according to \Cref{lem:foundations:control_affine}, we first perform a one-fold prolongation of each input, yielding
	\begin{equation}\label{eq:3GTF:exaProlonged}
		\dot x = f(x,u), \quad \dot u = u_{[1]},
	\end{equation}
	with extended state $x_{\mathrm{p}}=(x,u)$ and the new input $u_{[1]}$.
	The prolongation preserves the flat output $\varphi = (x^2, x^1, x^5)$ with $\ddiff{\varphi} = 4$, but now $K_{\mathrm{p}}=(2,2,2)$ and $R_{\mathrm{p}}=(5,4,5)$, giving $R_{\mathrm{p}}-K_{\mathrm{p}}=(3,2,3)$, \mbox{$\dmax = 3$}, \mbox{$\dmin = 2$}, and $\delta = 1$.
	With $P_{\mathrm{p}} = (4,3,4)$ and $\drp = 1$, each of the three zones consists of a single step, and the multi-indices collected in \Cref{tab:3GTF:indexMap} evaluate to
	\begin{equation*}
		K_\mathrm{p}-1 = (1,1,1), \quad \underset{(I)}{K_\mathrm{p}(1)-1 = (2,1,2)}, \quad 
		\underset{(II)}{K_\mathrm{p}(1) = P_{\mathrm{p}} - 1 = (3,2,3)}, \quad \underset{(III)}{P_{\mathrm{p}} = (4,3,4)} \, ,
	\end{equation*}
	where \mbox{$P_{\mathrm{p}} = R_{\mathrm{p}}-1$}.
	Then the codistribution sequence~\eqref{eq:3GTF:Qsequ} takes the form
	\begin{equation}
		\label{eq:3GTF:exaAcaQsequ}
		\Qc{(1,1,1)} \crksub{1} \Qc{(2,1,2)} \crksub{2} 
		\Qc{(3,2,3)} \crksub{1} \Qc{(4,3,4)} 
		= \spnb{\! \dif x,  \dif u},
	\end{equation}
	where
	\begin{equation}\label{eq:3GTF:QsequAcademic}
		\begin{aligned}
			\Qc{(1,1,1)} &= \spnb{\!\dif x^1, \dif x^2, \dif x^5, 
				\dif x^3 {+} u^1 \dif x^4, {-} x^7 \dif x^3 {-} \dif x^6 
				{+} x^4u^1 \dif x^7,  \dif u^1}, \\
			\Qc{(2,1,2)} &= \Qc{(1,1,1)} + \spnb{\!\dif x^7}, \\
			\Qc{(3,2,3)} &= \Qc{(2,1,2)} + \spnb{\!\dif u^2, 
				\dif x^6}, \\
			\Qc{(4,3,4)} &= \Qc{(3,2,3)} + \spnb{\!\dif u^3}.
		\end{aligned}
	\end{equation}
	The single step of zone (I) increases the dimension by one, the step of zone (II) by two, and the step of zone (III) again by one.
	Given the state $x_{\mathrm{p}}=(x,u)$ of the prolonged system~\eqref{eq:3GTF:exaProlonged}, it follows that all codistributions are integrable.
	According to \Cref{thm:3GTF:SFE}, the prolonged system is SFE to~\eqref{eq:3GTF:3GTF}.
	To construct the transformation, we use that $\overline{\hat{x}}_j^2 = \varphi^j_{[0,1]}$ for $j \in \{1,2,3\}$ and that the remaining coordinates are determined by the growing sequence~\eqref{eq:3GTF:QsequAcademic}:
	\begin{equation}\label{eq:3GTF:trfAcademic}
		\begin{alignedat}{3}
			\hat{x}_1^1 & = x^2, & \hspace{1em}
			\hat{x}_2^1 & = x^1, & \hspace{1em}
			\hat{x}_3^1 & = x^5, \\
			\hat{x}_1^2 & = x^3{+}x^4u^1, & 
			\hat{x}_2^2 & = u^1, & 
			\hat{x}_3^2 & = x^4x^7u^1{-}x^6, \\[0.5ex]
			& & & & 
			\hat{x}_3^3 & = x^7, \\
			& & 
			\hat{x}_2^3 & = u^2, & 
			\hat{x}_3^4 & = x^6, \\
			& & & & 
			\hat{x}_3^5 & = u^3.
		\end{alignedat}
	\end{equation}
	Applying~\eqref{eq:3GTF:trfAcademic} together with the input transformation 
	\begin{equation*}
		(\hat u^1, \hat u^2, \hat u^3) 
		= (\varphi^1_{[2]}(x_{\mathrm{p}}, u_{[1]}), u^2_{[1]}, u^3_{[1]})\, ,
	\end{equation*}
	the system takes the form 
	\begin{equation}\label{eq:3GTF:tfAcademic}
		\begin{alignedat}{2}
			\dot{\hat{x}}_1^1 & = \hat{x}_1^2,  & & \\
			\dot{\hat{x}}_1^2 & = \hat u^1,  & & \\[1ex]
			\dot{\hat{x}}_2^1 & = \hat{x}_2^2, & \hspace{3em}
			\dot{\hat{x}}_3^1 & = \hat{x}_3^2, \\
			& & 
			\dot{\hat{x}}_3^2 & = \hat{x}_2^2\hat{x}_3^1 {+} \hat{x}_3^3 {+} \hat{x}_3^3\hat{u}^1, \\
			\dot{\hat{x}}_2^2 & = a_2^2(\hat{x}_2^{2}, \hat{x}_2^{3}, \hat{x}_3^{2}, \hat{x}_3^{3}, \hat{x}_3^{4}) + b^2_{2,1}(\hat{x}_2^2,\hat{x}_3^{2}, \hat{x}_3^{3}, \hat{x}_3^{4})\hat{u}^1, & 
			\dot{\hat{x}}_3^3 & = a_3^3(\hat{x}_2^2, \hat{x}_3^{2}, \hat{x}_3^{3}, \hat{x}_3^{4}), \\
			\dot{\hat{x}}_2^3 & = \hat{u}^2, &
			\dot{\hat{x}}_3^4 & = a_3^4(\hat{x}_2^{2}, \hat{x}_2^{3}, \hat x_3), \\
			& &
			\dot{\hat{x}}_3^5 & = \hat{u}^3.
		\end{alignedat}
	\end{equation}
	The system~\eqref{eq:3GTF:tfAcademic} is of the form~\eqref{eq:3GTF:3GTF} with $k^1=2$, $p^2=3$, and $r^3=5$.
	Deriving the flat parameterization from top to bottom is directly related to the sequence of integrable codistributions~\eqref{eq:3GTF:exaAcaQsequ}.
	Starting from the integrator chains, one first obtains the flat parameterization for $\overline{\hat{x}}_1^2$, $\overline{\hat{x}}_2^2$, $\overline{\hat{x}}_3^2$, and $\hat u^1$.
	In the next step, only $\hat{x}_3^3 = \hat{x}_3^{k^3+\delta}$ can be recovered from the dynamics of $\dot{\hat{x}}_3^2$, which can be directly associated with $\delta = 1$ and $\Qc{(1,1,1)} \crksub{1} \Qc{(2,1,2)}$.
	Then, $\hat{x}_2^3 = \hat{x}_2^{k^2+1}$ and $\hat{x}_3^4 = \hat{x}_3^{k^3+\delta+1}$ follow from $\dot{\hat{x}}_2^2$ and $\dot{\hat{x}}_3^3$, see $\Qc{(2,1,2)} \crksub{2} 
	\Qc{(3,2,3)}$.
	Finally, the parameterization of $\hat{x}_3^5$ follows from $\dot{\hat{x}}_3^4$.
\end{exmpl}

\smallskip
\begin{exmpl}
	\label{exa:3GTF:aerialManip}
	We revisit the planar aerial manipulator~\eqref{eq:prolong:plan_man_dynamics} shown in \Cref{fig:prolong:aerial_manip}, whose equations of motion are of the form~\eqref{eq:3GTF:fxu} with the state $x=(q,v)$ of dimension $n=8$, the inputs $u=(u^1,u^2,u^3)$, and the flat output
	\begin{equation*}
		y = \bigl(q^3, \; q^2 - r_{\mathrm{e}}\sin(q^3+q^4), \; q^1 - r_{\mathrm{e}}\cos(q^3+q^4)\bigr) \, .
	\end{equation*}
	For the given flat output we have \mbox{$K=(2,2,2)$} and \mbox{$R=(4,4,4)$}, yielding \mbox{$\ddiff{\varphi}=4$}.
	Since \mbox{$R - K = (2,2,2)$}, the arrangement~\eqref{eq:3GTF:arrangement} is satisfied with \mbox{$\dmax = \dmin = 2$} and \mbox{$\delta = 0$}.
	After applying the input transformation \mbox{$\hat u^1 = \varphi^1_{[2]}(q^4, v^3, v^4, u)$}, the flat-output derivatives take the form~\eqref{eq:prolong:derivAerialManip} with \mbox{$P = (2,2,2) = K$}, $s = 2$, and \mbox{$\drp = r^2-p^2 = 2$}. Hence, \mbox{$n = k^1 + p^2 + r^3 = 2 + 2 + 4 = 8$}.
	
	Since $\delta = 0$ and $p^2 = k^2$, the zones (I) and (II) of~\eqref{eq:3GTF:DS3} are empty, so the sequence~\eqref{eq:3GTF:Qsequ} consists of the $\drp = 2$ steps of zone (III) alone and reduces to
	\begin{equation*}
		\Qc{(1,1,1)} \crksub{1} \Qc{(2,2,2)} \crksub{1} 
		\Qc{(3,3,3)} = \spnb{\!\dif x},
	\end{equation*}
	being completely integrable.
	By \Cref{thm:3GTF:SFE} the system is SFE to~\eqref{eq:3GTF:3GTF}.
	Hence, there exists a state transformation bringing the system~\eqref{eq:prolong:plan_man_dynamics} into 
	\begin{equation}
		\label{eq:3GTF:rotorcraft_normalform}
		\begin{alignedat}{3}
			\dot{\hat{x}}^1_1 & = \hat{x}^2_1, & \hspace{3em}
			\dot{\hat{x}}^1_2 & = \hat{x}^2_2, & \hspace{3em}
			\dot{\hat{x}}^1_3 & = \hat{x}^2_3, \\
			\dot{\hat{x}}^2_1 & = \hat u^1, & 
			\dot{\hat{x}}^2_2 & = \hat u^2, & 
			\dot{\hat{x}}^2_3 & = a^2_3(\hat{x}_1^1, \hat{x}_1^2, \hat{x}_3^1, \hat{x}_3^3) + b^2_{3,1}(\hat{x}_1^1, \hat{x}_3^1, \hat{x}_3^3)\hat u^1 + b^2_{3,2}(\hat{x}_3^1, \hat{x}_3^3)\hat u^2, \\
			& & & & \dot{\hat{x}}^3_3 & = \hat{x}^4_3, \\
			& & & & \dot{\hat{x}}^4_3 & = \hat u^3 ,
		\end{alignedat}
	\end{equation}
	with subsystem dimensions $k^1 = 2$, $p^2 = 2$, and $r^3 = 4$.
	Since $\delta = 0$ and $p^2 = k^2$, the $\hat{x}_2$-subsystem consists solely of the integrator chain $\dot{\hat{x}}^1_2 = \hat{x}^2_2$, $\dot{\hat{x}}^2_2 = \hat u^2$, and the coupled dynamics appear exclusively in the $\hat{x}_3$-subsystem.
	The aerial manipulator has been transformed into the normal form~\eqref{eq:3GTF:rotorcraft_normalform}, which is exactly the normal form for minimally underactuated configuration-flat cLCS as established, \eg by \textcite{Nicolau:MechanicalFlatness:EJC:2026}.
\end{exmpl}

%% file: MainMatter/08_3GTF/04_3GTF_proofs.tex
\section{Proofs}\label{sec:3GTF:proofs}

\subsection{Proof of \Cref{thm:3GTF:SFE}}
\label{sec:3GTF:prfTF}
The necessity and sufficiency parts of~\Cref{thm:3GTF:SFE} are proven separately.

\emph{Necessity:} We demonstrate that for any system of the form~\eqref{eq:3GTF:3GTF} with flat output $\varphi = (\hat{x}_1^1, \hat{x}_2^1, \hat{x}_3^1)$, the sequence~\eqref{eq:3GTF:Qsequ} consists solely of integrable codistributions.
To this end, we show that each codistribution of the sequence~\eqref{eq:3GTF:Psequ} admits a basis consisting of differentials of the state coordinates $\hat{x}$ and of the inputs $\hat u^1$ and $\hat u^2$ together with finitely many of their time derivatives.
Intersecting these codistributions with $\spnb{ \dif \hat{x}}$ leaves codistributions spanned by coordinate differentials, which are integrable.
Throughout, we use $\varphi^j_{[l+1]} = \Lie_{f_u} \varphi^j_{[l]}$, where $f_u$ denotes the extended vector field~\eqref{eq:flatness:extended_vector_field}.

\emph{Step~1: Codistribution $\Pc{K(0)-1}$.}
The integrator chains of~\eqref{eq:3GTF:3GTF} yield $\varphi^j_{[i]} = \hat{x}_j^{i+1}$ for $i = 0,\ldots,k^j-1$ and $j \in \{1,2,3\}$, so that
\begin{equation*}
	\Pc{K(0)-1} = \spnb{ \dif \varphi^1_{[0,k^1-1]}, \dif \varphi^2_{[0,k^2-1]}, \dif \varphi^3_{[0,k^3-1]}}
	= \spnB{ \dif \hat{x}_1, \dif \overline{\hat{x}}_2^{k^2}, \dif \overline{\hat{x}}_3^{k^3}} \, .
\end{equation*}
Since $\Pc{K(0)-1} \subset \spnb{ \dif \hat{x}}$, we obtain $\Qc{K(0)-1} = \Pc{K(0)-1}$, which is integrable.

\emph{Step~2: Codistributions $\Pc{K(1)-1}, \ldots, \Pc{K(\delta)-1}$, zone (I).}
By means of~\eqref{eq:3GTF:Ki}, we consider the multi-index $K(i)-1 = (k^1+i-1,\, k^2-1,\, k^3+i-1)$, for $i = 1,\ldots,\delta$, so that
\begin{equation*}\label{eq:3GTF:necPStep2}
	\Pc{K(i)-1} = \spnb{ \dif \varphi^1_{[0,k^1+i-1]}, \dif \varphi^2_{[0,k^2-1]}, \dif \varphi^3_{[0,k^3+i-1]}} \, .
\end{equation*}
According to~\eqref{eq:3GTF:DS3} together with~\eqref{eq:3GTF:3GTF}, the first flat-output component $\varphi^1$ contributes the derivatives $\varphi^1_{[k^1+i-1]} = \hat u^1_{[i-1]}$, for $i=1,\ldots,\delta$.
While the second flat-output component contributes no additional derivatives, \eqref{eq:3GTF:3GTF} implies that the derivatives $\varphi^3_{[k^3,k^3+\delta-1]}$ take the form 
\begin{equation*}\label{eq:3GTF:necPhi3Step2}
	\varphi^3_{[k^3+i-1]} = \varphi^3_{[k^3+i-1]}\bigl( \hat{x}_1, \overline{\hat{x}}_2^{k^2-\delta+i}, \overline{\hat{x}}_3^{k^3+i}, \hat u^1_{[0,i-1]} \bigr) ,
\end{equation*}
for $i = 1,\ldots,\delta$, where $\pad{\hat{x}_3^{k^3+i}} \varphi^3_{[k^3+i-1]} \neq 0$ is guaranteed by~\eqref{eq:3GTF:regCond1} together with the chain rule for $i>1$.
Consequently, proceeding inductively in $i$, any codistribution $\Pc{K(i)-1}$, $1\leq i \leq \delta$, is of the form
\begin{equation*}
	\begin{aligned}
		\Pc{K(i)-1} & = \spnB{  
			\dif \hat x_1, 
			\dif \hat{u}^1_{[0,i-1]}, 
			\dif \overline{\hat{x}}_2^{k^2}, 
			\dif \overline{\hat{x}}_3^{k^3+i-1}, 
			\dif \varphi^3_{[k^3+i-1]}\Bigl( \hat{x}_1, \overline{\hat{x}}_2^{k^2-\delta+i}, \overline{\hat{x}}_3^{k^3+i}, \hat u^1_{[0,i-1]} \Bigr) } \\
		& = \spnB{  
			\dif \hat x_1, 
			\dif \hat{u}^1_{[0,i-1]}, 
			\dif \overline{\hat{x}}_2^{k^2}, 
			\dif \overline{\hat{x}}_3^{k^3+i} }.
	\end{aligned}
\end{equation*}
The intersection of $\Pc{K(i)-1}$ with $\spnb{ \dif \hat{x}}$ for $i = 1,\ldots, \delta$ yields the sequence of integrable codistributions $\Qc{K(1)-1} \crkone \cdots \crkone \Qc{K(\delta)-1}$, where \mbox{$\Qc{K(i)-1} = \spnb{ \dif \hat{x}_1, \dif \overline{\hat{x}}_2^{k^2}, \dif \overline{\hat{x}}_3^{k^3+i}}$}.

\emph{Step~3: Codistributions $\Pc{K(\delta)}, \ldots, \Pc{P-1}$, zone (II).}
Any codistribution 
\begin{equation*}
	\Pc{K(\delta)+i} = \spnb{ \dif\varphi^1_{[0,k^1+\delta+i]}, \dif \varphi^2_{[0,k^2+i]}, \dif \varphi^3_{[0,k^3+\delta+i]} }, \quad \text{for any} \quad 0 \leq i \leq p^2-k^2-1,
\end{equation*}
is associated with zone (II).
First, consider $\varphi^1_{[k^1+\delta + i]} = \hat u^1_{[\delta + i]}$.
The structure of~\eqref{eq:3GTF:3GTF} directly implies that
\begin{equation}
	\label{eq:3GTF:necKplusi}
	\begin{aligned}
		\varphi^2_{[k^2+i]} 		& = \varphi^2_{[k^2+i]}\Bigl(\hat x_1, \hat u^1_{[0,i]}, \overline{\hat{x}}^{k^2+i+1}_2, \overline{\hat{x}}^{k^3+\delta+i+1}_3 \Bigr), \\
		\varphi^3_{[k^3+\delta+i]} 	& = \varphi^3_{[k^3+\delta+i]}\Bigl(\hat x_1, \hat u^1_{[0,\delta+i]}, \overline{\hat{x}}^{k^2+i+1}_2, \overline{\hat{x}}^{k^3+\delta+i+1}_3\Bigr),
	\end{aligned}
\end{equation}
with the regular Jacobian
\begin{equation}\label{eq:3GTF:necJacStep3}
	\det \left( \pad{(\hat{x}_2^{k^2+i+1}, \hat{x}_3^{k^3+\delta+i+1})}
	\begin{pmatrix} \varphi^2_{[k^2+i]} \\ \varphi^3_{[k^3+\delta+i]} \end{pmatrix} \right) \neq 0 ,
\end{equation}
ensured by the regularity condition~\eqref{eq:3GTF:regCond2} together with the chain rule for $i>0$.
With~\eqref{eq:3GTF:necJacStep3}, it follows that
\begin{equation*}
	\begin{aligned}
		\spnb{ \dif\varphi^2_{[k^2+i]}, \dif \varphi^3_{[k^3+\delta+i]}} & = \spnB{  \dif \hat{x}_2^{k^2+i+1}, \dif \hat{x}_3^{k^3+\delta+i+1} } \\
		& \hspace{1em} \Mod \spnB{\dif \hat{x}_1, \dif \hat{u}^1_{[0,\delta+i]}, \dif \overline{\hat{x}}^{k^2+i}_2, \dif \overline{\hat{x}}^{k^3+\delta+i}_3}.
	\end{aligned}
\end{equation*}
Accordingly, 
\begin{equation*}
	\Pc{K(\delta)+i} = \spnB{ \dif \hat{x}_1, \dif \overline{\hat{x}}_2^{k^2+i+1}, \dif \overline{\hat{x}}_3^{k^3+\delta+i+1}, \dif \hat u^1_{[0,\delta+i]}}, \quad \text{for any} \quad 0 \leq i \leq p^2-k^2-1,
\end{equation*}
and thus every $\Qc{K(\delta)+i} = \spnB{ \dif \hat{x}_1, \dif \overline{\hat{x}}_2^{k^2+i+1}, \dif \overline{\hat{x}}_3^{k^3+\delta+i+1}}$ is integrable.
Consequently, for zone~(II) we have the sequence of integrable codistributions 
\begin{equation*}
	\Qc{K(\delta)-1} \crksub{2} \Qc{K(\delta)} \crksub{2} \Qc{K(\delta)+1} \crksub{2} \cdots \crksub{2} \Qc{P-1} .
\end{equation*}

\emph{Step~4: Codistributions $\Pc{P}, \ldots, \Pc{R-1}$, zone (III).}
In zone (III), the derivatives of the first flat-output component are given by $\varphi^1_{[p^1,r^1-1]} = \hat u^1_{[p^1-k^1,\dmax-1]}$.
Next, consider the derivatives $\varphi^2_{[p^2-1]}, \varphi^3_{[p^3-1]}$ that take the form~\eqref{eq:3GTF:necKplusi} with~\eqref{eq:3GTF:necJacStep3} for $i=p^2-k^2-1$.
With the structure of~\eqref{eq:flatness:extended_vector_field} and~\eqref{eq:3GTF:3GTF}, the higher derivatives of these flat-output components are of the form
\begin{equation*}\label{eq:3GTF:necPhiStep4}
	\begin{aligned}
		\varphi^2_{[p^2+i]} &= \varphi^2_{[p^2+i]}\bigl( \hat{x}_1, \hat{x}_2, \overline{\hat{x}}^{p^3+i+1}_3, \hat u^1_{[0,p^2-k^2+i]}, \hat u^2_{[0,i]} \bigr) , \\
		\varphi^3_{[p^3+i]} &= \varphi^3_{[p^3+i]}\bigl( \hat{x}_1, \hat{x}_2, \overline{\hat{x}}_3^{p^3+i+1}, \hat u^1_{[0,p^3-k^3+i]}, \hat u^2_{[0,i]} \bigr) ,
	\end{aligned}
\end{equation*}
for any $0 \leq i \leq \drp-1$, where the input $\hat u^2$ and its time derivatives enter explicitly.
By means of~\eqref{eq:flatness:extended_vector_field}, the Jacobian~\eqref{eq:3GTF:necJacStep3} for $i = p^2-k^2-1$, and the regularity condition~\eqref{eq:3GTF:regCond3}, the Jacobian satisfies
\begin{equation}\label{eq:3GTF:necJacStep4}
	\det \left( \pad{(\hat{x}_3^{p^3+i+1}, \hat u^2_{[i]})}
	\begin{pmatrix} \varphi^2_{[p^2+i]} \\ \varphi^3_{[p^3+i]} \end{pmatrix} \right) \neq 0
\end{equation}
for any $0 \leq i \leq \drp-1$.
With~\eqref{eq:3GTF:necJacStep4} and $p^2-k^2 \leq p^3-k^3$, it follows that
\begin{equation*}
	\begin{aligned}
		\spnb{ \dif\varphi^2_{[p^2+i]}, \dif \varphi^3_{[p^3+i]}} & = \spnB{  \dif \hat u^2_{[i]}, \dif \hat{x}_3^{p^3+i+1} } \\
		& \hspace{1em} \Mod \spnB{ \dif \hat{x}_1, \dif \hat{u}^1_{[0,p^3-k^3+i]}, \dif \hat{x}_2, \dif \hat u^2_{[0,i-1]}, \dif \overline{\hat{x}}^{p^3+i}_3}.
	\end{aligned}
\end{equation*}
Accordingly, we obtain  
\begin{equation*}
	\Pc{P+i} = \spnB{ \dif \hat{x}_1, \dif \hat{x}_2, \dif \overline{\hat{x}}_3^{p^3+i+1}, \dif \hat u^1_{[0,p^3-k^3+i]}, \dif \hat u^2_{[0,i]}}, \quad \text{for any} \quad 0 \leq i \leq \drp-1.
\end{equation*}
Hence, every $\Qc{P+i} = \spnB{ \dif \hat{x}_1, \dif \hat{x}_2, \dif \overline{\hat{x}}_3^{p^3+i+1} }$ is spanned by coordinate differentials and thus integrable.
Consequently, for zone~(III) we have the sequence of integrable codistributions 
\begin{equation*}
	\Qc{P-1} \crksub{1} \Qc{P} \crksub{1} \Qc{P+1} \crksub{1} \cdots \crksub{1} \Qc{R-1} .
\end{equation*}

\emph{Sufficiency:} We show that any system~\eqref{eq:3GTF:fxu} with a flat output~\eqref{eq:3GTF:fo} for which all codistributions in~\eqref{eq:3GTF:Qsequ} are integrable can be transformed into a system representation of the form~\eqref{eq:3GTF:3GTF}.

\emph{Step~1: State transformation.}
Since the codistributions in~\eqref{eq:3GTF:Qsequ} are integrable by assumption, there exist functions $g_2^i(x)$, $i = k^2{+}1, \ldots, p^2$, and $g_3^i(x)$, $i = k^3{+}1, \ldots, r^3$, such that
\begin{equation*}
	\begin{aligned}
		\Qc{K(1)-1} 		&= \Qc{K(0)-1} + \spnB{ \dif g^{k^3+1}_3}, \\[-0.6em]
		&\hspace{0.5em} \vdots \\[-0.6em]
		\Qc{K(\delta)-1} 	&= \Qc{K(\delta-1)-1} + \spnB{ \dif g^{k^3+\delta}_3}, \\
		\Qc{K(\delta)} 		&= \Qc{K(\delta)-1} + \spnB{ \dif g^{k^2+1}_2, \dif g^{k^3+\delta+1}_3}, \\[-0.6em]
		&\hspace{0.5em} \vdots \\[-0.6em]
		\Qc{P-1} 			&= \Qc{P-2} + \spnB{ \dif g^{p^2}_2, \dif g^{p^3}_3}, \\
		\Qc{P} &= \Qc{P-1} + \spnB{ \dif g^{p^3+1}_3}, \\[-0.6em]
		&\hspace{0.5em} \vdots \\[-0.6em]
		\Qc{R-1} &= \Qc{R-2} + \spnB{ \dif g^{r^3}_3} = \spnb{ \dif x}.
	\end{aligned}
\end{equation*}
We introduce the invertible state transformation
\begin{equation*}\label{eq:3GTF:stateTrf}
	\begin{aligned}
		(\hat{x}_1^1, \ldots, \hat{x}_1^{k^1}, \hat{x}_2^1, \ldots, \hat{x}_2^{k^2}, 
		\hat{x}_3^1, \ldots, \hat{x}_3^{k^3}) &= \varphi_{[0,K-1]}(x), \\
		\hat{x}_2^{k^2+1} = g_2^{k^2+1}(x), \ldots, \hat{x}_2^{p^2} 
		&= g_2^{p^2}(x), \\
		\hat{x}_3^{k^3+1} = g_3^{k^3+1}(x), \ldots, \hat{x}_3^{r^3} 
		&= g_3^{r^3}(x).
	\end{aligned}
\end{equation*}
In these coordinates, the associated $\Qc{}$-sequence takes the form
\begin{equation*}
	\begin{alignedat}{4}
		&\Qc{K(1)-1} 		&&= \spnB{ 	\dif \hat{x}_1, \dif \overline{\hat{x}}_2^{k^2}, 
			\dif \overline{\hat{x}}_3^{k^3+1}} && \crkone \cdots \crkone
		\Qc{K(\delta)-1} 	&&= \spnB{  \dif \hat{x}_1, 	\dif \overline{\hat{x}}_2^{k^2}, 
			\dif \overline{\hat{x}}_3^{k^3+\delta} } \\
		\crktwo \;&\Qc{K(\delta)} 		&&= \spnB{  \dif \hat{x}_1, 	\dif \overline{\hat{x}}_2^{k^2+1}, 
			\dif \overline{\hat{x}}_3^{k^3+\delta+1} } &&\crktwo \cdots \crktwo
		\Qc{P-1} 			&&= \spnB{  \dif \hat{x}_1, \dif \hat{x}_2, 
			\dif \overline{\hat{x}}_3^{p^3} } \\
		\crkone \;&\Qc{P} 				&&= \spnB{  \dif \hat{x}_1, \dif \hat{x}_2, 
			\dif \overline{\hat{x}}_3^{p^3+1} } && \crkone \cdots \crkone
		\Qc{R-1} 			&&= \spnB{  \dif \hat{x}_1, \dif \hat{x}_2, \dif \hat{x}_3 }.
	\end{alignedat}
\end{equation*}

\emph{Step~2: Dynamics for $\hat{x}_2^{k^2}, \ldots, \hat{x}_2^{p^2 - 1}$ and $\hat{x}_3^{k^3}, \ldots, \hat{x}_3^{p^3 - 1}$.}
We apply the static input transformation $\hat u^1 = \varphi^1_{[k^1]}(\hat{x},u)$ replacing~$u^1$ after a possible relabeling.
For convenience, we denote the vector field~\eqref{eq:flatness:extended_vector_field} by $f_u$ regardless of the choice of state and input coordinates.
In the $\hat{x}$-coordinates, $f_u$ takes the form
\begin{equation}\label{eq:3GTF:vecFieldStep2}
	\begin{aligned}
		f_{u} &= \hat{x}_j^2\pad{\hat{x}_j^1} + \cdots 
		+ \hat{x}_j^{k^j}\pad{\hat{x}_j^{k^j-1}} + \hat u^1 \pad{\hat x^{k^1}_1}
		+ f_l^{i_l}(\hat{x}, \hat u^1, u^2, u^3)\pad{\hat{x}_l^{i_l}} \!+\!\! \sum_{\nu=0}^{\dmax-1} 
		\hat u^1_{[\nu+1]}\pad{\hat u^1_{[\nu]}} 
		\!+\!\! \sum_{\nu=0}^{\drp-1} 
		u^l_{[\nu+1]}\pad{u^l_{[\nu]}} ,
	\end{aligned}
\end{equation}
with $j=1,2,3$, $l=2,3$, $i_2 = k^2, \ldots, p^2$, and \mbox{$i_3 = k^3, \ldots, r^3$}.

The key idea underlying the remainder of this proof is as follows: since $\Qc{A} = \Pc{A} \cap \spnb{\dif \hat{x}}$ is spanned by coordinate differentials for any multi-index $A$, each $\Pc{A}$ of the sequence~\eqref{eq:3GTF:Psequ} admits an explicit basis.
By comparing this basis with the relation $\dif \varphi^j_{[i]} = \dif \Lie_{f_u}\varphi^j_{[i-1]}$, one can determine the admissible dependencies of the coefficient functions of~\eqref{eq:3GTF:vecFieldStep2}.
For each $0 \leq i \leq \delta-1$, a basis for the codistribution
\begin{equation*}\label{eq:3GTF:PcDelta}
	\Pc{K(i+1)-1} = \Pc{K(i)-1} 
	+ \spnb{ \dif \varphi^1_{[k^1+i]}, 
		\dif \varphi^3_{[k^3+i]}}
\end{equation*}
is given by
\begin{equation*}\label{eq:3GTF:PcDeltaX}
	\Pc{K(i+1)-1} = \spnB{ \dif \hat{x}_1, 
		\dif \hat u^1_{[0,i]}, 
		\dif \overline{\hat{x}}_2^{k^2}, 
		\dif \overline{\hat{x}}_3^{k^3+i+1}}.
\end{equation*}

Given that $\varphi^3_{[k^3+i]} = \Lie_{f_u}\varphi^3_{[k^3+i-1]}$, it follows that $f_3^{k^3+i}$ must explicitly depend on $\hat{x}_3^{k^3+i+1}$ while being independent of $(\hat{x}_2^{k^2+1}, \ldots, \hat{x}_2^{p^2})$ and $(\hat{x}_3^{k^3+i+2}, \ldots, \hat{x}_3^{r^3})$.
This proves the regularity condition~\eqref{eq:3GTF:regCond1}.

For $0 \leq i \leq p^2-k^2-1$, the codistributions
\begin{equation*}\label{eq:3GTF:PcCoupled}
	\Pc{K(\delta)+i} = \Pc{K(\delta)+i-1} 
	+ \spnb{ \dif \varphi^1_{[k^1+\delta+i]}, 
		\dif \varphi^2_{[k^2+i]}, 
		\dif \varphi^3_{[k^3+\delta+i]}}
\end{equation*}
take the form
\begin{equation*}\label{eq:3GTF:PsequCoupled}
	\Pc{K(\delta)+i} = \spnB{ \dif \hat{x}_1, 
		\dif \hat u^1_{[0,\delta+i]}, 
		\dif \overline{\hat{x}}_2^{k^2+i+1}, 
		\dif \overline{\hat{x}}_3^{k^3+\delta+i+1}}.
\end{equation*}

Again, given that $\varphi^2_{[k^2+i]} = \Lie_{f_u}\varphi^2_{[k^2+i-1]}$ and $\varphi^3_{[k^3+\delta+i]} = \Lie_{f_u}\varphi^3_{[k^3+\delta+i-1]}$, it follows that $f_2^{k^2+i}$ and $f_3^{k^3+\delta+i}$ must explicitly depend on $(\hat{x}_2^{k^2+i+1},\hat{x}_3^{k^3+\delta+i+1})$ such that the regularity condition~\eqref{eq:3GTF:regCond2} is satisfied.

It remains to determine the dependency of $f_3^{k^3+i}$, \mbox{$0 \leq i \leq p^3-k^3-1$}, on the $\hat{x}_2$-subsystem.
Given the $\hat{x}_2$-integrator chain \mbox{$\dot{\hat{x}}_2^l = \hat{x}_2^{l+1}$} for \mbox{$1 \leq l \leq k^2-1$}, any dependency of $f_3^{k^3+i}$ on $\hat{x}_2^l$ propagates through successive Lie derivatives and, after $k^2 - l$ differentiations, reaches $\hat{x}_2^{k^2}$.
One further differentiation introduces $f_2^{k^2}$, which depends on $\hat{x}_2^{k^2+1}$ and/or $\hat{x}_3^{k^3+\delta+1}$.
Since $\dif \hat{x}_2^{k^2+1}$ and $\dif \hat{x}_3^{k^3+\delta+1}$ first appear in $\Pc{K(\delta)}$, they must not enter $\Pc{K(i)-1}$ for $i \leq \delta$, implying that $f_3^{k^3+\delta-1}$ may depend on at most $\overline{\hat{x}}_2^{k^2}$.
This requires $l+\delta-1-i \leq k^2$, which further yields that $f_3^{k^3+i}$ may depend on at most $\overline{\hat{x}}_2^{k^2-\delta+1+i}$, for \mbox{$0 \leq i \leq p^3-k^3-1$}.

Given the control-affine structure of the system, the functions $f_3^{k^3+i}$, $0 \leq i \leq p^3-k^3-1$, decompose as
\begin{equation*}
	\begin{aligned}
		f_3^{k^3+i} &= a_3^{k^3+i}(\hat{x}_1, 
		\overline{\hat{x}}_2^{k^2-\delta+i+1}, 
		\overline{\hat{x}}_3^{k^3+i+1}) 
		+ b_{3,1}^{k^3+i}(\ldots)\hat u^1,
	\end{aligned}
\end{equation*}
while $f_2^{k^2+i}$, $0 \leq i \leq p^2-k^2-1$, take the form
\begin{equation*}
	\begin{aligned}
		f_2^{k^2+i} &= a_2^{k^2+i}(\hat{x}_1, 
		\overline{\hat{x}}_2^{k^2+i+1}, 
		\overline{\hat{x}}_3^{k^3+\delta+i+1}) 
		+ b_{2,1}^{k^2+i}( \ldots )\hat u^1 .
	\end{aligned}
\end{equation*}

\emph{Step~3: Input transformation $\hat u^2 = f^{p^2}_2(\hat{x},\hat u^1, u^2, u^3)$.}
Given~\eqref{eq:3GTF:DS3}, $\varphi^j_{[p^j]}$, \mbox{$j\in \{2,3\}$}, are the first functions depending explicitly on $u^2$ and additionally on $u^3$ if $s=0$.
Since the codistribution \mbox{$\Pc{P} = \spnb{ \dif \varphi^1_{[0,p^1]}, \dif \varphi^2_{[0,p^2]}, \dif \varphi^3_{[0,p^3]}}$} is given by
\[
\Pc{P}  =  \spnB{ \dif \hat{x}_1,
	\dif \hat u^1_{[0,p^3-k^3]}, 
	\dif \hat{x}_2, \alpha \dif u^2 
	+ \beta \dif u^3, \dif \overline{\hat{x}}_3^{p^3+1}},
\]
with $\beta = 0$ for $s > 0$, the functions $f_2^{p^2}$ and $f_3^{p^3}$ are given by
\begin{equation*}\label{eq:3GTF:fStep3}
	\begin{aligned}
		f_j^{p^j} = \tilde{a}_j(\hat{x}_1, \hat{x}_2, 
		\overline{\hat{x}}_3^{p^3+1}) 
		+ \tilde{b}_{j,1}( \ldots )\hat u^1
		+ \tilde{b}_{j,2}(\ldots) u^2 
		+ \tilde{b}_{j,3}( \ldots ) u^3,
	\end{aligned}
\end{equation*}
$j \in \{2,3\}$.
Applying the static input transformation
\begin{equation}\label{eq:3GTF:inputTrfStep3}
	\hat u^2 = f_2^{p^2}(\hat{x}_1, \hat{x}_2, 
	\overline{\hat{x}}_3^{p^3+1}, \hat u^1, u^2, u^3),
\end{equation}
replacing $u^2$ yields $f_2^{p^2} = \hat u^2$ and
\begin{equation*}
	f_3^{p^3} = a_3^{p^3}(\hat{x}_1, \hat{x}_2, 
	\overline{\hat{x}}_3^{p^3+1}) 
	+ b_{3,1}^{p^3}(\ldots)\hat u^1 
	+ b_{3,2}^{p^3}(\ldots)\hat u^2.
\end{equation*}
Note that $f_3^{p^3}$ is independent of $u^3$, as otherwise $\dif \hat{x}_3^{p^3+1}$ would not be contained in~$\Pc{P}$.

\emph{Step~4: Remaining dynamics for $\hat{x}_3^{p^3+1}, \ldots, \hat{x}_3^{r^3}$.}
After the input transformation~\eqref{eq:3GTF:inputTrfStep3}, the subsequent codistributions grow by one $\hat{x}_3$-coordinate at each level:
\begin{equation*}
	\begin{alignedat}{2}
		\Pc{P} &= \Pc{P-1} &&
		+ \spnb{ \dif \hat u^1_{[p^3-k^3]}, 
			\dif \hat u^2,
			\dif \hat{x}_3^{p^3+1}}, \\
		\Pc{P+1} &= \Pc{P} &&
		+ \spnb{ \dif \hat u^1_{[p^3-k^3+1]}, 
			\dif \hat u^2_{[1]},
			\dif \hat{x}_3^{p^3+2}}, \\[-0.5em]
		&\hspace{0.6em} \vdots \\[-0.5em]
		\Pc{R} &= 
		\Pc{R-1} &&
		+ \spnb{ \dif \hat u^1_{[\dmax]}, 
			\dif \hat u^2_{[\drp]}, \dif u^3}.
	\end{alignedat}
\end{equation*}
Note that $\dif u^3$ must appear in $\Pc{R}$, since flatness implies $\spnb{ \dif x, \dif u} \subset \spnb{ \dif \varphi_{[0,R]}}$.
Analogous reasoning as in Steps~2 and~3 shows that for $p^3-k^3 \leq i \leq r^3-k^3-1$, the functions $f_3^{k^3+i}$ take the form
\begin{equation*}
	\begin{aligned}
		f_3^{k^3+i} &= a_3^{k^3+i}(\hat{x}_1, \hat{x}_2, 
		\overline{\hat{x}}_3^{k^3+i+1}) + b_{3,1}^{k^3+i}( \ldots )\hat u^1 
		+ b_{3,2}^{k^3+i}( \ldots )\hat u^2,
	\end{aligned}
\end{equation*}
satisfying the regularity condition~\eqref{eq:3GTF:regCond3}.
Normalizing $f_3^{r^3} = \hat u^3$ by a static input transformation yields exactly the dynamics given in~\eqref{eq:3GTF:3GTF}, completing the proof.

\subsection{Proof of~\Cref{prop:3GTF:prolong}}
\label{sec:3GTF:prfProlong}

By assumption, we consider a three-input system of the form~$\dot{x}=f(x,u^1,u^2,u^3)$ with $n$ states and an \mbox{$(x,u)$-flat} output \mbox{$\varphi=(\varphi^1(x,u),\varphi^2(x,u),\varphi^3(x,u))$}. Further, assume that the given system is $\varphi$-SFL via minimal prolongations.
To the given flat output, we associate the multi-indices $K$ and $R$, and the differential difference $\ddiff{\varphi}$, which we briefly denote by $d$.
According to \Cref{thm:prolong:indexRelations}, the components of $\varphi$ can be relabeled such that~\eqref{eq:3GTF:arrangement} holds and the derivatives $\varphi_{[0,R]}$ can be brought into the form~\eqref{eq:prolong:DS3} with the integers $p^2$ and $p^3$.
For simplicity, we assume that after replacing $u^1$ via $\hat u^1 = \varphi^1_{[k^1]}(x,u)$, the derivatives $\varphi_{[0,R]}$ are already of the form~\eqref{eq:prolong:DS3} with $s=\drp$, \ie that the criterion for \mbox{$\varphi$-SFL} via minimal prolongations recalled in \Cref{sec:3GTF:prelim} is already satisfied with $u^2$.
With the multi-indices $K(i)-1$, $K(\delta)+i$, and $P+i$ collected in \Cref{tab:3GTF:indexMap}, one can construct the associated $\Pc{}$- and $\Qc{}$-sequences~\eqref{eq:3GTF:Psequ} and~\eqref{eq:3GTF:Qsequ}.
In the following, we show that a $d$-fold prolongation of each input of the considered system ensures integrability of the $\Qc{}$-sequence~\eqref{eq:3GTF:Qsequ} of the prolonged system
\begin{equation}\label{eq:3GTF:prolongedSys}
	\begin{aligned}
		\dot x & = f(x,\hat u^1,u^2,u^3), \\
		\dot{\hat{u}}^1_{[0,d-1]} & = \hat{u}^1_{[1,d]}, \hspace{0.5em}
		\dot u^2_{[0,d-1]} = u^2_{[1,d]}, \hspace{0.5em}
		\dot u^3_{[0,d-1]} = u^3_{[1,d]},
	\end{aligned}
\end{equation}
with state $x_{\mathrm{p}} = (x, u_{[0,d-1]})$ and input $u_{[d]}$, where \mbox{$u=(\hat u^1, u^2, u^3)$}.
Note that the prolonged system admits the same flat output $\varphi$ with differential difference $d$.
However, the corresponding multi-indices $K_{\mathrm{p}} = K+d$, $K_{\mathrm{p}}(i) = K(i)+d$ for $i=0,\ldots,\delta$, $P_{\mathrm{p}} = P+d$, and $R_{\mathrm{p}} = R+d$ are increased by $d$.

The structure of the time derivatives $\varphi_{[0,R_{\mathrm{p}}]}$ follows from~\eqref{eq:prolong:DS3} with $s = \drp$ and its extension of the form
\begin{subequations}\label{eq:3GTF:DS3e}
	\begin{alignat}{2}
		& \hspace{0em}
		\begin{aligned}[b]
			\varphi^1_{[r^1 + 1]} & = \hat u^1_{[\dmax + 1]}, \\
			& \hspace{0.5em} \vdots \\
			\varphi^1_{[k^1 + d]} & = \hat u^1_{[d]}, \\
			& \hspace{0.5em} \vdots \\
			\varphi^1_{[k^1 + d + \delta]} & = \hat u^1_{[d + \delta]}, \\
			& \hspace{0.5em} \vdots \\
			\varphi^1_{[r^1 + d - 1]} & = \hat u^1_{[\dmax + d - 1]} \, ,
		\end{aligned}
		\label{eq:3GTF:DS3e_a} \\
		\intertext{and}
		& \varphi^2_{[r^2 + 1]}(x, \hat u^1_{[0,\dmin + 1]},\, u^2_{[0,\drp + 1]},\, u^3_{[0,1]}),
		& \hspace{1em} & \varphi^3_{[r^3 + 1]}(x, \hat u^1_{[0,\dmax + 1]},\, u^2_{[0,\drp + 1]},\, u^3_{[0,1]}), \nonumber \\
		& \hspace{0.5em} \vdots & & \nonumber \\
		& \varphi^2_{[r^2 + \drp]}(x, \hat u^1_{[0,\dmin + \drp]},\, u^2_{[0,2\drp]},\, u^3_{[0,\drp]}),
		& & \hspace{0.5em} \vdots \nonumber \\
		& \hspace{0.5em} \vdots & & \nonumber \\
		& \varphi^2_{[k^2 + d]}(x, \hat u^1_{[0,d]},\, u^2_{[0,2\drp + \delta]},\, u^3_{[0,\drp + \delta]}),
		& & \varphi^3_{[k^3 + d]}(x, \hat u^1_{[0,d]},\, u^2_{[0,2\drp]},\, u^3_{[0,\drp]}), \nonumber \\
		& & & \hspace{0.5em} \vdots \nonumber \\
		& \hspace{0.5em} \vdots
		& & \varphi^3_{[k^3 + d + \delta]}(x, \hat u^1_{[0,d + \delta]},\, u^2_{[0,2\drp + \delta]},\, u^3_{[0,\drp + \delta]}), \nonumber \\
		& & & \hspace{0.5em} \vdots \nonumber \\
		& \varphi^2_{[r^2 + d - 1]}(x, \hat u^1_{[0,\dmin + d - 1]},\, u^2_{[0,\drp + d - 1]},\, u^3_{[0,d - 1]}),
		& & \varphi^3_{[r^3 + d - 1]}(x, \hat u^1_{[0,\dmax + d - 1]},\, u^2_{[0,\drp + d - 1]},\, u^3_{[0,d - 1]}) .
		\label{eq:3GTF:DS3e_b}
	\end{alignat}
\end{subequations}
By means of~\eqref{eq:3GTF:DS3e} and the fact that flatness implies \mbox{$\spnb{ \dif x, \dif u} \subset \spnb{ \dif \varphi_{[0,R]}}$}, it can be deduced that the $\Pc{}$-sequence associated with the prolonged system~\eqref{eq:3GTF:prolongedSys} takes the form
\begin{equation}\label{eq:3GTF:PsequProlonged}
	\begin{aligned}
		\Pc{K_{\mathrm{p}}(1)-1} &= \spnb{ \dif \varphi_{[0,K_{\mathrm{p}} - 1]}(x_{\mathrm{p}}), 
			\dif \hat u^1_{[d]}, \dif u^3_{[\drp]}} , \\
		& \hspace{0.5em} \vdots \\[-0.6ex]
		\Pc{K_{\mathrm{p}}(\delta - 1)-1} &= \spnb{ \dif \varphi_{[0,K_{\mathrm{p}} - 1]}(x_{\mathrm{p}}), 
			\dif \hat u^1_{[d,d + \delta - 2]},\, \dif u^3_{[\drp,\drp + \delta - 2]}} , \\
		\Pc{K_{\mathrm{p}}(\delta)-1} &= \spnb{ \dif x, 
			\dif \hat u^1_{[0,d + \delta - 1]}, 
			\dif u^2_{[0,2\drp + \delta - 1]}, 
			\dif u^3_{[0,\drp + \delta - 1]}} , \\
		\Pc{K_{\mathrm{p}}(\delta)} &= \spnb{ \dif x, 
			\dif \hat u^1_{[0,d + \delta]}, 
			\dif u^2_{[0,2\drp + \delta]}, 
			\dif u^3_{[0,\drp + \delta]}} , \\
		& \hspace{0.5em} \vdots \\[-0.6ex]
		\Pc{P_{\mathrm{p}}} &= \spnb{ \dif x, 
			\dif \hat u^1_{[0,2\dmax]}, 
			\dif u^2_{[0,d]}, 
			\dif u^3_{[0,\dmax]}} , \\
		& \hspace{0.5em} \vdots \\[-0.6ex]
		\Pc{R_{\mathrm{p}}-1} &= \spnb{ \dif x, 
			\dif \hat u^1_{[0,\dmax + d - 1]}, 
			\dif u^2_{[0,d + \drp - 1]}, 
			\dif u^3_{[0,d - 1]}} \, .
	\end{aligned}
\end{equation}

Intersecting the $\Pc{}$-sequence~\eqref{eq:3GTF:PsequProlonged} with \mbox{$\spnb{ \dif x_{\mathrm{p}}} = \spnb{ \dif x, \dif \hat u^1_{[0,d-1]}, \dif u^2_{[0,d-1]}, \dif u^3_{[0,d-1]}}$} yields the associated $\Qc{}$-sequence~\eqref{eq:3GTF:Qsequ}, where each codistribution is solely spanned by exact differentials.
Finally, \Cref{thm:3GTF:SFE} applied to the control-affine prolonged system yields SFE to~\eqref{eq:3GTF:3GTF}.
When the prolonged system is explicitly transformed into~\eqref{eq:3GTF:3GTF}, $\varphi$ appears as $(\hat x^1_1, \hat x^1_2, \hat x^1_3)$.

%% file: MainMatter/08_3GTF/05_3GTF_conclusion.tex
\section{Concluding Remarks}\label{sec:3GTF:conclusion}

We introduced a general structurally flat triangular form for \mbox{$x$-flat} control-affine three-input systems and derived necessary and sufficient conditions for static feedback equivalence to the proposed form that are formulated via the integrability of a sequence of codistributions based on a given flat output.
We showed that every system~\eqref{eq:prolong:fxu_3} that possesses a flat output of the form~\eqref{eq:prolong:fo_3} and is $\varphi$-SFL via minimal prolongations can be brought into~\eqref{eq:3GTF:3GTF} after a finite number of input prolongations.
The results were illustrated on a mechanical and an academic example.
For the two-input case, the analogous triangular form \parencite{Gstottner:TwoInputGTF:MMAR:2024} has been used to develop distribution-based algorithms to identify flat-output candidates, see \Cref{ch:2GTF}.
Future work will therefore focus on the development of distribution-based methods for identifying flat-output candidates for three-input systems by means of~\eqref{eq:3GTF:3GTF}.

%% file: MainMatter/09_multiChained/00_multiChained_intro.tex
Giving necessary and sufficient conditions for static feedback equivalence (SFE) of a nonlinear control system to a flat triangular form is one way to obtain computationally tractable sufficient conditions for flatness and thereby a constructive procedure for computing flat outputs.
In this chapter, we focus on $n$th-order control-affine systems of the form
\begin{equation}\label{eq:multiChained:ai_sys_m}
	\dot{x} = f(x) + g_1(x)u^1 + \cdots + g_m(x)u^m,
\end{equation} 
with at least three inputs ($m\ge 3$).
When the drift $f$ is absent, we call \eqref{eq:multiChained:ai_sys_m} a driftless system.
In the driftless case, a structurally flat triangular form is given by the \mbox{\emph{extended Goursat normal form}}
\begin{equation}\label{eq:multiChained:CCF} %
	\arraycolsep=1.5pt
	\begin{array}{rclcrclcrcl}
		\dot{\hat{x}}^1_1 & = & \hat{u}^1,& & \hspace{2em}
		\dot{\hat{x}}^1_2 & = & \hat{x}^2_2\hat{u}^1, & \hspace{2em} \cdots  & \hspace{2em}
		\dot{\hat{x}}^1_m & = & \hat{x}^2_m\hat{u}^1, \\
		&&&&& \vdots & &  & & \vdots & \\
		&&&&
		\dot{\hat{x}}^{k_2-1}_2 & = & \hat{x}^{k_2}_2\hat{u}^1, & \hspace{2em} \cdots  & \hspace{2em}
		\dot{\hat{x}}^{k_m-1}_m & = & \hat{x}^{k_m}_m\hat{u}^1, \\
		&&&&
		\dot{\hat{x}}^{k_2}_2 & = & \hat{u}^2, & \hspace{2em} \cdots  & \hspace{2em}
		\dot{\hat{x}}^{k_m}_m & = & \hat{u}^m, \;
	\end{array}
\end{equation}
which is a special case of a multi-chained form \parencite[see, \eg][]{Murray:NonholonomicMotionPlanning:1993, Murray:NilpotentBasesNonIntegrableDistributions:1994}.
Restricting further to chains of equal length (i.e., \mbox{$k_2=\cdots=k_m=k$}) yields the \emph{canonical contact form} that admits a complete geometric characterization, as shown by \textcite{Respondek:TransformingNonholonomicSystems:CDC:2001, Respondek:CanonicalContactSystems:2002}.
Allowing a drift that preserves this triangular structure leads to the \emph{canonical contact form with compatible drift} 
\begin{equation}\label{eq:multiChained:CCFD} %
	\arraycolsep=1.5pt
	\begin{array}{rclcrclcrcl}
		\dot{\hat{x}}^1_1 & = & \hat{u}^1,& &
		\dot{\hat{x}}^1_2 & = & \hat{x}^2_2\hat{u}^1 + a^1_2(\overline{\hat{x}}_2), & \hspace{2em} \cdots  & \hspace{2em}
		\dot{\hat{x}}^1_m & = & \hat{x}^2_m\hat{u}^1 + a^1_m(\overline{\hat{x}}_2), \\
		&&&&& \vdots & &  & & \vdots & \\
		&&&&
		\dot{\hat{x}}^{k-1}_2 & = & \hat{x}^k_2\hat{u}^1 + a^{k-1}_2(\hat{x}), & \hspace{2em} \cdots  & \hspace{2em}
		\dot{\hat{x}}^{k-1}_m & = & \hat{x}^k_m\hat{u}^1 + a^{k-1}_m(\hat{x}), \\
		&&&&
		\dot{\hat{x}}^k_2 & = & \hat{u}^2, & \hspace{2em} \cdots  & \hspace{2em}
		\dot{\hat{x}}^k_m & = & \hat{u}^m, \;
	\end{array}
\end{equation}
with \mbox{$\overline{\hat{x}}_i = (\hat{x}^1_1, \hat{x}^1_2, \ldots, \hat{x}^1_m, \ldots, \hat{x}^i_2, \ldots, \hat{x}^i_m)$} for \mbox{$1\leq i \leq k$}.
A complete geometric characterization of~\eqref{eq:multiChained:CCFD} can be found in \textcite{Li:MultiChainedWithDrift:2016}.

Inspired by the works of \textcite{Gstottner:TFBasedOnECF:MTNS:2021, Gstottner:TFBasedOnECF:IJC:2022} on control-affine systems with \mbox{$m=2$} inputs (see also \Cref{ch:2GTF}), where the extended chained form~\eqref{eq:2GTF:ECF} is augmented by input prolongations and integrator chains appended to the top states, we extend these approaches to systems with $m\ge 3$ control inputs.
The contributions of this chapter have been published in \textcite{Hartl:MultiChained:ECC:2026}:
\begin{enumerate}[label=\Roman*)]
	\item Based on the canonical contact form with compatible drift~\eqref{eq:multiChained:CCFD}, we introduce a structurally flat triangular form for control-affine systems with at least three inputs. 
	To this end, we place integrator chains of equal length before the $m-1$ chained inputs and add a chain shorter by $s$ before the distinguished input $\hat u^1$.
	Additionally, we append integrator chains of arbitrary length to the top state variables of~\eqref{eq:multiChained:CCFD}.
	\item For two specific instances of this structure, \ie for $s=0$ and for $s=1$, we provide necessary and sufficient conditions under which a control-affine system is SFE to the respective triangular form.
	These characterizations yield sufficient conditions for differential flatness and, in turn, constructive procedures for computing compatible flat outputs.
	\item As an application, we show that the gantry crane in three dimensions is SFE to the case $s=1$, and, leveraging the characterization, we provide a constructive procedure to compute a flat output of this system.
\end{enumerate}

This chapter begins by summarizing relevant known results in \Cref{sec:multiChained:knownResults}.
Our main contributions are then presented in \Cref{sec:multiChained:characterization}, followed by \Cref{sec:multiChained:examples} illustrating our main theorems using a practical example.
The proofs of the main results are presented in \Cref{sec:multiChained:proofs}.
Finally, \Cref{sec:multiChained:conclusion} provides some concluding remarks.

%% file: MainMatter/09_multiChained/01_multiChained_knownResults.tex
\section{Known Results}\label{sec:multiChained:knownResults}
For the canonical contact form with compatible drift \eqref{eq:multiChained:CCFD}, the drift and input vector fields can be written as
\begin{equation*}
	\begin{aligned}
		a   & = \sum_{i=1}^{k-1}\big(a^i_2\pad{\hat{x}^i_2} + \cdots + a^i_m\pad{\hat{x}^i_m} \big), \\ %
		b_1 & = \pad{\hat{x}^1_1} + \sum_{i=1}^{k-1} \big( \hat{x}^{i+1}_2\pad{\hat{x}^{i}_2} + \cdots + \hat{x}^{i+1}_m\pad{\hat{x}^{i}_m} \big), \quad
		b_2 = \pad{\hat{x}^k_2}, \quad \ldots \quad , b_m = \pad{\hat{x}^k_m}\, .
	\end{aligned}
\end{equation*}
Necessary and sufficient conditions under which a control-affine system of the form \eqref{eq:multiChained:ai_sys_m} is SFE to \eqref{eq:multiChained:CCFD} are presented in \textcite{Li:MultiChainedWithDrift:2016}.
At generic points, these conditions can be stated as follows.
\begin{theorem}\label{thm:multiChained:CCFD}
	Consider a control-affine system \eqref{eq:multiChained:ai_sys_m} with $(m-1)k+1$ states, $m\ge3$ inputs, the drift $f$ and the input distribution $\Dd = \spn\{g_1,\ldots,g_m\}$.
	The given system is locally SFE to \eqref{eq:multiChained:CCFD} if and only if
	\begin{enumerate}[label=\alph*)]
		\item $\Dd^{(k-1)}=\TX$,
		\item $\Dd^{(k-2)}$ has rank $(m-1)(k-1)+1$ and contains an involutive subdistribution $\Ld$ of corank one, and
		\item the drift $f$ satisfies the compatibility condition
		\begin{equation*}
			[f, \cauchy\big(\Dd^{(i)}\big) ] \subset \Dd^{(i)}, \quad \text{ for } \quad 1 \leq i \leq k-2 \; .
		\end{equation*}
	\end{enumerate}
\end{theorem}

As shown in \textcite{Respondek:CanonicalContactSystems:2002}, the existence of an involutive subdistribution $\Ld$ with corank one in $\Dd^{(k-2)}$ completely describes the geometry of systems SFE to \eqref{eq:multiChained:CCF} that can be summarized by the diagram
\begin{equation*}
	\begin{array}{ccccccccccc}
		\Dd & \underset{m-1}{\subset} & \cdots & \underset{m-1}{\subset} & \Dd^{(k-3)} & \underset{m-1}{\subset} & \Dd^{(k-2)} & \underset{m-1}{\subset} & \Dd^{(k-1)} = \TX  \\
		\rotsubset &  & & & \rotsubset & & \rotsubset & & \\
		\cauchy\big(\Dd^{(1)}\big) & \underset{m-1}{\subset} & \cdots & \underset{m-1}{\subset} & \cauchy\big(\Dd^{(k-2)}\big) & \underset{m-1}{\subset} & \Ld \; . &
	\end{array}
\end{equation*}

%% file: MainMatter/09_multiChained/02_multiChained_mainResults.tex
\section{A Flat Triangular Structure Based on a Multi-Chained Form}\label{sec:multiChained:characterization}
A natural augmentation of \eqref{eq:multiChained:CCFD} is to prepend integrator chains to the inputs, \ie to perform \emph{input prolongations}.
A complete characterization of the fully general case, where arbitrary chain lengths at all inputs are allowed, appears computationally intractable.
Therefore, we adopt a more tractable setting.
We apply $k^\zeta$-fold input prolongations to each of the $m-1$ chained inputs in \eqref{eq:multiChained:CCFD}, except that the integrator chain associated with the distinguished input $\hat{u}^1$ is shorter by $s$ (\ie of length $k^\zeta-s$).
In addition, we append integrator chains of arbitrary lengths to the top state variables.
The resulting system has the triangular structure
\begin{equation}
	\label{eq:multiChained:MCTF}
	\tag{MCTF$_s$}
	\arraycolsep = 1.5pt
	\hspace{-2em}
	\begin{array}{rl}
		\Sigma_\xi:\myleftbrace{7ex} & \hspace{1.025em}
		\begin{array}{rclcrclcrcl}
			\dot{\xi}^1_{1} & = & \xi^2_{1}, &  & \hspace{3.025em}
			\dot{\xi}^1_{2} & = & \xi^2_{2}, & \hspace{8.45em} \cdots  & \hspace{2.025em}
			\dot{\xi}^1_{m} & = & \xi^2_{m}, \\
			& \vdots & & \hspace{1.15em} & & \vdots & \hspace{5.62em} & & & \vdots & \\
			\dot{\xi}^{k^{\xi}_{1}}_{1} & = & \chi^1_1, & & \hspace{1.1em}
			\dot{\xi}^{k^{\xi}_{2}}_{2} & = & \chi^1_2, & \hspace{8.45em} \cdots  & \hspace{2.025em}
			\dot{\xi}^{k^{\xi}_{m}}_{m} & = & \chi^1_m, \\
		\end{array}\\[6ex]
		\Sigma_\chi:\myleftbrace{10ex} & \hspace{1.3em}
		\begin{array}{rclcrclcrcl}
			\dot{\chi}^1_1 & = & \zeta^1_1, & & \hspace{3em}
			\dot{\chi}^1_2 & = & \chi^2_2 \zeta^1_1 + a^1_2(\xi,\overline\chi_2), &\hspace{1em} \cdots&
			\dot{\chi}^1_m & = & \chi^2_m \zeta^1_1 + a^1_m(\xi,\overline\chi_2), \\
			&&&& \dot{\chi}^2_2 & = & \chi^3_2 \zeta^1_1 + a^2_2(\xi,\overline\chi_3), & \hspace{1em} \cdots &
			\dot{\chi}^2_m & = & \chi^3_m \zeta^1_1 + a^2_m(\xi,\overline\chi_3), \\
			&&&& & \vdots & & & & \vdots & \\
			&&&& \dot{\chi}^{k^{\chi}-1}_2 & = & \chi^{k^{\chi}}_2 \zeta^1_1 + a^{k^{\chi}-1}_2(\xi,\chi), & \hspace{1em} \cdots & \hspace{1em}
			\dot{\chi}^{k^{\chi}-1}_m & = & \chi^{k^{\chi}}_m \zeta^1_1 + a^{k^{\chi}-1}_m(\xi,\chi), \\
			&&&& \dot{\chi}^{k^{\chi}}_2 & = & \zeta^1_2 + b^{k^\chi}_{2,1}(\xi, \chi)\zeta^1_1, & \hspace{1em} \cdots &
			\dot{\chi}^{k^{\chi}}_m & = & \zeta^1_m + b^{k^\chi}_{m,1}(\xi, \chi)\zeta^1_1, \\
		\end{array}\\[9ex]
		\Sigma_\zeta:\myleftbrace{10ex} & \hspace{0em}
		\begin{array}{rclcrclcrcl}
			\dot{\zeta}^1_1 & = & \zeta^2_1, & & \hspace{3.075em}
			\dot{\zeta}^1_2 & = & \zeta^2_2, & \hspace{6.2em} \cdots  & \hspace{1.2em}
			\dot{\zeta}^1_m & = & \zeta^2_m, \\
			& \vdots & & \hspace{0.2em} & & \vdots & & &  & \vdots & \\
			\dot{\zeta}^{k^\zeta-s}_1 & = & \hat{u}^1, & &
			\dot{\zeta}^{k^\zeta-s}_2 & = & \zeta^{k^\zeta-s+1}_2, & \hspace{6.2em} \cdots  & \hspace{1.2em}
			\dot{\zeta}^{k^\zeta-s}_m & = & \zeta^{k^\zeta-s+1}_m, \\
			& & & & & \vdots & & & & \vdots & \\
			& & & & \dot{\zeta}^{k^\zeta}_2 &  =  & \hat{u}^2, & \hspace{6.2em} \cdots  & \hspace{1.2em}
			\dot{\zeta}^{k^\zeta}_m &  =  & \hat{u}^m, \\
		\end{array}
	\end{array}
\end{equation}
with \mbox{$\overline\chi_i=(\chi^1_1, \chi^1_2,\ldots,\chi^1_m,\ldots,\chi^i_2,\ldots,\chi^i_m)$, $2\le i \le k^\chi$}, and $\chi = \overline{\chi}_{k^\chi}$.
We refer to the system given above as the structurally flat triangular form based on the canonical contact form with compatible drift \eqref{eq:multiChained:MCTF}.
The index $s$ refers to the length difference of the first integrator chain of $\Sigma_\zeta$.

\newpage
The triangular form \eqref{eq:multiChained:MCTF} consists of three subsystems:
\begin{itemize}
	\item \emph{The lower subsystem $\Sigma_\zeta$} is in Brunovský normal form.
	More precisely, it is given by $m-1$ integrator chains of length $k^\zeta$, and one integrator chain of length \mbox{$k^\zeta-s$}.
	Hence, $\Sigma_\zeta$ consists of $mk^\zeta-s$ states, with its top variables $\zeta^1_1, \ldots, \zeta^1_m$ acting as inputs for $\Sigma_\chi$.\footnote{In the case $s=k^\zeta$, the distinguished input $\hat{u}^1$ enters $\Sigma_\chi$ directly, so there is no corresponding integrator chain in $\Sigma_\zeta$.}
	\item \emph{The middle subsystem} $\Sigma_\chi$ is essentially of the form \eqref{eq:multiChained:CCFD}, with the minor distinction that the functions $a^i_j$, for \mbox{$1\leq i \leq  k^\chi-1$} and $2 \leq j \leq m$, may also depend on the state $\xi$ of the upper subsystem $\Sigma_\xi$.
	We assume $k^\chi \geq 2$.
	This subsystem has $(m-1)k^\chi +1$ state variables and the top states $\chi^1_1, \ldots, \chi^1_m$ act as inputs for $\Sigma_\xi$.
	\item  \emph{The upper subsystem} $\Sigma_\xi$ consists of $m$ integrator chains of arbitrary lengths $k^\xi_j\geq 0$, for $1 \leq j \leq m$, comprising $\sum_{j=1}^{m} k^\xi_j$ state variables.
\end{itemize}
Hence, \eqref{eq:multiChained:MCTF} represents a system with $m$ inputs and
\begin{equation*}
	n = mk^\zeta-s + (m-1)k^\chi+1 + \sum_{j=1}^{m}k^\xi_j
\end{equation*}
states.

In the following, we state necessary and sufficient conditions for a control-affine system \eqref{eq:multiChained:ai_sys_m} with $n \ge 2(m-1)+1$ states (we assume $k^\chi\ge2$) and $m\ge 3$ inputs to be SFE to \eqref{eq:multiChained:MCTF} for $s=0$ and $s=1$.
The core idea is to characterize each subsystem of \eqref{eq:multiChained:MCTF} for $s=0$ and $s=1$ individually and to capture their interconnection through supplementary conditions.
Each structurally flat triangular form can then be geometrically characterized via a sequence of \emph{feedback invariant distributions}.
We begin with the case where the lower subsystem $\Sigma_{\zeta}$ consists of $m$ integrator chains of equal length $k^{\zeta}$, \ie $s=0$.
Since, in this case, the top state variables $\zeta^1_1, \ldots, \zeta^1_m$ of the subsystem $\Sigma_\zeta$ all have the same relative degree $k^\zeta$, we can normalize the lowest equations of the $\Sigma_\chi$-subsystem in~\eqref{eq:multiChained:MCTF} to $\dot \chi^{k^\chi}_j = \zeta^1_j$, $j=2,\ldots,m$, via regular state transformations of the form $\tilde{\zeta}^1_j = \zeta^1_j + b^{k^\chi}_{j,1}(\xi, \chi)\zeta^1_1$, $j=2,\ldots,m$.
By differentiating the transformed states $\tilde \zeta$ with respect to time and subsequent normalization, one obtains again $m-1$ integrator chains of the form $\dot{\tilde \zeta}^1_j = \tilde \zeta^2_j, \ldots, \dot{\tilde \zeta}^{k^\zeta}_j = \tilde u^j$ for each $2\leq j \leq m$. 
For notational convenience, we return to the coordinate symbols of~\eqref{eq:multiChained:MCTF} and write the form for $s=0$ as follows:
\begin{equation}
	\label{eq:multiChained:MCTF_0}
	\tag{MCTF$_0$}
	\arraycolsep = 1.5pt
	\hspace{-2em}
	\begin{array}{rl}
		\Sigma_\xi:\myleftbrace{7ex} & \hspace{1em}
		\begin{array}{rclcrclcrcl}
			\dot{\xi}^1_{1} & = & \xi^2_{1}, &  & \hspace{3.05em}
			\dot{\xi}^1_{2} & = & \xi^2_{2}, & \hspace{8.5em} \cdots  & \hspace{1.95em}
			\dot{\xi}^1_{m} & = & \xi^2_{m}, \\
			& \vdots & & \hspace{1.15em} & & \vdots & \hspace{5.62em} & & & \vdots & \\
			\dot{\xi}^{k^{\xi}_{1}}_{1} & = & \chi^1_1, & & \hspace{1.1em}
			\dot{\xi}^{k^{\xi}_{2}}_{2} & = & \chi^1_2, & \hspace{8.5em} \cdots  & \hspace{1.95em}
			\dot{\xi}^{k^{\xi}_{m}}_{m} & = & \chi^1_m, \\
		\end{array}\\[6ex]
		\Sigma_\chi:\myleftbrace{10ex} & \hspace{1.3em}
		\begin{array}{rclcrclcrcl}
			\dot{\chi}^1_1 & = & \zeta^1_1, & & \hspace{3em}
			\dot{\chi}^1_2 & = & \chi^2_2 \zeta^1_1 + a^1_2(\xi,\overline\chi_2), &\hspace{1em} \cdots&
			\dot{\chi}^1_m & = & \chi^2_m \zeta^1_1 + a^1_m(\xi,\overline\chi_2), \\
			&&&& \dot{\chi}^2_2 & = & \chi^3_2 \zeta^1_1 + a^2_2(\xi,\overline\chi_3), & \hspace{1em} \cdots &
			\dot{\chi}^2_m & = & \chi^3_m \zeta^1_1 + a^2_m(\xi,\overline\chi_3), \\
			&&&& & \vdots & & & & \vdots & \\
			&&&& \dot{\chi}^{k^{\chi}-1}_2 & = & \chi^{k^{\chi}}_2 \zeta^1_1 + a^{k^{\chi}-1}_2(\xi,\chi), & \hspace{1em} \cdots & \hspace{1em}
			\dot{\chi}^{k^{\chi}-1}_m & = & \chi^{k^{\chi}}_m \zeta^1_1 + a^{k^{\chi}-1}_m(\xi,\chi), \\
			&&&& \dot{\chi}^{k^{\chi}}_2 & = & \zeta^1_2, & \hspace{1em} \cdots &
			\dot{\chi}^{k^{\chi}}_m & = & \zeta^1_m , \\
		\end{array}\\[9ex]
		\Sigma_\zeta:\myleftbrace{7ex} & \hspace{1em}
		\begin{array}{rclcrclcrcl}
			\dot{\zeta}^1_1 & = & \zeta^2_1, & & \hspace{3.05em}
			\dot{\zeta}^1_2 & = & \zeta^2_2, & \hspace{8.55em} \cdots  & \hspace{2.15em}
			\dot{\zeta}^1_m & = & \zeta^2_m, \\
			& \vdots & & \hspace{0.2em} & & \vdots & & &  & \vdots & \\
			\dot{\zeta}^{k^\zeta}_1 & = & \hat{u}^1, & &
			\dot{\zeta}^{k^\zeta}_2 & = & \hat{u}^2, & \hspace{8.55em} \cdots  & \hspace{2.15em}
			\dot{\zeta}^{k^\zeta}_m & = & \hat{u}^m. \\
		\end{array}
	\end{array}
\end{equation}

\begin{theorem}\label{thm:multiChained:TFCCS+IC_0}
	Consider a control-affine system \eqref{eq:multiChained:ai_sys_m} with \mbox{$m\ge3$} inputs.
	Let the drift $f$ and the distribution \mbox{$\Dd_1=\spn\{g_1,\ldots,g_m\}$} define the sequence
	\begin{equation}\label{eq:multiChained:thm_TFCCS+IC_0_1_sequence}
		\Dd_{i+1} = \Dd_i + [f,\Dd_i],\quad  i=1,\ldots, k^\zeta,
	\end{equation}
	with $k^\zeta$ being the smallest integer such that $\Dd_{k^\zeta+1}$ is non-involutive.
	The given system is SFE to (MCTF$_0$) if and only if all of the following conditions hold:
	\begin{enumerate}[label=\arabic*)]
		\item \label{item:MCTF_0_1} $\Rkb{\Dd_i} = mi$, for all $1 \le i \le k^\zeta+1$.
		\item \label{item:MCTF_0_2} $ \Cauchy{\Dd_{k^\zeta+1}} =\Dd_{k^\zeta}$.
	\end{enumerate}
	For the remaining conditions, let $\Ed = \Dd_{k^\zeta+1}$.
	\begin{enumerate}[resume*]
		\item \label{item:MCTF_0_3} Let $k^\chi$ be the smallest integer such that $\Ed^{(k^\chi-1)} = \overline{\Ed}$.
		Then the following must hold:
		\begin{enumerate}[label=\alph*)]
			\item \label{item:MCTF_0_3_a} $\Rkb{\overline{\Ed}} = mk^{\zeta} + (m-1)k^{\chi}+1.$
			\item \label{item:MCTF_0_3_b} $\Rkb{\Ed^{(k^\chi-2)}} =  \Rkb{\overline{\Ed}}-(m-1)$ and there exists an involutive subdistribution \mbox{$\Ld \crksub{1} \Ed^{(k^\chi - 2)}.$}
			\item \label{item:MCTF_0_3_c} The drift $f$ satisfies the compatibility conditions:
			\begin{subequations}\label{eq:multiChained:thm0_drift_comp}
				\begin{equation}\label{eq:multiChained:thm0_drift_comp_1}
					[f, \Cauchy{\Ed^{(i)}} ] \subset \Ed^{(i)}, \text{ for } 1 \leq i \leq k^\chi-2,
				\end{equation}
				\begin{equation}\label{eq:multiChained:thm0_drift_comp_2}
					[f, \Ld] \subset \overline{\Ed}.
				\end{equation}
			\end{subequations}
		\end{enumerate}
		\item \label{item:MCTF_0_4} With $\Fd_0=\overline{\Ed}$, each distribution of the sequence
		\begin{equation*}
			\Fd_{i+1}=\Fd_{i} + [f, \Fd_{i}],\quad  i=0,\ldots, k^\xi-1,
		\end{equation*}
		where $k^\xi$ is the smallest integer such that $\Fd_{k^\xi} = \TX$, is involutive.
	\end{enumerate}
\end{theorem}

In simple terms, 1) ensures that $\Sigma_\zeta$ admits the Brunovský normal form and 2) that the top variables of $\Sigma_\zeta$ enter $\Sigma_\chi$ affinely.
Conditions 3a), 3b) and \eqref{eq:multiChained:thm0_drift_comp_1} ensure the contact form of $\Sigma_\chi$, while \eqref{eq:multiChained:thm0_drift_comp_2} ensures that the top variables of $\Sigma_\chi$ act as inputs for $\Sigma_\xi$.
Finally, item~4) guarantees that $\Sigma_\xi$ can be transformed to integrator chains.
A proof sketch of \Cref{thm:multiChained:TFCCS+IC_0} is given in \Cref{sec:multiChained:proof_MCTF_0}.
To verify the existence of an involutive corank one subdistribution $\Ld \crksub{1} \Ed^{(k^\chi-2)}$ required by condition~3b) of \Cref{thm:multiChained:TFCCS+IC_0}, we follow the constructive procedure as described, \eg in \textcite{Respondek:TransformingNonholonomicSystems:CDC:2001, Respondek:CanonicalContactSystems:2002, Li:MultiChainedWithDrift:2016} (for more details about involutive corank one subdistributions see \textcite{Pasillas-Lepine:ContactSystemsCorank:AAM:2001}).
The following proposition summarizes this procedure.

\begin{proposition}\label{prop:multiChained:constructing_L}
	Let $\Dd$ be a rank-$d$ distribution on the $n$-dimensional manifold $\X$ with its annihilator $\mathcal{P}$.
	For any $\omega^i \in \mathcal{P}$, define
	\begin{equation*}
		\mathcal{W}_i=\{ v \in \Dd: v \rfloor \dif \omega^i \in \Dd^\perp  \}= \Cauchy{\spnb{\dif \omega^i}^\perp} \cap \Dd .
	\end{equation*}
	Assume $\Rkb{\Dd^{(1)}} = d + r$ (\ie $\Rkb{\mathcal{P}^{(1)}} = n-d-r$) with $r\ge2$.
	Choose one-forms \mbox{$\omega^1, \ldots, \omega^r, \omega^{r+1}, \ldots, \omega^{n-d}$} such that \mbox{$\mathcal{P}=\spn\{\omega^1, \ldots,  \omega^{n-d}\}$} and \mbox{$\mathcal{P}^{(1)} = \spn \{\omega^{r+1},\ldots,\omega^{n-d}\}$}.
	Next, build the sum of two distributions $\Ld = \mathcal{W}_i + \mathcal{W}_j \text{ for any } 1 \leq i < j \leq r \; $.
	If $\Ld$ is involutive and has corank one in $\Dd$, then it is the unique involutive corank one subdistribution of $\Dd$.
	If the resulting $\Ld$ does not have corank one in $\Dd$ or is not involutive, there does not exist any involutive distribution which has corank one in $\Dd$.
\end{proposition}
\smallskip

Starting from~\eqref{eq:multiChained:MCTF_0}, the next, more involved case is given by \eqref{eq:multiChained:MCTF} with $s=1$, taking the form
\begin{equation}
	\label{eq:multiChained:MCTF_1}
	\tag{MCTF$_1$}
	\arraycolsep = 1.5pt
	\hspace{-2em}
	\begin{array}{rl}
		\Sigma_\xi:\myleftbrace{7ex} & \hspace{1.025em}
		\begin{array}{rclcrclcrcl}
			\dot{\xi}^1_{1} & = & \xi^2_{1}, &  & \hspace{3.025em}
			\dot{\xi}^1_{2} & = & \xi^2_{2}, & \hspace{8.425em} \cdots  & \hspace{2.025em}
			\dot{\xi}^1_{m} & = & \xi^2_{m}, \\
			& \vdots & & \hspace{1.15em} & & \vdots & \hspace{5.62em} & & & \vdots & \\
			\dot{\xi}^{k^{\xi}_{1}}_{1} & = & \chi^1_1, & & \hspace{1.1em}
			\dot{\xi}^{k^{\xi}_{2}}_{2} & = & \chi^1_2, & \hspace{8.425em} \cdots  & \hspace{2.025em}
			\dot{\xi}^{k^{\xi}_{m}}_{m} & = & \chi^1_m, \\
		\end{array}\\[6ex]
		\Sigma_\chi:\myleftbrace{10ex} & \hspace{1.3em}
		\begin{array}{rclcrclcrcl}
			\dot{\chi}^1_1 & = & \zeta^1_1, & & \hspace{3em}
			\dot{\chi}^1_2 & = & \chi^2_2 \zeta^1_1 + a^1_2(\xi,\overline\chi_2), &\hspace{1em} \cdots&
			\dot{\chi}^1_m & = & \chi^2_m \zeta^1_1 + a^1_m(\xi,\overline\chi_2), \\
			&&&& \dot{\chi}^2_2 & = & \chi^3_2 \zeta^1_1 + a^2_2(\xi,\overline\chi_3), & \hspace{1em} \cdots &
			\dot{\chi}^2_m & = & \chi^3_m \zeta^1_1 + a^2_m(\xi,\overline\chi_3), \\
			&&&& & \vdots & & & & \vdots & \\
			&&&& \dot{\chi}^{k^{\chi}-1}_2 & = & \chi^{k^{\chi}}_2 \zeta^1_1 + a^{k^{\chi}-1}_2(\xi,\chi), & \hspace{1em} \cdots & \hspace{1em}
			\dot{\chi}^{k^{\chi}-1}_m & = & \chi^{k^{\chi}}_m \zeta^1_1 + a^{k^{\chi}-1}_m(\xi,\chi), \\
			&&&& \dot{\chi}^{k^{\chi}}_2 & = & \zeta^1_2 + b^{k^\chi}_{2,1}(\xi, \chi)\zeta^1_1, & \hspace{1em} \cdots &
			\dot{\chi}^{k^{\chi}}_m & = & \zeta^1_m + b^{k^\chi}_{m,1}(\xi, \chi)\zeta^1_1, \\
		\end{array}\\[9ex]
		\Sigma_\zeta:\myleftbrace{10ex} & \hspace{0em}
		\begin{array}{rclcrclcrcl}
			\dot{\zeta}^1_1 & = & \zeta^2_1, & & \hspace{3.025em}
			\dot{\zeta}^1_2 & = & \zeta^2_2, & \hspace{8.15em} \cdots  & \hspace{1.1em}
			\dot{\zeta}^1_m & = & \zeta^2_m, \\
			& \vdots & & \hspace{0.2em} & & \vdots & & &  & \vdots & \\
			\dot{\zeta}^{k^\zeta-1}_1 & = & \hat{u}^1, & &
			\dot{\zeta}^{k^\zeta-1}_2 & = & \zeta^{k^\zeta}_2, & \hspace{8.15em} \cdots  & \hspace{1.2em}
			\dot{\zeta}^{k^\zeta-1}_m & = & \zeta^{k^\zeta}_m, \\
			& & & & \dot{\zeta}^{k^\zeta}_2 &  =  & \hat{u}^2, & \hspace{8.15em} \cdots  & \hspace{1.2em}
			\dot{\zeta}^{k^\zeta}_m &  =  & \hat{u}^m. \\
		\end{array}
	\end{array}
\end{equation}

In contrast to~\eqref{eq:multiChained:MCTF_0}, the lowest state equations of the subsystem $\Sigma_\chi$ cannot be normalized, because for any $2 \leq j \leq m$ where $b^{k^\chi}_{j,1} \neq 0$, successive normalization and differentiation along the corresponding chains of length $k^\zeta$ in $\Sigma_\zeta$ would ultimately result in $\dot \zeta^{k^\zeta-1}_j = f^{k^\zeta-1}_j( \xi, \chi, \zeta, \hat u^1 )$, which cannot be normalized via a regular state transformation anymore, contradicting the integrator-chain structure of $\Sigma_\zeta$.
The following theorem provides a geometric characterization of~\eqref{eq:multiChained:MCTF_1}.

\begin{theorem}\label{thm:multiChained:TFCCS+IC_1}
	Consider a system \eqref{eq:multiChained:ai_sys_m} with the drift $f$, the distribution $\Dd_1=\spn\{g_1,\ldots,g_m\}$ and the sequence \eqref{eq:multiChained:thm_TFCCS+IC_0_1_sequence}, where $\Dd_0 \coloneqq \{0\}$.
	The given system is SFE to~\eqref{eq:multiChained:MCTF_1} if and only if all of the following conditions hold:
	\begin{enumerate}[label=\arabic*)]
		\item \label{item:MCTF_1_1} $\Rkb{\Dd_{i}} = mi,\text{ for all } 1 \leq i \leq k^\zeta+1$.
		\item \label{item:MCTF_1_2} $\Cauchy{\Dd_{k^\zeta+1}}\neq\Dd_{k^\zeta}$.
		\item \label{item:MCTF_1_3} There exist $m-1$ vector fields \mbox{$c_j\in \Dd_{k^\zeta}$}, \mbox{$c_j\notin \Dd_{k^\zeta-1}$}, \mbox{$j=2,\ldots,m$}, which are linearly independent modulo $\Dd_{k^\zeta-1}$, such that\vspace{-0.5ex}
		\begin{equation}\label{eq:multiChained:thm_TFCCS+IC_1_item_1_E}
			\Ed = \Dd_{k^{\zeta}} + \spn\{[f, c_2], \ldots, [f, c_{m}]\}\vspace{-0.5ex}
		\end{equation}
		satisfies\vspace{-0.5ex}
		\begin{equation}\label{eq:multiChained:thm_EMCF+IC_1_item_1_CE}
			\Cauchy{\Ed} = \Dd_{k^\zeta - 1} + \spn\{c_2,\ldots,c_{m}\}\; .\vspace{-0.5ex}
		\end{equation}
		\item \label{item:MCTF_1_4} Condition~3) of \Cref{thm:multiChained:TFCCS+IC_0} holds for \eqref{eq:multiChained:thm_TFCCS+IC_1_item_1_E} with the difference that
		\begin{equation*}
			\Rkb{\overline{\Ed}} = mk^{\zeta} + (m-1)k^{\chi}.\vspace{-1ex}
		\end{equation*}
		\item \label{item:MCTF_1_5} With $\Fd_0=\overline \Ed$, condition~4) as defined in \Cref{thm:multiChained:TFCCS+IC_0} holds.
	\end{enumerate}
\end{theorem}
\smallskip

Within \Cref{thm:multiChained:TFCCS+IC_1}, $\Sigma_\zeta$ is characterized via the involutive distributions \mbox{$\Dd_1 \subset \cdots \subset \Dd_{k^\zeta-1} \subset \Cauchy{\Ed}$}.
By constructing the corresponding vector fields $c_2,\ldots,c_{m}$, we identify the $m$ integrator chains whose top variables act as chained inputs for $\Sigma_\chi$.
The subsystems $\Sigma_\chi$ and $\Sigma_\xi$ are characterized analogously to \Cref{thm:multiChained:TFCCS+IC_0}.
For the outline of the proof, see \Cref{sec:multiChained:proof_MCTF_1}.
Condition~3 of \Cref{thm:multiChained:TFCCS+IC_1} requires the construction of $m-1$ specific vector fields $c_2,\ldots,c_{m}$.
For \mbox{$m=2$}, \textcite[Sec. 4.1.1]{Gstottner:TFBasedOnECF:IJC:2022} provide necessary conditions from which candidates for $c_2$ are derived purely by algebraic operations and differentiation.
The next proposition extends these conditions to arbitrary $m \ge 2$.

\begin{proposition}\label{prop:multiChained:TFCCS_1}
	Consider a distribution sequence \mbox{$\Dd_0 \crksub{m} \Dd_1 \crksub{m} \Dd_2$}, where $\Dd_1$ is involutive and $\Dd_1 \not\subset \Cauchy{\Dd_2}$, and a vector field $f$ such that $[f, \Dd_0] \subset \Dd_1$ and $\Dd_2 = \Dd_1 + [f, \Dd_1]$.
	Suppose that \mbox{$\Dd_1 = \Dd_0 + \spnb{v_1, \ldots, v_m}$} and let
	$\Ed_1 = \Dd_0 + \spnb{c_2, \ldots, c_{m}}$ and \mbox{$\Ed_2 = \Dd_1 + \spnb{[c_2,f], \ldots, [c_{m}, f]} $}.
	If there exist $m-1$ vector fields \mbox{$c_j \in \Dd_1$}, \mbox{$c_j \notin \Dd_0$}, \mbox{$j=2,\ldots,m$}, which are linearly independent modulo $\Dd_0$ and satisfy $\Ed_1 \subset \Cauchy{\Ed_2}$, then these vector fields can only be of the form\vspace{-1ex}
	\begin{equation}\label{eq:multiChained:tech_result_vec_fields_c}
		c_j = \sum^{m}_{k=1} \alpha^k_jv_k \Mod \Dd_0 , \quad j=2,\ldots,m,\vspace{-1ex}
	\end{equation}
	and their $(m-1)m$ coefficient functions $\alpha^k_j$ must satisfy\vspace{-1ex}
	\begin{equation}\label{eq:multiChained:tech_result_conditions_set}
		\sum_{k=1}^{m} \alpha^k_i \alpha^k_j [v_k,[v_k,f]] + \sum_{1\le l < p \le m} (\alpha^l_i \alpha^p_j + \alpha^p_i \alpha^l_j)\,[v_l,[v_p,f]]\vspace{-1ex}
		\in \Dd_2
	\end{equation}
	for $2 \le i \le j \le m$, representing $\binom{m}{2}$ algebraic conditions.
	Consequently, candidates for the vector fields $c_2,\ldots,c_m$ can only be constructed from those solutions of~\eqref{eq:multiChained:tech_result_conditions_set} for which~\eqref{eq:multiChained:tech_result_vec_fields_c} are linearly independent modulo $\Dd_0$.
\end{proposition}

\smallskip

The proof of \Cref{prop:multiChained:TFCCS_1} can be found in \Cref{sec:multiChained:prfTFCCS1}.
By applying \Cref{prop:multiChained:TFCCS_1} to the sequence \mbox{$\Dd_{k^\zeta-1} \crksub{m} \Dd_{k^\zeta} \crksub{m} \Dd_{k^\zeta+1}$} and solving \eqref{eq:multiChained:tech_result_conditions_set} for the \mbox{$(m-1)m$} unknown functions $\alpha^k_j$, one obtains candidates for the vector fields $c_j$, $j=2,\ldots,m$, in item~3) of \Cref{thm:multiChained:TFCCS+IC_1}.

\begin{remark}
	Solving the system of polynomial equations \eqref{eq:multiChained:tech_result_conditions_set} for the coefficient functions can be computationally demanding, with complexity generally increasing as the number of inputs grows.
\end{remark}

\subsection{Computation of Flat Outputs}\label{sec:multiChained:computationOfFlatOutputs}

Systems of the form \eqref{eq:multiChained:MCTF} with $s=0$ or $s=1$ are flat with the top variables of the triangular form providing a compatible flat output.
If a system \eqref{eq:multiChained:ai_sys_m} is SFE to~\eqref{eq:multiChained:MCTF_0} or~\eqref{eq:multiChained:MCTF_1}, explicitly transforming the system into~\eqref{eq:multiChained:MCTF_0} or~\eqref{eq:multiChained:MCTF_1} is not required to compute flat outputs that appear as top state variables in the respective triangular forms.
In practice, one verifies the conditions of \Cref{thm:multiChained:TFCCS+IC_0,thm:multiChained:TFCCS+IC_1} sequentially.
If one of the tests succeeds, all compatible flat outputs, \ie all sets of functions which can serve as top variables of the corresponding triangular form, are obtained directly from the sequence of involutive distributions 
\begin{equation*}
	\Ld \subset \Fd_0 \subset \cdots \subset \Fd_{k^\xi-1}
\end{equation*}
appearing in both theorems.

%% file: MainMatter/09_multiChained/03_multiChained_examples.tex
\section{A Practical Example}\label{sec:multiChained:examples}
\begin{figure}[htbp]
	\centering
	\includegraphics{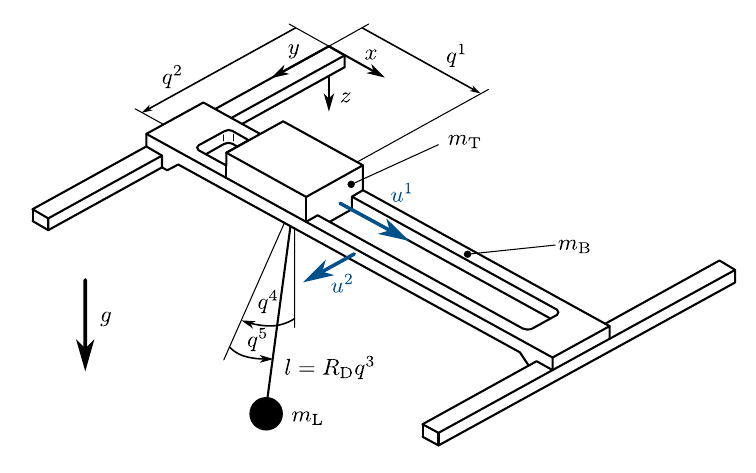}
	\caption{Schematic of a spatial gantry crane.}
	\label{fig:multiChained:crane}
\end{figure}

This section demonstrates static feedback equivalence of the three-dimensional gantry crane to \eqref{eq:multiChained:MCTF_1} by verifying the conditions of \Cref{thm:multiChained:TFCCS+IC_1}, thereby applying \Cref{prop:multiChained:constructing_L,prop:multiChained:TFCCS_1}, and transforming the crane into \eqref{eq:multiChained:MCTF_1}.
The gantry crane as shown in \Cref{fig:multiChained:crane} is a holonomic mechanical system with five degrees of freedom and three control inputs.

The coordinates $q^1$ and $q^2$ denote the position of the trolley in the $xy$-plane.
The length of the rope is given by $l=R_{\mathrm{D}}q^3$ with the radius of the rope drum $R_{\mathrm{D}}$ and its rotation angle $q^3$.
Furthermore, let $q^4$ be the rope's swing angle in the $yz$-plane, and $q^5$ the angle between the rope and its $yz$-projection.
Accordingly, the position of the load is given by
\begin{equation}\label{eq:multiChained:load_pos}
	\begin{aligned}
		x_{\mathrm{L}} & = q^1 + R_{\mathrm{D}}q^3\sin(q^5), \\
		y_{\mathrm{L}} & = q^2 + R_{\mathrm{D}}q^3\sin(q^4)\cos(q^5), \\
		z_{\mathrm{L}} & = R_{\mathrm{D}}q^3\cos(q^4)\cos(q^5).
	\end{aligned}
\end{equation}

To derive the state-space model of the crane, we neglect friction and apply the Lagrangian formalism using the Lagrangian \mbox{$L=T-V$}.
With $m_{\mathrm{T}}$, $m_{\mathrm{B}}$ and $m_{\mathrm{L}}$ indicating the masses of the trolley, the bridge, and the load, and $J$ denoting the inertia of the drum, $T$ refers to the kinetic energy given by
\begin{equation*}
	T = \frac{m_{\mathrm{L}}}{2}(\dot{x}_{\mathrm{L}}^2+\dot{y}_{\mathrm{L}}^2+\dot{z}_{\mathrm{L}}^2)+\frac{J}{2}(v^3)^2+\frac{m_{\mathrm{B}}+m_{\mathrm{T}}}{2}(v^2)^2+\frac{m_{\mathrm{T}}}{2}(v^1)^2.
\end{equation*}
The expression
\begin{equation*}
	V = -m_{\mathrm{L}}gz_{\mathrm{L}}
\end{equation*}
stands for the potential energy with the gravitational acceleration $g$.
The velocities corresponding to the configuration coordinates are denoted by \mbox{$v=(v^1,\ldots,v^5)$} and, together with $q$, constitute the full state.
Using $q$ and $v$, the crane's control-affine state-space representation is of the form
\begin{equation}\label{eq:multiChained:gantry_crane_sys}
	\dot{q} = v, \hspace{1em} \dot{v} = f_v + g_1u^1 + g_2u^2 + g_3u^3,
\end{equation}
with the forces $u^1$ and $u^2$ and the rope drum torque $u^3$.
The drift and the input vector fields of \eqref{eq:multiChained:gantry_crane_sys} are of the form
\begin{subequations}
	\begin{alignat}{1}
		f & = v^i\pad{q^i} + f_v^i(q^3, q^4, q^5, v^3, v^4, v^5)\pad{v^i}, \label{eq:multiChained:drift_crane} \\
		g_j & = g^i_j(q^3,q^4,q^5)\pad{v^i}, \label{eq:multiChained:input_crane}
	\end{alignat}
\end{subequations}
with $i=1,\ldots,5$, $j=1,2,3$.
Next, we show SFE of \eqref{eq:multiChained:gantry_crane_sys} to~\eqref{eq:multiChained:MCTF_1} by verifying the conditions of \Cref{thm:multiChained:TFCCS+IC_1}.

\emph{Computing the sequence \eqref{eq:multiChained:thm_TFCCS+IC_0_1_sequence}.}
Given the involutive input distribution $\Dd_1=\spn\{g_1,g_2,g_3\}$, we compute \mbox{$\Dd_2 = \Dd_1 + [f,\Dd_1]$}.
Since $\Dd_2$ is already non-involutive, we obtain $k^\zeta=1$.

\emph{Conditions~1) and 2).}
Given $\Rkb{\Dd_2}=6$ and \mbox{$\Cauchy{\Dd_2} \neq \Dd_1$}, items~1) and 2) of \Cref{thm:multiChained:TFCCS+IC_1} are satisfied.

\emph{Condition~3).}
To construct $m-1=2$ vector fields $c_2$ and $c_3$ such that \eqref{eq:multiChained:thm_TFCCS+IC_1_item_1_E} satisfies \eqref{eq:multiChained:thm_EMCF+IC_1_item_1_CE}, we apply \Cref{prop:multiChained:TFCCS_1}.
For the gantry crane, the sequence of distributions $\{ 0 \} \crksub{3} \Dd_1 \crksub{3} \Dd_2$ meets the assumptions of \Cref{prop:multiChained:TFCCS_1} with the drift vector field \eqref{eq:multiChained:drift_crane}.
Accordingly, we define the vector fields \eqref{eq:multiChained:tech_result_vec_fields_c} as
\begin{equation}\label{eq:multiChained:crane_c_i}
	c_j = \alpha^1_jg_1 + \alpha^2_jg_2 + \alpha^3_jg_3, \quad j=2,3.
\end{equation}
With the solution
\begin{subequations}
	\begin{alignat}{1}
		\alpha^1_2 & = -m_{\mathrm{T}}R_{\mathrm{D}}q^3\cos(q^4)\cos(q^5), \nonumber\\
		\alpha^2_2 & = 0, \nonumber\\
		\alpha^3_2 & = \frac12 Jq^3\cos(q^4)\sin(2q^5) \label{eq:multiChained:crane_alpha_1}
		\intertext{and}
		\alpha^1_3 & = 0, \nonumber \\
		\alpha^2_3 & = -(m_{\mathrm{B}}+m_{\mathrm{T}})R_{\mathrm{D}}q^3\cos(q^4)\cos(q^5), \nonumber \\
		\alpha^3_3 & = \frac12Jq^3\cos^2(q^5)\sin(2q^4) \label{eq:multiChained:crane_alpha_2}
	\end{alignat}
\end{subequations}
of the three corresponding algebraic conditions \eqref{eq:multiChained:tech_result_conditions_set},
we obtain the vector fields $c_2, c_3$ such that the distribution
\begin{equation*}
	\Ed = \spn\{g_1, g_2, g_3, [f,c_2], [f,c_3]\}
\end{equation*}
satisfies \mbox{$\Cauchy{\Ed} = \spn\{c_2, c_3\}$}.
Any other candidates for the vector fields $c_2$ and $c_3$ obtained via solving \eqref{eq:multiChained:tech_result_conditions_set} yield the same distribution $\Ed$.

\emph{Condition~4).}
With \mbox{$\Ed^{(1)}=\overline{\Ed}$}, it follows that \mbox{$k^\chi=2$}.
Given that \mbox{$\Rkb{\overline\Ed} = 7=mk^\zeta + (m-1)k^\chi$}, it remains to verify conditions~3b) and 3c) of \Cref{thm:multiChained:TFCCS+IC_0}.
The rank condition of item~3b) is met with \mbox{$\Rkb{\Ed} = 5$}.
To proceed, we aim to construct an involutive subdistribution \mbox{$\Ld \crksub{1} \Ed$}, such that item~3b) is satisfied entirely.
By choosing two linearly independent one-forms \mbox{$\omega^1,\omega^2$} such that \mbox{$\omega^i \in \Ed^\perp, \omega^i\notin (\Ed^{(1)})^\perp, i=1,2,$} we construct the distributions $\mathcal{W}_1$ and $\mathcal{W}_2$.
By building the sum of these two distributions, we obtain the subdistribution \mbox{$\Ld = \mathcal{W}_1 + \mathcal{W}_2$} that is involutive and has corank one in $\Ed$, \ie \mbox{$\Rkb{\Ld} = 4$}.
For the remaining item~3c), we have to check the compatibility conditions of the drift vector field.
This is accomplished by showing that \mbox{$[f,\Ld] \subset \overline{\Ed}$}.

\emph{Condition~5).}
With $\Fd_0 = \overline{\Ed}$, we obtain $\Fd_1= \TX$.
Consequently, the gantry crane also meets item~5) of \Cref{thm:multiChained:TFCCS+IC_1}.
The relation $\Rkb{\Fd_1} - \Rkb{\Fd_0} = 3$ implies that $\Sigma_\xi$ consists of 3 integrator chains of length $k^\xi=1$.

In fact, flat outputs of the gantry crane \eqref{eq:multiChained:gantry_crane_sys} that are compatible with~\eqref{eq:multiChained:MCTF_1} are all triples $\varphi=(\varphi^1,\varphi^2,\varphi^3)$ whose differentials span~$\Fd_0^\perp$, \ie $\spn\{\dif\varphi^1,\dif\varphi^2,\dif\varphi^3\}=\Fd_0^\perp$.
In the coordinates of the state-space representation \eqref{eq:multiChained:gantry_crane_sys}, the annihilator of the involutive distribution $\Fd_0$ is given by
\begin{equation*}
	\begin{aligned}
		\Fd_0^\perp = & \spn \Biggl\{ \frac{\cos(q^5)}{R_{\mathrm{D}}q^3}\dif q^1 - \frac{\sin(q^4)\sin(q^5)}{R_{\mathrm{D}}q^3}\dif q^2 + \dif q^5,
		\frac{\cos(q^4)}{R_{\mathrm{D}}q^3\cos(q^5)}\dif q^2 + \dif q^4,\\
		& \hspace{3em}\frac{\sin(q^5)}{R_{\mathrm{D}}}\dif q^1 + \frac{\sin(q^4)\cos(q^5)}{R_{\mathrm{D}}}\dif q^2 + \dif q^3 \Biggr\}.
	\end{aligned}
\end{equation*}

In particular, $\Fd_0^\perp$ is spanned by the differentials of \eqref{eq:multiChained:load_pos}.
Hence, the position of the load is an \eqref{eq:multiChained:MCTF_1}-compatible flat output.
To conclude, we have systematically derived a flat output that is compatible with \eqref{eq:multiChained:MCTF_1} by means of the geometric characterization provided in \Cref{thm:multiChained:TFCCS+IC_1}.
This complements the previous equation-driven derivation of the same flat output in \textcite{Rudolph:ExamplesRemarksOnQuasiStaticFeedback:AUT:1998}, which analyzes a reduced crane model and offers an insightful, example-oriented perspective.

Having shown that the gantry crane is SFE to \eqref{eq:multiChained:MCTF_1}, we now carry out the state and input transformations that bring the system into \eqref{eq:multiChained:MCTF_1}, following the sufficiency steps of the proof of \Cref{thm:multiChained:TFCCS+IC_1}, see \Cref{sec:multiChained:proof_MCTF_1}.

\emph{Steps~1 and 2: Decomposing \eqref{eq:multiChained:gantry_crane_sys} into $\Sigma_\zeta, \Sigma_\chi, \Sigma_\xi$}.
By means of the vector fields \eqref{eq:multiChained:crane_c_i} with their corresponding coefficient functions \eqref{eq:multiChained:crane_alpha_1} and \eqref{eq:multiChained:crane_alpha_2}, we introduce the input transformation
\begin{equation*}
	\begin{aligned}
		u^1 & = \alpha^1_2\tilde{u}^2 + \alpha^1_3\tilde{u}^3, \\
		u^2 & = \alpha^2_2\tilde{u}^2 + \alpha^2_3\tilde{u}^3, \\
		u^3 & = \alpha^3_2\tilde{u}^2 + \alpha^3_3\tilde{u}^3 + \tilde{u}^1,
	\end{aligned}
\end{equation*}
to split off the inputs $(\tilde{u}^2, \tilde{u}^3)$ by straightening out the vector fields $c_2$ and $c_3$.
From the geometric characterization of \Cref{thm:multiChained:TFCCS+IC_1}, we obtain the sequence of involutive distributions
\begin{equation*}
	\Cauchy{\Ed} \crksub{2} \Ld \crksub{3} \overline{\Ed} = \Fd_0 \crksub{3} \Fd_1 = \TX \; ,
\end{equation*}
where $\Ld^\perp = \spn\{ \dif \varphi^1, \dif \varphi^2, \dif \varphi^3, \dif \Lie_{f} \varphi^1, \dif \Lie_{f} \varphi^2, \dif\Lie_{f} \varphi^3 \}$ with
\begin{equation}
	\varphi = (x_{\mathrm{L}}, y_{\mathrm{L}}, z_{\mathrm{L}}) =
	(q^1 + R_{\mathrm{D}}q^3\sin(q^5),
	q^2 + R_{\mathrm{D}}q^3\sin(q^4)\cos(q^5),
	R_{\mathrm{D}}q^3\cos(q^4)\cos(q^5)).
\end{equation}
To straighten out these distributions simultaneously, we apply the state transformation
\begin{equation*}
	\arraycolsep = 1.5pt
	\begin{array}{rclcrclcrcl}
		\xi^1_1 & = & \varphi^3, & & \hspace{3em}
		\xi^1_2 & = & \varphi^1, & & \hspace{3em}
		\xi^1_3 & = & \varphi^2, \\[1ex]
		\tilde{\chi}^1_1 & = & \Lie_f \varphi^3, & & \tilde{\chi}^1_2 & = & \Lie_f \varphi^1, & & \tilde{\chi}^1_3 & = & \Lie_f \varphi^2, \\
		& & & &
		\tilde{\chi}^2_2 & = & q^4, & &
		\tilde{\chi}^2_3 & = & q^5, \\[1ex]
		& & & &
		\tilde{\zeta}^1_2 & = & v^4, & &
		\tilde{\zeta}^1_3 & = & v^5 .
	\end{array}
\end{equation*}
Consequently, we have decomposed the system into three subsystems $\Sigma_\xi, \Sigma_\chi,\Sigma_\zeta$ of the form
\begin{equation*}
	\arraycolsep = 1.5pt
	\begin{array}{rclcrclcrcl}
		\xidot^1_1 & = & \tilde{\chi}^1_1, & & \hspace{3em}
		\xidot^1_2 & = & \tilde{\chi}^1_2, & & \hspace{3em}
		\xidot^1_3 & = & \tilde{\chi}^1_3, \\[1ex]
		\dot{\tilde{\chi}}^1_1 & = &
		f^1_{\tilde \chi,1}(\tilde{x}_1, \tilde{u}^1), & & \dot{\tilde{\chi}}^1_2 & = &
		f^1_{\tilde \chi,2}(\tilde{x}_1, \tilde{u}^1), & & \dot{\tilde{\chi}}^1_3 & = &
		f^1_{\tilde \chi,3}(\tilde{x}_1, \tilde{u}^1), \\
		& & & &
		\dot{\tilde{\chi}}^2_2 & = & \tilde{\zeta}^1_2, & &
		\dot{\tilde{\chi}}^2_3 & = & \tilde{\zeta}^1_3, \\[1ex]
		& & & &
		\dot{\tilde{\zeta}}^1_2 & = &
		f^1_{\tilde \zeta,2}(\tilde{x}_2, \tilde{u}^1, \tilde{u}^3), & &
		\dot{\tilde{\zeta}}^1_3 & = &
		f^1_{\tilde \zeta,3}(\tilde{x}_2, \tilde{u}),
	\end{array}
\end{equation*}
where $\tilde{x}_1  =  (\xi^1_1, \tilde{\chi}^2_2, \tilde{\chi}^2_3, \tilde{\zeta}^1_2, \tilde{\zeta}^1_3)$ and $\tilde{x}_2  = (\xi^1_1,  \tilde{\chi}^1_1,  \tilde{\chi}^2_2,  \tilde{\chi}^2_3, \tilde{\zeta}^1_2,  \tilde{\zeta}^1_3)$.
Given that $\Sigma_\xi$ is already in Brunovský normal form, we proceed with Step~4 of the sufficiency part of \Cref{sec:multiChained:proof_MCTF_1}.

\emph{Step~4: Transforming $\Sigma_\chi$ to the contact form.}
The invertible input transformation \mbox{$\hat{u}^1 = f^1_{\tilde \chi,1}(\tilde{x}_1, \tilde{u}^1)$} transforms $\Sigma_{\chi}$ into a control-affine subsystem with the inputs $(\hat{u}^1, \tilde{\zeta}^1_2, \tilde{\zeta}^1_3)$:
\begin{equation*}
	\arraycolsep = 1.5pt
	\begin{array}{rclcrclcrcl}
		\dot{\tilde{\chi}}^1_1 & = & \hat{u}^1, & & \hspace{2em}
		\dot{\tilde{\chi}}^1_2 & = & (\hat{u}^1-g)
		\dfrac{\tan(\tilde{\chi}^2_3)}{\cos(\tilde{\chi}^2_2)}, & & \hspace{2em}
		\dot{\tilde{\chi}}^1_3 & = & (\hat{u}^1-g)\tan(\tilde{\chi}^2_2), \\[2ex]
		&&&& \dot{\tilde{\chi}}^2_2 & = & \tilde{\zeta}^1_2, & & \dot{\tilde{\chi}}^2_3 & = & \tilde{\zeta}^1_3  .
	\end{array}
\end{equation*}
By applying the state transformation
\begin{equation*}
	\arraycolsep = 1.5pt
	\begin{array}{rclcrclcrcl}
		\chi^1_1 & = & \tilde \chi^1_1, & & \hspace{2em}
		\chi^1_2 & = & \tilde \chi^1_2, & & \hspace{2em}
		\chi^1_3 & = & \tilde \chi^1_3, \\[1ex]
		& & & &
		\chi^2_2 & = & \dfrac{\tan(\tilde{\chi}^2_3)}{\cos(\tilde{\chi}^2_2)}, & &
		\chi^2_3 & = & \tan(\tilde{\chi}^2_2),
	\end{array}
\end{equation*}
we further obtain
\begin{equation*}
	\arraycolsep = 1.5pt
	\begin{array}{rclcrclcrcl}
		\dot{\chi}^1_1  & = & \hat{u}^1, & & \hspace{3em}
		\dot{\chi}^1_2 & = & (\hat{u}^1-g)\chi^2_2, & & \hspace{3em}
		\dot{\chi}^1_3 & = & (\hat{u}^1-g)\chi^2_3, \\[1ex]
		&&&&
		\dot{\chi}^2_2 & = & f^2_{\chi,2}(\chi^2_2, \chi^2_3, \tilde \zeta^1_2, \tilde \zeta^1_3 ), & &
		\dot{\chi}^2_3 & = & f^2_{\chi,3}(\chi^2_3, \tilde \zeta^1_2)  .
	\end{array}
\end{equation*}
With the state transformation
\begin{equation*}
	\begin{aligned}
		\zeta^1_2 & = f^2_{\chi,2}(\chi^2_2, \chi^2_3, \tilde \zeta^1_2, \tilde \zeta^1_3 ), \\
		\zeta^1_3 & = f^2_{\chi,3}(\chi^2_3, \tilde \zeta^1_2),
	\end{aligned}
\end{equation*}
the $\chi$-subsystem is then of the form $\Sigma_{\chi}$ as shown in \eqref{eq:multiChained:MCTF} with $k^\chi=2$.

\emph{Step~5: Transforming $\Sigma_\zeta$ into Brunovský normal form.}
In the last step, $\Sigma_\zeta$, given by the state equations
\begin{equation*}
	\begin{aligned}
		\dot \zeta^1_2 & =
		f^1_{\zeta,2}( \xi^1_1, \chi^1_1, \chi^2_2, \zeta^1_2, \hat{u}^1, \tilde{u}^2 ), \\
		\dot \zeta^1_3 & =
		f^1_{\zeta,3}( \xi^1_1, \chi^1_1, \chi^2_3, \zeta^1_3, \hat{u}^1, \tilde{u}^3 ),
	\end{aligned}
\end{equation*}
is transformed into two integrator chains of length $k^\zeta=1$ by simply applying the input transformation
\begin{equation*}
	\begin{aligned}
		\hat u^2 & =
		f^1_{\zeta,2}( \xi^1_1, \chi^1_1, \chi^2_2, \zeta^1_2, \hat{u}^1, \tilde{u}^2 ), \\
		\hat u^3 & =
		f^1_{\zeta,3}( \xi^1_1, \chi^1_1, \chi^2_3, \zeta^1_3, \hat{u}^1, \tilde{u}^3 )\, .
	\end{aligned}
\end{equation*}

Finally, the gantry crane in \eqref{eq:multiChained:MCTF_1} is given by
\begin{alignat*}{3}
	\xidot^1_1   &= \chi^1_1,  &\hspace{2em}
	\xidot^1_2   &= \chi^1_2,  &\hspace{2em}
	\xidot^1_3   &= \chi^1_3,   \\[1ex]
	\chidot^1_1  &= \hat{u}^1, &\quad
	\chidot^1_2  &= \chi^2_2 \hat{u}^1 -  \chi^2_2g,
	&\quad
	\chidot^1_3  &= \chi^2_3 \hat{u}^1 -  \chi^2_3g, \\
	&            &  \quad
	\chidot^2_2  &= \zeta^1_2,
	&\quad
	\chidot^2_3  &= \zeta^1_3,  \\[1ex]
	& &\quad
	\zetadot^1_2 &= \hat{u}^2, &\quad
	\zetadot^1_3 &= \hat{u}^3.
\end{alignat*}

%% file: MainMatter/09_multiChained/04_multiChained_proofs.tex
\newpage
\section{Proofs}
\label{sec:multiChained:proofs}

\subsection{Proof of \Cref{thm:multiChained:TFCCS+IC_0}}
\label{sec:multiChained:proof_MCTF_0}
\emph{Necessity:} It suffices to verify that a system of the form~\eqref{eq:multiChained:MCTF_0} meets all conditions of \Cref{thm:multiChained:TFCCS+IC_0}.
Throughout the proof of necessity, $a$ and $b_1, \ldots, b_m$ denote the drift and the input vector fields of \eqref{eq:multiChained:ai_sys_m} expressed in the coordinates $(\xi, \chi, \zeta)$ of~\eqref{eq:multiChained:MCTF_0}.
More precisely, the input vector fields are given by
\begin{equation*}\label{eq:multiChained:prf0_input_vf}
	b_1 = \pad{\zeta^{k^\zeta}_1}, \quad \ldots \quad , b_m = \pad{\zeta^{k^\zeta}_m} ,
\end{equation*}
and the drift vector field is given by the sum
\begin{equation}\label{eq:multiChained:prf0_drift}
	a = a_\xi + b_{\chi,1}\zeta^1_1 + b_{\chi,2}\zeta^1_2 + \cdots + b_{\chi,m}\zeta^1_m + a_\chi + a_\zeta
\end{equation}
with the individual vector fields of the form
\begin{subequations}\label{eq:multiChained:prf0_drift_parts}
	\begin{alignat}{1}
		a_\xi       & = \sum_{j=1}^{m} \Big( \xi^2_j\pad{\xi^1_j} + \cdots + \xi^{k^\xi_j}_j\pad{\xi^{k^\xi_j-1}_j} + \chi^1_j\pad{\xi^{k^\xi_j}_j} \Big), \label{eq:multiChained:prf0_a_xi} \\
		b_{\chi,1}  & = \pad{\chi^1_1} + \sum_{j=2}^{m} \Big( \chi^2_j\pad{\chi^1_j} + \cdots + \chi^{k^\chi}_j\pad{\chi^{k^\chi-1}_j} \Big), \label{eq:multiChained:prf0_b_chi_1} \\
		b_{\chi,j}  & = \pad{\chi^{k^\chi}_j}, \quad j=2,\ldots,m, \label{eq:multiChained:prf0_b_chi_j} \\
		a_\chi      & = \sum_{j=2}^{m} \Big( a^1_j\pad{\chi^1_j} + \cdots + a^{k^\chi-1}_j\pad{\chi^{k^\chi-1}_j} \Big), \label{eq:multiChained:prf0_a_chi} \\
		a_\zeta     & = \sum_{j=1}^{m} \Big( \zeta^2_j\pad{\zeta^1_j} + \cdots + \zeta^{k^\zeta}_j\pad{\zeta^{k^\zeta-1}_j} \Big). \label{eq:multiChained:prf0_a_zeta}
	\end{alignat}
\end{subequations}
Note that chains of length $k^\xi_j=0$ do not contribute to \eqref{eq:multiChained:prf0_a_xi}.
In the following, we use $\pad{\zeta}$ to denote the collection of vector fields $\pad{\zeta^i_j}$ for \mbox{$1\le i \le k^\zeta$} and \mbox{$1 \le j \le m$}, \ie \mbox{$\spnb{\pad{\zeta}} = \spnb{\pad{\zeta^{k^\zeta}_1}, \ldots, \pad{\zeta^{k^\zeta}_m}, \ldots, \pad{\zeta^{1}_1}, \ldots, \pad{\zeta^{1}_m}}$}.
Analogously, $\pad{\chi}$ and $\pad{\xi}$ denote the coordinate vector fields of $\Sigma_\chi$ and $\Sigma_\xi$.

\emph{Preliminary step: Constructing the sequence \eqref{eq:multiChained:thm_TFCCS+IC_0_1_sequence}.}
Since the vector fields $a_\xi$, $b_{\chi,1}\zeta^1_1$, \ldots, $b_{\chi,m}\zeta^1_m$, and $a_\chi$ of the drift \eqref{eq:multiChained:prf0_drift} are independent of \mbox{$\zeta^{k^\zeta}_j, \ldots, \zeta^2_j$}, \mbox{$j=1,\ldots,m$}, only Lie brackets with $a_\zeta$ generate new directions within the sequence~\eqref{eq:multiChained:thm_TFCCS+IC_0_1_sequence}.
In the coordinates of~\eqref{eq:multiChained:MCTF_0}, the sequence~\eqref{eq:multiChained:thm_TFCCS+IC_0_1_sequence} takes the form
\begin{equation}\label{eq:multiChained:prf0_D_sequence}
	\begin{aligned}
		\Dd_1         & = \spnb{ \pad{\zeta^{k^\zeta}_1}, \ldots, \pad{\zeta^{k^\zeta}_m} }, \\
		\Dd_2         & = \Dd_1 + [a, \Dd_1] = \Dd_1 + \spnB{ \pad{\zeta^{k^\zeta-1}_1}, \ldots, \pad{\zeta^{k^\zeta-1}_m} }, \\[-1ex]
		& \hspace{0.5em} \vdots \\
		\Dd_{i+1}     & = \Dd_i + [a, \Dd_i] = \Dd_i + \spnB{ \pad{\zeta^{k^\zeta-i}_1}, \ldots, \pad{\zeta^{k^\zeta-i}_m} }, \\[-1ex]
		& \hspace{0.5em} \vdots \\
		\Dd_{k^\zeta} & = \Dd_{k^\zeta-1} + [a, \Dd_{k^\zeta-1}] = \Dd_{k^\zeta-1} + \spnB{ \pad{\zeta^{1}_1}, \ldots, \pad{\zeta^{1}_m} } = \spnb{\pad{\zeta}}, \\
		\Dd_{k^\zeta+1} & = \Dd_{k^\zeta} + [a, \Dd_{k^\zeta}] = \spnB{ \pad{\zeta}, b_{\chi,1}, b_{\chi,2}, \ldots, b_{\chi,m} } .
	\end{aligned}
\end{equation}
The distributions $\Dd_1, \ldots, \Dd_{k^\zeta}$ are spanned by coordinate vector fields and are therefore involutive.
Given that 
\begin{equation}
	\label{eq:multiChained:prf0_bracket_b_chi}
	[b_{\chi,j}, b_{\chi,1}] = \pad{\chi^{k^\chi-1}_j} \not\in \Dd_{k^\zeta+1} \quad \text{for any} \quad 2 \leq j \leq m,
\end{equation}
the distribution $\Dd_{k^\zeta+1}$ is not involutive.

\emph{Condition~1).} For each distribution of the sequence~\eqref{eq:multiChained:prf0_D_sequence}, the Lie brackets of the drift $a$ with the generators of $\Dd_i$ add exactly $m$ vector fields that are linearly independent modulo $\Dd_i$.
Accordingly, we can write the sequence as $\Dd_1 \crksub{m} \Dd_2 \crksub{m} \cdots \crksub{m} \Dd_{k^\zeta} \crksub{m} \Dd_{k^\zeta+1}$, directly implying that \mbox{$\Rkb{\Dd_i} = mi$} holds for all \mbox{$1 \le i \le k^\zeta+1$}.

\emph{Condition~2).} Since the vector fields $b_{\chi,1}, b_{\chi,2}, \ldots, b_{\chi,m}$ are independent of the $\zeta$-coordinates, it follows that \mbox{$[\pad{\zeta^i_j}, b_{\chi,l}]=0$} for any \mbox{$1 \le i \le k^\zeta$} and \mbox{$1 \le j,l \le m$}.
The involutivity of $\spnb{\pad{\zeta}}$ then implies that \mbox{$\Dd_{k^\zeta} \subset \Cauchy{\Dd_{k^\zeta+1}}$}.
Conversely, the relation~\eqref{eq:multiChained:prf0_bracket_b_chi} implies \mbox{$\Dd_{k^\zeta} = \Cauchy{\Dd_{k^\zeta+1}}$} and thus that condition~2) is satisfied.

\emph{Condition~3).} From now on, consider \mbox{$\Ed = \Dd_{k^\zeta+1}$}.
The conditions 3a) to 3c) are essentially the necessary and sufficient conditions for the canonical contact form with compatible drift, see \Cref{thm:multiChained:CCFD} and \parencite{Li:MultiChainedWithDrift:2016}.
Indeed, the subsystem $\Sigma_\chi$ to which $\zeta^1_1, \zeta^1_2, \ldots, \zeta^1_m$ act as inputs is of the form \eqref{eq:multiChained:CCFD} with the only difference that its drift may depend on $\xi$.
Given the triangular dependencies of \eqref{eq:multiChained:MCTF_0}, the state variables $\xi$ do not influence the geometric characterization.
First, we compute the derived flag of $\Ed$, which reads
\begin{equation}\label{eq:multiChained:prf0_derived_flag}
	\begin{aligned}
		\Ed^{(1)}         & = \Ed + [\Ed, \Ed] = \Ed + \spnB{ \pad{\chi^{k^\chi-1}_2}, \ldots, \pad{\chi^{k^\chi-1}_m} }, \\[-1ex]
		& \hspace{0.5em} \vdots \\
		\Ed^{(i)}         & = \Ed^{(i-1)} + [\Ed^{(i-1)}, \Ed^{(i-1)}] = \Ed^{(i-1)} + \spnB{ \pad{\chi^{k^\chi-i}_2}, \ldots, \pad{\chi^{k^\chi-i}_m} }, \\[-1ex]
		& \hspace{0.5em} \vdots \\
		\Ed^{(k^\chi-2)}  & = \Ed^{(k^\chi-3)} + [\Ed^{(k^\chi-3)}, \Ed^{(k^\chi-3)}] = \Ed^{(k^\chi-3)} + \spnB{ \pad{\chi^{2}_2}, \ldots, \pad{\chi^{2}_m} }, \\
		\Ed^{(k^\chi-1)}  & = \spnb{ \pad{\zeta}, \pad{\chi} } = \overline{\Ed} .
	\end{aligned}
\end{equation}
Hence, $k^\chi$ is the smallest integer with \mbox{$\Ed^{(k^\chi-1)} = \overline{\Ed}$}.
With \mbox{$\Rkb{\overline{\Ed}} = mk^\zeta + (m-1)k^\chi + 1$}, condition~3a) is satisfied.
Condition~3b) holds as well, since \eqref{eq:multiChained:prf0_derived_flag} yields \mbox{$\Ed^{(k^\chi-2)} \crksub{m-1} \overline{\Ed}$} and the distribution
\begin{equation}\label{eq:multiChained:prf0_L}
	\Ld = \spnB{ \pad{\zeta}, \pad{\chi^{k^\chi}_2}, \ldots, \pad{\chi^{k^\chi}_m}, \ldots, \pad{\chi^{2}_2}, \ldots, \pad{\chi^{2}_m} } \crksub{1} \Ed^{(k^\chi-2)}
\end{equation}
is spanned by coordinate vector fields and therefore involutive.

Next, we show the compatibility conditions of the drift required by 3c). 
Computing the Cauchy characteristic distributions of $\Ed^{(i)}$ for \mbox{$1 \le i \le k^\chi-2$} yields
\begin{equation*}\label{eq:multiChained:prf0_cauchy}
	\begin{aligned}
		\Cauchy{\Ed}                & = \Dd_{k^\zeta}, \\
		\Cauchy{\Ed^{(1)}}          & = \spnB{ \pad{\zeta}, \pad{\chi^{k^\chi}_2}, \ldots, \pad{\chi^{k^\chi}_m} }, \\
		& \hspace{0.5em} \vdots \\
		\Cauchy{\Ed^{(i)}}          & = \spnB{ \pad{\zeta}, \pad{\chi^{k^\chi}_2}, \ldots, \pad{\chi^{k^\chi}_m}, \ldots, \pad{\chi^{k^\chi-i+1}_2}, \ldots, \pad{\chi^{k^\chi-i+1}_m} }, \\[-1ex]
		& \hspace{0.5em} \vdots \\
		\Cauchy{\Ed^{(k^\chi-2)}}   & = \spnB{ \pad{\zeta}, \pad{\chi^{k^\chi}_2}, \ldots, \pad{\chi^{k^\chi}_m}, \ldots, \pad{\chi^{3}_2}, \ldots, \pad{\chi^{3}_m} } .
	\end{aligned}
\end{equation*}
Given that the Lie bracket
\begin{equation*}
	[\pad{\chi^{k^\chi-i+1}_j}, a] = 
	\zeta^1_1\pad{\chi^{k^\chi-i}_j} 
	+ \sum_{l = 2}^{m} \pad{\chi^{k^\chi-i+1}_j}a^{k^\chi-i}_{l}\pad{\chi^{k^\chi-i}_l}
	\Mod \Cauchy{\Ed^{(i)}}
\end{equation*}
for any \mbox{$1 \le i \le k^\chi-2$} and $2 \leq j \leq m$, lies in $\Ed^{(i)}$, condition~\eqref{eq:multiChained:thm0_drift_comp_1} holds.
Consequently, condition~\eqref{eq:multiChained:thm0_drift_comp_2} follows directly from~\eqref{eq:multiChained:prf0_L} and
\begin{equation*}
	[\pad{\chi^{2}_j}, a] = 
	\zeta^1_1\pad{\chi^{1}_j} 
	+ \sum_{l = 2}^{m} \pad{\chi^{2}_j}a^{1}_{l}\pad{\chi^{1}_l} \Mod \Ld, \quad \text{for any } 2 \leq j \leq m.
\end{equation*}

\emph{Condition~4).} In the last step, we set \mbox{$\Fd_0 = \overline{\Ed}$} and compute the sequence \mbox{$\Fd_{i+1} = \Fd_i + [a, \Fd_i]$}, \mbox{$0 \le i \le k^\xi-1$}.
Since $a_\xi$ contributes the only directions that are not yet contained in $\Fd_0$, we obtain the distributions
\begin{equation*}\label{eq:multiChained:prf0_F_sequence}
	\begin{aligned}
		\Fd_{i+1} & = \Fd_i + [a_\xi, \Fd_i] = \Fd_i + \spnB{ \pad{\xi^{k^\xi_1-i}_1}, \ldots, \pad{\xi^{k^\xi_{l-1}-i}_{l-1}}, \pad{\xi^{k^\xi_{l+1}-i}_{l+1}}, \ldots, \pad{\xi^{k^\xi_m-i}_m} },
	\end{aligned}
\end{equation*}
$i=0,\ldots,k^\xi-1$.
Here, all chains having an index $l$ with \mbox{$k^\xi_l \le i$} are omitted, thereby taking arbitrary chain lengths \mbox{$k^\xi_1, \ldots, k^\xi_m$} into account.
The sequence terminates with \mbox{$\Fd_{k^\xi} = \TX$} for \mbox{$k^\xi = \max(k^\xi_1, \ldots, k^\xi_m)$}.
Each $\Fd_i$ is spanned by coordinate vector fields and is therefore involutive, \ie the well-known necessary and sufficient conditions for SFL of $\Sigma_\xi$ are satisfied.
If \mbox{$k^\xi = 0$}, then the subsystem $\Sigma_\xi$ is void, \ie \mbox{$\Fd_0 = \TX$}, and condition~4) is met trivially.
This completes the necessity part.

\newpage
\emph{Sufficiency:} To show sufficiency, we transform a system \eqref{eq:multiChained:ai_sys_m} that satisfies all conditions of \Cref{thm:multiChained:TFCCS+IC_0} into MCTF$_0$ step by step, using state and input transformations only.

\emph{Step~1: Splitting off $\Sigma_\zeta$.}
Consider a system of the form \eqref{eq:multiChained:ai_sys_m} for which the conditions of \Cref{thm:multiChained:TFCCS+IC_0} are met.
With condition~1), we obtain the sequence of involutive distributions \mbox{$\Dd_1 \crksub{m} \cdots \crksub{m} \Dd_{k^\zeta}$}.
Straightening out these involutive distributions simultaneously yields
\begin{equation}\label{eq:multiChained:prf0_suff_straight_zeta}
	\begin{aligned}
		\Dd_1			& = \spnb{ \pad{\tilde{\zeta}^{k^\zeta}} } , \\
		\Dd_2 			& = \spnb{ \pad{\tilde{\zeta}^{k^\zeta}}, \pad{\tilde{\zeta}^{k^\zeta-1}} }\, , \\
		& \hspace{0.5em} \vdots \\
		\Dd_{k^\zeta-1} & = \spnb{ \pad{\tilde{\zeta}^{k^\zeta}}, \ldots, \pad{\tilde{\zeta}^{2}} }\, , \\
		\Dd_{k^\zeta} 	& = \spnb{ \pad{\tilde{\zeta}} } \, ,
	\end{aligned}
\end{equation}
where \mbox{$\spnb{\pad{\tilde{\zeta}}} = \spnb{\pad{\tilde{\zeta}^{k^\zeta}}, \ldots, \pad{\tilde{\zeta}^{1}}}$} with \mbox{$\spnb{\pad{\tilde{\zeta}^{i}}} = \spnb{\pad{\tilde{\zeta}^{i}_1}, \ldots, \pad{\tilde{\zeta}^{i}_m}}$} for any \mbox{$1 \le i \le k^\zeta$}.
Throughout the sufficiency parts, tildes mark intermediate coordinates introduced by state transformations.
In these coordinates, the given system of the form \eqref{eq:multiChained:ai_sys_m} decomposes into	
\begin{equation}\label{eq:multiChained:prf0_suff_sys_z}
	\begin{aligned}
		\Sigma_z: \hspace{9pt}      & \zdot = f_z(z, \tilde{\zeta}^1_1, \ldots, \tilde{\zeta}^1_m) \, , \\
		\Sigma_\zeta: \hspace{9pt}  & \dot{\tilde{\zeta}} = f_{\tilde \zeta}(z, \tilde \zeta, u) \, ,
	\end{aligned}
\end{equation}
where $\Sigma_\zeta$ has a triangular structure. The top state variables of $\Sigma_\zeta$ given by  \mbox{$\tilde{\zeta}^1=(\tilde{\zeta}^1_1, \ldots, \tilde{\zeta}^1_m)$} then act as inputs for $\Sigma_z$.
Consequently, condition~2), \ie \mbox{$\Dd_{k^\zeta} = \Cauchy{\Dd_{k^\zeta+1}}$}, implies
\begin{equation*}
	\spnb{ \pad{\tilde{\zeta}^1} } \subset \cauchy\Bigl( \spnb{ \pad{\tilde{\zeta}^1}, [\pad{\tilde{\zeta}^1_1}, f_z], \ldots, [\pad{\tilde{\zeta}^1_m}, f_z] } \Bigr) .
\end{equation*}
According to \Cref{lem:foundations:control_affine}, there exists a state transformation
	\begin{equation*}
	\hat\zeta^1 = (\hat\zeta^1_1, \ldots, \hat\zeta^1_m) = \Phi_{\hat\zeta^1}(z,\tilde{\zeta}^1)
\end{equation*}
such that $\hat\zeta^1$ appear as control-affine inputs in $\Sigma_z$ of \eqref{eq:multiChained:prf0_suff_sys_z}.
For notational convenience, we relabel $\hat\zeta^1$ back to $\tilde \zeta^1$ and obtain
\begin{equation}\label{eq:multiChained:prf0_suff_sys_ai_z}
	\Sigma_z: \; \; \zdot = a_z(z) + b_{z,1}(z)\tilde\zeta^1_1 + \cdots + b_{z,m}(z)\tilde\zeta^1_m .
\end{equation}

\emph{Step~2: Decomposing $\Sigma_z$ into $\Sigma_\chi$ and $\Sigma_\xi$.}
Next, we define the distribution spanned by the input vector fields of \eqref{eq:multiChained:prf0_suff_sys_ai_z}, \ie $\Ed_z = \spnb{b_{z,1},\ldots,b_{z,m}}$.
Since $\Dd_{k^\zeta} = \spnb{\pad{\tilde{\zeta}}}$ holds in the coordinates of Step~1, the distribution $\Ed = \Dd_{k^\zeta} + \Ed_z$ coincides with $\Dd_{k^\zeta+1}$.
By assumption, $\Ed$ fulfills condition~3) of \Cref{thm:multiChained:TFCCS+IC_0}.
Accordingly, $\Ed_z$ satisfies
\begin{enumerate}[label=\alph*)]
	\item \mbox{$\Rkb{\overline{\Ed}_z} = (m-1)k^\chi + 1$}.
	\item $\Rkb{\Ed_z^{(k^\chi-2)}} = \Rkb{\overline{\Ed}_z} - (m-1)$ and there exists an involutive subdistribution $\Ld_z \crksub{1} \Ed_z^{(k^\chi-2)}$.
	\item The drift $a_z$ satisfies the compatibility conditions \mbox{$[a_z, \Cauchy{\Ed_z^{(i)}}] \subset \Ed_z^{(i)}$} for all \mbox{$1 \leq i \leq k^\chi-2$}, and \mbox{$[a_z, \Ld_z] \subset \overline{\Ed}_z$}.
\end{enumerate}
Following \textcite{Respondek:CanonicalContactSystems:2002}, it can be derived that the geometry of the subsystem described by $\Ed_z$ is given by the following diagram:
\begin{equation*}
	\arraycolsep=0.5pt
	\begin{array}{ccccccccc}
		\Ed_z & \crksub{m-1} & \cdots & \crksub{m-1} & \Ed_z^{(k^\chi-3)} & \crksub{m-1} & \Ed_z^{(k^\chi-2)} & \crksub{m-1} & \Ed_z^{(k^\chi-1)} = \overline{\Ed}_z \\[-0.2em]
		\rotsubset & & & & \rotsubset & & \rotsubset & & \\[0.9em]
		\Cauchy{\Ed_z^{(1)}} & \crksub{m-1} & \cdots & \crksub{m-1} & \Cauchy{\Ed_z^{(k^\chi-2)}} & \crksub{m-1} & \Ld_z .
	\end{array}
\end{equation*}
Since condition~4) of \Cref{thm:multiChained:TFCCS+IC_0} implies that all distributions $\Fd_{z,i+1} = \Fd_{z,i} + [a_z,\Fd_{z,i}]$, $\Fd_{z,0}=\overline{\Ed}_z$, \mbox{$i=0,\ldots,k^\xi-1$}, are involutive, we obtain the distribution sequence
\begin{equation*}
	\Cauchy{\Ed_z^{(1)}} \crksub{m-1} \cdots \crksub{m-1} \Cauchy{\Ed_z^{(k^\chi-2)}} \crksub{m-1} \Ld_z \hspace{-2pt} \crksub{m} \hspace{-2pt} \Fd_{z,0} \subset \cdots \subset \Fd_{z,k^\xi} 
\end{equation*}
that consists solely of involutive distributions.
Straightening out these distributions simultaneously yields
\begin{equation}\label{eq:multiChained:prf0_suff_straight_chi}
	\begin{aligned}
		\Cauchy{\Ed_z^{(1)}}        	& = \spnb{ \pad{\tilde{\chi}^{k^\chi}} }, \\[-1ex]
		& \hspace{0.5em} \vdots \\[-1ex]
		\Cauchy{\Ed_z^{(k^\chi-2)}} 	& = \spnb{ \pad{\tilde{\chi}^{k^\chi}}, \ldots, \pad{\tilde{\chi}^{3}} }, \\
		\Ld_z                       	& = \spnb{ \pad{\tilde{\chi}^{k^\chi}}, \ldots, \pad{\tilde{\chi}^{2}} }, \\
		\overline{\Ed}_z = \Fd_{z,0} 	& = \spnb{ \pad{\tilde{\chi}} }, \\[-1ex]
		& \hspace{0.5em} \vdots \\[-1ex]
		\Fd_{z,k^\xi} 					& = \spnb{ \pad{\tilde{\chi}}, \pad{\tilde{\xi}} } ,
	\end{aligned}
\end{equation}
where \mbox{$\spnb{\pad{\tilde{\chi}}} = \spnb{\pad{\tilde{\chi}^{k^\chi}}, \ldots, \pad{\tilde{\chi}^{1}}}$} with \mbox{$\spnb{\pad{\tilde{\chi}^{i}}} = \spnb{\pad{\tilde{\chi}^{i}_2}, \ldots, \pad{\tilde{\chi}^{i}_m}}$} for \mbox{$2 \le i \le k^\chi$}, and \mbox{$\spnb{\pad{\tilde{\chi}^{1}}} = \spnb{\pad{\tilde{\chi}^{1}_1}, \ldots, \pad{\tilde{\chi}^{1}_m}}$}.

\noindent Using the adapted coordinates of \eqref{eq:multiChained:prf0_suff_straight_chi} and given that \mbox{$[a_z, \Ld_z] \subset \overline{\Ed}_z$}, system \eqref{eq:multiChained:prf0_suff_sys_z} decomposes into the subsystems
\begin{equation}\label{eq:multiChained:prf0_suff_sys_step2}
	\begin{aligned}
		\Sigma_\xi \hspace{1pt}: & \hspace{4pt} \dot{\tilde{\xi}} = a_{\tilde \xi}( \tilde{\xi}, \tilde{\chi}^1_1, \ldots, \tilde{\chi}^1_m ) , \\
		\Sigma_\chi: & \; \dot{\tilde{\chi}} = a_{\tilde \chi}( \tilde{\xi}, \tilde{\chi}) + b_{\tilde \chi,1}( \tilde{\xi}, \tilde{\chi})\tilde\zeta^1_1 + \cdots + b_{\tilde \chi,m}( \tilde{\xi}, \tilde{\chi})\tilde\zeta^1_{m} , \\
		\Sigma_\zeta: & \hspace{4pt} \dot{\tilde{\zeta}} = f_{\tilde \zeta}(\tilde \xi, \tilde \chi, \tilde \zeta, u) .
	\end{aligned}
\end{equation}

\emph{Step~3: Transforming $\Sigma_\xi$ to Brunovsk\'y normal form.}
Given the involutive sequence $\Fd_{z,i+1}=\Fd_{z,i}+[a_z,\Fd_{z,i}]$, $\Fd_{z,0}=\overline{\Ed}_z$, \mbox{$i=0,\ldots,k^\xi-1$}, we know from static feedback linearizability that $\Sigma_\xi$ can be transformed into the Brunovsk\'y normal form of \eqref{eq:multiChained:MCTF} with the inputs $(\chi^1_1,\ldots, \chi^1_m)$ by means of state transformations of the form
\begin{equation*}
	\bigl( \xi, (\chi^1_1, \ldots, \chi^1_m) \bigr)
	= \bigl( \Phi_{\xi}(\tilde{\xi}), \Phi_{\chi^1}(\tilde{\xi}, \tilde{\chi}^1_1, \ldots, \tilde{\chi}^1_m) \bigr) ,
\end{equation*}
preserving \eqref{eq:multiChained:prf0_suff_straight_chi} as well as the triangular structure of \eqref{eq:multiChained:prf0_suff_sys_step2}.
If \mbox{$k^\xi_j = 0$} for all $j$, no $\xi$-variables are present and this step is void.

\emph{Step~4: Transforming $\Sigma_\chi$ to the contact form.}
Due to the triangular structure, the top $\chi$-variables are no longer altered by the transformation of Step~3 and the $\xi$-variables play no role in the transformation of the subsystem $\Sigma_\chi$.
The subsystem $\Sigma_\chi$ is control-affine and meets all conditions for a transformation into the canonical contact form with compatible drift, see \Cref{thm:multiChained:CCFD} and the work of \textcite{Li:MultiChainedWithDrift:2016}.
Moreover, the input vector fields act in the $\chi$-directions only.

\emph{Step~5: Transforming $\Sigma_\zeta$ to Brunovsk\'y normal form.}
Straightening out the distributions \eqref{eq:multiChained:prf0_suff_straight_zeta} in Step~1 transforms the subsystem $\Sigma_\zeta$ into a triangular form, which is preserved up to this point.
Hence, similar to the standard static feedback linearization problem, $\Sigma_\zeta$ can be transformed into $m$ integrator chains, each of length $k^\zeta$.
The resulting system is then of the form~\eqref{eq:multiChained:MCTF_0}, thereby completing the sufficiency part of the proof of \Cref{thm:multiChained:TFCCS+IC_0}.

\subsection{Proof of \Cref{thm:multiChained:TFCCS+IC_1}}
\label{sec:multiChained:proof_MCTF_1}

\emph{Necessity:} It suffices to verify that a system of the form~\eqref{eq:multiChained:MCTF_1} meets all conditions of \Cref{thm:multiChained:TFCCS+IC_1}.
Throughout proving necessity, we use $a$ and $b_1, \ldots, b_m$ to denote the drift and the input vector fields of \eqref{eq:multiChained:ai_sys_m} expressed in the coordinates $(\xi, \chi, \zeta)$ of~\eqref{eq:multiChained:MCTF_1}.
In contrast to~\eqref{eq:multiChained:MCTF_0}, the first integrator chain of $\Sigma_\zeta$ is of length $k^\zeta-1$, whereas the remaining chains are of length $k^\zeta$.
Accordingly, the input vector fields are given by
\begin{equation*}\label{eq:multiChained:prf1_input_vf}
	b_1 = \pad{\zeta^{k^\zeta-1}_1}, \quad b_2 = \pad{\zeta^{k^\zeta}_2}, \quad \ldots \quad , b_m = \pad{\zeta^{k^\zeta}_m},
\end{equation*}
and the drift vector field is of the form
\begin{equation}\label{eq:multiChained:prf1_drift}
	a = a_\xi + b_{\chi,1}\zeta^1_1 + b_{\chi,2}\zeta^1_2 + \cdots + b_{\chi,m}\zeta^1_m + a_\chi + a_\zeta,
\end{equation}
\ie the sum of the vector fields
\begin{subequations}\label{eq:multiChained:prf1_drift_parts}
	\begin{alignat}{1}
		a_\xi       & = \sum_{j=1}^{m} \Big( \xi^2_j\pad{\xi^1_j} + \cdots + \xi^{k^\xi_j}_j\pad{\xi^{k^\xi_j-1}_j} + \chi^1_j\pad{\xi^{k^\xi_j}_j} \Big), \label{eq:multiChained:prf1_a_xi} \\
		b_{\chi,1}  & = \pad{\chi^1_1} + \sum_{j=2}^{m} \Big( \chi^2_j\pad{\chi^1_j} + \cdots + \chi^{k^\chi}_j\pad{\chi^{k^\chi-1}_j} + b^{k^\chi}_{j,1}\pad{\chi^{k^\chi}_j} \Big), \label{eq:multiChained:prf1_b_chi_1} \\
		b_{\chi,j}  & = \pad{\chi^{k^\chi}_j}, \quad j=2,\ldots,m, \label{eq:multiChained:prf1_b_chi_j} \\
		a_\chi      & = \sum_{j=2}^{m} \Big( a^1_j\pad{\chi^1_j} + \cdots + a^{k^\chi-1}_j\pad{\chi^{k^\chi-1}_j} \Big), \label{eq:multiChained:prf1_a_chi} \\
		a_\zeta     & = \zeta^2_1\pad{\zeta^1_1} + \cdots + \zeta^{k^\zeta-1}_1\pad{\zeta^{k^\zeta-2}_1}
		+ \sum_{j=2}^{m} \Big( \zeta^2_j\pad{\zeta^1_j} + \cdots + \zeta^{k^\zeta}_j\pad{\zeta^{k^\zeta-1}_j} \Big). \label{eq:multiChained:prf1_a_zeta}
	\end{alignat}
\end{subequations}
Note that the only structural difference between~\eqref{eq:multiChained:prf1_drift_parts} and~\eqref{eq:multiChained:prf0_drift_parts} is the term $b^{k^\chi}_{j,1}\pad{\chi^{k^\chi}_j}$ in~\eqref{eq:multiChained:prf1_b_chi_1}. 
As in the necessity proof of \Cref{sec:multiChained:proof_MCTF_0}, we use $\pad{\zeta}$, $\pad{\chi}$, and $\pad{\xi}$ to denote the coordinate vector fields of $\Sigma_\zeta$, $\Sigma_\chi$, and $\Sigma_\xi$, respectively.

\emph{Preliminary step: Computing the sequence \eqref{eq:multiChained:thm_TFCCS+IC_0_1_sequence}.}
The vector fields $a_\xi$, $b_{\chi,1}\zeta^1_1$, \ldots, $b_{\chi,m}\zeta^1_m$, and $a_\chi$ of the drift \eqref{eq:multiChained:prf1_drift} are independent of \mbox{$\zeta^{k^\zeta-1}_1, \ldots, \zeta^{2}_1$} and \mbox{$\zeta^{k^\zeta}_j, \ldots, \zeta^2_j$}, \mbox{$j=2,\ldots,m$}.
Hence, only Lie brackets of $a_\zeta$ with generators of the distributions within the sequence~\eqref{eq:multiChained:thm_TFCCS+IC_0_1_sequence} create new directions.
In the coordinates of~\eqref{eq:multiChained:MCTF_1}, the sequence~\eqref{eq:multiChained:thm_TFCCS+IC_0_1_sequence} is given by
\begin{equation}\label{eq:multiChained:prf1_D_sequence}
	\begin{aligned}
		\Dd_1           & = \spnB{ \pad{\zeta^{k^\zeta-1}_1}, \pad{\zeta^{k^\zeta}_2}, \ldots, \pad{\zeta^{k^\zeta}_m} }, \\
		\Dd_2           & = \Dd_1 + [a, \Dd_1] = \Dd_1 + \spnB{ \pad{\zeta^{k^\zeta-2}_1}, \pad{\zeta^{k^\zeta-1}_2}, \ldots, \pad{\zeta^{k^\zeta-1}_m} }, \\[-1ex]
		& \hspace{0.5em} \vdots \\
		\Dd_{i+1}       & = \Dd_i + [a, \Dd_i] = \Dd_i + \spnB{ \pad{\zeta^{k^\zeta-i-1}_1}, \pad{\zeta^{k^\zeta-i}_2}, \ldots, \pad{\zeta^{k^\zeta-i}_m} }, \\[-1ex]
		& \hspace{0.5em} \vdots \\
		\Dd_{k^\zeta}   & = \Dd_{k^\zeta-1} + [a, \Dd_{k^\zeta-1}] = \Dd_{k^\zeta-1} + \spnB{ b_{\chi,1}, \pad{\zeta^{1}_2}, \ldots, \pad{\zeta^{1}_m} } = \spnb{ \pad{\zeta}, b_{\chi,1} }, \\
		\Dd_{k^\zeta+1} & = \Dd_{k^\zeta} + [a, \Dd_{k^\zeta}] = \spnB{ \pad{\zeta}, b_{\chi,1}, [a,b_{\chi,1}], b_{\chi,2}, \ldots, b_{\chi,m} } .
	\end{aligned}
\end{equation}
The coordinate vector fields $\pad{\zeta^{k^\zeta-1}_1}, \ldots, \pad{\zeta^{1}_1}$ associated with the first integrator chain of $\Sigma_{\zeta}$, which is shorter by one, are already contained in $\Dd_{k^\zeta-1}$.
Hence, contrary to~\eqref{eq:multiChained:MCTF_0}, $[\pad{\zeta^1_1},a]=b_{\chi,1}$ enters $\Dd_{k^\zeta}$ instead of a further coordinate vector field. 
The distributions $\Dd_1, \ldots, \Dd_{k^\zeta-1}, \Dd_{k^\zeta}$ are all involutive, because $\Dd_1, \ldots, \Dd_{k^\zeta-1}$ are spanned by coordinate vector fields and $\Dd_{k^\zeta}$ is spanned by $\pad{\zeta}$ and the vector field $b_{\chi,1}$ that is independent of the $\zeta$-coordinates.
We proceed by showing that $k^\zeta$ is indeed the smallest integer corresponding to a non-involutive distribution $\Dd_{k^\zeta+1}$.
In order to express $\Dd_{k^\zeta+1}$ in the coordinates of~\eqref{eq:multiChained:MCTF_1}, we compute the Lie bracket of $b_{\chi,1}$ with the drift, which is given by
\begin{equation}
	\label{eq:multiChained:prf1_bracket_a_b_chi_1}
	[a, b_{\chi,1}] = [a_\xi, b_{\chi,1}] + [\zeta^1_2 b_{\chi,2}, b_{\chi,1}] + \cdots + [\zeta^1_m b_{\chi,m}, b_{\chi,1}] + [a_\chi, b_{\chi,1}]
\end{equation}
since $b_{\chi,1}$ is independent of the $\zeta$-coordinates.
With
\begin{equation*}\label{eq:multiChained:prf1_bracket_scaled}
	[\zeta^1_j b_{\chi,j}, b_{\chi,1}]
	= \zeta^1_j \Big( \pad{\chi^{k^\chi-1}_j} + \sum_{l=2}^{m} \big( \pad{\chi^{k^\chi}_j} b^{k^\chi}_{l,1} \big) \pad{\chi^{k^\chi}_l} \Big)
	= \zeta^1_j \pad{\chi^{k^\chi-1}_j} \Mod \spnb{ b_{\chi,2}, \ldots, b_{\chi,m} },
\end{equation*}
for any $2 \leq j \leq m$, it follows that~\eqref{eq:multiChained:prf1_bracket_a_b_chi_1} can be expressed as
\begin{equation*}\label{eq:multiChained:prf1_bracket_a}
	[a, b_{\chi,1}] = [a_\xi, b_{\chi,1}] + \sum_{j=2}^{m} \zeta^1_j \pad{\chi^{k^\chi-1}_j} + [a_\chi, b_{\chi,1}] \Mod \spnb{ b_{\chi,2}, \ldots, b_{\chi,m} } ,
\end{equation*}
where, in general, $[ a_\xi, b_{\chi,1}] \in \spnb{\pad{\xi}}$ and $[a_\chi, b_{\chi,1}] \in \spnb{\pad{\chi}}$.
The non-involutivity of $\Dd_{k^\zeta+1}$ can now easily be shown by using the relations
\begin{equation*}\label{eq:multiChained:prf1_bracket_b_chi}
	[b_{\chi,j}, b_{\chi,1}] = \pad{\chi^{k^\chi-1}_j} \Mod \spnb{ b_{\chi,2}, \ldots, b_{\chi,m} } \quad \text{for any} \quad 2 \leq j \leq m .
\end{equation*}
The only possibility to ensure $[b_{\chi,j}, b_{\chi,1}] \in \Dd_{k^\zeta+1}$ is given by a linear combination of the form \mbox{$\alpha^1 b_{\chi,1} + \alpha^2 [a,b_{\chi,1}]$}.
However, the components $\pad{\chi^1_1}$ and $\sum_{j=2}^{m} \zeta^1_j \pad{\chi^{k^\chi-1}_j}$ of the respective vector fields $b_{\chi,1}$ and $[a,b_{\chi,1}]$ directly imply
\begin{equation}
	\label{eq:multiChained:prf1_bracket_b_chi_not_in}
	[b_{\chi,j}, b_{\chi,1}] \not\in \Dd_{k^\zeta+1} \quad \text{for any} \quad 2 \leq j \leq m ,
\end{equation}
and thus non-involutivity of $\Dd_{k^\zeta+1}$.

We proceed by verifying each condition of \Cref{thm:multiChained:TFCCS+IC_1} separately.

\emph{Condition~1).} In each step of computing the sequence~\eqref{eq:multiChained:prf1_D_sequence}, the Lie brackets of the drift $a$ with the generators of $\Dd_i$ add exactly $m$ directions that are linearly independent modulo $\Dd_i$.
For the last step, this follows from the fact that $[a,b_{\chi,1}]$ together with $b_{\chi,2}, \ldots, b_{\chi,m}$ are linearly independent modulo $\Dd_{k^\zeta}$.
Accordingly, we obtain $\Dd_1 \crksub{m} \Dd_2 \crksub{m} \cdots \crksub{m} \Dd_{k^\zeta} \crksub{m} \Dd_{k^\zeta+1}$, and thus \mbox{$\Rkb{\Dd_i} = mi$} for all \mbox{$1 \le i \le k^\zeta+1$}.

\emph{Condition~2).} In contrast to~\eqref{eq:multiChained:MCTF_0}, we have to show that the inclusion $[\Dd_{k^\zeta}, \Dd_{k^\zeta+1}] \subset \Dd_{k^\zeta+1}$ is violated, \ie that $\Dd_{k^\zeta} \neq \Cauchy{\Dd_{k^\zeta+1}}$.
Since $b_{\chi,1} \in \Dd_{k^\zeta}$ and $b_{\chi,j} \in \Dd_{k^\zeta+1}$, the relation~\eqref{eq:multiChained:prf1_bracket_b_chi_not_in} implies $b_{\chi,1} \not\in \Cauchy{\Dd_{k^\zeta+1}}$ and thus that $\Dd_{k^\zeta} \neq \Cauchy{\Dd_{k^\zeta+1}}$.

\emph{Condition~3).} To show that condition 3) is satisfied for any system of the form~\eqref{eq:multiChained:MCTF_1}, we construct $m-1$ vector fields $c_j \in \Dd_{k^\zeta}$, $c_j \not\in \Dd_{k^\zeta-1}$, $j=2,\ldots,m$, such that the distribution $\Ed = \Dd_{k^\zeta} + \spnb{[a,c_2], \ldots, [a,c_m]}$ satisfies $\Cauchy{\Ed} = \Dd_{k^\zeta-1} + \spnb{c_2, \ldots, c_m}$.
To this end, we consider the distributions $\Dd_{k^\zeta-1} \crksub{m} \Dd_{k^\zeta}$ and choose
\begin{equation*}\label{eq:multiChained:prf1_c_j}
	c_j = \pad{\zeta^{1}_j}, \quad j = 2,\ldots,m,
\end{equation*}
which yields $\Dd_{k^\zeta-1} + \spnb{c_2, \ldots, c_m} = \spnb{\pad{\zeta}}$.
With
\begin{equation*}
	[a, \pad{\zeta^1_j}] = -[\pad{\zeta^1_j}, a] = -b_{\chi,j} = -\pad{\chi^{k^\chi}_j}, \quad j=2,\ldots,m,
\end{equation*}
we obtain
\begin{equation}\label{eq:multiChained:prf1_E}
	\Ed = \Dd_{k^\zeta} + \spnb{[a,c_2], \ldots, [a,c_m]}
	= \spnB{ \pad{\zeta}, b_{\chi,1}, \pad{\chi^{k^\chi}_2}, \ldots, \pad{\chi^{k^\chi}_m} } .
\end{equation}
The vector fields $b_{\chi,1}, b_{\chi,2}, \ldots, b_{\chi,m}$ are independent of the $\zeta$-coordinates, which yields \mbox{$\spnb{\pad{\zeta}} \subset \Cauchy{\Ed}$}.
Conversely, the relation~\eqref{eq:multiChained:prf1_bracket_b_chi_not_in} implies that neither $b_{\chi,1}$ nor $b_{\chi,j}$, $j=2,\ldots,m$, belong to $\Cauchy{\Ed}$.
Consequently, $\Cauchy{\Ed} = \spnb{\pad{\zeta}} = \Dd_{k^\zeta-1} + \spnb{c_2, \ldots, c_m}$, thereby satisfying condition 3).

\emph{Conditions~4) and~5).}
The necessity of conditions~4) and~5) can be carried out analogously to the necessity part of \Cref{thm:multiChained:TFCCS+IC_0}, with \eqref{eq:multiChained:prf1_E} taking the role of $\Dd_{k^\zeta+1}$.
The only quantitative difference is the rank of $\overline{\Ed}$. 
Since the first integrator chain of $\Sigma_\zeta$ is of length $k^\zeta-1$, we obtain $\Rkb{\overline{\Ed}} = mk^\zeta + (m-1)k^\chi$.
This completes the necessity part of proving \Cref{thm:multiChained:TFCCS+IC_1}.

\emph{Sufficiency:} To prove sufficiency, we transform a system of the form~\eqref{eq:multiChained:ai_sys_m} satisfying \Cref{thm:multiChained:TFCCS+IC_1} into~\eqref{eq:multiChained:MCTF_1} using only state and static input transformations.

\emph{Step~1: Splitting off $\Sigma_\zeta$.}
The goal of this step is to split off $\Sigma_\zeta$ such that $m$ state variables of $\Sigma_\zeta$ appear as control-affine inputs in the subsystem above denoted by $\Sigma_z$.
By assumption, condition~1) holds.
Unlike the case of~\eqref{eq:multiChained:MCTF_0}, condition~2) of \Cref{thm:multiChained:TFCCS+IC_1} states $\Cauchy{\Dd_{k^\zeta+1}} \neq \Dd_{k^\zeta}$.
Therefore, proceeding as in Step~1 of the sufficiency part of \Cref{sec:multiChained:proof_MCTF_0} does not yield a control-affine subsystem $\Sigma_z$.
Consequently, we straighten out the truncated sequence $\Dd_1 \crksub{m} \cdots \crksub{m} \Dd_{k^\zeta-1}$ and obtain
\begin{equation*}\label{eq:multiChained:prf1_suff_straight_zeta}
	\Dd_1 = \spnb{ \pad{\tilde{\zeta}^{k^\zeta}} }, \quad \ldots, \quad
	\Dd_{k^\zeta-1} = \spnB{ \pad{\tilde{\zeta}^{k^\zeta}}, \ldots, \pad{\tilde{\zeta}^{2}} },
\end{equation*}
where \mbox{$\spnb{\pad{\tilde{\zeta}^i}} = \spnb{\pad{\tilde{\zeta}^i_1}, \ldots, \pad{\tilde{\zeta}^i_m}}$} for \mbox{$2 \le i \le k^\zeta$}.

Arguing analogously to the sufficiency part of \Cref{thm:multiChained:TFCCS+IC_0} and leveraging that $\spnb{\pad{\tilde{\zeta}^2}} \subset \Cauchy{\Dd_{k^\zeta}}$, we obtain
\begin{equation*}\label{eq:multiChained:prf1_suff_sys_z1}
	\begin{aligned}
		\zdot_1               & = a_{z_1}(z_1) + b_{z_1,1}(z_1)\tilde{\zeta}^2_1 + \cdots + b_{z_1,m}(z_1)\tilde{\zeta}^2_m, \\
		\dot{\tilde{\zeta}}_2 & = f_{\tilde \zeta_2}(z_1, \tilde{\zeta}_2, u),
	\end{aligned}
\end{equation*}
where $\tilde \zeta_2=(\tilde \zeta^{k^\zeta}, \ldots, \tilde \zeta^{2})$ with $\tilde \zeta^{i}=(\tilde{\zeta}^{i}_{1},\ldots,\tilde{\zeta}^{i}_{m})$ for any $2 \le i \le k^\zeta$.
Given condition~1), the distribution $\Dd_{z_1,1} = \spnb{b_{z_1,1}, \ldots, b_{z_1,m}}$ is involutive.
Next, we define $\Dd_{z_1,2} = \Dd_{z_1,1} + [a_{z_1}, \Dd_{z_1,1}]$, which is by assumption non-involutive with $\Cauchy{\Dd_{z_1,2}} \neq \Dd_{z_1,1}$, see condition~2) of \Cref{thm:multiChained:TFCCS+IC_1}.
Since condition~3) of \Cref{thm:multiChained:TFCCS+IC_1} holds by assumption and given that \mbox{$\Dd_{k^\zeta} = \Dd_{z_1,1}+\Dd_{k^\zeta-1}$} and \mbox{$\Dd_{k^\zeta+1} = \Dd_{z_1,2}+\Dd_{k^\zeta-1}$}, it follows that there exist $m-1$ linearly independent vector fields
\begin{equation}\label{eq:multiChained:prf1_suff_c_j}
	c_j = \sum_{k=1}^{m} \alpha^k_jb_{z_1,k}, \quad j=2,\ldots,m,
\end{equation}
such that $\Ed_{z_1} = \Dd_{z_1,1} + \spnb{[a_{z_1},c_2], \ldots, [a_{z_1},c_{m}]}$ satisfies $\Cauchy{\Ed_{z_1}}=\spnb{c_2,\ldots,c_{m}}$.
Verifiable necessary conditions on the coefficient functions $\alpha^k_j$ of~\eqref{eq:multiChained:prf1_suff_c_j} are provided by \Cref{prop:multiChained:TFCCS_1}, applied to \mbox{$\Dd_{k^\zeta-1} \crksub{m} \Dd_{k^\zeta} \crksub{m} \Dd_{k^\zeta+1}$}.
Then, we apply a state transformation $\hat\zeta^2=\Phi_{\hat\zeta^2}(z_1,\tilde \zeta^2)$ and relabel $\hat\zeta^2$ back to $\tilde \zeta^2$ such that
\begin{equation}\label{eq:multiChained:prf1_suff_sys_c_j}
	\zdot_1 = a_{z_1}(z_1) + \tilde b_{z_1,1}(z_1)\tilde {\zeta}^2_1 + c_2(z_1)\tilde\zeta^2_2 + \cdots + c_m(z_1)\tilde\zeta^2_m .
\end{equation}

Straightening out the vector fields $c_2,\ldots,c_m$ yields $\Dd_{z_1,1} = \spnb{\tilde b_{z_1,1},\pad{\tilde{\zeta}^1}}$ with $\tilde{\zeta}^1=(\tilde \zeta^1_2, \ldots, \tilde \zeta^1_m)$.
Note that in contrast to the blocks $\tilde\zeta^{i}$, $2 \le i \le k^\zeta$, the block $\tilde\zeta^1$ consists of $m-1$ state variables only.
Consequently, we have split off $m-1$ states $(\tilde{\zeta}^1_2,\ldots,\tilde{\zeta}^1_m)$ from \eqref{eq:multiChained:prf1_suff_sys_c_j}.
Without loss of generality, we assume that $\tilde b_{z_1,1}$ is associated with the input $\tilde\zeta^2_1$.
After these transformations, the complete system is of the form
\begin{equation}\label{eq:multiChained:prf1_suff_sys_z}
	\begin{aligned}
		\Sigma_z: \hspace{9pt}     & \zdot = a_z(z,\tilde \zeta^1) + b_{z,1}(z,\tilde \zeta^1)\tilde \zeta^2_1 = f_z(z, \tilde \zeta^1, \tilde \zeta^2_1), \\
		\Sigma_\zeta: \hspace{9pt} & \dot{\tilde{\zeta}} = f_{\tilde \zeta}(z, \tilde \zeta, u),
	\end{aligned}
\end{equation}
with $\Sigma_\zeta$ in triangular form.
Its top state variables \mbox{$(\tilde{\zeta}^1, \tilde{\zeta}^2_1)$} act as inputs to $\Sigma_z$.
Based on
\begin{equation*}
	\spnb{ \pad{\tilde \zeta ^1} } = \Cauchy{\Ed_{z_1}}
	= \cauchy\Bigl( \spnb{ \pad{\tilde \zeta^1}, b_{z,1}, [\pad{\tilde\zeta^1}, a_z] } \Bigr)
\end{equation*}
it can be shown by means of \Cref{lem:foundations:control_affine} that $\Sigma_z$ can be completely brought into an affine input form.
In particular, this is possible by a transformation of the form
\begin{equation*}
	(\hat\zeta^1,\hat\zeta_1^2)=\bigl(\Phi_{\hat\zeta^1}(z,\tilde\zeta^1),\Phi_{\hat\zeta^2_1}(z,\tilde\zeta^1,\tilde\zeta_1^2)\bigr),
\end{equation*}
which by construction preserves the triangular structure of $\Sigma_\zeta$ established so far.
Consequently, $\Sigma_z$ allows the control-affine representation
\begin{equation}\label{eq:multiChained:prf1_suff_sys_ai_z}
	\zdot = a_z(z) + b_{z,1}(z)\tilde\zeta^2_1 + b_{z,2}(z)\tilde{\zeta}^1_2 + \cdots + b_{z,m}(z)\tilde{\zeta}^1_m,
\end{equation}
where, for consistency, we returned to the $(z,\tilde \zeta)$-notation used in \eqref{eq:multiChained:prf1_suff_sys_z}.
By defining the input distribution $\Ed_z =\spnb{ b_{z,1},\ldots, b_{z,m}}$, we return to the starting point from Step~2 of the sufficiency part in \Cref{sec:multiChained:proof_MCTF_0}.
Thus, for the remaining subsystem \eqref{eq:multiChained:prf1_suff_sys_ai_z}, the case of~\eqref{eq:multiChained:MCTF_1} with $s=1$ reduces to the case of~\eqref{eq:multiChained:MCTF_0} with $s=0$.
The rest of the proof is analogous to Steps~2 to~5 of the proof of \Cref{thm:multiChained:TFCCS+IC_0}, with a minor difference at the end of Step~4.
Here, the lowest state equations corresponding to $\chi^{k^\chi}_j$, $j=2,\ldots,m$, cannot generally be normalized to $\dot{\chi}^{k^\chi}_j=\zeta^1_j$, $j=2,\ldots,m$, since $\zeta^1_1$ has a relative degree of $k^\zeta-1$, which in turn would not comply with the triangular form \eqref{eq:multiChained:MCTF_1}.
This completes the sufficiency part of proving \Cref{thm:multiChained:TFCCS+IC_1}.

\subsection{Proof of \Cref{prop:multiChained:TFCCS_1}}
\label{sec:multiChained:prfTFCCS1}

First, we establish a technical result to support the proof of \Cref{prop:multiChained:TFCCS_1} \parencite[see also][Lemma A.4]{Gstottner:PhDThesis:2023}.

\begin{lemma}
	\label{lem:multiChained:D0_D1_D2}
	Given a sequence of distributions $\Dd_0 \subset \Dd_1 \subset \Dd_2$, where $\Dd_1$ is involutive, and a vector field $f$ such that $[f,\Dd_0] \subset \Dd_1$ and $\Dd_2 = \Dd_1 + [f,\Dd_1]$, then \begin{equation*}\label{eq:multiChained:D0_in_CD2}
		\Dd_0 \subset \Cauchy{\Dd_2} \, .
	\end{equation*}
\end{lemma}

\begin{proof}
	Let $v \in \Dd_0$ and $w \in \Dd_1$.
	The Jacobi identity yields
	\begin{equation*}
		[v,[w,f]] + [f,[v,w]] + [w,[f,v]] = 0 ,
	\end{equation*}
	with the relations $[f,[v,w]] \in \Dd_2$ and $[w,[f,v]] \in \Dd_2$.
	The first relation is implied by the assumption that $\Dd_1$ is involutive.
	Hence, $[v,w] \in \Dd_1$ and therefore $[f,[v,w]] \in [f,\Dd_1] \subset \Dd_2$.
	From the assumptions $[f,v] \in [f,\Dd_0] \subset \Dd_1$ and involutivity of $\Dd_1$ the second relation $[w,[f,v]] \in \Dd_1 \subset \Dd_2$ follows directly.
	Consequently, $[v,[w,f]] \in \Dd_2$ must hold for all $w \in \Dd_1$.
	As $\Dd_2 = \Dd_1 + [f,\Dd_1]$ is generated by $\Dd_1$ together with the brackets $[f,w]$, $w \in \Dd_1$, and as $[v,\Dd_1] \subset \Dd_1$, it follows that $\Dd_0 \subset \Cauchy{\Dd_2}$.
\end{proof}

The following proof is a generalization of the considerations of \textcite[][Lemma A.5]{Gstottner:PhDThesis:2023}, where a similar construction has been established for a distribution sequence of the form $\Dd_0 \crksub{2} \Dd_1 \crksub{2} \Dd_2$, with $\Dd_1$ involutive and $\Dd_2$ non-involutive. %

\begin{proof}[Proof of \Cref{prop:multiChained:TFCCS_1}]
	Assume that the hypotheses of \Cref{prop:multiChained:TFCCS_1} hold.
	Throughout, we consider the index ranges $k,l=1,\ldots,m$ and $i,j=2,\ldots,m$. 
	We use the Einstein summation convention unless the summation is written out explicitly.
	
	\emph{Step~1} (Admissible form of the vector fields $c_2,\ldots,c_m$):
	Given the assumption \mbox{$c_j \in \Dd_1$} and the decomposition \mbox{$\Dd_1 = \Dd_0 + \spnb{v_1,\ldots,v_m}$}, each of the vector fields $c_j$ can be expressed as
	\begin{equation}\label{eq:multiChained:prf_cj_split}
		c_j = w_j + \alpha^k_j v_k , \qquad w_j \in \Dd_0 ,
	\end{equation}
	with uniquely determined coefficient functions $\alpha^k_j$, which proves~\eqref{eq:multiChained:tech_result_vec_fields_c}.
	As $c_j \notin \Dd_0$, at least one of the coefficient functions $\alpha^1_j, \ldots, \alpha^m_j$ does not vanish for each $j$.
	
	\emph{Step~2} (Weakening conditions on vector fields of the Cauchy characteristic distribution):
	Recall that we search for vector fields~\eqref{eq:multiChained:prf_cj_split} such that the distributions
	\begin{equation*}
		\Ed_1 = \Dd_0 + \spnb{c_2, \ldots, c_{m}} , \qquad
		\Ed_2 = \Dd_1 + \spnb{[c_2,f], \ldots, [c_{m}, f]}
	\end{equation*}
	satisfy $\Ed_1 \subset \Cauchy{\Ed_2}$.
	Given that $c_j \in \Dd_1$, we have $[c_j,f] \in [f,\Dd_1] \subset \Dd_2$ and therefore $\Ed_2 \subset \Dd_2$.
	Hence, $[v,w] \in \Ed_2 \subset \Dd_2$ must hold for any $v \in \Ed_1$ and $w \in \Ed_2$, further implying the weaker necessary condition $[v,w] \in \Dd_2$.
	This condition is ensured for any $v \in \Dd_0$, $w \in \Ed_2$ according to \Cref{lem:multiChained:D0_D1_D2}, and for any $v \in \spnb{c_2,\ldots,c_m}$, $w \in \Dd_1$ since $\Dd_1$ is involutive.
	Consequently, only the combination $v = c_i$ and $w = [c_j,f]$ remains, which yields the weaker necessary condition
	\begin{equation}\label{eq:multiChained:tech_result_weak}
		[c_i,[c_j,f]] \in \Dd_2 , \qquad 2 \leq i,j \leq m ,
	\end{equation}
	on the vector fields $c_2, \ldots, c_m$.
	
	\emph{Step~3} (Symmetry of the second-order Lie brackets):
	For all $1 \leq l,k \leq m$ the Jacobi identity yields
	\begin{equation*}
		[v_l,[v_k,f]] + [f,[v_l,v_k]] + [v_k,[f,v_l]] = 0 \, ,
	\end{equation*}
	with the relation $[f,[v_l,v_k]] \in \Dd_2$.
	Given that $\Dd_1$ is involutive, we have $[v_l,v_k] \in \Dd_1$ and therefore $[f,[v_l,v_k]] \in [f,\Dd_1] \subset \Dd_2$.
	As $[v_k,[f,v_l]] = -[v_k,[v_l,f]]$, it follows that
	\begin{equation}\label{eq:multiChained:bracket_symmetry}
		[v_l,[v_k,f]] = [v_k,[v_l,f]] \Mod \Dd_2 \, .
	\end{equation}
	
	\emph{Step~4} (Evaluating the condition on the coefficient functions):
	The bracket of~\eqref{eq:multiChained:tech_result_weak} decomposes into
	\begin{equation*}
		[c_i,[c_j,f]] = \underbrace{[w_i, \overbrace{[w_j,f]}^{\in \Dd_1}] + [w_i,\overbrace{[\alpha^k_j v_k,f]}^{\in \Dd_2}] + [\alpha^l_i v_l,\overbrace{[w_j,f]}^{\in \Dd_1}]}_{\in \Dd_2} + [\alpha^l_i v_l,[\alpha^k_j v_k,f]] \, .
	\end{equation*}
	Given the assumptions $[f,\Dd_0] \subset \Dd_1$ and $\Dd_2 = \Dd_1 + [f,\Dd_1]$, we have $[w_j,f] \in \Dd_1$ and $[\alpha^k_j v_k,f] \in \Dd_2$, respectively.
	According to \Cref{lem:multiChained:D0_D1_D2} the relation $w_i \in \Dd_0 \subset \Cauchy{\Dd_2}$ is satisfied, from which follows directly that the first two terms are in $\Dd_2$, whereas the third term is contained in $\Dd_1$ by involutivity of $\Dd_1$.
	Consequently,
	\begin{equation}\label{eq:multiChained:prf_mod_D0}
		[c_i,[c_j,f]] = [\alpha^l_i v_l,[\alpha^k_j v_k,f]] \Mod \Dd_2 .
	\end{equation}
	Applying the Leibniz rule~\eqref{eq:foundations:Leibniz} yields
	\begin{equation*}
		[\alpha^k_j v_k,f] = \alpha^k_j [v_k,f] - \Lie_f(\alpha^k_j)\, v_k ,
	\end{equation*}
	where $\Lie_f(\alpha^k_j) v_k \in \Dd_1$.
	Given that $\alpha^l_i v_l \in \Dd_1$ and that $\Dd_1$ is involutive, we obtain
	\begin{equation*}
		[\alpha^l_i v_l,[\alpha^k_j v_k,f]] = [\alpha^l_i v_l, \alpha^k_j [v_k,f]] \Mod \Dd_2 .
	\end{equation*}
	Expanding the remaining bracket by the Leibniz rule once more results in
	\begin{equation*}\label{eq:multiChained:tech_result_expansion}
		[\alpha^l_i v_l,[\alpha^k_j v_k,f]] =
		\alpha^l_i \alpha^k_j\, [v_l,[v_k,f]]
		+ \underbrace{\alpha^l_i \Lie_{v_l}(\alpha^k_j)\, [v_k,f]}_{\in \Dd_2}
		- \underbrace{\alpha^k_j \Lie_{[v_k,f]}(\alpha^l_i)\, v_l}_{\in \Dd_1} \Mod \Dd_2 .
	\end{equation*}
	Together with~\eqref{eq:multiChained:prf_mod_D0}, the condition~\eqref{eq:multiChained:tech_result_weak} is therefore equivalent to
	\begin{equation}\label{eq:multiChained:tech_result_bilinear}
		\sum_{l=1}^{m} \sum_{k=1}^{m} \alpha^l_i \alpha^k_j\, [v_l,[v_k,f]] \in \Dd_2 \, , \qquad 2 \leq i,j \leq m \, .
	\end{equation}
	
	\emph{Step~5} (Exploiting symmetry):
	Given~\eqref{eq:multiChained:tech_result_bilinear}, the terms with $l=k$ yield the first sum of~\eqref{eq:multiChained:tech_result_conditions_set}, whereas for $l \neq k$ the two terms associated with $(l,k)$ and $(k,l)$ can be combined using~\eqref{eq:multiChained:bracket_symmetry}, which results in the second sum of~\eqref{eq:multiChained:tech_result_conditions_set}.
	As the obtained expression is symmetric with respect to a permutation of $i$ and $j$, the conditions associated with the pairs $(i,j)$ and $(j,i)$ coincide. 
	Therefore, it suffices to require these conditions for $2 \leq i \leq j \leq m$, finally resulting in $\binom{m}{2}$ algebraic conditions in the $(m-1)m$ coefficient functions $\alpha^k_j$.
	
	Finally, since $\Dd_0 \subset \Cauchy{\Dd_2}$ by \Cref{lem:multiChained:D0_D1_D2}, the assumption $\Dd_1 \not\subset \Cauchy{\Dd_2}$ implies that at least one of the brackets $[v_l,[v_p,f]]$, $1 \le l \le p \le m$, is not contained in $\Dd_2$.
	Consequently, \eqref{eq:multiChained:tech_result_conditions_set} constrains the coefficient functions $\alpha^k_j$ in a nontrivial manner.
\end{proof}
\smallskip

\begin{remark}
	As stated in \textcite[Lemma A.5]{Gstottner:PhDThesis:2023}, for the special case $m=2$, only the vector field $c_2 = \alpha^1_2 v_1 + \alpha^2_2 v_2$ has to be determined, and the single condition~\eqref{eq:multiChained:tech_result_conditions_set} is of the form
	\begin{equation*}
		(\alpha^1_2)^2 [v_1,[v_1,f]] + 2\alpha^1_2 \alpha^2_2\, [v_1,[v_2,f]] + (\alpha^2_2)^2 [v_2,[v_2,f]] \in \Dd_2 \, .
	\end{equation*}
\end{remark}

%% file: MainMatter/09_multiChained/05_multiChained_conclusion.tex
\section{Concluding Remarks}\label{sec:multiChained:conclusion}

We introduced the triangular form \eqref{eq:multiChained:MCTF} for multi-input control-affine systems and gave necessary and sufficient conditions for static feedback equivalence to~\eqref{eq:multiChained:MCTF_0} and~\eqref{eq:multiChained:MCTF_1} that involve solely differentiation and algebraic operations.
These conditions are constructive in the sense that compatible flat outputs can be computed directly from the involved distributions, without explicitly transforming the system.
We demonstrated that the gantry crane in three dimensions is SFE to~\eqref{eq:multiChained:MCTF_1} and successfully recovered the load position as a flat output.
Our results extend structurally flat triangular forms to systems with $m\ge3$ inputs and provide sufficient conditions for flatness as well as procedures to derive flat outputs that are compatible with~\eqref{eq:multiChained:MCTF_0} and~\eqref{eq:multiChained:MCTF_1}.

Future work could address the characterization of further triangular forms, \eg \eqref{eq:multiChained:MCTF} with $s \geq 2$.
However, such a generalization may be considerably more complex than the step from $s=0$ to $s=1$.
For the case $s=1$, it suffices to identify the states belonging to $\Sigma_\zeta$ and to verify that the remaining subsystem is locally SFE to the (canonical) contact form with appended integrator chains. The reason is that in adapted coordinates the state $\chi^1_1$ associated with the distinguished input $\hat{u}^1$ and the states $(\zeta^1_2,\ldots,\zeta^1_m)$ acting as chained inputs of $\Sigma_\chi$ share the same relative degree $k^\zeta$. Consequently, any state transformation \mbox{$(\tilde{\zeta}^1_2,\ldots,\tilde{\zeta}^1_m)=\Phi(\chi,\zeta^1_2,\ldots,\zeta^1_m)$} is compatible with the triangular structure \eqref{eq:multiChained:MCTF_1}.
In contrast, for the case $s\geq 2$, after identifying $\Sigma_\zeta$, one can still analyze the remaining subsystem separately and test SFE to the contact form with integrator chains. If the test succeeds, the overall system can be rendered into a structurally flat triangular form similar to \eqref{eq:multiChained:MCTF}, with the difference that the lower subsystem $\Sigma_\zeta$ need not be a pure stack of integrator chains. In general, the derivatives $\dot{\zeta}^{i}_j$, for any $k^\zeta-s \leq i \leq k^\zeta-1$ and $2 \leq j \leq m$, may depend explicitly on the distinguished input $\hat{u}^1$.

%% file: BackMatter/backmatter.tex
\backmatter

\input{BackMatter/bibliography}
\printindex

%% file: BackMatter/bibliography.tex
\printbibliography